\documentclass[11pt]{article}
\usepackage[T1]{fontenc}
\usepackage{lmodern,microtype,amsmath,amssymb,amsthm,mathtools,mathrsfs,tikz-cd}
\usepackage[margin=1in]{geometry}
\usepackage{xurl,hyperref}
\usepackage{needspace}
\hypersetup{colorlinks=true,linkcolor=blue,citecolor=blue,urlcolor=blue,
pdftitle={Logical consequence and essential incompleteness in recursion categories -- Version 204},pdfauthor={Florian Lengyel}}
\newtheorem{theorem}{Theorem}[section]
\newtheorem{proposition}[theorem]{Proposition}
\newtheorem{lemma}[theorem]{Lemma}
\newtheorem{corollary}[theorem]{Corollary}
\newcommand{\N}{\mathbb N}
\newcommand{\PA}{\mathrm{PA}}
\newcommand{\Pfn}{\mathbf{Pfn}}
\newcommand{\ran}{\operatorname{ran}}
\newcommand{\llbracket}{\mathopen{[\![}}
\newcommand{\rrbracket}{\mathclose{]\!]}}
\title{Logical consequence and essential incompleteness\\
in recursion categories}
\author{Florian Lengyel\\
  \small\href{mailto:flengyel@gradcenter.cuny.edu}{\texttt{flengyel@gradcenter.cuny.edu}}}
\date{Version 204\\4 December 2026}

\newcommand{\Tm}{\mathsf{Tm}}
\newcommand{\Fm}{\mathsf{Fm}}
\newcommand{\FV}{\operatorname{FV}}
\newcommand{\Two}{\mathbf 2}
\newcommand{\Adm}{\mathsf{Adm}}
\newcommand{\im}{\operatorname{im}}
\newcommand{\Tot}{\operatorname{Tot}}
\newcommand{\Split}{\operatorname{Split}}
\newcommand{\Par}{\operatorname{Par}}
\newcommand{\Mono}{\operatorname{Mono}}
\newcommand{\List}{\mathsf L}
\newcommand{\nil}{\mathsf{nil}}
\newcommand{\cons}{\mathsf{cons}}
\newcommand{\mem}{\mathsf{mem}}
\newcommand{\del}{\mathsf{del}}
\newcommand{\ok}{\iota^{1}}
\newcommand{\fail}{\iota^{0}}
\theoremstyle{definition}
\newtheorem{definition}[theorem]{Definition}
\theoremstyle{plain}

\begin{document}
\maketitle

\begin{abstract}
In their 1987 paper \emph{Dominical categories: recursion theory without
elements}, Robert A. Di Paola and Alex Heller introduced recursion
categories as the setting for an algebraization of generalized
incompleteness. They reserved the algebraization for subsequent work. This
monograph aims to realize their objective. Instead of representing
computable functions in a given theory, we begin with a recursion
category and construct, under additional hypotheses, first-order
theories internal to its restriction idempotent completion. Suppose the
subobjects represented by a disjoint pair of restriction idempotents
generate a consistent theory.
That theory is essentially incomplete, meaning that it has no complete
consistent internal extension in its language, exactly when the pair is
inseparable. It is also initial among consistent theories with an
assignment of sentences that are provable on the first subobject and
refutable on the second. These initial theories assemble into a left
adjoint to the functor taking a theory to its theorem and refutation
subobjects. For each of three recursion categories, we construct a
consistent, essentially incomplete theory internal to its restriction
idempotent completion. The examples use Montagna's syntactic category
for Peano arithmetic (assuming that Peano
arithmetic is consistent), uniform oracle computation from all binary
representations of a fixed Miller sequence, and cosheaves on a three-point
space.
\end{abstract}

\clearpage
\pdfbookmark[1]{Contents}{contents}
\begingroup
\hypersetup{linktoc=all}
\ExplSyntaxOn
\NewCommandCopy \PrintContentsEntry \contentsline
\RenewDocumentCommand \contentsline { m m m m }
  {
    \regex_match:nnTF { \A (section|appendix) \. } {#4}
      { \hypersetup{linkcolor=blue} }
      { \hypersetup{linkcolor=black} }
    \PrintContentsEntry{#1}{#2}{#3}{#4}
  }
\ExplSyntaxOff
\small
\tableofcontents
\endgroup
\clearpage
\section*{Preface}
\addcontentsline{toc}{section}{Preface}

In their 1987 paper \emph{Dominical categories: recursion theory without
elements}, Robert A. Di Paola and Alex Heller introduced recursion
categories as the setting for an algebraization of generalized
incompleteness \cite[pp.~594--596]{DPH}. They reserved the
algebraization for subsequent work \cite[p.~629]{DPH}. This monograph aims
to realize their objective. Instead of representing computable functions in
a given theory, we begin with a recursion category\footnote{We use Heller's
1990 definition, which requires prodominicality in place of dominicality
\cite[Proposition~5.1 and Section~9]{Heller}. Montagna's syntactic category
fails dominicality \cite[p.~106]{Montagna}.} and construct internal
first-order theories.

For each of three recursion categories, we construct a
consistent, essentially incomplete theory. The first example uses
Montagna's syntactic category for Peano arithmetic~\cite[p.~105]{Montagna} and assumes that Peano
arithmetic is consistent. The other two illustrate Heller's call for
examples ``substantially different in spirit from the prototype''
\cite[p.~1252]{Heller}, the recursion category of partial recursive
functions. The second example concerns what one oracle program can compute
from every binary representation of a fixed Miller sequence. The third uses cosheaves on a
three-point space.

The construction takes place in the category of
total morphisms of the restriction idempotent completion. We assume this
category is regular and is a locos in the sense of
Cockett~\cite[p.~1]{CockettLists}. Maietti~\cite[Definition~2.5]{MaiettiLists}
calls such a category a \emph{regular locos}. Its parameterized lists supply first-order
syntax and finite derivations for a fixed variable object with decidable
equality. We also assume weak choice in the completion, meaning that
every partial monomorphism $p:X\rightharpoonup Y$
has a section $s:Y\rightharpoonup X$ satisfying $ps=\bar s$ and $psp=p$,
where $\bar s$ is the restriction idempotent of $s$
(Section~\ref{subsec:products-coproducts-local-connectedness}).

To see when a pair of disjoint subobjects generates an essentially
incomplete theory (Corollary~\ref{cor:signed-first-order-incompleteness}),
begin with Sections~\ref{sec:preliminaries} and~\ref{subsec:theories-and-interpretation},
then read Corollary~\ref{cor:domain-incompleteness} and
Sections~\ref{sec:internal-adjunctions} and~\ref{sec:free-first-order-theories}.
Consult Appendix~\ref{app:syntax-theories} for the construction of syntax
and derivations. For the diagonal comparison, read Section~\ref{sec:lifting}
together with its application to incompleteness in Theorem~\ref{thm:logical-comparison}.

Appendix~\ref{app:reading-lean-proofs} connects the results with their
Lean proofs and identifies the three theorems registered in version~3
of Palomar entry \texttt{PALOMAR-2026-11-22-000009}.

\subsection*{Acknowledgment of AI assistance}
\addcontentsline{toc}{subsection}{Acknowledgment of AI assistance}

Codex wrote Lean proofs under my direction. ChatGPT assisted with the
mathematical development and manuscript revisions. Claude (Anthropic)
reviewed manuscript drafts and checked citations and attributions against
the sources. ChatGPT and Claude each corrected errors in the other's
suggestions. I am responsible for the manuscript and its formalization.

\clearpage
\section{Introduction}

Suppose a theory must prove some propositional atoms and refute others.
Can those requirements rule out a complete consistent extension with
computably enumerable (c.e.) theorems? In a propositional language with atoms $p_n$, take
disjoint c.e.\ sets $A,B\subseteq\N$. Assert $p_n$ for $n\in A$ and
$\neg p_n$ for $n\in B$. If a complete consistent extension in this language had a
computable enumeration of its theorems, we could decide, for
each $n$, whether $p_n$ is a theorem by waiting for $p_n$ or $\neg p_n$
to appear. Completeness ensures that at least one appears, and
consistency that at most one does. The set of positive answers would contain $A$ and be disjoint
from $B$. If $A,B$ are \emph{recursively inseparable}, there is no such
recursive set and hence no such extension.

We ask the corresponding question for first-order theories internal to
the restriction idempotent completion of a recursion category. For
partial functions, a subset $A$ of $X$ determines both a subobject
$A\hookrightarrow X$ and a restriction idempotent, the partial identity
on $A$. A partition into two sets gives complementary partial identities.
In a restriction category with restriction zeros, a disjoint pair of restriction idempotents
$a,b$ on $X$ is \emph{inseparable} if no complementary pair $c,c'$ on
$X$ satisfies $a\le c$ and $b\le c'$. Under the hypotheses below, $a,b$ generate a first-order theory by
specifying which atoms to assert and which to refute. If the theory is
consistent, it has no complete consistent internal extension in its
language exactly when $a,b$ are inseparable
(Corollary~\ref{cor:signed-first-order-incompleteness}). A consistent
theory with no such extension is called \emph{essentially incomplete}.

\subsection{The theory generated by a pair}
\label{subsec:intro-generated}

Let $\mathscr C=\Split(\mathscr R)$ be the restriction idempotent
completion of a recursion category $\mathscr R$, and let
$\mathcal D=\Tot(\mathscr C)$ be its category of total morphisms.
A \emph{locos} is a category with finite limits, disjoint pullback-stable
finite coproducts, and a parameterized list object for each object
\cite[p.~1]{CockettLists}. A \emph{regular locos} is a locos that is
also a regular category \cite[Definition~2.5]{MaiettiLists}.
Assume that $\mathcal D$ is a regular locos and that every monomorphism
in $\mathcal D$ has a partial inverse in $\mathscr C$.
Splitting then identifies the restriction idempotents on $X$ with the
subobjects of $X$ in $\mathcal D$
(Section~\ref{subsec:restriction-idempotents}). Fix a variable object
with decidable equality for the presentations in $\mathcal D$.
The parameterized lists in $\mathcal D$ suffice to
construct syntax for first-order signatures of bounded finite arity and
derivations in every parameter slice
(\hyperref[par:initial-lists]{Appendix~\ref*{app:categorical-hypotheses}}).

For an object $X$ of $\mathcal D$, take a first-order language whose
only nonlogical symbols are nullary predicates indexed by $X$. Let $S_X$ be its sentence object and
$\theta_X:X\to S_X$ its atomic sentence constructor. For disjoint subobjects $a,b$ of $X$, let $T_{a,b}$ be the
theory generated by these atoms on $a$ and their negations on $b$. Its theorems
form the image of the morphism sending each derivation of a sentence
to its conclusion (Theorem~\ref{thm:first-order-theory}).
Let $T_Q\hookrightarrow S_Q$ be a consistent theory in a presentation
$Q$, where $S_Q$ is the object of formulas with no free variables and
$\nu_Q:S_Q\to S_Q$ is negation. For a total morphism $h:Y\to Z$ and a
subobject $B\hookrightarrow Z$, write $h^*B$ for its inverse image on $Y$.
Thus $T_Q$ and $\nu_Q^*T_Q$, the subobjects of provable and
refutable sentences, are disjoint. The theory is complete if their
join is all of $S_Q$.

Suppose $T_{a,b}$ is consistent. A total assignment $f:X\to S_Q$
extends uniquely to a logical translation whose sentence component
$\sigma_S:S_X\to S_Q$ satisfies $\sigma_S\theta_X=f$. This translation is a
morphism of theories from $T_{a,b}$ to $T_Q$ exactly when
\[
                 a\le f^*T_Q,\qquad b\le f^*(\nu_Q^*T_Q).
\]
This universal property gives a left adjoint to the functor taking
a consistent theory to its theorem and refutation subobjects
(Theorem~\ref{thm:free-first-order-adjunction}).
Suppose $a,b$ are inseparable and $f$ satisfies the two bounds.
A separator for the theorem and refutation
subobjects of a consistent closed extension of $T_Q$ would pull back
along $f$ to a separator of $a,b$. Hence every such extension is
incomplete (Corollary~\ref{cor:domain-incompleteness}).
Taking $T_Q=T_{a,b}$ and $f=\theta_X$ gives essential incompleteness
of the generated theory. Conversely, a
separator of $a,b$ gives a one-element interpretation of the language of $T_{a,b}$
with the specified truth values on the atoms. Its true sentences form
a complete consistent extension of $T_{a,b}$
(Corollary~\ref{cor:signed-first-order-incompleteness}).
If equality on the atom object $X$ is decidable, disjointness of $a,b$
already implies consistency of $T_{a,b}$
(Proposition~\ref{prop:finite-support-consistency}).

\subsection{Inseparable pairs from diagonal computations}

Where do inseparable pairs come from? Suppose the recursion category
$\mathscr R$ has ranges and binary restriction coproducts. Choose an
object $U$ of $\mathscr R$, a Turing morphism
$\tau:U\times U\rightharpoonup U$, and an isomorphism $U\cong U+U$.
The morphism $\tau$ evaluates programs on arguments. Evaluating a program on itself
and taking the inverse images of the two output summands gives disjoint
restriction idempotents $a_0,a_1$ on $U$.

Let $\mathcal A$ be a restriction category with ranges, restriction zeros
and binary restriction coproducts. A \emph{range functor} preserves
restrictions and ranges \cite[p.~424]{CGHRangeI}. Section~\ref{sec:lifting}
compares the diagonal pair with its image under a range functor
$F:\mathscr R\to\mathcal A$ that also preserves restriction zeros and
binary restriction coproducts. Assume $F(1_U)\ne0$.
Let $P,N$ be disjoint restriction idempotents on $FU$ containing
$F(a_0),F(a_1)$, respectively. A \emph{conditional} for $N,P$ is a partial
morphism $s:FU\rightharpoonup FU+FU$ whose inverse images of the first
and second summands are $N$ and $P$, respectively. If such a conditional
lifts to $\ell:U\rightharpoonup U+U$, so that $F\ell=s$ under the
canonical coproduct identification,
then some total $g:U\to U$ has
$\ran(Fg)$ nonzero and disjoint from $P\vee N$. Hence $P\vee N\ne1_{FU}$
(Theorem~\ref{thm:comparison}). In particular, $a_0,a_1$ are
inseparable if, for every complementary pair on $U$, a total morphism
$U\to U+U$ agrees with the second injection on the first part and
the first injection on the second
(Corollary~\ref{cor:source-conditionals}).
Appendix~\ref{app:lifting-counterexample} gives a faithful range functor
for which the image pair has a separator and no conditional for that
separator lifts.

When $\mathcal A$ is split, $F$ extends to
$\widehat F:\Split(\mathscr R)\to\mathcal A$. For a theory with sentence
object $S$ and a total sentence assignment $\theta:(U,1_U)\to S$, take
$P,N$ to be the inverse images of the interpreted theorem and refutation
idempotents along $\widehat F\theta$. If the interpreted idempotents are
disjoint, $F(a_0)\le P$, $F(a_1)\le N$, and a conditional for $N,P$
lifts along $F$, then the theorem and refutation
idempotents have proper join both on the original sentence object
and on the interpreted sentence object (Theorem~\ref{thm:logical-comparison}).

\subsection{The category over the theorem object}

An internal theory $t:T\hookrightarrow S$ determines a recursion
category. Write $\mathscr C[T]$ for the category of partial maps with
monic domain inclusions in the slice $\mathcal D/T$. Its full restriction
subcategory on the projections $T\times X\to T$ for $X$ in $\mathscr R$
is a recursion category whose restriction idempotent completion is
equivalent to $\mathscr C[T]$ (Lemma~\ref{lem:partial-slice-turing}).
For a theory inclusion $i:T\hookrightarrow U$ in the same language,
postcomposition defines a fully faithful restriction functor
$\Sigma_i:\mathscr C[T]\to\mathscr C[U]$. On the underlying categories,
$\Sigma_i$ is both left and right adjoint to pullback along $i$
(Theorem~\ref{thm:theory-extension}).

For a consistent theory $t:T\hookrightarrow S$, consider its constant family
$1_T\times t:T\times T\hookrightarrow T\times S$ in $\mathscr C[T]$.
If this family is essentially incomplete, then so is $t$.
Extensions of the constant family may vary with the
parameter in $T$. For the converse, suppose $\lambda:1\to T$ is a point,
where $1$ is terminal in $\mathcal D$. If $W\hookrightarrow T\times S$
is a complete consistent extension of the constant family, then
$(\lambda\times1_S)^*W\hookrightarrow S$ is a complete consistent
extension of $t$.
A logical theorem $1\to S$ factoring through $t$ supplies such a point
(Theorem~\ref{thm:associated-incompleteness}).

\subsection{Three recursion categories}

\paragraph{Arithmetic.}
Montagna asked how his syntactic recursion category $S_{\PA}$ for Peano
arithmetic relates to the category of partial recursive functions
\cite[pp.~114--115]{Montagna}. For a c.e.\ axiom set containing the
chosen $\PA$ axioms, Section~\ref{subsec:numerical-realization} gives a
computable bijection between numerical codes for derivations ending in
sentences and the corresponding syntactic codes under standard
interpretation. This bijection preserves conclusions.
For $M=\N$ or an ultrapower of $\N$, interpreting program graphs in $M$
gives a range functor from $S_{\PA}$ to the category of sets and partial functions.
Let $T$ be the theory of a consistent c.e.\ set $\Gamma$ of arithmetic
axioms from which every $\PA$ axiom is derivable. Let $\alpha(x)$ assert
that program $x$ halts on input $x$ with even output, and let $\underline n$
denote the numeral for $n$. On the numerical object $\omega$ of $S_{\PA}$,
searching for a $\Gamma$-proof of $\alpha(\underline n)$ or its negation
gives a lift $\omega\rightharpoonup\omega+\omega$ of the conditional
for refutation and provability in $M$
(Lemma~\ref{lem:arithmetic-proof-search}).
Applying Theorem~\ref{thm:logical-comparison}
gives incompleteness of the theory generated by $\Gamma$ in $\Split(S_{\PA})$
and of its interpretation in each such $M$
(Theorem~\ref{thm:arithmetic-internal-comparison}).

The primitive-recursive map $n\mapsto\ulcorner\alpha(\underline n)\urcorner$
sends indices of programs that halt on their own index with even output
into the theorem codes of $T$, and those that do so with odd output
into its refutation codes. Since these two sets of indices are recursively inseparable, so are the
two sets of standard sentence codes (Lemma~\ref{lem:arithmetic-diagonal-representation} and
Corollary~\ref{cor:arithmetic}).

Kleene constructed an \emph{effectively inseparable} pair of disjoint
c.e.\ sets $C_0,C_1$. From indices of disjoint c.e.\ supersets
$D_0\supseteq C_0$ and $D_1\supseteq C_1$, one can compute a number
outside $D_0\cup D_1$ \cite[pp.~800--802]{Kleene1950}.
Montagna formulated effective inseparability using a total morphism on
indices and asked whether an effectively inseparable pair can lose this
property under standard interpretation
\cite[Remark~3.1]{Montagna}. Proposition~\ref{prop:standard-separability-counterexample}
treats ordinary inseparability. If $\PA$ is consistent, there are two
restriction idempotents on $\omega$ in $S_{\PA}$ with no complementary
separator even though both representing predicates have empty truth sets in $\N$.
For which pairs of $\PA$-provably disjoint $\Sigma_1$ predicates does
recursive separability of their truth sets in $\N$ imply separability of
the represented restriction idempotents in $S_{\PA}$?

For a program index $e$, let $\Gamma_e$ consist of the chosen $\PA$ axioms
and all arithmetic sentences on whose codes the program with index $e$ halts.
Theorem~\ref{thm:uniform-independent-sentences} constructs a morphism
from the numerical object to the sentence object in $\Tot(\Split(S_{\PA}))$.
Its standard interpretation is a total recursive function on program indices.
Whenever $\Gamma_e$ is consistent, the value at $e$ codes a sentence
independent of $\Gamma_e$. If $\PA$ is consistent, this function witnesses
effective extensibility in Pour-El's sense for the presentation of $\PA$
in Section~\ref{subsec:uniform-independent-sentences}
\cite[p.~61, Definition~8]{PourEl}\cite[p.~272]{PourEl1970}.
Splitting the restriction idempotents of $S_{\PA}$ for even and odd diagonal
outputs gives two subobjects of $\omega$ in $\Tot(\Split(S_{\PA}))$.
If $\PA$ is consistent, these subobjects generate a consistent, essentially
incomplete internal theory in the first-order language whose only nonlogical
symbols are nullary predicates indexed by $\omega$
(Lemma~\ref{lem:arithmetic-signed-theory}).

\paragraph{Uniform computation.}
Fix a Miller sequence $a:\N\to[0,1]$. A binary representation of $a$
encodes one binary expansion of each $a(n)$, allowing either expansion
when two exist. The defining property of $a$ is that
if the oracle program with index $d$ computes the same real $r\in[0,1]$
from every binary representation of $a$, then $a(d)=r$. Bauer and
Hanson give this binary formulation of Miller's construction
\cite[Theorem~6.3]{Miller2004}\cite[Definition~2.1 and Theorem~2.2]{BauerHanson}.
Section~\ref{sec:miller-category} constructs a recursion category
$\mathcal E_a$ for $a$. A morphism is a partial function computed by one
oracle program with the same values and
halting domain for every binary representation of $a$. Each
representation computes a separator of $\{n:a(n)<1/2\}$ and $\{n:a(n)>1/2\}$,
but no program computes the same separator from every representation
(Corollary~\ref{cor:miller-cuts-inseparable}). In $\Split(\mathcal E_a)$
we extend the theory of real closed ordered fields by constants $c_n$ and
the strict rational bounds on $c_n$ that hold at $a(n)$. This theory
proves $2c_n<1$ when $a(n)<1/2$ and refutes it when $a(n)>1/2$.
Every consistent
extension in this language is incomplete if it has an axiom set that one
oracle program semidecides from every binary representation of $a$
(Theorem~\ref{thm:miller-incompleteness}).

\paragraph{Cosheaves on a three-point space.}
Let $X$ be the three-point space obtained by gluing two Sierpi\'nski
spaces along their open singletons. A set-valued cosheaf on $X$ is
determined up to isomorphism by its values on the two copies and the
maps from its value on their intersection. These form a diagram of
shape $1\leftarrow0\to2$. Let $\mathcal E$ be the category of diagrams
of this shape in the category of c.e.\ sets and computable maps.
Section~\ref{sec:cosheaves} constructs $\mathscr R_X$ as a full subcategory
of the category of partial maps in $\mathcal E$ with monic domain inclusions.
This recursion category is not restriction equivalent to the category of
partial recursive functions (Proposition~\ref{prop:fork-distinction}).
Let $Y$ be a diagram in $\mathcal E$ with maps $u_j:Y_0\to Y_j$ for
$j=1,2$, and let $A,B$ be disjoint c.e.\ subfunctors of $Y$.
A separator consists of subsets $C_i\subseteq Y_i$ decidable on $Y_i$
with $A_i\subseteq C_i$ and $B_i\cap C_i=\varnothing$ for $i=0,1,2$,
such that $u_j^{-1}(C_j)=C_0$ for $j=1,2$.
We construct an internal propositional theory whose evaluations at the
endpoints $1$ and $2$ are consistent. Every consistent extension of either endpoint
theory in its language with a c.e.\ axiom set leaves an atom undecided
(Corollary~\ref{cor:cosheaf-essential-incompleteness}).
The internal propositional theory has a conservative first-order
extension that is itself essentially incomplete (Proposition~\ref{prop:fork-first-order-conservative}).
The construction over the theorem object applies in all three categories
(Corollaries~\ref{cor:arithmetic-associated-categories},
\ref{cor:miller-associated-categories} and~\ref{cor:fork-associated-theories}).

Table~\ref{tab:first-order-examples} identifies where the hypotheses of
Section~\ref{subsec:intro-generated} are verified for each category.
The parameterized lists in its last row also give the derivation algebras
for varying axiom subobjects used in Theorem~\ref{thm:associated-incompleteness}.
For the ordered-field signature with constants $c_n$, see
Section~\ref{subsec:miller-field-theory}. For the propositional and
first-order signatures on the three-point space, see
Sections~\ref{subsec:fork-propositional-theories} and~\ref{subsec:fork-first-order}.
\begin{table}[htbp]
\centering
\caption{Hypotheses for first-order theories in the three examples.}
\label{tab:first-order-examples}
\small
\renewcommand{\arraystretch}{1.22}
\begin{tabular}{@{}p{.35\linewidth}lll@{}}
\hline
Hypothesis & Arithmetic & Miller sequence & Three-point space \\
\hline
\raggedright Regularity and disjoint, pullback-stable finite coproducts
  & Lem.~\ref{lem:syntactic-total-category}
  & Prop.~\ref{prop:miller-theory-realization}
  & Prop.~\ref{prop:fork-total} \\
\raggedright Partial inverses of monomorphisms
  & Lem.~\ref{lem:syntactic-total-category}
  & Prop.~\ref{prop:miller-theory-realization}
  & Props.~\ref{prop:fork-structure},~\ref{prop:fork-recursion} \\
\raggedright Decidable equality on variables
  & \S\ref{sec:st-parameterized-syntax}
  & Prop.~\ref{prop:miller-theory-realization}
  & Prop.~\ref{prop:fork-first-order-realization} \\
\raggedright Parameterized list objects
  & Prop.~\ref{prop:st-list-initiality}
  & Prop.~\ref{prop:miller-theory-realization}
  & Prop.~\ref{prop:fork-syntax-initial} \\
\hline
\end{tabular}
\end{table}

\subsection{Related work}

\subsubsection{Categories of partial computation}

To describe partial computation, we use Cockett and Lack's restriction
categories \cite{CockettLack} (Section~\ref{sec:preliminaries}).
Rosolini generalized dominical categories to $P$-categories
\cite{RosoliniThesis,Rosolini}, which Heller used to define prodominical
categories \cite[Section~5]{Heller}.
Cockett and Hofstra show that a Turing object carries a partial
combinatory algebra. The Turing category is equivalent to the category
obtained by splitting a class of idempotents in the category of
computable morphisms between finite powers of that algebra
\cite[Theorem~4.9]{CockettHofstra}.

Heller's existence theorem for recursion categories assumes local
connectedness of the ambient category \cite[Sections~8--9]{Heller}.
Di Paola and Montagna asked for a generalization covering their
syntactic categories \cite[p.~644]{DPM}. A version of Heller's theorem
places the local connectedness hypothesis on the target of a faithful
iteration functor from the ambient category. The target is called
\emph{separated} because its connected restriction idempotents are
jointly epimorphic \cite{Lengyel2004,Corrections}.

\subsubsection{Diagonal inseparability in recursion categories}

Di Paola and Heller gave conditions on sections and coproducts in a
dominical recursion category under which the two diagonal domains of
a Turing morphism $X\times X\rightharpoonup X+X$ are inseparable whenever $1_X\ne0_X$
\cite[pp.~621, 625--626, Theorem~8.15]{DPH}.
Section~\ref{subsec:di-paola-heller-diagonal} gives their hypotheses
and the argument in restriction-category notation.

An equivalence relation $R$ on $\N$ is \emph{precomplete} if for each
partial recursive $\psi:\N\rightharpoonup\N$ there is a total recursive
$g:\N\to\N$ with $\psi(x)\mathrel R g(x)$ wherever $\psi(x)$ is defined.
For such an $R$, Ershov's fixed-point theorem for the quotient numbering
$n\mapsto[n]_R$ says that for every total recursive $f:\N\to\N$ there
is an $n$ with $f(n)\mathrel R n$
\cite[Ch.~II, \S4, Proposition~8, p.~161, and remark on p.~162]{Ershov1977}%
\cite[p.~1153, Theorem~3.1]{BarendregtTerwijn}.
It follows that any two distinct $R$-classes are recursively inseparable
\cite[p.~126, Proposition~2(b)]{Bernardi}. Bernardi extends the fixed-point
theorem to dominical recursion categories \cite[\S3, Corollary~1]{Bernardi}.
In one of his numerical examples, two program indices are equivalent exactly when
$\PA$ proves that they compute the same partial function \cite[p.~125]{Bernardi}.
Montagna obtained effectively inseparable pairs of domains in his
syntactic recursion category for $\PA$
\cite[pp.~105--108 and Remark~3.1]{Montagna}. Di Paola and Montagna
defined the categories $S_T$ for consistent extensions $T$ of $\PA$
\cite[p.~646]{DPM}. Section~\ref{sec:arithmetic} constructs an
internal theory from the diagonal pair in $S_{\PA}$.

The diagonal pair of Theorem~\ref{thm:comparison} also occurs in
an earlier comparison theorem \cite[Theorem~4.1]{Lengyel2006}.
Appendix~\ref{app:lifting-counterexample} gives a counterexample to
that theorem as stated. Cockett credits me with the following result.
Every nontrivial discrete Turing category with finite joins of compatible
morphisms stable under composition has inseparable restriction
idempotents \cite[Sections~5.3 and 7.1, Theorem~7.8]{CockettComputability}.

\subsubsection{Inseparable sets and theories}

Martin and Pour-El constructed an essentially undecidable c.e.\ theory $U$
of one equivalence relation. Every c.e.\ extension of $U$ in the same
language is axiomatizable over $U$ by one sentence. Their starting axioms
require an equivalence relation with at most one class of each positive
finite size. To obtain $U$ they effectively enumerate a set of positive
integers with infinite complement. When $n$ enters this set, they adjoin
either the assertion that exactly one class has $n$ elements or its negation
\cite[Theorem~I and its proof, pp.~205--207]{MartinPourEl}.
Downey gives the propositional version in the language with atoms $p_n$
\cite[p.~245 and Theorem~3.1, p.~249]{Downey}. For some recursively inseparable c.e.\
sets $A,B$, the axioms $p_n$ for $n\in A$ and $\neg p_n$ for $n\in B$
generate a theory $T$ for which every c.e.\ extension in this language
is axiomatizable over $T$ by one formula.
For any recursively inseparable c.e.\ pair $A,B$, Cheng uses a first-order
language with zero, successor and a unary predicate $P$. His axioms
distinguish the numerals $\underline n$ and assert $P(\underline n)$ for
$n\in A$ and $\neg P(\underline n)$ for $n\in B$. Every consistent
c.e.\ extension in this language leaves some $P(\underline n)$ undecided
\cite[Definition~3.4 and Lemma~3.5]{Cheng}.

Shoenfield uses an inseparable pair to construct an essentially
undecidable theory of an equivalence relation. Every consistent
c.e.\ extension in its language is undecidable. Given a nonrecursive
c.e.\ set $A$, he constructs
recursively inseparable c.e.\ sets $B,C$, each of the Turing degree of $A$
\cite[Theorem~1, p.~389]{Shoenfield}. With indices starting at zero, let $A_n$ assert
that some equivalence class has exactly $n+1$ elements. Shoenfield
requires at most one class of each positive finite size and adds $A_n$ for
$n\in B$ and $\neg A_n$ for $n\in C$. In a consistent decidable extension,
the set of $n$ for which $A_n$ is provable would recursively separate
$B$ from $C$. The set of theorems of Shoenfield's theory has the same
Turing degree as $A$
\cite[Theorem~2, pp.~390--391]{Shoenfield}.

Smullyan considers systems in which some sentences are designated
provable and some refutable. The representation function takes an
expression $E$ and a natural number $n$ to an expression $E(n)$,
which is a sentence when $E$ is a predicate. Consistency means that no sentence
is both provable and refutable. A predicate $H$ \emph{strongly separates}
disjoint sets $A,B$ if $H(n)$ is provable for $n\in A$ and refutable
for $n\in B$. A set is \emph{definable} if some predicate strongly
separates it from its complement \cite[Chapter~III, \S5, p.~48]{Smullyan}.
Write $E_i$ for the expression with G\"odel number $i$. Smullyan assumes
that a single total computable function $s$ gives
$s(i,n)=\ulcorner E_i(n)\urcorner$ for all $i,n$.
Thus the diagonal $i\mapsto s(i,i)$ is computable
\cite[Chapter~III, \S8, p.~52]{Smullyan}. With this coding, if every
recursive set is definable, no recursive set separates the codes of
provable sentences from those of refutable sentences
\cite[Chapter~III, \S16, Theorem~22, p.~59]{Smullyan}. Consistency makes
the two sets disjoint. For a consistent arithmetical system in which every
recursive set is definable, the sets of codes of provable and refutable
sentences are therefore recursively inseparable. This is statement~(3)
of Di Paola and Heller \cite[p.~595]{DPH}.

If a predicate $H$ in a consistent system strongly separates a
recursively inseparable pair, the sets of codes of the system's provable and
refutable sentences are recursively inseparable \cite[Chapter~III, \S17,
Theorem~23(b), pp.~59--60]{Smullyan}. For this implication it suffices
that $n\mapsto\ulcorner H(n)\urcorner$ be computable for that $H$.
The inverse image of a recursive separator of these two sets would
recursively separate the given pair. In synthetic computability, Kirst
and Peters construct an independent sentence in each consistent extension
with semidecidable provability when the original system strongly separates
their diagonal pair \cite[Fact~19 and Theorem~20]{KirstPeters}.
In Corollary~\ref{cor:domain-incompleteness},
a separator of the theorem and refutation restriction idempotents would
pull back along the total morphism $\theta:X\to S$ to a separator of
the given inseparable pair on $X$.

Janiczak proved that the first-order theory of one equivalence relation
is decidable \cite[\S3, Theorem~4]{Janiczak}. Murwanashyaka, Pakhomov,
and Visser's theory $\mathsf{Jan}$ further requires, for each $n\ge1$,
at most one class of size $n$ and at least $n$ classes of size at
least $n$ \cite[\S4.1]{MPV}. For disjoint c.e.\ sets $B,C$, they adjoin
$A_n$ for $n\in B$ and $\neg A_n$ for $n\in C$. The resulting theory is essentially
undecidable exactly when $B,C$ are recursively inseparable
\cite[Section~4.4, p.~1169]{MPV}.
Over $\mathsf{Jan}$, every first-order sentence is provably equivalent to
an effectively obtainable Boolean combination of the $A_n$
\cite[Theorem~4.1(i), proof of~(ii), and Theorem~4.3]{MPV}.
The complete consistent extensions of $\mathsf{Jan}$ are obtained by
choosing one of $A_n,\neg A_n$ for every $n$
\cite[Section~4.1 and Theorem~4.3, pp.~1163--1164]{MPV}.
Thus each set $D$ containing $B$ and disjoint from $C$ gives a complete consistent
extension by adjoining $A_n$ for $n\in D$ and $\neg A_n$ otherwise.
This extension is c.e.\ exactly when $D$ is recursive.

For disjoint c.e.\ subsets $B,C$ of the numerical object $\N$ in
Section~\ref{subsec:numerical-realization}, complementary separators
are exactly the pairs $(D,\N\setminus D)$ with $D$ a recursive
separator of $B,C$. Equality on $\N$ is decidable, so
Proposition~\ref{prop:finite-support-consistency} gives consistency of
$T_{B,C}$. By Corollary~\ref{cor:signed-first-order-incompleteness},
$T_{B,C}$ is essentially incomplete exactly when the corresponding
extension of $\mathsf{Jan}$ is essentially undecidable.
Ehrenfeucht constructed a c.e.\ theory for which a recursive set separates
the codes of provable sentences from the codes of refutable sentences, although every consistent
c.e.\ extension in its language is undecidable
\cite{Ehrenfeucht}\cite[\S2.4, after Theorem~9]{VisserEHU}.

Je\v{r}\'{a}bek takes a finitary
consequence relation on a countable set of formulas and gives a translation
into classical propositional logic that preserves and reflects consequence
\cite[Theorem~2.4]{Jerabek}. Thus each deductively closed theory is the
inverse image of the propositional theory generated by its translated
formulas. With an effective coding of formulas, Je\v{r}\'{a}bek's translation
has the same Turing degree as consequence from finite sets of premises.

To construct the retraction in
Proposition~\ref{prop:fork-first-order-conservative}, interpret equality
and quantification at each vertex on a one-element domain. The quantifier
clause is the singleton case of finite-domain grounding
\cite[Section~3.2, p.~230]{WittocxMarienDenecker}. The interpretations
commute with the two transition maps and give a retraction $k:S_{\mathrm f}\to S$
of the inclusion $j:S\to S_{\mathrm f}$ of propositional sentences into
first-order sentences. The first-order extension proves $j(\varphi)$ exactly
when the propositional theory proves $\varphi$
(Proposition~\ref{prop:fork-first-order-conservative}).

\subsubsection{Internal arithmetic and categorical provability}

Maietti characterizes the initial arithmetic universe $U_0$ as the initial
pretopos with parameterized list objects
\cite[Definition~2.6 and Theorem~6.3]{MaiettiLists}. Van Dijk and
Gietelink Oldenziel construct an initial arithmetic universe $U'_0$
inside $U_0$. In their account of Joyal's argument, syntactic
completeness of $U'_0$ implies that $U'_0$ is trivial. If $U_0$ is
consistent, it cannot prove the consistency of $U'_0$
\cite[Theorems~5.8, 5.19 and 5.20]{vanDijkGO}.

Di Paola and Heller point out that diagonalizable algebras and the
provability logic $\mathrm{GL}$ take the formalized L\"ob theorem as an
axiom. In modal notation it is
$\Box(\Box\varphi\to\varphi)\to\Box\varphi$, where $\Box$ expresses
provability. They discuss the difficulty of extending the
de Jongh--Sambin fixed-point theorem to numerals and quantification
\cite[pp.~595--596]{DPH}. Di Paola exhibited an arithmetical formula
$F(x)$ for which provable equivalence need not preserve the fixed-point
property \cite{DiPaolaFixedPoints}. In every c.e.\ $\Sigma_1$-sound
extension $T$ of $\PA$ there are $T$-provably equivalent sentences
$\varphi,\psi$ such that
\[
 T\vdash\varphi\leftrightarrow F(\underline{\ulcorner\varphi\urcorner}),
 \qquad
 T\nvdash\psi\leftrightarrow F(\underline{\ulcorner\psi\urcorner}).
\]
Ramesh derives a categorical form of
L\"ob's theorem for \emph{introspective theories}, corresponding to
the inference from $\Box\varphi\vdash\varphi$ to $\vdash\varphi$.

An essentially algebraic theory extending the theory of categories with finite limits
is introspective if each model is equipped with a homomorphism into an
internal model of the same theory in its underlying category
\cite[Definition~2.7 and the discussion on p.~48]{Ramesh2023}.
For the modal endofunctor $\Box$ on the category of global presheaves
of an introspective theory, each $g:\Box P\to P$ has a unique guarded fixed
point $\omega:1\to P$ satisfying $g\circ\Box(\omega)=\omega$, with
$\Box 1$ identified with $1$ \cite[Theorem~4.19, p.~82]{Ramesh2023}.
Ramesh's arithmetic example uses finite set theory in a formulation
bi-interpretable with $\PA$. He takes the exact completion of its regular
category of $\Sigma_1$-definable classes and maps whose $\Sigma_1$
graphs are provably total and single-valued
\cite[\S2.4.1, Construction~2.9]{Ramesh2023}.
His other examples include the initial arithmetic universe and full
subcategories of presheaves for guarded recursion and for $\mathrm{GL}$
\cite[Sections~2.4.2 and 6.4]{Ramesh2023}.

Cockett starts with a provability predicate for the restriction order on
programs in a nontrivial Turing category with a restriction zero. On the
restriction terminal object he constructs a restriction idempotent distinct
from both zero and the identity
\cite[Section~7.5, Theorem~7.14]{CockettComputability}. In our construction, the theorem
subobject is the image of the conclusion morphism from derivations ending
in sentences.

\section{Categorical preliminaries}\label{sec:preliminaries}

\subsection{Partial maps and restriction idempotents}\label{subsec:restriction-idempotents}

Composition is written $gf=g\circ f$, so $f$ is applied first.
In a \emph{restriction category} $\mathcal C$, each $f:X\rightharpoonup Y$
has a restriction $\bar f:X\rightharpoonup X$. For $g:X\rightharpoonup Z$
and $h:Y\rightharpoonup W$, the axioms~\cite[Section~2.1.1]{CockettLack} are
\[
 f\bar f=f,\qquad
 \bar f\bar g=\bar g\bar f,\qquad
 \overline{g\bar f}=\bar g\bar f,\qquad
 \bar h f=f\overline{hf}.
\]
The morphisms $\bar f$ are idempotent. They are called
\emph{restriction idempotents}, or \emph{domains} in
recursion-category terminology \cite[Section~5]{Heller}.
The morphism $f$ is \emph{total} when $\bar f=1_X$.
The \emph{category of total morphisms} $\operatorname{Tot}(\mathcal C)$
has the objects of $\mathcal C$ and its total morphisms.
A \emph{restriction functor} $F:\mathcal C\to\mathcal A$ between
restriction categories satisfies $F(\bar f)=\overline{F(f)}$ for every
morphism $f$. A \emph{restriction equivalence} consists of restriction
functors in both directions whose composites are naturally isomorphic
to the respective identity functors.

Restriction idempotents on $X$ are ordered by $a\le b$ when $ba=a$.
Their meet is composition, their greatest element is $1_X$, and
$a\vee b$ denotes their least upper bound when it exists.
For parallel partial morphisms, the restriction order is
$f\le g$ when $f=g\bar f$.
Parallel morphisms $f,g:X\rightharpoonup Y$ are \emph{compatible} when
$f\bar g=g\bar f$. Their join, when it exists, is their least upper
bound in the restriction order.
A \emph{restriction zero} $0_{X,Y}:X\rightharpoonup Y$ is
absorbing under composition and satisfies
$\overline{0_{X,Y}}=0_{X,X}$. We abbreviate $0_{X,X}$ to $0_X$.
Restriction idempotents $a,b$ on $X$ are disjoint when $ab=0_X$.
They are complementary when also $a\vee b=1_X$.
A disjoint pair $a_0,a_1$ is \emph{inseparable} if no complementary
pair $c,c'$ satisfies $a_0\le c$ and $a_1\le c'$.

For $f:X\rightharpoonup Y$ and a restriction idempotent $a$ on $Y$,
the \emph{inverse image} of $a$ is the restriction idempotent
$f^*a=\overline{af}$ on $X$. For restriction idempotents $a,b$ on $Y$,
the restriction identities give
\[
 f^*(ab)=(f^*a)(f^*b),\qquad
 f^*0_Y=0_X,\qquad f^*1_Y=\bar f.
\]
The middle equality assumes restriction zeros. For $g:Y\rightharpoonup Z$
and a restriction idempotent $c$ on $Z$, the composition law is
\[
 (gf)^*c=\overline{cgf}=\overline{\overline{cg}\,f}=f^*(g^*c).
\]
Thus inverse image is order-preserving (it preserves meets), and it
preserves the greatest restriction idempotent when $f$ is total.
The \emph{range} $\ran(f)$ of $f:X\rightharpoonup Y$ is the least
restriction idempotent $r$ on $Y$ for which $rf=f$
\cite[Section~6]{Heller}. For parallel $g,h:Y\rightharpoonup Z$ we require the agreement law
\[
 gf=hf\quad\Longrightarrow\quad
 g\ran(f)=h\ran(f).
\]
Together with $\overline{\ran(f)}=\ran(f)$ and $\ran(f)f=f$, this
agreement law (RR.5) implies the equational range axioms of Cockett,
Guo, and Hofstra
\cite[Definition~2.12, Section~4.11, and Lemma~4.12]{CGHRangeI}.
For a partial function $f$, the restriction idempotent
$\bar f$ and the range $\ran(f)$ are the partial identities on its
domain of definition and image, respectively.

A \emph{restriction monomorphism} $m:A\to X$ is a total morphism
with a partial inverse $r:X\rightharpoonup A$ satisfying
$rm=1_A$ and $mr=\bar r$.
A restriction idempotent $e$ on $X$ \emph{splits} if
$e=mr$ for a total $m:A\to X$ and $r:X\rightharpoonup A$
with $rm=1_A$. Since $m$ is total, $\bar r=\overline{mr}=\bar e=e$,
so $r$ is the partial inverse of $m$.
The category is \emph{split} when every restriction
idempotent splits.

In a split restriction category $\mathcal C$, sending $e=mr$ to the
class of $m:A\hookrightarrow X$ gives an order isomorphism from the
restriction idempotents on $X$ to the subobjects of $X$ in
$\operatorname{Tot}(\mathcal C)$ represented by restriction monomorphisms
of $\mathcal C$.
For splittings $e=mr$ and $d=ns$, the inequality $e\le d$ means $de=e$.
Then $n(sm)=dm=dem=m$. Since this composite is total, so is $sm$,
and hence $m$ factors through $n$ in the total category.
Conversely, if $m=nk$ in the total category, then $dm=m$ and $de=e$.
The inverse sends the class of $m$ to $mr$, where $r$ is its unique partial inverse
\cite[Section~2.3.3, Lemma~2.25]{CockettLack}.
Every subobject of $X$ arises in this way precisely when each
monomorphism into $X$ in the total category has such a partial inverse.

The \emph{restriction idempotent completion} of a restriction category
$\mathcal C$, denoted by $\operatorname{Split}(\mathcal C)$, is obtained
by splitting the restriction idempotents of $\mathcal C$.
Cockett--Lack denote this category by $K_r(\mathcal C)$
\cite[Section~2.3.3]{CockettLack}.
The objects of $\operatorname{Split}(\mathcal C)$ are pairs $(X,e)$, where $e$ is a
restriction idempotent on $X$. Its morphisms
$f:(X,e)\rightharpoonup(Y,d)$ are morphisms
$f:X\rightharpoonup Y$ satisfying $f=dfe$.
The identity of $(X,e)$ is $e$, and $f$ is total there when
$\bar f=e$. Thus $(X,e)$ is the object through which $e$ splits.

The \emph{Karoubi envelope} $\operatorname{Kar}(\mathcal C)$ has as objects
pairs $(X,e)$ with $e:X\rightharpoonup X$ and $e^2=e$. A morphism
$(X,e)\rightharpoonup(Y,d)$ is an $f:X\rightharpoonup Y$ with $f=dfe$. The identity of
$(X,e)$ is $e$. The restriction of $f$ is represented by $\bar f e$,
so $f$ is total in the envelope precisely when $\bar f e=e$.
For the class $E$ of all idempotents, Cockett and Lack denote this
construction by $K_E(\mathcal C)$
\cite[Section~2.3.3, Proposition~2.26]{CockettLack}.

For a category $\mathcal E$ with pullbacks, let
$\operatorname{Par}(\mathcal E,\operatorname{Mono})$ be its category
of partial maps, where $\operatorname{Mono}$ denotes all monomorphisms
of $\mathcal E$ \cite[Section~3]{CockettLack}.
The objects of $\Par(\mathcal E,\Mono)$ are those of $\mathcal E$. A morphism
$X\rightharpoonup Y$ is an isomorphism class of spans
$X\xleftarrow{m}D\xrightarrow{f}Y$ with $m$ monic, and composition
uses pullback. The restriction of this morphism is represented by
$X\xleftarrow{m}D\xrightarrow{m}X$.
We identify the total category of $\Par(\mathcal E,\Mono)$ with $\mathcal E$.

\subsection{Products, coproducts, and local connectedness}\label{subsec:products-coproducts-local-connectedness}

A \emph{binary restriction product} $X\times Y$ has total
projections $\pi_1:X\times Y\to X$ and $\pi_2:X\times Y\to Y$.
For morphisms $f:Z\rightharpoonup X$ and $g:Z\rightharpoonup Y$,
there is a unique $\langle f,g\rangle:Z\rightharpoonup X\times Y$
with
\[
 \pi_1\langle f,g\rangle=f\bar g,\qquad
 \pi_2\langle f,g\rangle=g\bar f,\qquad
 \overline{\langle f,g\rangle}=\bar f\bar g.
\]
For $f:X\rightharpoonup X'$ and $g:Y\rightharpoonup Y'$, their product is
$f\times g=\langle f\pi_1,g\pi_2\rangle:X\times Y\rightharpoonup X'\times Y'$.
The total diagonal is
$\Delta_X=\langle1_X,1_X\rangle:X\to X\times X$.
A restriction category admits a $P$-category structure inducing its given
restriction if and only if it has binary restriction products
\cite[Proposition 4.5]{CockettLackIII}.

Binary \emph{restriction coproducts} are categorical coproducts with
total injections $i_0:X\to X+Y$ and $i_1:Y\to X+Y$.
For morphisms $f:X\rightharpoonup Z$ and $g:Y\rightharpoonup Z$,
write $[f,g]:X+Y\rightharpoonup Z$ for their copairing.
For $f:X\rightharpoonup X'$ and $g:Y\rightharpoonup Y'$, write
$f+g=[i_0 f,i_1 g]:X+Y\rightharpoonup X'+Y'$.
The \emph{codiagonal} is
$\nabla_X=[1_X,1_X]:X+X\to X$.
For restriction idempotents $a,b$ on $X$, their copairing is
$[a,b]:X+X\rightharpoonup X$. A restriction idempotent $r$ on $X$
satisfies $r[a,b]=[a,b]$ precisely when $ra=a$ and $rb=b$, by the
coproduct property. The least such $r$ is therefore
$\ran[a,b]=a\vee b$ whenever ranges exist.

A range functor in the sense of Cockett, Guo, and Hofstra
\cite[p.~424]{CGHRangeI} preserves restrictions and ranges.
We also require a \emph{range functor}
$F:\mathcal C\to\mathcal A$ to preserve
restriction zeros and binary restriction coproducts \cite[p.~7]{Lengyel2006}.
In particular, the canonical morphism
$\chi_{X,Y}=[F i_0,F i_1]:FX+FY\to F(X+Y)$
is an isomorphism, and
$F[f,g]\chi_{X,Y}=[Ff,Fg]$ for $f:X\rightharpoonup Z$ and
$g:Y\rightharpoonup Z$. For restriction idempotents $a,b$ on $X$, put
$h=F[a,b]:F(X+X)\rightharpoonup FX$ and $u=\chi_{X,X}$.
For every restriction idempotent $r$ on $FX$, one has
$rhu=hu$ if and only if $rh=h$, since $u$ is an isomorphism.
Thus $\ran(h)=\ran(hu)$, giving
\[
 F(a\vee b)=\ran(F[a,b])=\ran[F(a),F(b)]=F(a)\vee F(b).
\]
Since $F$ also preserves composition, zeros, and identities, it sends
complementary pairs to complementary pairs.
It need not preserve restriction products. Let $\Pfn$ denote the
category of sets and partial functions. For example, the functor
$F:\Pfn\to\Pfn$ given by $F(X)=X\times\{0,1\}$ and
$F(f)=f\times1_{\{0,1\}}$ preserves restrictions, images, zeros,
and coproducts. Its canonical morphism from $F(X\times Y)$ to
$FX\times FY$ sends $((x,y),a)$ to $((x,a),(y,a))$, and is
not surjective when $X,Y$ are nonempty.

A restriction idempotent $a$ on $X$ is \emph{connected} if, for
restriction idempotents $b,c$ on $X$, the equations $a=b\vee c$ and
$bc=0$ imply $b=0$ or $c=0$. The category is \emph{locally connected}
when its connected restriction idempotents are jointly epimorphic: for
$f,g:X\rightharpoonup Y$, the equations $fa=ga$ for every connected
restriction idempotent $a$ on $X$ imply $f=g$.
Lengyel~\cite[Sections~3.1--3.2]{Lengyel2006} defines local connectedness
for $P$-categories with binary coproducts and ranges that commute with products.
Whenever $\ran[b,c]$ exists, morphisms that agree on $b$ and $c$ agree
on their join $\ran[b,c]$ by the range agreement law, as Heller's definition
of union requires
\cite[Sections~6 and~8]{Heller}.

For any morphism $p:X\rightharpoonup Y$, a \emph{section} of $p$ is a
morphism $s:Y\rightharpoonup X$ with $ps=\bar s$ and $psp=p$
\cite[Section~6]{Heller}.
A \emph{partial monomorphism} $p:X\rightharpoonup Y$ satisfies
$pu=pv\Rightarrow\bar p u=\bar p v$ for all
$u,v:W\rightharpoonup X$.
\emph{Weak choice} means that every partial monomorphism has a section.
In $\Pfn$, a partial function $s$ is a section of $p$ if and only if it assigns
to each point of $\im(p)$ one of its preimages under $p$ and is undefined
elsewhere. If $p$ is a partial monomorphism, it is injective on its domain of
definition, so its inverse on $\im(p)$ is its unique section.

\subsection{Recursion categories}

A restriction category with binary restriction products and absorbing zero
morphisms is \emph{prodominical} if $f\times0_{A,B}=0_{X\times A,Y\times B}$
for every $f:X\rightharpoonup Y$ and all objects $A,B$
\cite[Section~5]{Heller}. This equation implies
$\bar 0=\pi_1(1\times0)\Delta=0$. Conversely, for restriction zeros,
$\overline{f\times0}=\overline{f\pi_1}\,\overline{0\pi_2}=0$, so $f\times0=0$.
A category is \emph{isotypical} if any two of its objects are isomorphic.

A \emph{Turing morphism} on $U$ is a morphism
$\tau:U\times U\rightharpoonup U$ such that, for every object $X$
and every $f:X\times U\rightharpoonup U$, there is a total
parameter morphism $r:X\to U$ satisfying $f=\tau(r\times1_U)$.
A \emph{recursion category} is a prodominical isotypical category with a
Turing morphism. Heller allows a Turing morphism of type
$W\times X\rightharpoonup Y$~\cite[Section~9]{Heller}. In an isotypical
category, isomorphisms $W\cong U$, $X\cong U$, and $Y\cong U$ give the type
$U\times U\rightharpoonup U$ and preserve totality of the parameter morphisms.

In a restriction category $\mathcal C$, a \emph{restriction terminal object}
$1$ has a unique total morphism $!_X:X\to1$ for each object $X$,
satisfying $!_Yf=!_X\bar f$ for every $f:X\rightharpoonup Y$.
A restriction category is \emph{cartesian} if it has binary
restriction products and a restriction terminal object.
A \emph{Turing category} is a cartesian restriction category with an
object $U$, called a \emph{Turing object}, such that every object $X$
admits a total morphism $m_X:X\to U$ and a morphism
$r_X:U\rightharpoonup X$ with $r_Xm_X=1_X$, and there is a
Turing morphism on $U$. This is the characterization of
Cockett--Hofstra~\cite[Theorem 3.4]{CockettHofstra}.

\section{Diagonal comparison and complementary conditionals}\label{sec:lifting}

For a Turing morphism $\tau:U\times U\rightharpoonup U$ and an
isomorphism $\zeta:U\to U+U$, let $a_0,a_1$ be the inverse images under
$\zeta\tau\Delta_U$ of the first and second summand restriction idempotents
on $U+U$, respectively. These inverse images are disjoint.
Let $F:\mathscr R\to\mathcal A$ be a range
functor. Given disjoint restriction idempotents $P\geq F(a_0)$ and
$N\geq F(a_1)$ on $FU$, a \emph{conditional} for $N,P$ is a partial morphism
$s:FU\rightharpoonup FU+FU$ whose inverse images of the first and second
summand idempotents are $N$ and $P$, respectively. Thus the first
inverse image under $s$ contains $F(a_1)$ and the second contains
$F(a_0)$. The comparison theorem uses this reversal to show that if
$s$ lifts along $F$, some total $g:U\to U$ has $\ran(Fg)$ disjoint
from $P\vee N$.

For a binary restriction coproduct $Y+Z$, put
$\varepsilon_0=1_Y+0_Z$ and $\varepsilon_1=0_Y+1_Z$.
For the coproduct injections $i_j$, one has
$\varepsilon_j i_j=i_j$ and $\varepsilon_k i_j=0$ for $k\ne j$.
Hence $\overline{\varepsilon_k}i_j=i_j\overline{\varepsilon_k i_j}
=\varepsilon_k i_j$ for both injections, so each $\varepsilon_k$ is a
restriction idempotent. The product $\varepsilon_0\varepsilon_1$ is
zero since it vanishes on both injections.
Any upper bound $r$ of $\varepsilon_0,\varepsilon_1$ satisfies
$r i_j=r\varepsilon_j i_j=i_j$ for both $j$. The coproduct property
gives $r=1_{Y+Z}$, so $\varepsilon_0\vee\varepsilon_1=1_{Y+Z}$.

\subsection{The comparison theorem}

\begin{theorem}[Comparison theorem]\label{thm:comparison}
Let $\mathscr R$ be a recursion category with ranges and binary
restriction coproducts, let $\mathcal A$ be a restriction category with
ranges, restriction zeros, and binary restriction coproducts, and let
$F:\mathscr R\to\mathcal A$ be a range functor.
Choose a Turing morphism $\tau:U\times U\rightharpoonup U$ and an
isomorphism $\zeta:U\to U+U$. Define
\[
 h=\zeta\tau\Delta_U:U\rightharpoonup U+U,\qquad
 a_0=h^*(1_U+0_U),\qquad a_1=h^*(0_U+1_U).
\]
Let $P,N$ be disjoint restriction idempotents on $FU$ such that
$F(a_0)\le P$ and $F(a_1)\le N$. Suppose that
$s:FU\rightharpoonup FU+FU$ satisfies
\[
 s^*(1_{FU}+0_{FU})=N,\qquad
 s^*(0_{FU}+1_{FU})=P,
\]
and that there is a morphism $\ell:U\rightharpoonup U+U$ with
$F\ell=\chi_{U,U}s$.
Then there is a total morphism $g:U\to U$ such that
\[
 (Fg)^*P=(Fg)^*N=0_{FU}.
\]
For every such $g$, the range $r=\ran(Fg)$ satisfies
$r(P\vee N)=0_{FU}$. If $F(1_U)\ne0$, then $r\ne0_{FU}$ and
$P\vee N\ne1_{FU}$.
\end{theorem}
\begin{proof}
Put $u=\zeta^{-1}\ell:U\rightharpoonup U$. Apply the Turing property
to $u\pi_2:U\times U\rightharpoonup U$, obtaining a total morphism
$g:U\to U$ with $\tau(g\times1_U)=u\pi_2$.
Since $g$ is total,
\[
 (g\times1_U)\langle1_U,g\rangle=\langle g,g\rangle=\Delta_Ug,
 \qquad \pi_2\langle1_U,g\rangle=g.
\]
Precomposing with $\langle1_U,g\rangle$ therefore gives
$\tau\Delta_Ug=ug$. Composing with $\zeta$ gives $hg=\ell g$.

Write
$E=Fg:FU\to FU$ and
$H=\chi_{U,U}^{-1}Fh:FU\rightharpoonup FU+FU$.
Applying $F$ to $hg=\ell g$ and composing with $\chi_{U,U}^{-1}$ gives $HE=sE$.
For $i=0,1$, let $\varepsilon_i$ and $\varepsilon_i'$ be the $i$th summand
idempotents on $U+U$ and $FU+FU$, respectively. The coproduct comparison
satisfies $F(\varepsilon_i)\chi_{U,U}=\chi_{U,U}\varepsilon_i'$, so
$F(a_i)=H^*\varepsilon_i'$. Applying $E^*$ and using $HE=sE$ gives
$E^*F(a_i)=(HE)^*\varepsilon_i'=(sE)^*\varepsilon_i'$.
The two prescribed inverse images under $s$ give
\[
 E^*F(a_0)=E^*N,\qquad E^*F(a_1)=E^*P.
\]
Applying $E^*$ to $F(a_0)\le P$ and $F(a_1)\le N$ gives
\[
 E^*N=E^*F(a_0)\le E^*P,\qquad
 E^*P=E^*F(a_1)\le E^*N.
\]
Thus $E^*N=E^*P$, and their meet is
$E^*(PN)=0_{FU}$. Hence both are zero.

Now let $g:U\to U$ be any total morphism with $(Fg)^*P=(Fg)^*N=0_{FU}$,
and put $E=Fg$ and $r=\ran(E)$. Since $\overline{PE}=E^*P=0_{FU}$, we have
$PE=(PE)\overline{PE}=0_{FU}$, and likewise $NE=0_{FU}$.
Range agreement gives $Pr=Nr=0_{FU}$. Restriction idempotents
commute, so $r[P,N]=[rP,rN]=0_{FU+FU,FU}$. Applying range
agreement to the copairing $[P,N]$ gives
\[
 r(P\vee N)=r\ran[P,N]=0_{FU}.
\]
If $r=0_{FU}$, then $E=rE=0_{FU}$, so totality gives
$F(1_U)=\bar E=0_{FU}$. Thus $F(1_U)\ne0$ implies $r\ne0_{FU}$,
which rules out $P\vee N=1_{FU}$.
\end{proof}

\begin{corollary}[Lifted separators]\label{cor:separator}
Under the hypotheses of Theorem~\ref{thm:comparison} on
$\mathscr R$, $\mathcal A$, $F$, $\tau$, and $\zeta$, suppose that
$F(1_U)\ne0$. A complementary pair $P,N$ on $FU$ satisfying
$F(a_0)\le P$ and $F(a_1)\le N$ admits no pair of morphisms
$s:FU\rightharpoonup FU+FU$ and
$\ell:U\rightharpoonup U+U$ with
\[
 s^*(1_{FU}+0_{FU})=N,\qquad
 s^*(0_{FU}+1_{FU})=P,\qquad
 F\ell=\chi_{U,U}s.
\]
\end{corollary}
\begin{proof}
Such morphisms would give $P\vee N\ne1_{FU}$ by
Theorem~\ref{thm:comparison}, contradicting complementarity.
\end{proof}

\subsection{Complementary conditionals}

\begin{corollary}[Inseparability from complementary conditionals]
\label{cor:source-conditionals}
Under the hypotheses of Theorem~\ref{thm:comparison} on
$\mathscr R$, $\mathcal A$, $F$, $\tau$, and $\zeta$, suppose that
$F(1_U)\ne0$.
Suppose that, for every complementary pair $c,c'$ on $U$, there
is a total morphism $\ell_c:U\to U+U$ satisfying
\[
 \ell_cc=i_1c,\qquad \ell_cc'=i_0c',
\]
where $i_0,i_1:U\to U+U$ are the coproduct injections.
Then the restriction idempotents $a_0,a_1$ of
Theorem~\ref{thm:comparison} are inseparable in $\mathscr R$.
\end{corollary}
\begin{proof}
Put $\varepsilon_0=1_U+0_U$ and $\varepsilon_1=0_U+1_U$.
The restriction idempotents $a_0,a_1$ are disjoint, since
\[
 a_0a_1=h^*(\varepsilon_0\varepsilon_1)=h^*0_{U+U}=0_U.
\]
Suppose $c,c'$ separate $a_0,a_1$. The defining equations of
$\ell_c$ give
\[
 (\varepsilon_0\ell_c)c=0=(i_0c')c,\qquad
 (\varepsilon_0\ell_c)c'=i_0c'=(i_0c')c'.
\]
Thus $\varepsilon_0\ell_c$ and $i_0c'$ agree after precomposition
with the copairing $[c,c']:U+U\rightharpoonup U$. The range of $[c,c']$ is
$c\vee c'=1_U$, so the agreement law gives $\varepsilon_0\ell_c=i_0c'$.
Interchanging the summands gives $\varepsilon_1\ell_c=i_1c$.
Taking restrictions yields $\ell_c^*\varepsilon_0=c'$ and
$\ell_c^*\varepsilon_1=c$.

Since $F$ preserves meets, joins, zeros, and identities,
$P=F(c)$ and $N=F(c')$ are complementary on $FU$.
For the canonical coproduct isomorphism
$\chi_{U,U}:FU+FU\to F(U+U)$, define
$s_c=\chi_{U,U}^{-1}F(\ell_c):FU\to FU+FU$.
Restriction preservation and the coproduct comparison give
\[
 s_c^*(1_{FU}+0_{FU})=N,\qquad
 s_c^*(0_{FU}+1_{FU})=P.
\]
Together with $F(\ell_c)=\chi_{U,U}s_c$, these identities contradict
Corollary~\ref{cor:separator}.
\end{proof}

\begin{proposition}\label{prop:disjoint-joins}
Let $\mathcal C$ be a restriction category with restriction zeros and
binary restriction coproducts. Suppose every pair of parallel morphisms
whose restriction idempotents are disjoint has a join in the restriction
order.
For complementary restriction idempotents $c,c'$ on $X$, the morphism
\[
 \ell_c=(i_1c)\vee(i_0c'):X\rightharpoonup X+X
\]
is total and satisfies $\ell_cc=i_1c$ and $\ell_cc'=i_0c'$.
\end{proposition}
\begin{proof}
The restrictions of $i_1c$ and $i_0c'$ are $c$ and $c'$ because
the injections are total. Any common upper bound $k$ of these
morphisms satisfies $kc=i_1c$ and $kc'=i_0c'$ by the definition of
the restriction order. Thus $c,c'\le\bar k$, so $1_X=c\vee c'\le\bar k$
and $k$ is total. This applies in particular to their join $\ell_c$.
\end{proof}

Appendix~\ref{app:lifting-counterexample} gives a faithful range functor
$F$ and complementary restriction idempotents $P,N$ on $FU$ separating
$F(a_0),F(a_1)$. A conditional for $N,P$ exists in the target,
but no conditional for this pair lifts along $F$.

\subsection{Di Paola and Heller's diagonal theorem}
\label{subsec:di-paola-heller-diagonal}

Di Paola and Heller work in a dominical recursion category throughout
their Section~8 \cite[pp.~597, 601, 621]{DPH}. Their Theorem~8.15
assumes that the category is $c^+$-dominical. Thus every morphism
$f:Y\rightharpoonup Z$ has a section $s:Z\rightharpoonup Y$ satisfying
$fs=\bar s$ and $fsf=f$. The restriction idempotent $fs=\bar s$
fixes $f$, and $uf=vf$ implies $u(fs)=v(fs)$ for parallel
$u,v:Z\rightharpoonup W$. Thus $\ran(f)=fs$
\cite[p.~612, Definitions~6.1--6.2]{DPH}.
The category has binary coproducts for which $f+g$ is total whenever
$f$ and $g$ are total, and the canonical morphisms
$(X\times Y)+(X\times Z)\to X\times(Y+Z)$ are isomorphisms
\cite[p.~615, Definition~7.1]{DPH}.

Let $\tau:X\times X\rightharpoonup X+X$ be a Turing morphism in their
sense: for every $p:X\times X\rightharpoonup X+X$ there is a total
$k:X\to X$ with $p=\tau(k\times 1_X)$ \cite[p.~601, Definition~4.1]{DPH}.
Put $h=\tau\Delta_X$. Its two summand inverse images
$h^*(1_X+0_X)$ and $h^*(0_X+1_X)$ are disjoint. Suppose a
complementary pair $c,d$ separates them in this order. The proof of
Di Paola and Heller's Proposition~7.7, applied to $d$, gives a total
$f:X\to X+X$ whose first and second summand inverse images are $d$ and
$c$, respectively \cite[pp.~617, 625--626]{DPH}. Applying the Turing
property to $f\pi_2$ gives a total $g:X\to X$ with $hg=fg$, as in the
proof of Theorem~\ref{thm:comparison}. The separator inequalities then
give $g^*c=g^*d=0_X$. Inverse image preserves binary joins in their
category \cite[pp.~615--616, Proposition~7.2(iii)]{DPH}. Since $g$ is
total, $1_X=g^*(c\vee d)=g^*c\vee g^*d=0_X$. Thus the two diagonal
inverse images are inseparable when $1_X\ne0_X$
\cite[pp.~625--626, Theorem~8.15]{DPH}.

Theorem~\ref{thm:comparison} uses range agreement in the target,
first on $Fg$ and then on $[P,N]$. Applied here to $g$ and $[c,d]$,
the same calculation gives $\ran(g)(c\vee d)=0_X$. Since $c\vee d=1_X$,
this gives $g=\ran(g)g=0_X$ and hence $1_X=\bar g=0_X$.

\section{Internal theories and essential incompleteness}\label{sec:internal-theories}

\subsection{Theories and their interpretation}\label{subsec:theories-and-interpretation}

Let $\mathscr R$ be a restriction category with ranges, restriction
zeros, and binary restriction coproducts. Put
$\mathscr C=\Split(\mathscr R)$ and $\mathcal D=\Tot(\mathscr C)$.
Assume that $\mathcal D$ is regular with disjoint, pullback-stable finite
coproducts and has the syntax of Definition~\ref{def:categorical-syntax}.
Write $\Phi$ for the formula object ($\Fm$ in Appendix~\ref{app:first-order-syntax})
and $j:S\hookrightarrow\Phi$ for its sentence subobject. For an axiom
subobject $i_A:A\hookrightarrow S$, suppose the inference
endofunctor $H_A:\mathcal D/\Phi\to\mathcal D/\Phi$ of
Appendix~\ref{app:first-order-derivations} has an initial algebra
with derivation object $D_A$ and conclusion morphism $c_A:D_A\to\Phi$.
If $\mathcal D$ is a regular locos
(Section~\ref{subsec:intro-generated}), its parameterized lists supply both
the syntax and the derivation algebras for a variable object with decidable equality
(\hyperref[par:initial-lists]{Appendix~\ref*{app:categorical-hypotheses}}).
The pullback in $\mathcal D$
\[
\begin{tikzcd}
 D_{A,S}\arrow[r]\arrow[d,"c_{A,S}"'] & D_A\arrow[d,"c_A"]\\
 S\arrow[r,hook,"j"'] & \Phi
\end{tikzcd}
\]
restricts conclusions to sentences. By
Theorem~\ref{thm:first-order-theory}, the regular image
$m_A:T_{A,S}\hookrightarrow S$ of $c_{A,S}$ is the inverse image along $j$ of the least deductively closed formula
subobject containing the axioms. Assume that $m_A$ is a restriction monomorphism in
$\mathscr C$: it has a partial inverse
$r_A:S\rightharpoonup T_{A,S}$ with
$r_A m_A=1_{T_{A,S}}$ and $m_A r_A=\bar r_A$.
Lemma~\ref{lem:range-regular-image} then gives the restriction
idempotent representing the sentence theory,
\[
 t_A=m_A r_A=\ran(c_{A,S}):S\rightharpoonup S.
\]
Negation preserves the empty free-variable list, so it restricts
to a total morphism $\nu:S\to S$ in $\mathcal D$.
Write $T=T_{A,S}$ for the theorem subobject of $S$. The refutation
subobject of this theory is $\nu^*T$, represented by $\nu^*t_A$.
The theory is \emph{consistent} when $T\wedge\nu^*T=\bot$,
equivalently $t_A\nu^*t_A=0_S$. To see the equivalence, let $e,d$ be
restriction idempotents on $S$. A total $u:W\to S$ factors through the
subobject represented by $e$ precisely when $eu=u$. Since $e,d$ commute,
$edu=u$ holds precisely when $eu=du=u$. Thus $ed$ represents the meet
in the full subobject order. If $0_S=mr$ splits through $Z$ with
$rm=1_Z$, then $1_Z=r0_Sm=0_Z$. Every morphism out of $Z$ is therefore
zero and total, so $Z$ is initial in $\mathcal D$ and $0_S$ represents $\bot$.

The theory is \emph{complete} when $T\vee\nu^*T=\top$ in
the subobject order of $S$ in $\mathcal D$. The subobject represented by
$t_A\vee\nu^*t_A$ contains both $T$ and $\nu^*T$, so completeness
implies $t_A\vee\nu^*t_A=1_S$.
The converse holds if every monomorphism into $S$ in $\mathcal D$
has a partial inverse in $\mathscr C$ (Section~\ref{subsec:restriction-idempotents}).
For the definition of essential incompleteness, suppose that $H_U$ has
an initial algebra for every sentence subobject $u:U\hookrightarrow S$.
Call $U$ \emph{deductively closed} if the sentence conclusion
$c_{U,S}:D_{U,S}\to S$ factors through $u$.
The theory $T_{A,S}$ is \emph{essentially incomplete} when it is consistent
and, for every deductively closed $U$ in the same language,
\[
 T_{A,S}\leq U,\quad U\wedge\nu^*U=\bot
 \quad\Longrightarrow\quad U\vee\nu^*U\ne\top.
\]

Let $F:\mathscr R\to\mathcal A$ be a range functor, where
$\mathcal A$ is a split restriction category. For each restriction
idempotent $e$ on an object $X$ of $\mathscr R$, choose a splitting
\[
 F(e)=m_e r_e,\qquad
 m_e:E_e\to FX,\qquad r_e:FX\rightharpoonup E_e,\qquad
 r_e m_e=1_{E_e},
\]
with $m_e$ total. Choose the identity splitting when $e=1_X$.
These choices define a restriction functor
\[
 \widehat F:\mathscr C\longrightarrow\mathcal A,\qquad
 \widehat F(X,e)=E_e,\qquad
 \widehat F(f)=r_d F(f)m_e
\]
for $f:(X,e)\rightharpoonup(Y,d)$. On the full subcategory of objects
$(X,1_X)$ this functor agrees with $F$. The splitting equations and
$f=dfe$ give the identity and composition laws. Since $m_d$ is total and
$m_d\widehat F(f)=F(f)m_e$, the restriction axiom gives
\[
 m_e\overline{\widehat F(f)}
 =m_e\overline{F(f)m_e}=F(\bar f)m_e.
\]
Composing on the left with $r_e$ proves preservation of restriction.

Put $a=\ran(f)$ in $\mathscr R$. Since $df=f$, we have $a\le d$.
Thus $a$ also represents the range of $f$ in $\mathscr C$, where
the restriction idempotents on $(Y,d)$ are precisely those below $d$.
The restriction idempotent $\widehat F(a)=r_dF(a)m_d$ fixes
$\widehat F(f)$ because $af=f$.
If a restriction idempotent $q$ on $E_d$ satisfies
$q\widehat F(f)=\widehat F(f)$, the restriction axiom
$q r_d=r_d\overline{q r_d}$ gives
$m_d q r_d=F(d)\overline{q r_d}$, a product of restriction idempotents
on $FY$. Moreover, $(m_d q r_d)F(f)=F(f)$. Consequently
$F(a)=\ran(F(f))\le m_d q r_d$, and hence
$r_d F(a)m_d\le q$ since $r_d m_d=1_{E_d}$. Thus
$\ran(\widehat F(f))=\widehat F(\ran(f))$.
For a zero morphism $0:(X,e)\rightharpoonup(Y,d)$,
$\widehat F(0)=r_d F(0)m_e=0_{E_e,E_d}$ because $F$ preserves zeros.

The coproduct of $(X,e)$ and $(Y,d)$ in $\mathscr C$ is
$(X+Y,e+d)$. The canonical morphism
\[
 \kappa_{e,d}=r_{e+d}\chi_{X,Y}(m_e+m_d):
 E_e+E_d\longrightarrow E_{e+d}
\]
has inverse
$(r_e+r_d)\chi_{X,Y}^{-1}m_{e+d}$. The inverse equations follow
from $m_e r_e=F(e)$, $m_d r_d=F(d)$, and
$F(e+d)=\chi_{X,Y}(F(e)+F(d))\chi_{X,Y}^{-1}$.
Thus $\widehat F$ preserves binary restriction coproducts.
Since $a\vee b=\ran[a,b]$ for restriction idempotents $a,b$ on
the same object, preservation of coproducts and ranges gives
$\widehat F(a\vee b)=\widehat F(a)\vee\widehat F(b)$.

\begin{proposition}[Interpretation of a sentence theory]\label{prop:interpreted-theory}
Let $F:\mathscr R\to\mathcal A$ be a range functor with split
target, and let $\widehat F:\Split(\mathscr R)\to\mathcal A$ be the
extension by chosen splittings. Let $c_{A,S}:D_{A,S}\to S$ send a
derivation from the axioms $A\hookrightarrow S$ to its sentence
conclusion, and let $m_A:T_{A,S}\hookrightarrow S$ represent its image.
Suppose $m_A$ has partial inverse $r_A:S\rightharpoonup T_{A,S}$ and
put $t_A=m_A r_A=\ran(c_{A,S})$. Then
\begin{gather*}
 \widehat F(t_A)=\ran(\widehat F(c_{A,S})),\\
 \widehat F(m_A)\widehat F(r_A)=\widehat F(t_A),\qquad
 \widehat F(r_A)\widehat F(m_A)=1_{\widehat F(T_{A,S})}.
\end{gather*}
Suppose moreover that $\mathcal A=\Par(\mathcal E,\Mono)$ for a
regular category $\mathcal E$ and that the total morphism
$\widehat F(c_{A,S})$ factors in $\mathcal E$ through a
monomorphism $v:W\hookrightarrow\widehat F S$. Then
there is a unique $h:\widehat F(T_{A,S})\to W$ in $\mathcal E$
such that $v h=\widehat F(m_A)$. Put
\[
 d_W=[\widehat F S\xleftarrow{v}W\xrightarrow{v}\widehat F S]:
 \widehat F S\rightharpoonup\widehat F S.
\]
For sentence negation $\nu:S\to S$, if $d_W(\widehat F\nu)^*d_W=0$, then
$\widehat F(t_A)(\widehat F\nu)^*\widehat F(t_A)=0$.
\end{proposition}
\begin{proof}
Range preservation gives the first equation, and functoriality
gives the two splitting equations. In $\Par(\mathcal E,\Mono)$,
every monomorphism of $\mathcal E$ has a partial inverse.
Lemma~\ref{lem:range-regular-image} therefore identifies the range
of $\widehat F(c_{A,S})$ with the partial identity on its regular
image in $\mathcal E$. The splitting equations for $\widehat F(t_A)$
show that $\widehat F(m_A)$ represents this image. Since
$\widehat F(c_{A,S})$ factors through $v$, its image factors as
$\widehat F(m_A)=vh$. The factor $h$ is unique because $v$ is monic.
This factorization gives $\widehat F(t_A)\le d_W$. Monotonicity of inverse image and meet
then gives
\[
 \widehat F(t_A)(\widehat F\nu)^*\widehat F(t_A)
 \le d_W(\widehat F\nu)^*d_W=0.
\]
\end{proof}

For an interpretation in $\Par(\mathcal E,\Mono)$, where $\mathcal E$ is regular,
let the validity subobject be
$v:W\hookrightarrow\widehat F S$. Soundness means that there is a morphism
$k:\widehat F(D_{A,S})\to W$ in $\mathcal E$ such that
$v k=\widehat F(c_{A,S})$. If validity and its inverse image under
negation are disjoint, the proposition then gives consistency of the
interpreted sentence theory.

\subsection{Semantic consistency and a lifted conditional}

\begin{theorem}\label{thm:logical-comparison}
Let $\mathscr R,\mathcal A$ and $F$ satisfy the hypotheses on the
categories and functor in Theorem~\ref{thm:comparison}. Choose the
Turing morphism $\tau:U\times U\rightharpoonup U$ and the isomorphism
$\zeta:U\to U+U$ as in that theorem, and let $a_0,a_1$ be the two
diagonal restriction idempotents defined there. Suppose that $\mathcal A$ is split and
that $F(1_U)\ne0$.
Let $A\hookrightarrow S$ be an axiom subobject as in
Section~\ref{subsec:theories-and-interpretation}, with sentence
conclusion morphism $c_{A,S}:D_{A,S}\to S$ in $\Split(\mathscr R)$. Put
$t_A=\ran(c_{A,S})$. Let $\nu:S\to S$ be the total sentence negation and
$\theta:(U,1_U)\to S$ a total sentence assignment in $\Split(\mathscr R)$. With the identity splitting at $1_U$,
$\widehat F\theta:FU\to\widehat F S$. Put
\[
 t=\widehat F(t_A),\qquad
 P=(\widehat F\theta)^*t,\qquad
 N=(\widehat F\theta)^*(\widehat F\nu)^*t.
\]
Assume that $t(\widehat F\nu)^*t=0$, $F(a_0)\le P$, and
$F(a_1)\le N$.
Suppose there are partial morphisms
$s:FU\rightharpoonup FU+FU$ and
$\ell:U\rightharpoonup U+U$ satisfying
\[
 s^*(1_{FU}+0_{FU})=N,\qquad
 s^*(0_{FU}+1_{FU})=P,\qquad
 F\ell=\chi_{U,U}s.
\]
Then there is a total $g:U\to U$ in $\mathscr R$ such that
\[
 (\widehat F(\theta g))^*t=0,\qquad
 (\widehat F(\theta g))^*(\widehat F\nu)^*t=0.
\]
In particular,
\[
 t\vee(\widehat F\nu)^*t\ne1_{\widehat F S},\qquad
 t_A\vee\nu^*t_A\ne1_S.
\]
\end{theorem}
\begin{proof}
Preservation of meets and zero by inverse image gives
$PN=(\widehat F\theta)^*\bigl(t(\widehat F\nu)^*t\bigr)=0$.
Theorem~\ref{thm:comparison} therefore supplies a total $g:U\to U$
with $(Fg)^*P=(Fg)^*N=0$. Since $\widehat F$ agrees with $F$ on
$\mathscr R$, composition of inverse images gives the two equalities.

Put $k=\widehat F(\theta g):FU\to\widehat F S$, $r=\ran(k)$, and
$t'=(\widehat F\nu)^*t$. The two zero inverse images give
$tk=t'k=0_{FU,\widehat F S}$. Range agreement gives $tr=t'r=0_{\widehat F S}$.
Since restriction idempotents commute, $r[t,t']=[rt,rt']=0$.
Range agreement applied to the copairing $[t,t']$ now gives
\[
 r(t\vee t')=r\ran[t,t']=0_{\widehat F S}.
\]
Since $k$ is total and $1_{FU}=F(1_U)\ne0$, its range is nonzero.
Thus $t\vee(\widehat F\nu)^*t\ne1_{\widehat F S}$.
Since $\widehat F$ preserves restrictions,
\[
 \widehat F(\nu^*t_A)=\widehat F(\overline{t_A\nu})
 =\overline{t\,\widehat F(\nu)}=(\widehat F\nu)^*t .
\]
If $t_A\vee\nu^*t_A=1_S$, preservation of binary joins would therefore give
$t\vee(\widehat F\nu)^*t=1_{\widehat F S}$, a contradiction.
\end{proof}

\subsection{Inseparability in the source}

\begin{corollary}\label{cor:domain-incompleteness}
Let $\mathcal X$ be a restriction category with restriction zeros and
binary joins of restriction idempotents preserved by inverse image along total morphisms.
Let $X$ and $S$ be objects of $\mathcal X$, and let $a,b$ be
inseparable restriction idempotents on $X$. Suppose that
$\theta:X\to S$ and $\nu:S\to S$ are total, and that a restriction
idempotent $t_0$ on $S$ satisfies $a\le\theta^*t_0$ and
$b\le\theta^*\nu^*t_0$.
For every restriction idempotent $t\ge t_0$ on $S$ with $t\,\nu^*t=0_S$,
the pair $t,\nu^*t$ is inseparable. In particular,
$t\vee\nu^*t\ne1_S$.
\end{corollary}
\begin{proof}
Suppose complementary restriction idempotents $e,e'$ on $S$ satisfy
$t\le e$ and $\nu^*t\le e'$. Put
$c=\theta^*e$ and $c'=\theta^*e'$. Inverse image preserves
meets and zero, so $cc'=\theta^*(ee')=0_X$.
Preservation of joins and totality of $\theta$ give
$c\vee c'=\theta^*(e\vee e')=\theta^*1_S=1_X$.
Monotonicity gives
$a\le\theta^*t_0\le\theta^*t\le c$ and
$b\le\theta^*\nu^*t_0\le\theta^*\nu^*t\le c'$.
Thus $c,c'$ would separate $a,b$, a contradiction.
If $t\vee\nu^*t=1_S$, the disjoint pair $t,\nu^*t$ would
itself be such a complementary separator.
\end{proof}

Let $U$ be a computably enumerable theory of classical predicate logic
in a finite signature. Suppose a recursive function sends two recursively
inseparable sets into the provable and refutable sentences of $U$,
respectively. Visser proves that $U$ is then essentially undecidable,
meaning that every consistent computably enumerable extension of $U$
in the same language is undecidable \cite[Section~2.1 and Lemma~23]{VisserEHU}.
In synthetic computability, Kirst and Peters assume a universal enumeration
of partial functions. If a sentence assignment sends the two sets of their
diagonal pair into the provable and refutable sentences, respectively,
they construct an independent sentence in each consistent extension
with semidecidable provability
\cite[Definition~7, Axiom~13, Definitions~17--18, Fact~19 and Theorem~20]{KirstPeters}.
Corollary~\ref{cor:domain-incompleteness} gives inseparability of the
restriction idempotents $t$ and $\nu^*t$ for provability and refutability.
In the split case, let
$w:J\hookrightarrow S$ represent their join $t\vee\nu^*t$.
Properness means that $1_S:S\to S$ does not factor through $w$.
In a category with terminal object $1$, there can be a proper subobject
$A\hookrightarrow Y$ through which every global element $1\to Y$ factors. For
example, let a nontrivial group $G$ act on itself by left
multiplication. The inclusion $1\hookrightarrow 1+G$ of $G$-sets is
proper, but every morphism $1\to 1+G$ factors through it because the
second summand has no fixed point.

The endomorphisms of $(X,1_X)$ in $\Split(\mathscr R)$ are those of
$X$ in $\mathscr R$, with the same restrictions and composition.
The two objects therefore have the same complementary pairs of
restriction idempotents. An inseparable pair on $X$ remains
inseparable on $(X,1_X)$. It therefore supplies the inseparable pair
in Corollary~\ref{cor:domain-incompleteness} for a total sentence
assignment $\theta:(X,1_X)\to S$ in $\Split(\mathscr R)$.

Section~\ref{sec:arithmetic} applies
Theorem~\ref{thm:logical-comparison} to a soundness factorization
and the lift in $S_{\PA}$ constructed in
Lemma~\ref{lem:arithmetic-proof-search}.
The numerical, Miller-sequence, and cosheaf realizations apply
Corollary~\ref{cor:domain-incompleteness}.

\subsection{Generation and logical translations}
\label{sec:internal-adjunctions}

Continue with $\mathscr C=\Split(\mathscr R)$ and
$\mathcal D=\Tot(\mathscr C)$. Assume that $\mathcal D$ is regular
with disjoint, pullback-stable finite coproducts. Fix a first-order
syntax as in Definition~\ref{def:categorical-syntax}. For every
axiom subobject of its sentence object, assume an initial algebra
of derivations as in Appendix~\ref{app:first-order-derivations}. For an object $X$ of $\mathcal D$, write
$\operatorname{Sub}_{\mathcal D}(X)$ for the ordered collection of
subobjects of $X$, with order given by factorization. If
$f:X\to Y$ is total, write $f^*B$ for the inverse image of
$B\hookrightarrow Y$, and $f_!A$ for the image of
$A\hookrightarrow X\xrightarrow{f}Y$.

Let $j:S\hookrightarrow\Phi$ be the sentence inclusion. For
$A\hookrightarrow S$, let $C(A)\hookrightarrow\Phi$ be the least
deductively closed subobject of $\Phi$ containing $j_!A$
(Theorem~\ref{thm:first-order-theory}), and put
\[
 \operatorname{Gen}(A)=j^*C(A)=T_{A,S}.
\]
Write $\operatorname{Th}_{\mathcal D}(S)$ for the sentence theories,
ordered by inclusion. Equivalently, these are the subobjects $T$ with
$\operatorname{Gen}(T)=T$.

\begin{theorem}[Reflection into sentence theories]\label{thm:first-order-reflection}
Fix a first-order syntax as in Definition~\ref{def:categorical-syntax}
in a regular category $\mathcal D$ with disjoint, pullback-stable
finite coproducts. Suppose there is an initial derivation algebra
for every axiom subobject of the sentence object $S$. Then
$\operatorname{Gen}$ on $\operatorname{Sub}_{\mathcal D}(S)$ is
extensive, monotone, and idempotent. With codomain
$\operatorname{Th}_{\mathcal D}(S)$, it is left adjoint to the inclusion
$\iota:\operatorname{Th}_{\mathcal D}(S)\hookrightarrow
\operatorname{Sub}_{\mathcal D}(S)$. Thus, for every axiom
subobject $A$ and sentence theory $T$,
\[
 \operatorname{Gen}(A)\leq T\quad\Longleftrightarrow\quad A\leq T.
\]
For each theory $T$ choose a representative $i_T:|T|\hookrightarrow S$.
Let $J:\operatorname{Th}_{\mathcal D}(S)\to\mathcal D/S$ send $T$
to $i_T$ and $T\leq U$ to the unique factorization of $i_T$ through $i_U$. Then
$\Gamma(a:A\to S)=\operatorname{Gen}(\im a)$ defines a functor
$\Gamma:\mathcal D/S\to\operatorname{Th}_{\mathcal D}(S)$ with
$\Gamma\dashv J$.
\end{theorem}
\begin{proof}
Axiom introduction gives $A\leq\operatorname{Gen}(A)$, and
leastness of $C(A)$ gives monotonicity. The deductively closed subobject
$C(A)$ contains $j_!\operatorname{Gen}(A)$, whence
$C(\operatorname{Gen}(A))\leq C(A)$. Pullback along $j$ gives
$\operatorname{Gen}(\operatorname{Gen}(A))\leq\operatorname{Gen}(A)$,
and axiom introduction gives the reverse inequality. For a theory $T$, monotonicity gives
$\operatorname{Gen}(A)\leq\operatorname{Gen}(T)=T$ if $A\leq T$.
The converse follows from $A\leq\operatorname{Gen}(A)$.
If $k:(a:A\to S)\to(b:B\to S)$ lies over $S$, then $a=bk$,
so $\im a\leq\im b$. Applying generation gives $\Gamma(k)$.
A morphism in $\mathcal D/S$ from $a$ to $J(T)$ exists uniquely
exactly when $\im a\leq T$.
By the displayed equivalence with $A=\im a$, this hom-set is a
singleton exactly when $\Gamma(a)\leq T$, naturally in $a$ and $T$.
\end{proof}

Thus $\operatorname{Gen}(A)$ is initial in the poset of sentence theories containing $A$, ordered by inclusion.

A first-order presentation $P$ consists of the named-variable
syntax of Definition~\ref{def:categorical-syntax}, the logical rules of
Appendix~\ref{app:first-order-derivations}, and a choice of initial
derivation algebra for each subobject $A\hookrightarrow S_P$ of its
sentence object. Choosing $A$ specifies the nonlogical axioms of a
theory in $P$. Write $\Tm_P,\Phi_P,S_P,j_P,\nu_P$ for the term
object, formula object, sentence object, sentence inclusion, and
sentence negation. Write $\operatorname{Gen}_P$ for generation and
$C_P(A)\hookrightarrow\Phi_P$ for the least deductively closed subobject
containing $j_{P,!}A$.

Fix a common variable object $V$ for two such presentations $P,Q$.
A logical translation $\sigma:P\to Q$ consists of total morphisms
\[
 \sigma_{\Tm}:\Tm_P\to\Tm_Q,\qquad
 \sigma_{\Phi}:\Phi_P\to\Phi_Q,\qquad
 \sigma_S:S_P\to S_Q.
\]
The term morphism fixes variables, $\sigma_{\Tm}\eta_P=\eta_Q$,
where $\eta_P:V\to\Tm_P$ and $\eta_Q:V\to\Tm_Q$ are the variable constructors.
The formula morphism preserves equality, negation, implication, and quantification by the equations
\begin{align*}
 \sigma_\Phi\mathsf{eq}_P&=\mathsf{eq}_Q(\sigma_{\Tm}\times\sigma_{\Tm}),&
 \sigma_\Phi\neg_P&=\neg_Q\sigma_\Phi,\\
 \sigma_\Phi({\Rightarrow}_P)&=({\Rightarrow}_Q)(\sigma_\Phi\times\sigma_\Phi),&
 \sigma_\Phi{\forall}_P&={\forall}_Q(1_V\times\sigma_\Phi).
\end{align*}
The sentence morphism satisfies $j_Q\sigma_S=\sigma_\Phi j_P$.
Since $j_Q$ is monic and formula negation restricts to sentence
negation in each presentation, $\sigma_S\nu_P=\nu_Q\sigma_S$.

For substitution, put $E_P=V\times\Tm_P$, $E_Q=V\times\Tm_Q$ and
$e=1_V\times\sigma_{\Tm}:E_P\to E_Q$. Write
$a_{T,P}:\Tm_P\times E_P\to\Tm_P$ for term substitution and
$i_P:\Adm_P\hookrightarrow\Phi_P\times E_P$,
$a_{F,P}:\Adm_P\to\Phi_P$ for the admissibility inclusion and
formula substitution. Use the corresponding notation for $Q$.
We require $\sigma_{\Tm}a_{T,P}=a_{T,Q}(\sigma_{\Tm}\times e)$
and a morphism $s:\Adm_P\to\Adm_Q$ satisfying
\[
 i_Q s=(\sigma_\Phi\times e)i_P,\qquad
 a_{F,Q}s=\sigma_\Phi a_{F,P}.
\]
Thus each admissible substitution in $P$ translates to an admissible
substitution in $Q$ with the indicated value.

For $n\in\{0,1,2\}$, write $R_n^P$ for the object of logical
rule instances with $n$ premises, with premise and conclusion morphisms
\[
 p_n^P:R_n^P\to\Phi_P^n,\qquad q_n^P:R_n^P\to\Phi_P,
\]
and use the corresponding notation for $Q$.
Preservation of the logical rules means that there are morphisms
$\rho_n:R_n^P\to R_n^Q$ with
\[
 p_n^Q\rho_n=\sigma_{\Phi}^{n}p_n^P,\qquad
 q_n^Q\rho_n=\sigma_{\Phi}q_n^P.
\]
The object $R_0^P$ consists of instances of the seven logical axiom schemes.
For nonlogical axioms $i_A:A\hookrightarrow S_P$, the nullary rule object
of $H_A$ is $R_0^P+A$, with conclusion morphism $[q_0^P,j_P i_A]$.
For generalization and modus ponens
one may take $\rho_1=1_V\times\sigma_\Phi$ and
$\rho_2=\sigma_\Phi\times\sigma_\Phi$, respectively.
The translation consists of $\sigma_{\Tm},\sigma_\Phi,\sigma_S$.
The conditions on this triple require only the existence of $s$ and
the $\rho_n$.
Composition is componentwise. A nonlogical predicate
may be interpreted by a formula. Put
$\operatorname{Th}_P=\operatorname{Th}_{\mathcal D}(S_P)$.

\begin{theorem}[Translation Galois connection]\label{thm:translation-galois}
Let $\sigma:P\to Q$ be a logical translation between presentations
satisfying the hypotheses of
Theorem~\ref{thm:first-order-reflection}. Inverse image along
$\sigma_S$ sends sentence theories to sentence theories, and
\[
 \sigma_\#:\operatorname{Th}_P\rightleftarrows
 \operatorname{Th}_Q:\sigma^*,\qquad
 \sigma_\#(T)=\operatorname{Gen}_Q(\sigma_!T),\qquad
 \sigma_\#\dashv\sigma^*.
\]
Here $\sigma_!$ and $\sigma^*$ abbreviate the image and inverse-image
operations for $\sigma_S$. Moreover,
\[
 \operatorname{Gen}_Q\sigma_!
   =\sigma_\#\operatorname{Gen}_P.
\]
For composable logical translations $\sigma:P\to Q$ and
$\rho:Q\to R$,
\[
 (\rho\sigma)_\#=\rho_\#\sigma_\#,\qquad
 (\rho\sigma)^*=\sigma^*\rho^*.
\]
\end{theorem}
\begin{proof}
Let $T$ be a $Q$-theory. Put $D=C_Q(T)\hookrightarrow\Phi_Q$ and
$E=\sigma_\Phi^*D\hookrightarrow\Phi_P$. Closure of $D$ under the
$n$-premise rule means $(p_n^Q)^*(D^n)\leq(q_n^Q)^*D$ in
$\operatorname{Sub}_{\mathcal D}(R_n^Q)$. Pulling back along $\rho_n$
gives $(p_n^P)^*(E^n)\leq(q_n^P)^*E$. For $n=0$, the left side is
the whole object of logical axiom instances. Since
$j_P^*E=\sigma_S^* j_Q^*D=\sigma^*T$, also $j_{P,!}\sigma^*T\leq E$. Thus
$C_P(\sigma^*T)\leq\sigma_{\Phi}^*C_Q(T)$.
Pullback along $j_P$ gives
$\operatorname{Gen}_P(\sigma^*T)\leq\sigma^*T$;
axiom introduction gives the reverse inclusion.

For every $A\hookrightarrow S_P$ and every $Q$-theory $T$,
Theorem~\ref{thm:first-order-reflection} and the image--inverse-image
adjunction give
\[
 \operatorname{Gen}_Q(\sigma_!A)\le T
 \quad\Longleftrightarrow\quad A\le\sigma^*T
 \quad\Longleftrightarrow\quad \operatorname{Gen}_P(A)\le\sigma^*T,
\]
where the last equivalence uses closure of $\sigma^*T$.
Taking $A$ to be a theory gives $\sigma_\#\dashv\sigma^*$.
For arbitrary $A$, the display and this adjunction show that
$\operatorname{Gen}_Q(\sigma_!A)$ and $\sigma_\#\operatorname{Gen}_P(A)$
have the same upper bounds in $\operatorname{Th}_Q$, so they are equal.
Finally, $(\rho\sigma)^*=\sigma^*\rho^*$ by functoriality of pullback.
Both $(\rho\sigma)_\#$ and $\rho_\#\sigma_\#$ are left adjoint to this inverse image, so they coincide by uniqueness of left adjoints between posets.
\end{proof}

Let $\mathsf{Ax}_V(\mathcal D)$ have pairs $(P,A)$ as objects,
where $P$ has variable object $V$ and $A\hookrightarrow S_P$ is an
axiom subobject. Its morphisms are logical translations
$\sigma:(P,A)\to(Q,B)$ satisfying $\sigma_!A\leq B$.
Let $\mathsf{Th}_V(\mathcal D)$ be its full subcategory on sentence
theories. Theorem~\ref{thm:translation-galois} also gives a
reflection
\[
 \mathsf{Ax}_V(\mathcal D)\rightleftarrows
 \mathsf{Th}_V(\mathcal D),\qquad
 (P,A)\longmapsto(P,\operatorname{Gen}_P(A)).
\]
The right adjoint is inclusion. The hom-set bijection leaves the
translation unchanged, since, for a target theory $T$,
$\sigma_!A\leq T$ exactly when
$\sigma_!\operatorname{Gen}_P(A)\leq T$.

\subsection{Change of the ambient category}
\label{sec:deduction-change-of-base}

Let $\mathscr C_i$ be split restriction categories and put
$\mathcal D_i=\Tot(\mathscr C_i)$ for $i=1,2$. Assume the
hypotheses of Theorem~\ref{thm:first-order-reflection} for a presentation
in each $\mathcal D_i$. Write $j_i:S_i\hookrightarrow\Phi_i$ for the
inclusion of sentences into formulas in the $i$th presentation,
$\operatorname{Gen}_i$ for generation, and $\operatorname{Th}_i$ for
the poset of sentence theories.
Let $\Gamma_i\dashv J_i$ be the functors of
Theorem~\ref{thm:first-order-reflection}. Let
$F:\mathscr C_1\to\mathscr C_2$ preserve restrictions and induce
a regular functor $G:\mathcal D_1\to\mathcal D_2$. A regular
functor preserves finite limits and regular epimorphisms. Fix a
total morphism $\sigma:GS_1\to S_2$. For a subobject represented by
$i_A:A\hookrightarrow S_1$ and a morphism $a:B\to S_1$, put
\[
 L(A)=\im(\sigma G i_A),\qquad
 K(a)=\sigma Ga:GB\to S_2.
\]
Then $L:\operatorname{Sub}_{\mathcal D_1}(S_1)\to
\operatorname{Sub}_{\mathcal D_2}(S_2)$ is monotone. The functor
$K:\mathcal D_1/S_1\to\mathcal D_2/S_2$ sends a morphism $k$ over $S_1$
to $Gk$ over $S_2$.
For $i=1,2$ and an axiom subobject $B\hookrightarrow S_i$, write
$c_{B,S_i}:D_{B,S_i}\to S_i$ for the pullback along $j_i$ of the
conclusion morphism $c_B:D_B\to\Phi_i$ for derivations from $B$.

\begin{proposition}[Comparison of deduction]\label{prop:deduction-comparison}
With $F,G,\sigma,L$ and $K$ as in
Section~\ref{sec:deduction-change-of-base}, suppose that for every
$A\hookrightarrow S_1$
there is a total morphism
\[
 p_A:GD_{A,S_1}\to D_{L(A),S_2},\qquad
 c_{L(A),S_2}p_A=\sigma Gc_{A,S_1}.
\]
Then $L^{\mathrm{th}}(T)=\operatorname{Gen}_2L(T)$ defines a
functor on theory orders satisfying
\[
 L^{\mathrm{th}}\operatorname{Gen}_1=\operatorname{Gen}_2L,
 \qquad \Gamma_2K=L^{\mathrm{th}}\Gamma_1.
\]
The downward square in the following diagram commutes. In the upward
direction, factorization through the generated theory gives a natural
transformation $KJ_1\to J_2L^{\mathrm{th}}$.
\[
\begin{tikzcd}[column sep=large,row sep=large]
 \mathcal D_1/S_1\arrow[r,"K"]
   \arrow[d,shift right=.8ex,"\Gamma_1"'] &
 \mathcal D_2/S_2\arrow[d,shift right=.8ex,"\Gamma_2"']\\
 \operatorname{Th}_1\arrow[r,"L^{\mathrm{th}}"']
   \arrow[u,shift right=.8ex,"J_1"'] &
 \operatorname{Th}_2\arrow[u,shift right=.8ex,"J_2"']
\end{tikzcd}
\qquad \Gamma_i\dashv J_i .
\]
If $L\dashv R$ on subobject orders, $R$ sends theories to theories
and $L^{\mathrm{th}}\dashv R|_{\operatorname{Th}_2}$.
\end{proposition}
\begin{proof}
Factor $c_{A,S_1}$ through its image $\operatorname{Gen}_1(A)$.
Since $G$ preserves the regular epimorphism in this factorization,
\[
 L(\operatorname{Gen}_1(A))
 =\im(\sigma Gc_{A,S_1})
 =\im(c_{L(A),S_2}p_A)
 \leq\operatorname{Gen}_2(L(A)).
\]
Applying $\operatorname{Gen}_2$ gives one inequality in the first
identity by idempotence. The other follows from
$A\leq\operatorname{Gen}_1(A)$ by monotonicity of $L$ and
$\operatorname{Gen}_2$. Factoring $a$ through its image in the same
way gives $\im(K(a))=L(\im a)$, proving the second identity.
For each theory $T$, the unique factorization of $KJ_1(T)$ through
$J_2L^{\mathrm{th}}(T)$ defines the component of the comparison at $T$. Uniqueness proves naturality.
For a closed $B$, adjunction gives $LRB\leq B$, and hence
\[
 L\operatorname{Gen}_1(RB)
 \leq\operatorname{Gen}_2(LRB)\leq B.
\]
Thus $\operatorname{Gen}_1(RB)\leq RB$. Axiom introduction gives
the reverse inequality, so $RB$ is closed. For each source theory $T$,
Theorem~\ref{thm:first-order-reflection} now gives
$L^{\mathrm{th}}(T)\le B\iff L(T)\le B\iff T\le R(B)$,
where the last equivalence is $L\dashv R$.
\end{proof}

Suppose $G$ has a right adjoint $G^{\mathrm R}:\mathcal D_2\to\mathcal D_1$
with unit $\eta:1_{\mathcal D_1}\to G^{\mathrm R}G$. For $X\in\mathcal D_1$,
$Y\in\mathcal D_2$ and $u:GX\to Y$, write $u^\flat=G^{\mathrm R}u\,\eta_X$.
Define $K_u:\mathcal D_1/X\to\mathcal D_2/Y$ by $K_u(a)=uGa$ and
$K_u(k)=Gk$. For $a:A\to X$, $b:B\to Y$ and $k:GA\to B$, transposition gives
\[
 bk=uGa\quad\Longleftrightarrow\quad G^{\mathrm R}b\,k^\flat=u^\flat a .
\]
By the pullback property, solutions on the right correspond to morphisms
from $a$ to $R_u(b)=(u^\flat)^*(G^{\mathrm R}b)$ over $X$. This bijection
is natural in $a,b$ and gives $K_u\dashv R_u$. On a morphism $h$ over $Y$,
$R_u(h)$ is induced on the pullbacks by $1_X$ and $G^{\mathrm R}h$.

For $u=\sigma$ and $i_B:B\hookrightarrow S_2$, the morphism $R_\sigma(i_B)$
represents a subobject $R(B)$ since $G^{\mathrm R}$ preserves monomorphisms.
For $i_A:A\hookrightarrow S_1$, the image $L(A)$ lies in $B$ precisely when
$\sigma G i_A$ factors through $i_B$. The bijection identifies such a
factorization with $A\le R(B)$, giving $L\dashv R$.

To construct the derivation comparison, suppose $\sigma_\Phi:G\Phi_1\to\Phi_2$
satisfies $\sigma_\Phi G j_1=j_2\sigma$. Taking $u=\sigma_\Phi$ gives
an adjunction $K_\Phi\dashv R_\Phi$ between the slices over
$\Phi_1$ and $\Phi_2$. For each $A\hookrightarrow S_1$, suppose given
a natural transformation $\lambda:K_\Phi H_A\to H_{L(A)}K_\Phi$.
For $q:B\to\Phi_1$, a label for a premise $\varphi:W\to\Phi_1$ is a
morphism $b:W\to B$ with $qb=\varphi$. The component $\lambda_q$
compares rule instances whose premises are labeled through $q$ and
$K_\Phi(q)$, respectively. As a morphism over $\Phi_2$, it preserves the
translated conclusion.

Regard $c=c_{L(A)}:D_{L(A)}\to\Phi_2$ as an object of the target slice,
with initial algebra $\delta:H_{L(A)}c\to c$. Let $\epsilon$ be the
counit of $K_\Phi\dashv R_\Phi$. The composite
\[
 K_\Phi H_A R_\Phi c
 \xrightarrow{\lambda_{R_\Phi c}} H_{L(A)}K_\Phi R_\Phi c
 \xrightarrow{H_{L(A)}(\epsilon_c)} H_{L(A)}c
 \xrightarrow{\delta}c
\]
transposes to an $H_A$-algebra on $R_\Phi c$. Initiality gives an
algebra morphism from $c_A$ to $R_\Phi c$. Transposing its underlying
slice morphism gives $h:GD_A\to D_{L(A)}$ with
$c_{L(A)}h=\sigma_\Phi Gc_A$. Write $k_A:D_{A,S_1}\to D_A$ for the
pullback projection. Then
\[
 c_{L(A)}h\,Gk_A=\sigma_\Phi G j_1\,Gc_{A,S_1}
                 =j_2\sigma Gc_{A,S_1}.
\]
The pullback $D_{L(A),S_2}=D_{L(A)}\times_{\Phi_2} S_2$ therefore gives
$p_A$ with components $h\,Gk_A$ and $\sigma Gc_{A,S_1}$.

\subsection{Free first-order theories and inseparability}
\label{sec:free-first-order-theories}

Let $\mathscr C$ be a split restriction category and
$\mathcal D=\Tot(\mathscr C)$ its total category. As in
Section~\ref{sec:internal-adjunctions}, suppose that $\mathcal D$ is regular
with disjoint, pullback-stable finite coproducts. Assume that every
monomorphism of $\mathcal D$ has a partial inverse in $\mathscr C$. Weak choice in $\mathscr C$
(Section~\ref{subsec:products-coproducts-local-connectedness}) implies this
condition. Indeed, let $m:A\hookrightarrow X$ be monic in $\mathcal D$
and suppose $mu=mv$ for $u,v:W\rightharpoonup A$. Since $m$ is total,
$\bar u=\bar v$. Split this idempotent as $ir$ with $ri=1$ and $i$ total.
Then $ui$ and $vi$ are total, so monicity gives $ui=vi$. Composing with
$r$ gives $u=v$. Thus $m$ is a partial monomorphism and weak choice gives
a section $s:X\rightharpoonup A$. The section equations give $ms=\bar s$
and $msm=m$. Cancelling $m$ gives $sm=1_A$, so $s$ is a partial inverse.

Under these hypotheses the span representation of
Section~\ref{sec:theory-extensions}.1 gives
$\mathscr C\simeq\Par(\mathcal D,\Mono)$. The empty spans
$X\leftarrow0\to Y$ are restriction zeros since the initial object is
stable under pullback. Restriction idempotents correspond to subobjects,
and inverse image along a total morphism is pullback in $\mathcal D$.
It preserves binary joins because a join is the regular image of a
copairing and both regular images and finite coproducts are stable under pullback.
Fix a first-order presentation in $\mathcal D$ as in
Section~\ref{sec:internal-adjunctions}, with sentence object $S$ and
negation $\nu:S\to S$. Let $T\hookrightarrow S$ be a consistent
sentence theory. By
Corollary~\ref{cor:domain-incompleteness}, $T$ is essentially incomplete
if there are inseparable subobjects $a,b$ of an object $X$ and a total
morphism $f:X\to S$ such that $a\le f^*T$ and $b\le f^*(\nu^*T)$.

Assume now that $\mathcal D$ is a regular locos, and fix a variable
object $V$ with decidable equality. For each
$X\in\mathcal D$, use the signature with $\mathsf{Rel}_0=X$ and all
other signature objects initial. By
\hyperref[par:initial-lists]{Appendix~\ref*{app:categorical-hypotheses}},
the initial syntax and derivation algebras for this signature exist and
are stable under change of parameter. Write $P_X$ for the resulting
presentation. For its syntax, abbreviate the subscript $P_X$ to $X$,
as in $\Tm_X,\Phi_X,S_X,j_X$ and $\nu_X$.
Conversely, a parameter-stable initial algebra for the two-sorted syntax
of each such signature gives a parameterized list object $\List A$ for every $A$.
The construction realizes $\List A$ as a subobject of the formula
object $\Phi_{1+A}$
(\hyperref[par:lists-from-syntax]{Appendix~\ref*{app:categorical-hypotheses}}).

The term component of the syntax endofunctor is canonically isomorphic to the constant functor at $V$,
so the variable constructor $\eta_X:V\to\Tm_X$ is an isomorphism by Lambek's lemma.
Since $\Tm_X^0=1$, the relation
constructor at arity $0$ in Appendix~\ref{app:first-order-syntax}
gives $r_0:X\to\Phi_X$. Its values are the propositional atoms of $P_X$.
Their free-variable lists are empty, so $r_0$ factors through the
sentence inclusion $j_X:S_X\hookrightarrow\Phi_X$ as
$j_X\theta_X$, with $\theta_X:X\to S_X$.
For a generalized element $x:W\to X$, the corresponding atom is
$\theta_Xx:W\to S_X$.
For disjoint subobjects $a,b\hookrightarrow X$, with inclusions
$i_a,i_b$, put
\[
 A_{a,b}=\im(\theta_Xi_a)\vee\im(\nu_X\theta_Xi_b),
 \qquad T_{a,b}=\operatorname{Gen}_{P_X}(A_{a,b}).
\]

Let $\mathsf{Pair}_c(\mathcal D)$ have triples $(X,a,b)$ as
objects, where $a\wedge b=0$ and $T_{a,b}$ is consistent. A
morphism $f:(X,a,b)\to(Y,c,d)$ is a total $f:X\to Y$ satisfying
$a\leq f^*c$ and $b\leq f^*d$.
Let $\mathsf{FO}_V(\mathcal D)$ be the full subcategory of
$\mathsf{Th}_V(\mathcal D)$ on the pairs $(P,T)$ with $T$ consistent.
A morphism $(P,T)\to(Q,U)$, called a translation of $T$ into $U$,
is a logical translation $\sigma:P\to Q$ with $\sigma_!T\leq U$.
Define
\[
 \Sigma_{\mathrm{FO}}(X,a,b)=(P_X,T_{a,b}),\qquad
 J_{\mathrm{FO}}(P,T)=(S_P,T,\nu_P^*T).
\]
The functor $\Sigma_{\mathrm{FO}}$ sends $f$ to the logical translation
$P_X\to P_Y$ extending $\theta_Yf$, and $J_{\mathrm{FO}}$ sends $\sigma$ to
$\sigma_S$.

In Voutsadakis's adjunction between hierarchies of sets and relational
signatures, an assignment of formulas to relation symbols that respects
the finite variable contexts extends by recursion on formulas
\cite[Definition~3 and Theorem~7]{Voutsadakis}.
Here an assignment of sentences to the nullary predicates extends to a
translation of theories when it respects the positive and negative axioms.

Fix $(X,a,b)$ in $\mathsf{Pair}_c(\mathcal D)$. An object of the
comma category $(X,a,b)\downarrow J_{\mathrm{FO}}$ is a pair $((Q,U),f)$,
where $(Q,U)$ is in $\mathsf{FO}_V(\mathcal D)$ and $f:X\to S_Q$ is
a total assignment satisfying $a\leq f^*U$ and $b\leq f^*(\nu_Q^*U)$.
A morphism from $((Q,U),f)$ to $((Q',U'),f')$ is a theory morphism
$\sigma:(Q,U)\to(Q',U')$ with $\sigma_S f=f'$.

\begin{theorem}[Free first-order adjunction]
\label{thm:free-first-order-adjunction}
Let $\mathscr C$ be a split restriction category whose total category
$\mathcal D$ is a regular locos (Section~\ref{subsec:intro-generated}).
Suppose every monomorphism of $\mathcal D$ has a partial inverse in
$\mathscr C$. Fix a variable object $V$ with decidable equality. Then
\[
 \Sigma_{\mathrm{FO}}:
 \mathsf{Pair}_c(\mathcal D)\rightleftarrows
 \mathsf{FO}_V(\mathcal D):J_{\mathrm{FO}},\qquad
 \Sigma_{\mathrm{FO}}\dashv J_{\mathrm{FO}}.
\]
For $(X,a,b)$ in $\mathsf{Pair}_c(\mathcal D)$, the unit has
underlying morphism $\theta_X:X\to S_X$. The theory $(P_X,T_{a,b})$
with this atom constructor is initial in $(X,a,b)\downarrow J_{\mathrm{FO}}$.
For each $(Q,U)$ in $\mathsf{FO}_V(\mathcal D)$, every total
assignment $f:X\to S_Q$ extends uniquely to a logical translation
$\widehat f:P_X\to Q$ with $\widehat f_S\theta_X=f$. This translation
is a theory morphism $(P_X,T_{a,b})\to(Q,U)$ exactly when
$a\leq f^*U$ and $b\leq f^*(\nu_Q^*U)$.
The counit at $(Q,U)$ is the translation
$\Sigma_{\mathrm{FO}}J_{\mathrm{FO}}(Q,U)\to(Q,U)$ extending $1_{S_Q}$.
\end{theorem}
\begin{proof}
Let $X$ be any object of $\mathcal D$, let $(P,T)$ be a theory in
$\mathsf{FO}_V(\mathcal D)$, and let $f:X\to S_P$ be a total assignment.
Interpret variables by the constructor
$\eta_P:V\to\Tm_P$ and the nullary relation symbols by
$j_Pf:X\to\Phi_P$. Initiality of the free syntax
gives a unique term and formula interpretation $\widehat f$.
Let $W_X,W_P$ be the chosen list objects for $V$ in $P_X,P$, respectively,
and let $\ell:W_X\xrightarrow{\sim}W_P$ be the unique isomorphism of their list algebras. Write
$\FV_X:\Phi_X\to W_X$ and $\FV_{\Tm_X}:\Tm_X\to W_X$ for the
free-variable occurrence morphisms on formulas and terms, and use
the corresponding notation for $P$. Since $f$ takes values in
sentences, the interpretation of each propositional atom has an empty
occurrence list.
At a quantifier, $\ell$ commutes with deletion of the bound variable;
at equality and implication it commutes with concatenation.
The occurrence folds therefore give
$\FV_P\widehat f_\Phi=\ell\FV_X$ on formulas and
$\FV_{\Tm_P}\widehat f_{\Tm}=\ell\FV_{\Tm_X}$ on terms.
Pullback along the empty-list inclusion gives the sentence morphism $\widehat f_S:S_X\to S_P$.

Put $E_X=V\times\Tm_X$, $E_P=V\times\Tm_P$, and
$e=1_V\times\widehat f_{\Tm}:E_X\to E_P$. Every term of $P_X$ is a
variable. For a term $t$ and variables $v,x$ over a common parameter
object, substituting $t$ for $x$ in $v$ gives $t$ on the fiber $v=x$
and $v$ on the complementary fiber. These two cases give
$\widehat f_{\Tm}a_{T,X}=a_{T,P}(\widehat f_{\Tm}\times e)$.

Write $\beta_X:\Phi_X\times E_X\to 1+\Phi_X$ and
$\beta_P:\Phi_P\times E_P\to 1+\Phi_P$ for formula substitution with
failure in the first summand. At a propositional atom, substitution fixes its
interpreting sentence by the absent-variable identity of
Appendix~\ref{app:substitution}. At equality, the term substitution
equation applies to both terms. Negation and implication propagate
failure and otherwise act on the substituted arguments.
At $\forall y\,\varphi$, substitution for $x$ fixes the quantified
formula in each presentation when $y=x$. When $y\ne x$, the list
isomorphism $\ell$ preserves the tests $x\in\FV_X(\varphi)$ and
$y\in\FV_{\Tm_X}(t)$ in~\eqref{eq:quantifier-fold}. Thus the
constructor equations agree, and initiality over $E_X$ gives
\[
 (1_1+\widehat f_\Phi)\beta_X=\beta_P(\widehat f_\Phi\times e).
\]
Pulling back the success summand gives $s:\Adm_X\to\Adm_P$ with
$i_Ps=(\widehat f_\Phi\times e)i_X$ and $a_{F,P}s=\widehat f_\Phi a_{F,X}$.
These equations translate the
instantiation and equality-substitution instances, and preservation
of the free-variable test translates quantifier distribution.
The three propositional schemes use only negation and implication.
Reflexivity is preserved because $\widehat f_\Phi$ preserves equality.
Thus $\widehat f:P_X\to P$ is a logical translation. Any translation
extending $f$ agrees with $\widehat f$ on terms and formulas by
initiality, and then on sentences because $j_P$ is monic.

For disjoint $a,b\hookrightarrow X$, the inverse image
$\widehat f_S^*T$ is a sentence theory by
Theorem~\ref{thm:translation-galois}. By
Theorem~\ref{thm:first-order-reflection}, it contains $T_{a,b}$ exactly
when it contains $A_{a,b}$. The definition of $A_{a,b}$ and the
image--inverse-image adjunction therefore give
\[
 T_{a,b}\le\widehat f_S^*T
 \quad\Longleftrightarrow\quad
 a\le f^*T\quad\text{and}\quad b\le f^*(\nu_P^*T),
\]
since $\widehat f_S\theta_X=f$ and $\widehat f_S$ preserves negation.

Take $X=S_P$ and $f=1_{S_P}$, and put $\epsilon=\widehat f$.
For $a=T$ and $b=\nu_P^*T$, both bounds are equalities.
Thus $T_{a,b}\le\epsilon_S^*T$. The theory $\epsilon_S^*T$ is
consistent because $\epsilon_S$ preserves negation and inverse image preserves
meets and bottom. Hence $T_{a,b}$ is consistent, so
$J_{\mathrm{FO}}(P,T)$ belongs to $\mathsf{Pair}_c(\mathcal D)$.
For a theory morphism $\sigma:(P,T)\to(Q,U)$,
$T\le\sigma_S^*U$ and $\sigma_S\nu_P=\nu_Q\sigma_S$ give
$\nu_P^*T\le\sigma_S^*\nu_Q^*U$. Thus $J_{\mathrm{FO}}$ acts on
morphisms by $\sigma\mapsto\sigma_S$, which preserves identities and
composition.

Now let $(X,a,b)$ belong to $\mathsf{Pair}_c(\mathcal D)$.
The signed axioms give
$a\le\theta_X^*T_{a,b}$ and $b\le\theta_X^*\nu_X^*T_{a,b}$,
so $\theta_X$ is a morphism of pairs into
$J_{\mathrm{FO}}(P_X,T_{a,b})$. By the displayed equivalence, each
morphism of pairs $f:(X,a,b)\to J_{\mathrm{FO}}(P,T)$ factors uniquely
as $f=\widehat f_S\theta_X$ with $\widehat f$ a theory morphism.
Thus $((P_X,T_{a,b}),\theta_X)$ is initial in
$(X,a,b)\downarrow J_{\mathrm{FO}}$.

These universal morphisms give the adjunction. On a morphism of pairs
$k:(X',a',b')\to(X,a,b)$ the left adjoint extends $\theta_X k$.
Identities and composites are preserved by uniqueness of extension.
For a theory morphism $\rho:(P,T)\to(Q,U)$, the two translations
$\widehat{\rho_S f k}$ and $\rho\,\widehat f\,\Sigma_{\mathrm{FO}}(k)$
agree on the atoms, proving naturality in both variables.
The unit is $\theta_X$, and the counit is the extension $\epsilon$ of
$1_{S_P}$.
\end{proof}

For any regular locos $\mathcal D$ and variable object $V$ with
decidable equality, the theorem applies with
$\mathscr C=\Par(\mathcal D,\Mono)$. Both functors are defined using
objects, subobjects and morphisms of $\mathcal D$.
In a given split restriction category, partial inverses
of monomorphisms identify the subobjects in the adjunction with
restriction idempotents (Section~\ref{subsec:restriction-idempotents}).

The initial derivation algebra gives $T_{a,b}$ as the image of the
conclusion morphism on derivations ending in sentences.
By Theorem~\ref{thm:first-order-reflection}, this image is the least
sentence theory containing $A_{a,b}$, hence the meet of all such theories.
The construction requires no arbitrary meets in
$\operatorname{Sub}_{\mathcal D}(S_X)$.

\begin{corollary}\label{cor:signed-first-order-incompleteness}
Under the hypotheses of
Theorem~\ref{thm:free-first-order-adjunction}, let $X$ be an object of $\mathcal D$
and let $a,b$ be disjoint subobjects of $X$. Suppose $T_{a,b}$ is consistent.
Then $T_{a,b}$ is essentially incomplete if and only if $(a,b)$
is inseparable in $\mathscr C$, that is, if and only if no complementary
subobjects $C,D$ of $X$ satisfy $a\leq C$ and $b\leq D$.
\end{corollary}
\begin{proof}
Axiom introduction gives $a\le\theta_X^*T_{a,b}$ and
$b\le\theta_X^*\nu_X^*T_{a,b}$. If $(a,b)$ is inseparable,
Corollary~\ref{cor:domain-incompleteness} applied along $\theta_X$
therefore gives $U\vee\nu_X^*U\ne\top$ for every consistent closed
theory $U\ge T_{a,b}$. Thus $T_{a,b}$ is essentially incomplete.

Conversely, let $m:C\hookrightarrow X$ and $n:D\hookrightarrow X$
be complementary subobjects containing $a$ and $b$, respectively.
Disjointness and extensivity make $[m,n]:C+D\to X$ monic, and
its image is the join of the two subobjects, hence all of $X$.
Thus $[m,n]$ is an isomorphism. Let $\Two=1+1$ with injections
$\mathbf{f},\mathbf{t}:1\to\Two$, in that order. The total morphism
$d=[\mathbf{t}!_C,\mathbf{f}!_D][m,n]^{-1}:X\to\Two$
is true on $a$ and false on $b$.
Interpret the terms in $1$, the propositional atoms by $d$, equality
by $\mathbf{t}:1\to\Two$ under $1\times1\cong1$, negation and
implication by their Boolean truth functions, and universal quantification
by the projection
$\pi_2:V\times\Two\to\Two$.
Free syntax gives a total valuation $v:\Phi_X\to\Two$.

We show that admissible substitution preserves the value of a formula.
Put $E_X=V\times\Tm_X$. In the substitution algebra over $E_X$
(Appendix~\ref{app:substitution}), keep the term carrier $E_X\times\Tm_X^2\to E_X$ and restrict
the formula carrier to $E_X\times B\to E_X$, where
\[
 B=(\Phi_X\times1)+(\Phi_X\times_{\Two}\Phi_X)
 \hookrightarrow \Phi_X\times(1+\Phi_X).
\]
The first summand admits every failure. The second is the kernel pair
of $v$, so a successful result must have the value of the original formula.
Substitution fixes each propositional atom, and every equality has value
$\mathbf t$. Negation and implication preserve equality of values on
successful results. At $\forall y\,\varphi$, substitution for $x$
returns the original formula when $y=x$. When $y\ne x$, a successful
result has the value of the substituted body, hence of $\varphi$.
These constructor equations give a subalgebra. By initiality the
substitution fold factors through it. On the admissibility subobject
$i_X:\Adm_X\hookrightarrow\Phi_X\times E_X$, the result
$a_{F,X}:\Adm_X\to\Phi_X$ therefore satisfies
$v a_{F,X}=v\pi_{\Phi_X}i_X$.

It follows that instantiation and substitutivity of equality have value
$\mathbf t$. Reflexivity has that value by the interpretation of
equality, and quantifier distribution has it because quantification leaves
each truth value unchanged. The propositional schemes have value
$\mathbf{t}$, and modus ponens and generalization preserve truth.
Hence the subobject $K=v^*\mathbf t\hookrightarrow\Phi_X$ is closed under the
logical rules. Put $U=j_X^*K=(vj_X)^*\mathbf t$. Since $j_{X,!}U\le K$,
leastness gives $C_{P_X}(U)\le K$. Pullback along $j_X$ gives
$\operatorname{Gen}_{P_X}(U)\le U$, and axiom introduction gives equality. Negation
interchanges true and false, so $\nu_X^*U=(v j_X)^*\mathbf{f}$.
Since $v j_X\theta_X=d$, the signed axioms lie in $U$, so $T_{a,b}\leq U$.
The two fibers are complementary, so $U$ is a complete consistent
extension of $T_{a,b}$.
\end{proof}

\begin{proposition}[Consistency from finite supports]
\label{prop:finite-support-consistency}
Under the hypotheses of Theorem~\ref{thm:free-first-order-adjunction},
let $X$ be an object of $\mathcal D=\Tot(\mathscr C)$ with decidable
equality, and let $a,b\hookrightarrow X$ be disjoint subobjects.
Then $T_{a,b}$ is consistent. It is essentially incomplete exactly
when $(a,b)$ is inseparable in $\mathscr C$.
\end{proposition}
\begin{proof}
Let $m:M\hookrightarrow S_X$ represent $T_{a,b}\wedge\nu_X^*T_{a,b}$.
Both $m$ and $\nu_Xm$ factor through $T_{a,b}$. Pull the regular
epimorphism from sentence derivations onto $T_{a,b}$ back along each
factorization. The fiber product of the two resulting covers of $M$
gives a regular epimorphism $p:W\to M$ by pullback stability and
composition. Over $W$ there are derivations with conclusions $mp$ and
$\nu_Xmp$.

Let $K:W\to\List X$ concatenate the lists of indices in $X$ of the
positive nonlogical axioms used in the two derivations. Decidable
equality on $X$ gives the membership morphism
$\mem:X\times\List X\to\Two$. Interpret the atoms by
$\mem\langle\pi_X,K\pi_W\rangle:W\times X\to\Two$.
Every positive axiom used is true by construction, and every negative
axiom used is true because $a\wedge b=0$. By
Appendix~\ref{app:finite-support-consistency}, both conclusions are
true under this valuation. Since one is the negation of the other,
$\mathbf t!_W=\mathbf f!_W$. As $p$ is epic, $\mathbf t!_M=\mathbf f!_M$.
Thus $M$ maps to the pullback of the disjoint injections
$\mathbf t,\mathbf f:1\to\Two$, which is initial.
Strictness of the initial object gives $M\cong0$, proving consistency.
Corollary~\ref{cor:signed-first-order-incompleteness} gives the equivalence.
\end{proof}

\section{Theory extensions and recursion categories}
\label{sec:theory-extensions}

Let $\mathscr R$ be a recursion category, let $\mathscr C=\Split(\mathscr R)$
be its restriction idempotent completion, and put $\mathcal D=\Tot(\mathscr C)$.
To an internal theory $t:T\hookrightarrow S$ in $\mathcal D$ we associate
the category of partial maps in the slice $\mathcal D/T$.
An inclusion of theories induces a fully
faithful functor between their associated categories. For consistent $t$,
Theorem~\ref{thm:associated-incompleteness} shows that essential incompleteness of
the constant family $1_T\times t:T\times T\hookrightarrow T\times S$
over $T$ implies essential incompleteness of $t$. The converse holds
when the theorem object $T$ has a point. Here $1$ denotes the terminal
object of $\mathcal D$, and a point of $T$ is a total morphism $1\to T$
in $\mathscr C$. We prove the converse by evaluating an extension at
such a point.

\subsection{Categories associated with internal theories}

Assume that $\mathcal D$ is regular with disjoint stable finite coproducts. Assume also that every monomorphism $m:A\hookrightarrow X$
of $\mathcal D$ has a partial inverse $m^\dagger:X\rightharpoonup A$
with $m^\dagger m=1_A$ and $mm^\dagger=\overline{m^\dagger}$.
A span $X\xleftarrow{m}A\xrightarrow{f}Y$ in $\mathcal D$ with
$m$ monic represents $fm^\dagger$ in $\mathscr C$. Conversely, if
$h:X\rightharpoonup Y$ and $\bar h=mm^\dagger$, then $hm$ is total
and $h=(hm)m^\dagger$. Any two splittings of $\bar h$ give isomorphic
spans. For a second span $Y\xleftarrow{n}B\xrightarrow{g}Z$,
write $a:A\times_Y B\to A$ and $b:A\times_Y B\to B$ for the
pullback projections. The monomorphism $a$ represents the restriction idempotent of
$n^\dagger f$. Indeed, a total $k:W\to A$ factors through $a$
if and only if $fk$ factors through $n$, equivalently if and only if
$n^\dagger f k$ is total. Hence $a a^\dagger=\overline{n^\dagger f}$.
Since $n^\dagger f a=b$, we have $n^\dagger f=b a^\dagger$ and
\[
 (g n^\dagger)(f m^\dagger)=(g b)(m a)^\dagger .
\]
The identity span represents the identity morphism, giving
$\mathscr C\simeq\Par(\mathcal D,\Mono)$.

For $T\in\mathcal D$, set
\[
 \mathscr C[T]=\Par(\mathcal D/T,\Mono).
\]
An object is a total morphism $p:X\to T$. A partial morphism from
$p:X\to T$ to $q:Y\to T$ is a span $X\xleftarrow{m}A\xrightarrow{f}Y$
with $m$ monic and $pm=qf$, up to isomorphism of its middle object
commuting with both legs.
Composition is by pullback. The total category of $\mathscr C[T]$ is $\mathcal D/T$.
We identify a partial morphism over $T$ with its underlying partial
morphism $h:X\rightharpoonup Y$ in $\mathscr C$. For the span above,
$h=fm^\dagger$ satisfies $qh=qfm^\dagger=pmm^\dagger=p\bar h$.
Conversely, if $qh=p\bar h$, choose a splitting $\bar h=mm^\dagger$.
Then $hm$ is total and $qhm=pm$, so the span with legs $m,hm$ lies over $T$.

Every restriction idempotent on $p$ is represented by a span
$X\xleftarrow{m}A\xrightarrow{m}X$. It splits through $pm:A\to T$.
The total morphism into $p$ has legs $1_A,m$, and its partial inverse has
legs $m,1_A$. Their composites are the identity on $pm$ and the given
restriction idempotent on $p$.

\begin{lemma}[Turing structure in partial slices]
\label{lem:partial-slice-turing}
Let $\mathscr R$ be a recursion category, $\mathscr C=\Split(\mathscr R)$,
and $\mathcal D=\Tot(\mathscr C)$. Suppose $\mathcal D$ is regular with
disjoint, pullback-stable finite coproducts and every monomorphism of
$\mathcal D$ has a partial inverse in $\mathscr C$. Then $\mathscr C$
and $\mathscr C[T]=\Par(\mathcal D/T,\Mono)$ for every $T\in\mathcal D$ are
Turing categories. Choose a Turing morphism $\tau:Q\times Q\rightharpoonup Q$
in $\mathscr R$. Then $T\times Q\to T$ is a Turing object of $\mathscr C[T]$.
Under the product identification
$(T\times Q)\times_T(T\times Q)\cong T\times(Q\times Q)$, its
Turing morphism is
$1_T\times\tau:T\times(Q\times Q)\rightharpoonup T\times Q$ over $T$.
Let $\mathscr R[T]$ be the full restriction subcategory of $\mathscr C[T]$ on the objects
$T\times X\to T$ for $X\in\mathscr R$. Then $\mathscr R[T]$ is a
recursion category and
\[
 \Split(\mathscr R[T])\simeq\mathscr C[T].
\]
\end{lemma}
\begin{proof}
The terminal object of $\mathcal D$ is restriction terminal in
$\mathscr C$. For $f:X\rightharpoonup Y$, split $\bar f=mr$.
The total morphism $fm$ satisfies $!_Yfm=!_Xm$, so composition with
$r$ gives $!_Yf=!_X\bar f$.

Identify $Q$ with $(Q,1_Q)$ in $\mathscr C$. For a split object $(X,e)$,
choose an isomorphism $k:X\to Q$ in $\mathscr R$. The morphism
$ke:(X,e)\to Q$ is total since $\overline{ke}=e$, and
$ek^{-1}:Q\rightharpoonup(X,e)$ is its left inverse since
$(ek^{-1})(ke)=e=1_{(X,e)}$. The Turing morphism extends as in
Cockett--Hofstra~\cite[Section 3.5]{CockettHofstra}.
A morphism $(X,e)\times Q\rightharpoonup Q$ is represented in $\mathscr R$
by $f:X\times Q\rightharpoonup Q$ with $f(e\times1_Q)=f$.
Choose a total parameter $a:X\to Q$ with $f=\tau(a\times1_Q)$.
Then $f=\tau((ae)\times1_Q)$, and $ae:(X,e)\to Q$ is total since
$\overline{ae}=e$.
Thus $\mathscr C$ is Turing.

For $p:X\to T$, choose a total morphism $m_X:X\to Q$ with a left
inverse as above. Then $m_X$ is monic, so
$m=\langle p,m_X\rangle:X\hookrightarrow T\times Q$ is monic. Its partial inverse
$m^\dagger:T\times Q\rightharpoonup X$ is a retraction over $T$ since
$m^\dagger m=1_X$ and $p m^\dagger=\pi_1mm^\dagger=\pi_1\overline{m^\dagger}$.
The slice product of $p$ and $T\times Q\to T$ is
$X\times_T(T\times Q)\cong X\times Q$, with morphism $p\pi_1$ to $T$.
Let $\varphi:(X\times Q\xrightarrow{p\pi_1}T)\rightharpoonup(T\times Q\xrightarrow{\pi_1}T)$
be a partial morphism over $T$. Its second component is
$f=\pi_2\varphi:X\times Q\rightharpoonup Q$ in $\mathscr C$.
Since $\pi_2$ is total, $\bar f=\bar\varphi$. The equation over $T$ is
$\pi_1\varphi=p\pi_1\bar\varphi$.
Choose a total $a:X\to Q$ with $f=\tau(a\times1_Q)$. The total
parameter $\langle p,a\rangle:(X\xrightarrow{p}T)\to(T\times Q\xrightarrow{\pi_1}T)$ induces,
under the two slice product identifications, the morphism
\[
 \langle p\pi_1,\langle a\pi_1,\pi_2\rangle\rangle:
 X\times Q\longrightarrow T\times(Q\times Q).
\]
Write $g$ for its composite with $1_T\times\tau$. Then $\pi_2g=f$, so
$\bar g=\bar f=\bar\varphi$. Since $g$ lies over $T$,
$\pi_1g=p\pi_1\bar g=\pi_1\varphi$. The two components determine the
partial morphism, so $g=\varphi$.

An isomorphism $X\cong Y$ in $\mathscr R$ induces
$T\times X\cong T\times Y$ over $T$. The restriction product of two
such families is represented by $T\times(X\times Y)\to T$.
The middle object of the zero span is initial in $\mathcal D/T$.
Pullback stability of the initial object makes the product of the
zero span with any partial map a zero span. Fullness supplies the parameter
$\langle p,a\rangle$ whenever $p$ is a projection $T\times X\to T$ with $X\in\mathscr R$.
Since $\mathscr C[T]$ is split, the full inclusion of $\mathscr R[T]$
extends to $\Split(\mathscr R[T])$. This extension is fully faithful. Indeed, between splittings of restriction idempotents
$e,d$ on constant families, morphisms correspond to morphisms $h$ between
those families with $h=dhe$. Every $p:X\to T$ splits
$mm^\dagger$ on $T\times Q\to T$ by the morphism
$m=\langle p,m_X\rangle$ and its partial inverse constructed above.
Thus the extension is essentially surjective and gives the stated
restriction equivalence.
\end{proof}

If $\Tot(\mathscr R)$ had a terminal object, isotypicality would make
the Turing object $Q$ terminal there. Then $1_Q$ would be the only
total parameter $Q\to Q$. The projection $\pi_2$ and the zero morphism
from $Q\times Q$ to $Q$ would therefore both equal
$\tau(1_Q\times 1_Q)$. Composing with the diagonal gives $1_Q=0_Q$.
Since every object of $\mathscr R$ is isomorphic to $Q$, every morphism
of $\mathscr R$ would be zero (cf.~\cite[Section~3.6]{CockettHofstra}).

Fix a propositional or first-order deductive system in $\mathcal D$
as in Section~\ref{sec:internal-theories}, with sentence object $S$
and negation $\nu:S\to S$. In each slice $\mathcal D/P$, take the syntax
and logical rules obtained by pullback along $!_P:P\to 1$. The sentence
object is $P\times S\to P$. Write $\Phi$ for the formula object. If $R_n$ is the object of instances
of the logical rules of arity $n$, with premise and conclusion morphisms
$p_n:R_n\to\Phi^n$ and $q_n:R_n\to\Phi$, the corresponding morphisms in the slice are
$1_P\times p_n$ and $1_P\times q_n$. Assume an initial derivation algebra
for every axiom subobject of $P\times S\to P$, including those that vary
with the parameter.
For a sentence theory $t:T\hookrightarrow S$, take $P=T$ and define the
sentence family and the constant family of theorems
\[
 \widetilde S_T=(T\times S\xrightarrow{\pi_1}T),\qquad
 \widetilde t=1_T\times t:T\times T\hookrightarrow T\times S.
\]
Pullback along $!_T:T\to1$ preserves deductively closed sentence
theories, as shown in the proof of Theorem~\ref{thm:associated-incompleteness}.
Thus $\widetilde t$ is a sentence theory in $\mathcal D/T$, the total
category of $\mathscr C[T]$.

\subsection{Functoriality under theory extension}

\begin{theorem}[Theory extensions and associated categories]
\label{thm:theory-extension}
Let $\mathscr R,\mathscr C,\mathcal D$ satisfy the hypotheses of
Lemma~\ref{lem:partial-slice-turing}. Fix a propositional or first-order
deductive system with sentence object $S$. In each slice $\mathcal D/P$,
take the syntax and logical rules obtained by pullback along $!_P:P\to1$,
and assume an initial derivation algebra for every axiom subobject of
$P\times S\to P$. For internal theories
$t:T\hookrightarrow S$ and $u:U\hookrightarrow S$, let
$i:T\hookrightarrow U$ satisfy $t=ui$. Postcomposition defines a
fully faithful restriction functor
\[
 \Sigma_i:\mathscr C[T]\longrightarrow\mathscr C[U].
\]
Pullback defines $i^*:\mathscr C[U]\to\mathscr C[T]$, and the
underlying categories have adjunctions
\[
 \Sigma_i\dashv i^*\dashv\Sigma_i.
\]
If $i$ is not an isomorphism, $\Sigma_i$ is not essentially surjective.
For composable theory inclusions $i,j$,
$\Sigma_j\Sigma_i=\Sigma_{ji}$.

The sentence and theorem comparison morphisms in $\mathcal D/U$
are $i\times1_S$ and $i\times i$. They give the commutative square
\[
\begin{tikzcd}
 \Sigma_i(T\times T\to T)
   \arrow[r,"i\times i"]\arrow[d,hook,"\Sigma_i\widetilde t"'] &
 (U\times U\to U)\arrow[d,hook,"\widetilde u"]\\
 \Sigma_i\widetilde S_T\arrow[r,"i\times1_S"'] & \widetilde S_U.
\end{tikzcd}
\]
Equivalently, $\widetilde S_T\cong i^*\widetilde S_U$ and
$\widetilde t\leq i^*\widetilde u$.
\end{theorem}
\begin{proof}
For the adjunctions between the categories of partial maps, it suffices
that $\mathcal D$ have pullbacks and that $i:T\hookrightarrow U$ be monic.
Postcomposition sends $p:X\to T$ to $ip:X\to U$ and retains each
span. Given $q:Y\to T$, a span $X\xleftarrow{m}A\xrightarrow{f}Y$
over $U$ satisfies $ipm=iqf$. Cancelling $i$ gives $pm=qf$. This common
composite is the unique morphism $A\to T$ making both legs lie over $T$.
Isomorphisms of spans preserve this morphism, so $\Sigma_i$ is fully
faithful. Retaining the span preserves its restriction and gives
$\Sigma_j\Sigma_i=\Sigma_{ji}$.
The functor $i^*$ sends $q:Y\to U$ to the projection $T\times_U Y\to T$.
It sends $Y\xleftarrow{m}A\xrightarrow{f}Z$ over $U$ to
$T\times_UY\xleftarrow{i^*m}T\times_UA\xrightarrow{i^*f}T\times_UZ$
over $T$. The left leg remains monic, and pullback preserves the pullbacks
defining span composition.

For $p:X\to T$ and $q:Y\to U$, let $X\xleftarrow{m}A\xrightarrow{f}Y$
represent $\Sigma_i p\rightharpoonup q$. Since $ipm=qf$, the right leg $f$
factors uniquely through $T\times_UY\to Y$ by
$\langle pm,f\rangle:A\to T\times_UY$. This gives
\[
 \mathscr C[U](\Sigma_i p,q)\cong\mathscr C[T](p,i^*q).
\]
For the adjunction $i^*\dashv\Sigma_i$, let $Y\xleftarrow{m}A\xrightarrow{f}X$
represent $q\rightharpoonup\Sigma_i p$, so $qm=ipf$.
The pair $\langle pf,m\rangle:A\to T\times_UY$ is monic because its
composite with the projection to $Y$ is $m$. It is the left leg of a
span $i^*q\rightharpoonup p$. Conversely, composing a monic left leg
with $T\times_UY\hookrightarrow Y$ recovers a monic left leg over $U$.
These inverse assignments give
\[
 \mathscr C[T](i^*q,p)\cong\mathscr C[U](q,\Sigma_i p).
\]
For each object $Y$ over $U$, write $Y_T=T\times_UY$ and
$i_Y:Y_T\hookrightarrow Y$ for the projection. For objects $q:Y\to U$
and $q':Z\to U$, let $h:q\rightharpoonup q'$ have span
$Y\xleftarrow{m}A\xrightarrow{f}Z$. Then
$Y_T\times_Y A\cong A_T\cong A\times_Z Z_T$, since both legs lie over $U$.
Using these pullbacks to compose spans gives
\[
 h\,i_Y=i_Z\,\Sigma_i(i^*h),\qquad
 \Sigma_i(i^*h)\,i_Y^\dagger=i_Z^\dagger h.
\]
The bijections from the hom-sets over $T$ to those over $U$ send
$a:p\rightharpoonup i^*q$ to $i_Y\Sigma_i(a)$ and
$b:i^*q\rightharpoonup p$ to $\Sigma_i(b)i_Y^\dagger$.
The two equations give naturality in $q$. Naturality in $p$ follows
from functoriality of $\Sigma_i$ and associativity of composition.
The unit of $i^*\dashv\Sigma_i$ at $q$ is
$i_Y^\dagger:q\rightharpoonup\Sigma_i i^*q$, with restriction $i_Yi_Y^\dagger$.

Suppose $1_U:U\to U$ is isomorphic in $\mathscr C[U]$ to
$\Sigma_i(p:X\to T)$. The isomorphism from $1_U$ to $ip$ has a
total underlying morphism $b:U\to X$ since its inverse $a$ satisfies
$ab=1_U$ and hence $1_U=\overline{ab}\leq\bar b$. Since $b$ lies
over $U$, $i(pb)=1_U$. Monicity of $i$ now gives $(pb)i=1_T$.
Thus for proper $i$ the object $1_U$ lies outside the essential
image of $\Sigma_i$.
The comparison identity
$(1_U\times u)(i\times i)=(i\times1_S)(1_T\times t)$
follows from $ui=t$. The pullbacks along $i$ of the sentence family
and the theorem subobject identify canonically with $T\times S\to T$
and $1_T\times u:T\times U\hookrightarrow T\times S$, respectively.
Under these identifications, $1_T\times i$ includes $T\times T$ in
$T\times U$ over $T$.
\end{proof}

Using the equivalences of Lemma~\ref{lem:partial-slice-turing},
the functor $\Sigma_i$ can be written
\[
 \Split(\mathscr R[T])\xrightarrow{\Sigma_i}\Split(\mathscr R[U]).
\]
Let $p:X\to T$ and $q:Y\to T$. For every object $W$ and all morphisms
$x:W\to X$, $y:W\to Y$, monicity of $i$ gives $ipx=iqy$ if and only if $px=qy$.
Thus $X\times_T Y\to X\times_U Y$ is an isomorphism preserving the
two projections, so $\Sigma_i$ preserves binary restriction products.
Its value at the restriction terminal object $1_T:T\to T$ is $i:T\to U$,
which is restriction terminal precisely when $i$ is an isomorphism.
For $q:Y\to U$, the unit $i_Y^\dagger:q\rightharpoonup\Sigma_i i^*q$ is total precisely when
$i_Y:T\times_UY\to Y$ is an isomorphism, that is, when $q$ factors through $i$.

Two isomorphic bases can admit a proper inclusion for which
postcomposition misses the identity family. In the numerical recursion
category $\mathrm{Rec}$ of partial recursive
functions (Section~\ref{subsec:numerical-realization}), let $\omega$ be
the numerical object with carrier $\N$. For an infinite computably enumerable
subset $A$ of $\N$, let $e_A:\omega\rightharpoonup\omega$ be the partial
identity on $A$. We construct an isomorphism from $X=(\omega,1_{\omega})$
to $X_A=(\omega,e_A)$ in $\Split(\mathrm{Rec})$. Fix a program that halts
on $x$ exactly when $x\in A$. Encode an input and a stage by a recursive
pairing and put
\[
 D=\{\langle x,s\rangle:\text{the program first halts on $x$ at stage $s$}\}.
\]
A simulation for $s$ steps decides membership in $D$. Each $x\in A$
occurs at exactly one such stage, so the first projection maps $D$
bijectively onto $A$. Since $D$ is infinite and recursive, its
increasing enumeration $d:\N\to D$ is total recursive. Let
$p$ be the numerical projection defined by $p(\langle x,s\rangle)=x$.
Then $e(n)=p(d(n))$ enumerates $A$ without repetitions. The inverse
search $r(x)=\min\{n:e(n)=x\}$ is partial recursive, with domain $A$.
As partial functions on $\N$ these maps satisfy
\[
     r e=1_{\N},\qquad e r=\bar r .
\]
These equations make $e:X\to X_A$ and $r:X_A\to X$ inverse total
morphisms. Postcomposition with $r$ identifies the slices of
$\Tot(\Split(\mathrm{Rec}))$ over $X_A$ and $X$ and hence their
categories of partial maps. The partial identity
$e_A$ represents the inclusion $j:X_A\hookrightarrow X$. If $A$ is
proper, the argument of Theorem~\ref{thm:theory-extension} shows that
the identity family over $X$ lies outside the essential image of
postcomposition with $j$.

\subsection{Essential incompleteness in the associated category}\label{subsec:essential-incompleteness-slice}

For a theory $u:U\hookrightarrow S$, define the constant-family functor
\[
 B_U:\mathscr C\to\mathscr C[U],\qquad
 B_U(X)=(U\times X\to U),\qquad B_U(f)=1_U\times f.
\]
The functor $B_U$ preserves restrictions, totality, and finite restriction
products. It sends $\tau$ to the Turing morphism $1_U\times\tau$ of
Lemma~\ref{lem:partial-slice-turing} and restricts to a functor
$\mathscr R\to\mathscr R[U]$. Given a point $\lambda_U:1\to U$, pullback along $\lambda_U$ sends $p:X\to U$ to
$E_U(p)=1\times_U X$ and pulls back both legs of a partial-map span.
Identifying $\mathcal D/1$ with $\mathcal D$ gives
$E_U:\mathscr C[U]\to\mathscr C$. The projections
$1\times_U(U\times X)\cong X$ give a natural isomorphism
$E_UB_U\cong1_{\mathscr C}$.
Thus $B_U$ is faithful when $U$ has a point.

For a consistent theory $u:U\hookrightarrow S$, let $v:V\hookrightarrow S$
represent the refutation subobject $\nu^*u$. Consistency gives
$U\times_S V\cong 0$, so extensivity makes $[u,v]:U+V\to S$ monic.
Define $\delta_u:S\rightharpoonup\Two$ by the span
\[
 S\xleftarrow{[u,v]}U+V\xrightarrow{[\mathbf t !_U,\mathbf f !_V]}\Two.
\]
Its restriction represents the join $u\vee\nu^*u$. We also write $u$ and $\nu^*u$ for the restriction idempotents representing these subobjects.
Put
\[
 \widetilde\delta_u=B_U(\delta_u):
 U\times S\rightharpoonup U\times\Two.
\]

\begin{theorem}[Incompleteness in an associated category]
\label{thm:associated-incompleteness}
Assume the categorical and syntax hypotheses of Theorem~\ref{thm:theory-extension},
including an initial derivation algebra in each slice $\mathcal D/P$ for
every axiom subobject $A\hookrightarrow P\times S$ over $P$.
Let $u:U\hookrightarrow S$ be a consistent internal sentence theory.
If $\widetilde u=B_U(u)$ is essentially incomplete in $\mathscr C[U]$,
then $u$ is essentially incomplete in $\mathscr C$. The converse holds
if there is a total morphism $1\to U$.

If $U$ has a point, then
\[
\begin{aligned}
 u\text{ is incomplete}
 &\quad\Longleftrightarrow\quad
 \widetilde\delta_u\text{ is not total},\\
 (u,\nu^*u)\text{ is inseparable in }\mathscr C
 &\quad\Longleftrightarrow\quad
 \widetilde\delta_u\text{ has no total extension in }\mathscr C[U].
\end{aligned}
\]
Let $t:T\hookrightarrow S$ be a consistent theory whose theorem object
$T$ has a point. Suppose $a,b$ are inseparable restriction
idempotents on $X$ and a total morphism $\theta:X\to S$ satisfies
$a\leq\theta^*t$ and $b\leq\theta^*(\nu^*t)$. For every consistent
extension $u\geq t$, the theory $\widetilde u$ is essentially incomplete
in $\mathscr C[U]$ and $\widetilde\delta_u$ has no total extension there.
\end{theorem}
A logical theorem $\lambda:1\to S$ that factors through every consistent
theory supplies a point of each such theorem object.
\begin{proof}
On total morphisms $B_U$ is the change of base
$B:\mathcal D\to\mathcal D/U$ along $!_U:U\to1$, with
$\mathcal D/1\cong\mathcal D$. Change of base preserves finite limits.
Regularity makes images stable under pullback, and extensivity makes
finite coproducts stable under pullback. Thus change of base preserves
consistency and completeness.

Let $j:S\hookrightarrow\Phi$ include sentences among formulas.
For a closed sentence theory $v\hookrightarrow S$, let
$C(v)\hookrightarrow\Phi$ be the formula subobject generated by $v$,
so $j^*C(v)=v$. A subobject $K\hookrightarrow\Phi$ is closed under the
logical rules precisely when $p_n^*(K^n)\le q_n^*K$ in $\operatorname{Sub}_{\mathcal D}(R_n)$
for each rule arity $n$. Since $B$ preserves pullbacks and finite products,
these inequalities for $C(v)$ give the corresponding inequalities for
$B(C(v))$ under the rules in the slice. This subobject contains the
axioms $Bv$ as sentences. By initiality and restriction to sentences,
\[
 \operatorname{Gen}(Bv)\le (Bj)^*B(C(v))=B(j^*C(v))=Bv.
\]
Axiom introduction gives the reverse inclusion.

A complete consistent closed extension of $u$ therefore gives one of
$\widetilde u$. This proves the first implication.

For the converse, choose a point $\lambda_U:1\to U$. For each object
$Z$ of $\mathcal D$, put $s_Z=\langle\lambda_U !_Z,1_Z\rangle:Z\to U\times Z$.
For $f:Z\to Z'$ we have $(Bf)s_Z=s_{Z'}f$ in $\mathcal D$.
Let $W\hookrightarrow BS$ be a closed sentence theory in the slice and
$K=C(W)\hookrightarrow B\Phi$ its generated formula subobject.
Put $W_0=s_S^*W$ and $C_0=s_\Phi^*K$. Then
$j^*C_0=s_S^*(Bj)^*K=W_0$.
For each $n$, closure of $K$ under the slice rules gives
\[
 (Bp_n)^*(K^{\times_U n})\le (Bq_n)^*K,
\]
where the power is taken over $U$. Pullback along $s_{R_n}$ gives
$p_n^*(C_0^n)\le q_n^*C_0$ since $(Bf)s_Z=s_{Z'}f$ for
$f=p_n,q_n$ and evaluation at $\lambda_U$ preserves finite products.
Thus $C_0$ is closed under the original rules and $j^*C_0=W_0$.
Initiality gives $\operatorname{Gen}(W_0)\le W_0$, and axiom
introduction gives the reverse inclusion.

If $W$ is a consistent complete closed extension of $\widetilde u$,
then $u=s_S^*(Bu)\le W_0$. Evaluation at $\lambda_U$ preserves
the meets, joins, bottom and top expressing consistency and completeness,
so $W_0$ is a consistent complete closed extension of $u$.
This proves the converse.

Given a point of $U$, the isomorphism $E_UB_U\cong1_{\mathscr C}$ shows that $\delta_u$ is total exactly when
$B_U(\delta_u)$ is total. By definition, $\delta_u$ is total exactly
when $u$ is complete. The true and false fibers of a total extension of $\delta_u$ separate $u$ and
$\nu^*u$. Conversely, a complementary separator of these subobjects defines a
total extension of $\delta_u$. Both $B_U$ and $E_U$ carry total extensions to total extensions. The isomorphism $E_UB_U\cong1_{\mathscr C}$ therefore gives the second equivalence.
Finally, for each inclusion $i:T\hookrightarrow U$ the composite
$i\lambda_T:1\to U$ of a point $\lambda_T:1\to T$ with $i$ is a point of $U$.
Corollary~\ref{cor:domain-incompleteness} makes the theorem and
refutation subobjects of every consistent extension of $t$ inseparable.
Every consistent extension of $u$ also extends $t$, so $u$ is essentially
incomplete. The equivalence for constant families gives essential
incompleteness of $\widetilde u$, and inseparability of $u,\nu^*u$ excludes a
total extension of $\widetilde\delta_u$.
\end{proof}

\section{The syntactic recursion category}\label{sec:syntactic}

Let $T$ be a consistent extension of $\PA$ in the language of arithmetic.
Its nonlogical symbols are the constants $0,1$, the binary operations
$+,\cdot$, and the binary relation $<$. Equality is logical. The numeral for $n\in\N$ is the closed term
given by $\underline 0=0$ and $\underline{n+1}=(\underline n+1)$.

Montagna defines the syntactic category $S$ of partial maps for $\PA$~\cite[p.~105]{Montagna}.
For each consistent extension $T$ of $\PA$, Di Paola and Montagna
define $S_T$ by uniform provable equality in $T$~\cite[p.~646]{DPM}.
We present its objects by formal product and coproduct expressions.
Let $\mathsf O$ be the set of terms generated
by the constant $\omega$ and the binary operations $\times$ and $+$,
with syntactic equality. In the category of sets, assign a set $|X|$
to each expression $X\in\mathsf O$ by
\[
 |\omega|=\N,\qquad
 |X\times Y|=|X|\times|Y|,\qquad
 |X+Y|=|X|\amalg|Y|,
\]
where $A\amalg B=(A\times\{0\})\cup(B\times\{1\})$.
For products use the primitive-recursive pairing
$\langle a,b\rangle=2^a(2b+1)-1$ with inverse
$n\mapsto(\pi_0 n,\pi_1 n)$. For coproducts use even and odd codes.
Define the bijections
$\gamma_X:|X|\to\N$ by recursion on $X$:
\[
 \begin{aligned}
 \gamma_\omega&=1_\N,\\
 \gamma_{X\times Y}(x,y)
   &=\langle\gamma_X(x),\gamma_Y(y)\rangle,\\
 \gamma_{X+Y}(x,0)&=2\gamma_X(x),\qquad
 \gamma_{X+Y}(y,1)=2\gamma_Y(y)+1.
 \end{aligned}
\]
The arithmetic formulas below use the single sort of PA.
The numerical pairing, its two projections, and division with
remainder by $2$ are primitive recursive. PA proves their defining
and inverse equations.

In what follows, primitive-recursive symbols abbreviate their defining
formulas in $\PA$~\cite[p.~644]{DPM}. Use Kleene's prime-exponent coding
of systems of equations and their deductions
\cite[\S\S56--57, pp.~276--281]{Kleene1952}. Write
$[a_0,\ldots,a_k]=\prod_{i=0}^k p_i^{a_i}$, where $p_i$ is the
$(i+1)$st prime. For a prime $p$ and $w>0$, write $v_p(w)$ for the
exponent of $p$ in $w$. In Kleene's equational language the numeral $\bar x$
consists of $x$ successors of zero. Its code $N(x)$ satisfies
$N(0)=23$ and $N(x+1)=[21,N(x)]$.

A deduction node with conclusion of code $c$ has code $[c]$, $[c,s]$
or $[c,s,t]$ (Df\,12), where $s,t$ code the premise deductions.
At a leaf, $c$ codes an equation of the system. At a node $[c,s]$,
the equation of code $c$ is obtained from the concluding equation of
the premise by substituting one numeral for every occurrence of a variable
that occurs there (Df\,9). At a node $[c,s,t]$, the deduction coded by $s$
concludes with a closed equation and the deduction coded by $t$ concludes
with an equation giving the value of a function letter at numeral arguments. The equation of code $c$
is obtained by replacing, in the right side of the first equation, one or
more occurrences of the left side of the second by its right-hand numeral (Df\,10).

Let $S_1(e,x,q)$ be Kleene's ternary predicate of Df\,13. It tests
whether $q$ codes a deduction from the system of code $e$ concluding
$F(\bar x)=\bar y$ for some $y$, where $F$ is the function letter
at the head of the left side of the system's last equation. For a
fixed system and input, Kleene's predicate $T_1(e,x,q)$ holds exactly
when $q$ is the least code satisfying the test. We denote it by $K$, so
\[
 K(e,x,q)\equiv S_1(e,x,q)\land\forall r<q\,\neg S_1(e,x,r).
\]
Let $U_0$ be Kleene's primitive-recursive decoding function (Df\,15).
If a deduction of code $q$ concludes $F(\bar x)=\bar y$, its concluding
equation has code $v_2(q)$, its right side has code $v_5(v_2(q))=N(y)$,
and $U_0(q)=y$.
Following Montagna's convention for numbers that are not computation
codes \cite[p.~115, Note~1]{Montagna}, define the output $U$ in $\PA$ by
\[
 V(q)\ \longleftrightarrow\ \exists e\,\exists x\,K(e,x,q),\qquad
 U(q)=
 \begin{cases}
 U_0(q) & \text{if }V(q),\\
 0      & \text{otherwise}.
 \end{cases}
\]
The predicates $S_1$, $K$, $V$ and the graph of $U$ have bounded
arithmetical definitions.\footnote{At each node use the bounded tests for
prime exponents, term formation and substitution. To test whether
substituting a term for a variable in the expression of code $a$ gives
the expression of code $b$, compare the proposed result with the replacing
term at that variable. At other variables and at zero require equality.
At compound expressions require equal head symbols and equal arities,
then compare the corresponding operands. A failure is witnessed by a path to a failed comparison.
For each pair of positive operand codes $i,j$ below the roots on this
path, mark bit $s=i+j$ in one integer and bit $s+i$ in another.
Each operand code is a prime exponent in its parent code. Thus for the
next pair $i',j'$ we have $2(i'+j')\le i+j$, and the intervals $[s,2s)$
are disjoint. The two marks recover $i$ and $j$. Every $s$ is at most
$\lfloor\log_2 a\rfloor+\lfloor\log_2 b\rfloor$, so both integers are
less than $2(ab+1)^2$. In Df\,10 let $L=\bar y$ be the numerical premise
and $v$ be Kleene's first variable. Test for a term $u$ containing $v$
such that $u[L/v]$ and $u[\bar y/v]$ are the old and new right sides,
respectively. Replacing the selected occurrences of $L$ in the old right
side by $v$ lowers its code, since $v$ has smaller code than $L$.
Thus the search for $u$ need only examine term codes below the code of
the first premise's concluding equation. Only initial equation codes $c$
with $2^c\le q$ can occur in a deduction
of code at most $q$, since its leaves have codes $[c]=2^c$ and each
premise code is an exponent in its parent code. For $q>0$ every such
premise code is at most $\lfloor\log_2 q\rfloor$, so the truth values
of the deduction test on all possible premises fit in a binary table
of code less than $2(q+1)$. A set $B$ of the allowable initial
equation codes is recorded by $\sum_{c\in B}2^c<2(q+1)$. Search these
sets, the possible principal function-letter codes and the inputs
(the latter two at most $q$), testing whether $q$ is the least
deduction code for the equations coded in $B$, the letter and the input.
Conversely, any such set of equations can be made into a system with
the specified principal letter by appending an equation with that head
and code greater than $q$. Its leaf cannot occur in a deduction of
code at most $q$.}
At stage $h$ search $q\le h$ for $K(e,x,q)$. If there is such a $q$,
put $E(e,x,h)=U_0(q)+1$. Otherwise put $E(e,x,h)=0$. This search
is primitive recursive.
For the arguments of the universal interpreter and the entries of a trace,
use the pairing
\[
 \operatorname{pair}(a,b)=
 \begin{cases} b^2+a & a<b,\\ a^2+a+b & b\le a.\end{cases}
\]
For $m=\lfloor\sqrt{t}\rfloor$ and $r=t-m^2$, its inverse
$(\mathsf{st}(t),\mathsf{out}(t))$ is $(r,m)$ if $r<m$ and
$(m,r-m)$ otherwise. These projections are primitive recursive,
and $\PA$ proves the inverse equations. A trace code is
$t=\operatorname{pair}(h,y)$, where $h$ is the least successful stage
and $y$ is the output of the halting computation. The trace predicate is
\[
 \mathsf{Tr}(e,x,t)\quad\Longleftrightarrow\quad
 E(e,x,\mathsf{st}(t))=\mathsf{out}(t)+1
 \ \land\ \forall r<\mathsf{st}(t)\; E(e,x,r)=0.
\]
The graph of evaluation is
\[
 G(e,x,y)\equiv
 \exists t\,\bigl(\mathsf{Tr}(e,x,t)\land\mathsf{out}(t)=y\bigr),
 \qquad G_e(x,y)=G(\underline e,x,y).
\]
If $K(e,x,q)$ holds, every stage below $q$ returns zero and stage $q$
returns $U(q)+1$. Conversely, if $h$ is the first nonzero stage, its
witness $q\le h$ must equal $h$, since stage $q$ already returns
$U(q)+1$. Thus $\PA$ proves
\[
 G(e,x,y)\longleftrightarrow\exists q\,\bigl(K(e,x,q)\land U(q)=y\bigr).
\]
In particular, $G$ has a $\Sigma_1$ definition.
For $X,Y\in\mathsf O$, let $\mathcal I(X,Y)=\N$.
An index $e\in\mathcal I(X,Y)$ is interpreted using
$\gamma_X$ for inputs and $\gamma_Y$ for outputs.

\begin{lemma}\label{lem:arithmetized-evaluation}
For this computation coding, there are an index $u\in\N$ and
primitive-recursive functions
$\operatorname{s},\operatorname{comp}:\N^2\to\N$
such that PA proves functionality
of $G$ and the universal closures of
\begin{align}
 G_u(\langle e,x\rangle,y)
   &\leftrightarrow G(e,x,y),
   \label{eq:arithmetized-universal}\\
 G(\operatorname{s}(e,a),x,y)
   &\leftrightarrow G(e,\langle a,x\rangle,y),
   \label{eq:arithmetized-specialization}\\
 G(\operatorname{comp}(f,e),x,z)
   &\leftrightarrow
     \exists y\,\bigl(G(e,x,y)\land G(f,y,z)\bigr).
   \label{eq:composition}
\end{align}
Regard $u$ as an element of $\mathcal I(\omega\times\omega,\omega)$.
For each fixed $e\in\N$, there is an index
$k_e\in\N$ for which PA proves
\[
 \forall a\forall p\,
 \bigl(G_{k_e}(a,p)\leftrightarrow
       p=\operatorname{s}(\underline e,a)\bigr).
\]
In particular, PA proves $\forall a\exists!p\,G_{k_e}(a,p)$.
\end{lemma}
\begin{proof}
Let $u_0$ be an index for the universal interpreter on inputs
$\operatorname{pair}(e,x)$, and let $s_0:\N^2\to\N$ be the primitive-recursive
parameter function for this pairing. The interpreter and the formalized
parameter theorem~\cite[p.~108]{Montagna} give the universal closures in $\PA$ of
\[
 \begin{aligned}
 G_{u_0}(\operatorname{pair}(e,x),y)&\longleftrightarrow G(e,x,y),\\
 G(s_0(d,a),x,y)&\longleftrightarrow G(d,\operatorname{pair}(a,x),y).
 \end{aligned}
\]
Choose an index $u$ for the program that decodes $\langle e,x\rangle$ and
runs the interpreter on $\operatorname{pair}(e,x)$. Choose an index $v$
for the program that decodes $\operatorname{pair}(e,\operatorname{pair}(a,x))$
and runs the program with index $e$ on $\langle a,x\rangle$.
The interpreter equation and the inverse equations for the two pairings give in $\PA$
\[
 G_v(\operatorname{pair}(e,\operatorname{pair}(a,x)),y)\longleftrightarrow G(e,\langle a,x\rangle,y).
\]
Two applications of the parameter equation give
\eqref{eq:arithmetized-specialization} for the primitive-recursive
function $\operatorname{s}(e,a)=s_0(s_0(v,e),a)$.
Choose an index $c$ whose program, on input
$\langle\langle f,e\rangle,x\rangle$, searches successive codes
of pairs $(t,t')$ for which
\[
 \mathsf{Tr}(e,x,t)\land\mathsf{Tr}(f,\mathsf{out}(t),t').
\]
At the first such pair it returns $\mathsf{out}(t')$. Put
$\operatorname{comp}(f,e)=\operatorname{s}(c,\langle f,e\rangle)$,
which is primitive recursive. In $\PA$, the code of any witnessing
pair bounds the least successful code. Conversely, a successful test
supplies witnesses to both graphs, with intermediate value
$\mathsf{out}(t)$. For fixed $e,x$, at most one $q$ satisfies
$K(e,x,q)$, and its concluding numeral determines the output. Hence
$\PA$ proves that $G$ is functional. If two trace pairs succeed,
functionality of $G(e,x,-)$ gives the same intermediate value $y$,
and functionality of $G(f,y,-)$ gives the same final value.
This proves~\eqref{eq:composition}.
For $k_e$, use an index for the primitive-recursive function
$a\mapsto\operatorname{s}(e,a)$, whose defining equation and
totality are provable in PA.
\end{proof}

The objects of $S_T$ are the terms in $\mathsf O$. Its morphisms
$X\rightharpoonup Y$ are the equivalence classes in
$\mathcal I(X,Y)$ under
\begin{equation}\label{eq:uniform}
 e\equiv_T f
 \quad\Longleftrightarrow\quad
 T\vdash \forall x\forall y\,
       \bigl(G_e(x,y)\leftrightarrow G_f(x,y)\bigr).
\end{equation}
Write $[e]_T$ for the class of $e\in\mathcal I(X,Y)$.

For $e\in\mathcal I(X,Y)$ and $f\in\mathcal I(Y,Z)$, define
$[f]_T[e]_T=[\operatorname{comp}(f,e)]_T$.
Substitution of $T$-provably equivalent graphs in
\eqref{eq:composition} proves independence of representatives.
Choose an index $i$ for the identity program, so that
$\PA\vdash\forall x\forall y\,(G_i(x,y)\leftrightarrow y=x)$.
Its class in $\mathcal I(X,X)/{\equiv_T}$ is $1_X$.
The identity and associativity equations follow by substituting
the graph of $i$ and reassociating the existential quantifiers
in~\eqref{eq:composition}.

Montagna's objects are the sets generated from $\N$ by
Cartesian products and the displayed disjoint unions
\cite[p.~105]{Montagna}. Write $S_T^{\mathrm{set}}$ for the
corresponding set presentation~\cite[p.~646]{DPM}, with the program
numbering and object codings fixed above. Use von Neumann natural
numbers and Kuratowski ordered pairs. Each $|X|$ is infinite, by
the bijection $\gamma_X$. The element $0=\varnothing$ belongs to
$\N$ and is no ordered pair, so $\N$ is neither a product nor a
tagged union of these sets. The set of second coordinates is $B$ for $A\times B$ and
$\{0,1\}$ for $A\amalg B$. Since $B$ is infinite, these sets differ.
The sets of first and second coordinates recover the factors of a product.
In $A\amalg B$, the first coordinates of the pairs with second
coordinate $0$ recover $A$, and those with second coordinate $1$ recover $B$. Induction
therefore shows that $|X|=|Y|$ implies $X=Y$. In particular, each
object of the set presentation has a unique coding $\gamma_X$
given by the displayed recursion. Denote the class of $e$ in the
set presentation by $[e]_T^{\mathrm{set}}$. There is a functor
\[
 \Pi_T:S_T\longrightarrow S_T^{\mathrm{set}},\qquad
 \Pi_T(X)=|X|,\qquad \Pi_T([e]_T)=[e]_T^{\mathrm{set}}.
\]
Every object of $S_T^{\mathrm{set}}$ is $|X|$ for a term
$X\in\mathsf O$, and the map on each hom-set is a bijection
because both presentations use \eqref{eq:uniform} for the same indices.
Thus $\Pi_T$ is an isomorphism of categories. Montagna denotes the set
presentation for $T=\PA$ by $S$~\cite[p.~105]{Montagna}.

In Montagna's $S'$ and Di Paola and Montagna's $S'_T$, the pointwise relation identifies
$e,f\in\mathcal I(X,Y)$ when, for every standard input code $n$,
\[
 T\vdash\forall y\,
   \bigl(G_e(\underline n,y)\leftrightarrow G_f(\underline n,y)\bigr).
\]
Montagna's $S'$ is the case
$T=\PA$ of Di Paola and Montagna's $S'_T$ \cite{Montagna,DPM}.
Corollary~2 of \emph{Pointwise provable equality and the failure of
composition}~\cite{Composition} shows that, for every consistent
c.e.\ extension $T$ of $\PA$, the proposed composition on $S'_T$
depends on the choice of representatives.

For $X\in\mathsf O$ and a $\Sigma_1$ arithmetic formula $C(x)$,
where $x$ is the numerical code variable for $X$, choose
an index $j_C$ for which
\[
 \PA\vdash\forall x\forall y\,
 \bigl(G_{j_C}(x,y)\leftrightarrow(C(x)\land y=x)\bigr).
\]
A program with index $j_C$ searches for a witness to $C(x)$
and returns $x$ upon finding one
\cite[p.~109, equation~$(*)$]{Montagna}. Write
$[C]_T=[j_C]_T:X\rightharpoonup X$.
For $f=[e]_T:X\rightharpoonup Y$, put
\[
 D_e(x)\equiv\exists y\,G_e(x,y),\qquad
 R_e(y)\equiv\exists x\,G_e(x,y),\qquad \bar f=[D_e]_T.
\]
Uniformly equivalent graphs have provably equivalent predicates $D_e$
and $R_e$. By \eqref{eq:composition}, $f\bar f=f$, and partial
identities on the same object satisfy $[C]_T[D]_T=[C\land D]_T$.
Hence $\bar f\bar g=\bar g\bar f$ for $g=[p]_T:X\rightharpoonup Z$.
The graph of $g\bar f$ is $D_e(x)\land G_p(x,z)$, so
$\overline{g\bar f}=[D_e\land D_p]_T=\bar g\bar f$.
For $h=[q]_T:Y\rightharpoonup Z$, functionality of $G_e$ gives in $T$
\[
 G_e(x,y)\ \longrightarrow\
 \bigl(D_{\operatorname{comp}(q,e)}(x)\longleftrightarrow D_q(y)\bigr).
\]
Thus $\bar h f$ and $f\overline{hf}$ both have graph
$G_e(x,y)\land D_q(y)$. This verifies the four restriction identities.
Every restriction idempotent is a partial identity of the form $[C]_T$,
and each such partial identity is its own restriction. Consequently
\begin{equation}\label{eq:domain-order}
 [C]_T\le[D]_T
 \quad\Longleftrightarrow\quad
 T\vdash\forall x\,(C(x)\longrightarrow D(x)).
\end{equation}
Conjunction and disjunction therefore give their meets and joins.
For a restriction idempotent $[C]_T:Y\rightharpoonup Y$, the
equation $[C]_T[e]_T=[e]_T$ holds if and only if
$T$ proves $G_e(x,y)\to C(y)$ universally, equivalently when
$T$ proves $R_e(y)\to C(y)$ universally. By \eqref{eq:domain-order},
$[R_e]_T$ is the least such idempotent.
Write $g_1=[p]_T,g_2=[q]_T:Y\rightharpoonup Z$. If $g_1[e]_T=g_2[e]_T$, the
composition equation and PA-provable functionality of $G_e$ give
\[
 T\vdash\forall y\forall z\,
 \bigl(R_e(y)\longrightarrow
       (G_p(y,z)\leftrightarrow G_q(y,z))\bigr).
\]
A witness $x$ to $R_e(y)$ can be used in the equality of
the composite graphs, and functionality of $G_e$ identifies the intermediate output with $y$. Hence $g_1[R_e]_T=g_2[R_e]_T$ in $S_T$.
The same search program $j_{R_e}$ represents the range over every
extension of $T$.

For $[e]_T:W\rightharpoonup X$ and $[f]_T:W\rightharpoonup Y$,
a program $h$ runs both computations and pairs their outputs.
For $[p]_T:X\rightharpoonup Z$ and $[q]_T:Y\rightharpoonup Z$,
a program $k$ reads the input tag and runs the indicated program.
Their graphs satisfy the following equivalences in $\PA$:
\[
 \begin{aligned}
 G_h(w,\langle x,y\rangle)&\longleftrightarrow G_e(w,x)\land G_f(w,y),\\
 G_k(2x,z)&\longleftrightarrow G_p(x,z),\\
 G_k(2y+1,z)&\longleftrightarrow G_q(y,z).
 \end{aligned}
\]
Composing $[h]_T$ with the two numerical projections
gives $[e]_T[D_f]_T$ and $[f]_T[D_e]_T$, respectively.
Since both projections are total, either composite has the same
predicate of defined inputs as $[h]_T$, namely $D_e\land D_f$.
The two components determine each output pair, so the projection
equations characterize $[h]_T$ as the restriction pairing. PA proves
that every input has a unique expression $2n+i$ with $i<2$.
The equations on the two injections therefore determine $[k]_T$.
Put $\tau_T=[u]_T:\omega\times\omega\rightharpoonup\omega$.
For $f=[e]_T:X\times\omega\rightharpoonup\omega$, put
$r=[k_e]_T:X\to\omega$. Lemma~\ref{lem:arithmetized-evaluation}
proves that $r$ is total and gives a PA-proof of
\[
 G_e(\langle a,x\rangle,y)\leftrightarrow
 \exists p\,
 \bigl(G_{k_e}(a,p)\land G_u(\langle p,x\rangle,y)\bigr)
\]
for all numerical codes $a,x,y$.
The composition and product graph equations therefore give
$f=\tau_T(r\times1_\omega)$ in $S_T$.
Thus $\tau_T$ is a Turing morphism. With source $X$ and target
$\omega$, the identity program $i$ computes $\gamma_X$ on $|X|$.
With source $\omega$ and target $X$, it computes $\gamma_X^{-1}$.
By~\eqref{eq:composition} its two classes are inverse in $S_T$.

Take $C(x)$ to be $x\ne x$ in the construction of $j_C$, and put
$z=j_C$. Thus $\PA\vdash\forall x\forall y\,\neg G_z(x,y)$.
Since $\mathcal I(X,Y)=\N$, the same index defines
$0_{X,Y}=[z]_T:X\rightharpoonup Y$ for every $X,Y$.
For $f=[a]_T:X\rightharpoonup Y$, the graphs of $0_{Y,Z}f$ and
$f0_{W,X}$ are given by~\eqref{eq:composition} as
\[
 \exists v\,(G_a(x,v)\land G_z(v,y)),\qquad
 \exists v\,(G_z(x,v)\land G_a(v,y)).
\]
PA proves the universal negation of each formula. The graph of
$f\times 0_{U,V}$ on input $\langle x,u\rangle$ and output
$\langle y,v\rangle$ is $G_a(x,y)\land G_z(u,v)$, which PA also
refutes universally. The restriction of $0_{X,Y}$ is represented by
$\exists y\,G_z(x,y)$. Hence $\overline{0_{X,Y}}=0_{X,X}$.
By~\eqref{eq:uniform}, $0_{Y,Z}f=0_{X,Z}$, $f\,0_{W,X}=0_{W,Y}$,
and $f\times 0_{U,V}=0_{X\times U,Y\times V}$.
Thus $S_T$ is a recursion category.

\subsection{Total morphisms in the restriction idempotent completion}
\label{subsec:syntactic-total-splitting}

To construct syntax and theories in
$\mathcal B_T=\Tot(\Split(S_T))$, we present its objects by
arithmetic predicates. Robinson and Rosolini~\cite[pp.~108--109]{RobinsonRosolini}
describe the one-object syntactic partial-map category of PA by
$\Sigma_1$ formulas that PA proves single-valued, modulo provable
equivalence.

Let $\mathcal P_T$ have as objects the $\Sigma_1$ arithmetic formulas
$C(x)$ with free variable $x$. A morphism from $C$ to $D$
is represented by a $\Sigma_1$ formula $\Gamma(x,y)$ for which $T$
proves
\begin{align}
 &\forall x\forall y\,
   \bigl(\Gamma(x,y)\longrightarrow C(x)\land D(y)\bigr),
                                               \label{eq:syntactic-support}\\
 &\forall x\,
   \bigl(C(x)\longrightarrow\exists!y\,\Gamma(x,y)\bigr).
                                               \label{eq:syntactic-totality}
\end{align}
Two representing formulas define the same morphism when $T$ proves
their universal equivalence. The identity on $C$ has graph
$C(x)\land y=x$. For graphs $\Gamma(x,y)$ from $C$ to $D$ and
$\Delta(y,z)$ from $D$ to $E$, the composite from $C$ to $E$ has graph
$(\Delta\Gamma)(x,z)\equiv
\exists y\,(\Gamma(x,y)\land\Delta(y,z))$.
These formulas are $\Sigma_1$ and satisfy
\eqref{eq:syntactic-support}--\eqref{eq:syntactic-totality}.
The composites of $\Gamma$ with the two identities have
graphs $C(x)\land\Gamma(x,y)$ and $\Gamma(x,y)\land D(y)$.
By \eqref{eq:syntactic-support} each is equivalent in $T$ to
$\Gamma(x,y)$. Reassociating the existential quantifiers gives
associativity. We write
$\Gamma:C\to D$ for the morphism represented by $\Gamma(x,y)$.
Identity relations give isomorphisms between provably equivalent
carrier predicates.

\begin{lemma}\label{lem:syntactic-functional-search}
For every $\Sigma_1$ formula $\Gamma(x,y)$ there is an index
$a_\Gamma$ such that PA proves
\begin{gather*}
 \forall x\forall y\,
   \bigl(G_{a_\Gamma}(x,y)\longrightarrow\Gamma(x,y)\bigr),\\
 \forall x\,
   \bigl(\exists y\,G_{a_\Gamma}(x,y)
          \longleftrightarrow\exists y\,\Gamma(x,y)\bigr).
\end{gather*}
If $T$ proves that $\Gamma$ is functional, then
\[
 T\vdash\forall x\forall y\,
       \bigl(G_{a_\Gamma}(x,y)\longleftrightarrow\Gamma(x,y)\bigr).
\]
\end{lemma}
\begin{proof}
Write $\Gamma(x,y)$ in the PA-provably equivalent form
$\exists w\,R(x,y,w)$, with $R$ primitive recursive. Search the
codes $n=0,1,\ldots$ in increasing order for
$R(x,\pi_0n,\pi_1n)$, and return $\pi_0n$ at the first $n$ satisfying
this predicate. Let $a_\Gamma$ be an index of this search.

PA proves by induction on the number of tests that a halting run of $a_\Gamma$ returns $\pi_0n$ for the least $n$ satisfying $R(x,\pi_0n,\pi_1n)$. Conversely,
the least such $n$, if one exists, supplies a finite
halting computation. Formalized least-number search and the
computation coding therefore prove the first two assertions.
If $T$ proves that $\Gamma$ is functional, it also proves that every
$y$ satisfying $\Gamma(x,y)$ equals the output of the search on $x$.
Hence $T$ proves the universal equivalence of $G_{a_\Gamma}(x,y)$
and $\Gamma(x,y)$.
\end{proof}

\begin{lemma}\label{lem:syntactic-total-category}
There is an equivalence $\mathcal P_T\simeq\mathcal B_T$.
The category $\mathcal B_T$ is regular, with finite coproducts
that are disjoint and stable under pullback. Every monomorphism
of $\mathcal B_T$ has a partial inverse in $\Split(S_T)$.
For $\Gamma:C\to D$ in the predicate presentation, its regular
image is represented by the inclusion
\[
 R_\Gamma(y)\equiv\exists x\,\Gamma(x,y)
 \quad\hookrightarrow\quad D(y).
\]
In particular, every subobject of a predicate $D$ is isomorphic
over $D$ to an inclusion of a $\Sigma_1$ predicate.
\end{lemma}
\begin{proof}
Define $J_T:\mathcal P_T\to\mathcal B_T$ by sending the predicate $C$ to $(\omega,[C]_T)$ and the morphism
represented by $\Gamma:C\to D$ to $[a_\Gamma]_T$. By
Lemma~\ref{lem:syntactic-functional-search}, the graph $G_{a_\Gamma}$ is
$T$-provably equivalent to $\Gamma$. Conditions
\eqref{eq:syntactic-support}--\eqref{eq:syntactic-totality} imply
\[
 [a_\Gamma]_T=[D]_T[a_\Gamma]_T[C]_T,
 \qquad\overline{[a_\Gamma]_T}=[C]_T.
\]
These are the support and totality equations for a morphism
$(\omega,[C]_T)\to(\omega,[D]_T)$ in $\mathcal B_T$.
By \eqref{eq:composition}, $J_T$ preserves composition. The graph of
the identity on $C$ represents $[C]_T$.

Conversely, a total morphism from $(\omega,[C]_T)$ to
$(\omega,[D]_T)$ has a graph satisfying
\eqref{eq:syntactic-support}--\eqref{eq:syntactic-totality} in $T$.
Equality of these morphisms is universal $T$-provable graph
equivalence. Thus $J_T$ is full and faithful.
For an object $(X,e)$ of $\Split(S_T)$, let $j:X\to\omega$ be
the coding isomorphism and put $e'=jej^{-1}$. The morphism
$je:(X,e)\to(\omega,e')$ is an isomorphism with inverse $ej^{-1}$.
If $b$ represents $e'$, put $C(x)\equiv\exists y\,G_b(x,y)$.
The equation $e'=\overline{e'}$ says that $T$ proves
\[
 G_b(x,y)\longleftrightarrow(C(x)\land y=x)
\]
universally. Hence $e'=[C]_T$, proving the equivalence.

We prove the remaining claims in $\mathcal P_T$.
The predicate $x=0$ is terminal, since $C(x)\land y=0$ represents
the unique morphism to it from $C$.
A product of $C$ and $D$ is represented by
$C(\pi_0z)\land D(\pi_1z)$ with its numerical projections.
If $\Gamma:A\to C$ and
$\Delta:A\to D$, their pairing has graph
\[
 \exists x\exists y\,
   \bigl(\Gamma(a,x)\land\Delta(a,y)\land z=\langle x,y\rangle\bigr).
\]
The PA-provable pairing identities give its universal property.
For parallel morphisms $\Gamma,\Delta:C\to D$, the equalizer is
the inclusion into $C$ of
\[
 E(x)\equiv C(x)\land
             \exists y\,(\Gamma(x,y)\land\Delta(x,y)).
\]
On $E$, functionality of $\Gamma$ and $\Delta$ makes their graphs agree.
Conversely, let $\Lambda:A\to C$ equalize them. Work in $T$ and
suppose $\Lambda(a,x)$. Then $C(x)$, so totality of $\Gamma$ gives
$y$ with $\Gamma(x,y)$. Since $\Gamma\Lambda=\Delta\Lambda$, there
is an $x'$ with $\Lambda(a,x')\land\Delta(x',y)$. Functionality of
$\Lambda$ gives $x'=x$, whence $E(x)$. Thus $\Lambda(a,x)$ defines
a morphism $A\to E$. Its composite with the inclusion has graph
$\Lambda(a,x)$, and the inclusion is monic. This proves the equalizer
property and hence finite completeness. In particular, the pullback
of $\Gamma:C\to B$ and $\Delta:D\to B$ is represented by
\[
 P(w)\equiv C(\pi_0w)\land D(\pi_1w)\land
       \exists y\,(\Gamma(\pi_0w,y)\land\Delta(\pi_1w,y)),
\]
with the two numerical projections.

Call a morphism $\varepsilon:C\to D$ in $\mathcal P_T$
\emph{provably surjective} when
\[
 T\vdash\forall y\,
       \bigl(D(y)\longrightarrow\exists x\,\varepsilon(x,y)\bigr).
\]
Every such morphism has a section. Apply the first two assertions
of Lemma~\ref{lem:syntactic-functional-search} to $\varepsilon(x,y)$
with input $y$ and output $x$. Let $s$ be the resulting search index.
PA proves that for each $y$ at most one $x$ satisfies $G_s(y,x)$,
and that $G_s(y,x)$ implies $\varepsilon(x,y)$. In $T$, support and surjectivity give
$\exists x\,G_s(y,x)\leftrightarrow D(y)$, and $G_s(y,x)$ implies
$C(x)$. Thus $s$ defines $\sigma:D\to C$. Functionality of
$\varepsilon$ and totality of $\sigma$ give
$\varepsilon\sigma=1_D$.

Such a split epimorphism is the coequalizer of its kernel pair.
Let $k_0,k_1:K\rightrightarrows C$ be the kernel-pair
projections, and let $\beta:C\to Z$ satisfy
$\beta k_0=\beta k_1$. Since
$\varepsilon=\varepsilon\sigma\varepsilon$, the pair
$(1_C,\sigma\varepsilon)$ induces a morphism $C\to K$.
Thus $\beta=\beta\sigma\varepsilon$, so
$\beta\sigma:D\to Z$ is the required factorization. If
$\lambda\varepsilon=\beta$, then
$\lambda=\lambda\varepsilon\sigma=\beta\sigma$, proving
uniqueness.

Every $\Gamma:C\to D$ factors through $R_\Gamma$ by the same
graph, followed by the inclusion into $D$ with graph $R_\Gamma(y)\land z=y$.
The morphism $C\to R_\Gamma$ is provably surjective, hence a split
epimorphism and the coequalizer of its kernel pair. The inclusion
$R_\Gamma\hookrightarrow D$ is monic.
Conversely, a regular epimorphism $\Gamma:C\to D$ is extremal, so
its monic factor $R_\Gamma\hookrightarrow D$ is an isomorphism. Hence $T$ proves
$D(y)\longrightarrow R_\Gamma(y)$ universally. By the definition of $R_\Gamma$,
this says that $\Gamma$ is provably surjective.
Thus regular epimorphisms are precisely the provable
surjections, and they all split. A pullback of a split epimorphism
$\varepsilon:C\to D$ along $\Gamma:Z\to D$ has the section
$\langle\sigma\Gamma,1_Z\rangle:Z\to C\times_D Z$.
Consequently regular epimorphisms are stable under pullback.
This proves regularity and the asserted image formula.

The false predicate is initial. If $C$ admits a morphism to it,
totality gives $T\vdash\forall x\,\neg C(x)$, so $C$ is
isomorphic to the false predicate. Thus the initial object is strict. A coproduct is represented by the predicate
\[
 (C+D)(z)\equiv
   \exists x\,(z=2x\land C(x))\;\lor\;
   \exists y\,(z=2y+1\land D(y)),
\]
with the even and odd injections. Copairing selects the first graph
on even inputs and the second on odd inputs. The parity identities prove
the coproduct equations and disjointness of its injections.
For $\Gamma:A\to C+D$, put
\[
 A_C(a)\equiv\exists x\,\Gamma(a,2x),\qquad
 A_D(a)\equiv\exists y\,\Gamma(a,2y+1).
\]
In the two pullbacks of the coproduct injections along $\Gamma$,
projection to the first coordinate identifies the pullback carriers
with $A_C$ and $A_D$, respectively, because functionality of $\Gamma$
and injectivity of the tags determine the second coordinate. The maps
to $A$ are the inclusions $A_C\hookrightarrow A$ and $A_D\hookrightarrow A$.
Totality and functionality of $\Gamma$ prove in $T$ that
\[
 A(a)\longleftrightarrow A_C(a)\lor A_D(a),\qquad
 \neg(A_C(a)\land A_D(a)).
\]
The morphism $A_C+A_D\to A$ sends $2a$ and $2a+1$ to $a$ on their
respective summands.
Its inverse has graph
\[
 (A_C(a)\land z=2a)\;\lor\;(A_D(a)\land z=2a+1).
\]
The partition equations prove both inverse identities. Hence finite
coproducts are disjoint and stable under pullback.

Let $\Gamma:C\to D$ be monic and form its kernel pair. Its carrier is
\[
 K(w)\equiv C(\pi_0w)\land C(\pi_1w)\land
    \exists y\,(\Gamma(\pi_0w,y)\land\Gamma(\pi_1w,y)).
\]
Monicity implies equality of the two kernel-pair projections.
Consequently, $T$ proves $K(w)\longrightarrow\pi_0w=\pi_1w$ universally.
Using the numerical pairing, this gives
\[
 T\vdash\forall x\forall x'\forall y\,
  \bigl(\Gamma(x,y)\land\Gamma(x',y)\longrightarrow x=x'\bigr).
\]
By this injectivity statement, the transposed relation $\Gamma(x,y)$,
with input $y$ and output $x$, is $T$-provably functional.
Identify $C$ and $D$ with their images under $J_T$.
By Lemma~\ref{lem:syntactic-functional-search}, the transposed relation
defines a partial morphism $r:D\rightharpoonup C$ in $\Split(S_T)$ whose domain
predicate is $R_\Gamma$. Totality and functionality of $\Gamma$,
together with the displayed injectivity statement, prove
\[
 r\Gamma=1_C,\qquad
 \Gamma r=[R_\Gamma]_T=\bar r.
\]
Here $[R_\Gamma]_T$ denotes the partial identity on the predicate
$R_\Gamma$, regarded as a partial endomorphism of the split object
presented by $D$. The corestriction $C\to R_\Gamma$ is an isomorphism,
with the same transposed relation as its total inverse.
\end{proof}

In particular, there is a restriction equivalence
\[
 \Par(\mathcal B_T,\Mono)\simeq\Split(S_T).
\]
A span $C\xleftarrow{m}E\xrightarrow{g}D$ is sent
to $gm^\dagger$, where $m^\dagger:C\rightharpoonup E$ is the partial inverse of $m$.
Conversely, present the source and target of a partial morphism by
predicates $C$ and $D$, and let $e$ represent the morphism in these
coordinates. Let $i:D_e\hookrightarrow C$ be the inclusion.
Then $ii^\dagger=\overline{[e]_T}$, and $[e]_Ti:D_e\to D$ is total.
The span with legs $i$ and $[e]_Ti$ represents
$([e]_Ti)i^\dagger=[e]_T$. If $gm^\dagger=[e]_T$ for another such
span, then $mm^\dagger=ii^\dagger$ and $g=[e]_Tm$. Uniqueness of
splittings up to isomorphism therefore identifies the two spans.
By the pullback calculation in Section~\ref{sec:theory-extensions},
composition of spans agrees with composition in $\Split(S_T)$.

By Lemma~\ref{lem:syntactic-total-category}, $\mathcal B_T$ is regular
with disjoint stable finite coproducts, and its monomorphisms have
partial inverses in $\Split(S_T)$. Lemma~\ref{lem:partial-slice-turing}
therefore makes $\Split(S_T)$ a Turing category with Turing object
$(\omega,1_\omega)$ and Turing morphism represented by $\tau_T=[u]_T$.
The restriction equivalence supplies a restriction
terminal object, represented by the singleton predicate $x=0$.
Binary restriction products are
$(X,e)\times(Y,d)=(X\times Y,e\times d)$.
For every object $(X,e)$, the total morphism
$e:(X,e)\to(X,1_X)$ has partial retraction
$e:(X,1_X)\rightharpoonup(X,e)$, and $(X,1_X)\cong(\omega,1_\omega)$
by the coding isomorphism.

Ranges extend to $\Split(S_T)$ by the same representatives.
For a morphism $f:(X,e)\rightharpoonup(Y,d)$, the equation
$df=f$ implies $\ran_{S_T}(f)\leq d$. This range is therefore
a restriction idempotent on $(Y,d)$, with the same leastness
and agreement properties. Lemma~\ref{lem:range-regular-image}
applies because every monomorphism of $\mathcal B_T$ has a
partial inverse.

\subsection{Syntax and lists}
\label{sec:st-parameterized-syntax}

We use primitive-recursive codes for finite sequences with length,
entry, and concatenation operations whose defining equations are
provable in $\PA$. Each finite sequence has a unique code. The empty
sequence has code $0$, and prepending $a$ to a sequence with code $w$
gives code $1+\langle a,w\rangle$. For every $w>0$, decoding
$w-1=\langle a,t\rangle$ gives a unique head $a$ and tail $t<w$.
Iteration reaches $0$ within $w$ steps. Thus every number is a
sequence code, and this bound gives primitive-recursive sequence
operations whose equations follow by induction in $\PA$.
All arithmetical implications and equivalences in this subsection
are understood to be universally quantified.

\begin{lemma}[Finite membership conditions]
\label{lem:st-finite-sigma1}
Let $C(x)$ be $\Sigma_1$, and let $a$ code a finite sequence with
entries $a_i$. The assertion that all entries satisfy $C$ is equivalent
in $\PA$ to a $\Sigma_1$ formula. In particular, let $L(x,w)$ be a
binary $\Sigma_1$ formula. For a fixed nonnegative integer $m$ and unary $\Sigma_1$
formulas $D_j(x)$ for $j<m$, put
\[
 C_L(x)\equiv\bigvee_{j<m}\bigl(L(x,\underline j)\land D_j(x)\bigr).
\]
The assertion that all entries satisfy $C_L$ is equivalent in $\PA$
to a $\Sigma_1$ formula.
\end{lemma}
\begin{proof}
Write $C(x)$ as $\exists v\,C_0(x,v)$ with $C_0$ primitive recursive.
For a sequence code $a$, use a coded sequence of witnesses:
\[
 \exists b\,\bigl(\operatorname{len}(b)=\operatorname{len}(a)
   \land\forall i<\operatorname{len}(a)\,
                  C_0(a_i,b_i)\bigr).
\]
Reading the entries of $b$ gives $C(a_i)$ for every
$i<\operatorname{len}(a)$. Conversely, suppose all entries of $a$
satisfy $C$. Induction in $\PA$ on $k\leq\operatorname{len}(a)$ gives
witnesses for the first $k$ entries. The initial witness list is
empty, and the successor step appends a witness for $C(a_k)$.
This induction also covers coded lists of nonstandard length in models of $\PA$.
The finite disjunction defining $C_L$ is $\Sigma_1$, so the first
assertion applies to $C_L$. When $m=0$, the disjunction is false, so
the condition that all entries satisfy $C_L$ is equivalent to
$\operatorname{len}(a)=0$.
\end{proof}

Fix a nonnegative integer $d$. Choose an object $V$ of $\mathcal B_T$
to index variable names. For $0\le k\le d$, choose objects
$\mathsf{Fun}_k$ and $\mathsf{Rel}_k$ to index the $k$-ary function
and relation symbols, respectively.
For each of these objects $B$, choose a predicate presentation
$J_T(C_B)\cong B$ as in Lemma~\ref{lem:syntactic-total-category}.
In numerical expressions write $B(x)$ for $C_B(x)$. Claims of
primitive recursiveness refer to these codes. The chosen isomorphisms
transport the resulting morphisms to the given objects.
The numerical equality test gives $\epsilon:V\times V\to 1+1$,
with value $\mathbf t$ on equal codes and $\mathbf f$ on unequal
codes. The diagonal of $V$
and the complement of its diagonal are represented by
$V(x)\land V(y)\land x=y$ and
$V(x)\land V(y)\land x\ne y$, respectively.

Give the variable, function, relation, equality, negation, implication,
and universal-quantifier constructors distinct numerical tags, one for
each constructor summand. Let $J$ be the finite set of tags.
For $j\in J$, a record with tag $j$ is a two-entry sequence $(j,\ell)$
if the constructor has a label $\ell$, and the one-entry sequence $(j)$
otherwise. The label is a variable name for a variable or quantifier
and a symbol for a function or relation. A word is a sequence of record
codes. Write $[a]$ for the one-entry word with record code $a$, and
write concatenation of words by juxtaposition.

Read a word from left to right. The stack is initially empty. Each
entry on the stack is a pair $(s,w)$ consisting of a sort (term or
formula) and a word of that sort. At a record $a$ with input sorts
$s_1,\ldots,s_k$ and output sort $s$, replace the suffix
$(s_1,w_1),\ldots,(s_k,w_k)$ by $(s,w_1\cdots w_k[a])$.
At arity zero this appends $(s,[a])$. Reject an entry whose record
has the wrong length or an unknown tag, or whose required suffix is
absent. Variables are nullary. A $k$-ary function or relation takes
$k$ terms, equality takes two terms, implication takes two formulas,
and negation and quantification take one formula. Variables and
functions produce terms. The other constructors produce formulas.

After each successful step the stack words concatenate, in order, to
the prefix read so far. Moreover, if a prefix gives stack $\sigma$
from the empty stack, it gives stack $\rho\sigma$ from any initial
stack $\rho$. Induction on prefix length proves both statements in
$\PA$, since the step replaces a suffix of $\sigma$ by a single entry
whose word is the concatenation of the suffix words followed by the record. A word parses with
sort $s$ when the scan succeeds and the final stack consists of one entry of that sort.
The last step then recovers its ordered argument words, each shorter
than the input. All these operations are primitive recursive on
sequence codes.

The predicate $\operatorname{Tm}(t)$ requires that $t$ parse as a term,
that its variable labels satisfy $V$, and that each function label of
arity $k$ satisfy $\mathsf{Fun}_k$. The formula
$\operatorname{Fm}(a)$ has the analogous conditions for formulas,
including membership in $\mathsf{Rel}_k$ for relation labels and in $V$ for
quantifier labels. For each $j\in J$, let $L(x,\underline j)$ say that the record
with code $x$ has tag $j$.
For a constructor with a label, $D_j(x)$ asserts that the label
of $x$ belongs to its specified carrier. For a constructor without
a label, take $D_j(x)$ to be true. Applying Lemma~\ref{lem:st-finite-sigma1}
to the finite disjunction of $L(x,\underline j)\land D_j(x)$ over $j\in J$ gives
$\Sigma_1$ formulas for membership in $\operatorname{Tm}$ and $\operatorname{Fm}$.
For example, let $w$ be a word whose parse tree has a relation
symbol $r$ of arity $k$ at its root and ordered term subtrees
with words $t_1,\ldots,t_k$. Then $\PA$ proves, under this
parsing hypothesis,
\[
  \operatorname{Fm}(w)\ \longleftrightarrow\
  \mathsf{Rel}_k(r)\land\bigwedge_{j=1}^k\operatorname{Tm}(t_j).
\]
The same argument gives the carrier equations for the other
constructors. Conversely, if the argument words parse with the required sorts, the
parser recovers them in order from their concatenation followed by the
constructor record.
Write
\[
 \Tm=(\omega,[\operatorname{Tm}]_T),\qquad
 \Fm=(\omega,[\operatorname{Fm}]_T)
\]
for the corresponding objects of $\mathcal B_T$.

\begin{proposition}[Initial algebras for terms and formulas]
\label{prop:st-syntax-initiality}
Fix a nonnegative integer $d$, an object $V$ of $\mathcal B_T$, and
objects $\mathsf{Fun}_k,\mathsf{Rel}_k$ of $\mathcal B_T$ for
$0\leq k\leq d$. Powers below
denote finite products. The endofunctor
$K:\mathcal B_T^2\to\mathcal B_T^2$ defined by
\[
 K(X,Y)=\left(
 V+\coprod_{k=0}^{d}\mathsf{Fun}_k\times X^k,
 X^2+\coprod_{k=0}^{d}\mathsf{Rel}_k\times X^k+Y+Y^2+V\times Y
 \right)
\]
has an initial algebra in $\mathcal B_T^2$, with carriers
$\Tm$ and $\Fm$. This algebra is stable
under parameters in the sense of Appendix~\ref{app:syntax-theories}: for every object $P$,
its pullback to $(\mathcal B_T/P)^2$ is initial for $K_P$.
\end{proposition}
\begin{proof}
Lemma~\ref{lem:syntactic-total-category} gives regularity and extensivity.
Proposition~\ref{prop:st-list-initiality} below constructs parameterized
lists for every object of $\mathcal B_T$. Apply the
\hyperref[par:initial-lists]{list construction of Appendix~\ref*{app:categorical-hypotheses}}
to the constructors of $K$, with sorts for terms and formulas.

A word for a term or formula encodes a path from the empty stack
to the one-entry stack containing its sort. At each entry record the
constructor and the stack of sorts left after its premises are removed.
For example, an equality edge requires two term sorts at the top of
the stack and replaces them by one formula sort.
Reading the constructor records from the edges recovers the word,
including every variable and symbol code.
Both operations are primitive recursive. Induction in $\PA$ on the word
length shows that the stacks on a composable path from the empty stack
are precisely those recovered by the parser. Symbol labels are unchanged,
so the operations preserve the carrier predicates and define inverse
morphisms in $\mathcal B_T$. Concatenating the argument words and appending the constructor record
corresponds to composing the prefixed paths for the arguments, in order,
then appending the rule edge. This is an algebra isomorphism, and its pullback
identifies the respective algebras in every parameter slice.
\end{proof}

\begin{proposition}[Parameterized lists]
\label{prop:st-list-initiality}
For every object $B$ of $\mathcal B_T$, the endofunctor
$Z\mapsto1+B\times Z$ has an initial algebra stable under
parameters.
\end{proposition}
\begin{proof}
Choose a predicate presenting $B$, again written $B(x)$. Put
\[
 \operatorname{List}_B(w)\equiv\forall i<\operatorname{len}(w)\,B(w_i).
\]
Lemma~\ref{lem:st-finite-sigma1} gives a $\Sigma_1$ presentation.
The empty sequence and the operation of prepending an entry are
primitive recursive. PA proves that the empty list satisfies
$\operatorname{List}_B$ and that every nonempty list satisfying
$\operatorname{List}_B$ is uniquely a first entry satisfying $B$
followed by a tail satisfying $\operatorname{List}_B$.
Prepending any such entry to any such tail gives a list satisfying
$\operatorname{List}_B$.

Let $\xi:X\to P$ be the carrier of an algebra in $\mathcal B_T/P$.
Its nil operation is a morphism $P\to X$ over $P$, and its cons
operation has source $(P\times B)\times_P X$. In predicate presentations
of $P$ and $X$, fix $p,w$ satisfying $P(p)$ and $\operatorname{List}_B(w)$,
and put $n=\operatorname{len}(w)$. An evaluation records values
$u_0,\ldots,u_n$. The nil operation sends $p$ to $u_0$, and for
$i<n$ the cons operation sends $((p,w_{n-1-i}),u_i)$ to $u_{i+1}$.
Lemma~\ref{lem:st-finite-sigma1} combines the carrier and computation
witnesses for these steps into a single code. The evaluation graph
requires $P(p)$, $\operatorname{List}_B(w)$, and the existence of
this code and an evaluation ending at the specified output $u_n$.
It is therefore $\Sigma_1$. Since the operations are total on their sources and lie over $P$,
induction in $T$ on $i\leq n$ constructs the evaluation through $u_i$
and proves that $u_i$ is unique and satisfies $\xi(u_i)=p$.
Thus the graph defines a morphism over $P$
by Lemma~\ref{lem:syntactic-functional-search}.
The nil and cons equations follow by splitting the evaluation sequence,
and induction in $T$ on length proves uniqueness of any morphism
satisfying these equations.
\end{proof}

\subsection{Free variables and substitution}
\label{sec:st-substitution-realization}

\begin{proposition}
\label{prop:st-substitution-realization}
On the codes for lists, terms and formulas in
Section~\ref{sec:st-parameterized-syntax}, the list operations, free-variable morphisms,
term substitution, and the formula-substitution morphism
$\Fm\times(V\times\Tm)\to 1+\Fm$ of Appendix~\ref{app:syntax-theories} are represented by algorithms whose
defining equations and preservation of the specified carriers are
provable in $\PA$. Restricting each graph to its source predicate
gives a morphism of $\mathcal B_T$. These are the morphisms
constructed by parameterized initiality in
Appendices~\ref{app:first-order-syntax} and~\ref{app:substitution}.
In particular, $\Adm\hookrightarrow\Fm\times V\times\Tm$ is the
complemented subobject of triples $(\varphi,x,t)$ for which $t$
is free for $x$ in $\varphi$.
\end{proposition}
\begin{proof}
Let $W$ be the list object on $V$ of Proposition~\ref{prop:st-list-initiality}.
The numerical functions for concatenation, membership, and deletion
are primitive recursive. Restricting their graphs to the respective
source predicates gives morphisms $W^2\to W$, $V\times W\to 1+1$,
and $V\times W\to W$.
Membership returns true if some entry equals the variable and false if
every entry differs from it. Deletion removes every occurrence.
Induction in $\mathrm{PA}$ on sequence length proves their nil and
cons equations and the two membership identities displayed in
Appendix~\ref{app:first-order-syntax}.
By Proposition~\ref{prop:st-list-initiality}, these equations determine
the three list operations.

The free-variable maps $\FV_{\Tm}:\Tm\to W$ and
$\FV_{\Fm}:\Fm\to W$ are defined by recursion on terms and formulas.
A variable contributes the singleton list. At a function symbol, a relation
symbol, equality, or implication, concatenate the lists in argument order.
Negation retains the list for its operand. Quantification deletes the bound
variable from the list for its body. Repeated free occurrences give
repeated entries. This is a primitive-recursive traversal
on finite codes. Induction in $\mathrm{PA}$ on node count proves
that its output satisfies $\operatorname{List}_V$ and proves the
constructor equations. These are the equations of the
$K$-algebra on $(W,W)$ of Appendix~\ref{app:first-order-syntax}, so
Proposition~\ref{prop:st-syntax-initiality} identifies this algorithm
with $\FV_{\Tm}$ and $\FV_{\Fm}$.

For substitution, use a traversal which retains at each node both
its original subtree and its computed result. Its parameters are
a variable code $x$ satisfying $V(x)$ and a term code $t$
satisfying $\operatorname{Tm}(t)$. Put $E=V\times\Tm$.
The substitution morphisms of Appendix~\ref{app:substitution}, with the expression first, have types
\[
 a_T:\Tm\times E\longrightarrow\Tm,\qquad
 b_F:\Fm\times E\longrightarrow1+\Fm .
\]
Write
$\fail_{\Fm}:1\to1+\Fm$ and $\ok_{\Fm}:\Fm\to1+\Fm$ for the
coproduct injections. Write $*$ for the sole element of the terminal predicate, with code $0$.
On failure the value is $\fail_{\Fm}(*)$. On success it is
$\ok_{\Fm}(\psi)$, where $\psi$ is the substituted formula.
Negation uses $1_1+\neg:1+\Fm\to1+\Fm$.
Define $\widehat{\Rightarrow}:(1+\Fm)^2\to1+\Fm$ on $\Fm\times\Fm$
by $\ok_{\Fm}\mathord{\Rightarrow}$, and
$\widehat\forall:V\times(1+\Fm)\to1+\Fm$ on $V\times\Fm$
by $\ok_{\Fm}\forall$. On each remaining summand of either source,
use the unique morphism to $1$ followed by $\fail_{\Fm}$.
At a term variable $v$, the result is $t$ if $v=x$ and is the
original variable term otherwise. At a function symbol, apply the
constructor to the substituted arguments. At an atomic formula,
apply its constructor to the substituted terms, followed by
$\ok_{\Fm}$. At negation and implication, apply the morphisms
just defined to the values computed for the immediate subformulas.

At a quantified formula $\forall y\,\varphi$, let $z$ be the
computed value in $1+\Fm$ for its body. The algorithm returns
\[
 \begin{cases}
  \ok_{\Fm}(\forall y\,\varphi),&y=x,\\
  \widehat\forall(y,z),&y\ne x\text{ and }
       \bigl(x\notin\operatorname{FV}(\varphi)
             \text{ or }y\notin\operatorname{FV}(t)\bigr),\\
  \fail_{\Fm}(*),&\text{otherwise}.
 \end{cases}
\]
Here $x\notin\FV(\varphi)$ means that the numerical list
contains no entry equal to $x$, and the other occurrence assertions have the
same meaning. When $y=x$, the quantifier binds every free occurrence
of $x$ in its body. The first branch therefore succeeds with the original
quantified formula even if substitution in its body failed.
These branches give equation~\eqref{eq:quantifier-fold}.

The traversal is primitive recursive: it runs through the finite
node sequence, retaining finite lists of original subtrees and
computed values, using only primitive-recursive coding operations.
For inputs satisfying the source predicates, induction in $\PA$ proves
that the term output satisfies $\operatorname{Tm}$ and that every formula
output in the second summand has the form $\ok_{\Fm}(\psi)$ with
$\operatorname{Fm}(\psi)$.
The same induction proves that the first component is the original
subtree and verifies all the constructor equations of the
$K_E$-algebra of Appendix~\ref{app:substitution}.
Uniqueness in Proposition~\ref{prop:st-syntax-initiality} identifies
the morphisms computed by the traversal with $a_T$ and $b_F$.

Let $D(\varphi,x,t)$ be the source predicate
$\operatorname{Fm}(\varphi)\land V(x)\land\operatorname{Tm}(t)$.
Let $\operatorname{tag}(\varphi,x,t)$ be the numerical tag of the result of the
traversal, with $1$ for success and $0$ for failure. Set $\operatorname{tag}(\varphi,x,t)=0$ if
$\varphi$ fails to parse as a formula or $t$ fails to parse as a term. The traversal
parses constructor tags and tests equality of numerical labels, so
$\operatorname{tag}$ is primitive recursive independently of signature membership. Write $\operatorname{FreeFor}(\varphi,x,t)$ for the condition that no free occurrence
of $x$ in $\varphi$ lies in the scope of a quantifier binding a
variable free in $t$. At an atom the condition holds, negation
preserves it, and implication requires it of both subformulas.
At a quantifier binding $x$ there is no free occurrence of $x$.
A quantifier binding $y\ne x$ adds a binder above every free occurrence
of $x$ in its body. Thus
\[
 \begin{aligned}
 &\operatorname{FreeFor}(\forall y\,\varphi,x,t)\\
 &\quad\longleftrightarrow
 y=x\ \lor\ \bigl(\operatorname{FreeFor}(\varphi,x,t)\land
          (x\notin\FV(\varphi)\lor y\notin\FV(t))\bigr).
 \end{aligned}
\]
These clauses and the equations of the traversal prove by induction
in $\PA$ that, on $D$, its tag is $1$ exactly when $\operatorname{FreeFor}(\varphi,x,t)$ holds.
The inverse images of the two summands of $1+\Fm$ therefore have
predicates
\[
 \operatorname{Adm}(\varphi,x,t)\equiv D(\varphi,x,t)\land
 \operatorname{tag}(\varphi,x,t)=1,\qquad
 D(\varphi,x,t)\land\operatorname{tag}(\varphi,x,t)=0.
\]
They are complements in the subobject order of $\Fm\times V\times\Tm$.
Pulling back $b_F$ along $\ok_{\Fm}$ gives the admissible substitution
morphism $a_F:\Adm\to\Fm$.
Restricting $a_T$ and $b_F$ as in Appendix~\ref{app:substitution}
gives the identity- and absent-variable substitution equations.
\end{proof}

\subsection{Derivations and theories}
\label{subsec:syntactic-theories}

Let $\operatorname{fv}_{\Fm}(z)$ denote the numerical free-variable
list function. Since $0$ codes the empty list,
the predicate
$\operatorname{Sent}(z)\equiv
\operatorname{Fm}(z)\land\operatorname{fv}_{\Fm}(z)=0$
presents the sentence object
$S=(\omega,[\operatorname{Sent}]_T)$. Its inclusion into $\Fm$
is represented by the identity on sentence codes. This is the
pullback of the empty-list morphism along $\FV_{\Fm}$ required
by Definition~\ref{def:sentence-object}.

\Needspace{10\baselineskip}
\begin{lemma}\label{lem:syntactic-derivation-initiality}
For any $T\supseteq\PA$, define $S_T$ by \eqref{eq:uniform} and put
$\mathcal B_T=\Tot(\Split(S_T))$. Let $N$ be a nonnegative integer and let
$F,R_0,\ldots,R_N$ be objects of $\mathcal B_T$. Fix morphisms
\[
 p_n:R_n\longrightarrow F^n,\qquad
 q_n:R_n\longrightarrow F\qquad(0\leq n\leq N).
\]
The inference endofunctor $H$ of
Appendix~\ref{app:closed-subobjects} has an initial algebra in
$\mathcal B_T/F$. In predicate presentations, its carrier and the
graph of its conclusion morphism have $\Sigma_1$ definitions.
\end{lemma}
\begin{proof}
The proofs of Lemma~\ref{lem:syntactic-total-category} and
Proposition~\ref{prop:st-list-initiality} use only $T\supseteq\PA$.
Choose predicate presentations $i:F'\xrightarrow{\cong}F$ and
$j_n:R'_n\xrightarrow{\cong}R_n$ with carriers $F'(z)$ and $C_n(r)$
(Lemma~\ref{lem:syntactic-total-category}). Transport along $i,j_n$
gives the inference endofunctor $H'$ over $F'$.
Write $\operatorname{tuple}_n$ for right-associated pairing, with
empty tuple $0$ and $\operatorname{tuple}_1(z)=z$.
Let $Q_n$ be the predicate object of codes
$\operatorname{tuple}_n(z_1,\ldots,z_n)$ with $F'(z_j)$ for every $j$.
Thus $Q_0$ is the terminal predicate $z=0$, and $Q_1=F'$.
The isomorphism $\rho_n:(F')^n\to Q_n$ projects the entries of the
left-associated power and pairs them to the right in order. Its
inverse pairs them to the left. For fixed $n$ the numerical recodings
are primitive recursive, and $\PA$ proves their inverse equations
on the indicated carriers. For $n=0,1$ both are identities.
Take indices $u_n,v_n$ for $\rho_n(i^{-1})^np_nj_n$
and $i^{-1}q_nj_n$, respectively.

For $0\leq n\leq N$, define the code of a node with rule label $r$
and ordered children $d_1,\ldots,d_n$ by
\[
 \operatorname{node}_n(r,d_1,\ldots,d_n)=
 1+\langle n,\langle r,\operatorname{tuple}_n(d_1,\ldots,d_n)\rangle\rangle .
\]
The code $0$ is invalid. For $d>0$, decode
$d-1=\langle n,\langle r,t\rangle\rangle$ and require $n\leq N$.
At arity zero require $t=0$. At positive arity decode
$t=\operatorname{tuple}_n(d_1,\ldots,d_n)$ and require each $d_j$
to be a tree code. Since $\langle a,b\rangle\geq\max(a,b)$, each
$d_j$ is smaller than $d$. Recursion on $d$ therefore gives a
primitive-recursive shape test and a traversal that visits the children
in order before recording their parent.

Let $P(d)$ assert that $d$ passes this test and that a sequence assigns
one conclusion code to each node in the traversal.
At a node for the rule instance $(n,r)$, let $z$ be its assigned code and
let $z_1,\ldots,z_n$ be the codes assigned to its premise derivations
in order. Require
\[
 C_n(r)\land G_{v_n}(r,z)\land
        G_{u_n}(r,\operatorname{tuple}_n(z_1,\ldots,z_n)).
\]
At a nullary node the premise tuple is $0$. The last entry of the sequence
is the conclusion code assigned to the root.
By Lemma~\ref{lem:st-finite-sigma1}, one finite sequence codes
the membership and computation witnesses for all nodes. Existential
quantification over the sequence gives a $\Sigma_1$ definition of $P$.

For a tree $d$ with rule instance $(n,r)$ at its root,
put $C(d,z)\equiv P(d)\land G_{v_n}(r,z)$, using the finite
disjunction over possible root arities. This relation is $\Sigma_1$
and $\PA$ proves its functionality. Witness search gives an index
$e_c$ with $\PA\vdash\forall d\,\forall z\,
(G_{e_c}(d,z)\leftrightarrow C(d,z))$. The sequence in $P(d)$
contains the conclusion at the root, so PA proves
$P(d)\leftrightarrow\exists z\,G_{e_c}(d,z)$ universally.
Since $v_n$ represents $i^{-1}q_nj_n:R'_n\to F'$, $T$ proves
that this conclusion satisfies $F'(z)$. Put $D'=(\omega,[P]_T)$.
Then $e_c$ represents a total conclusion morphism $c:D'\to F'$.

For each $0\leq n\leq N$, $T$ proves
\begin{align}
 &P\bigl(\operatorname{node}_n(r,d_1,\ldots,d_n)\bigr)
                                                        \label{eq:syntactic-derivation-domain}\\
 &\quad\longleftrightarrow
 C_n(r)\land\bigwedge_{j=1}^{n}P(d_j)\land
 \exists z_1\cdots z_n\,
 \left(G_{u_n}(r,\operatorname{tuple}_n(z_1,\ldots,z_n))
       \land\bigwedge_{j=1}^{n}C(d_j,z_j)\right).
 \notag
\end{align}
For the forward implication, restrict the witnesses to each child's
traversal and read its conclusion. Conversely, choose witness sequences
for the children. Functionality of the conclusion graph identifies their
root conclusions with $z_1,\ldots,z_n$. Since $T$ proves $v_n$ total
on $C_n$, there is a conclusion for the parent. Concatenate the children's
lists of conclusions in order and append the parent's conclusion.
Keep the witnesses at the child nodes. At the parent use the witnesses
for $C_n(r)$, the prescribed premise computation, and the computation
of the parent's conclusion.
For $n=0$ this gives a one-node tree.
Since $u_n$ returns the right-associated code of the ordered premises,
the right-hand side presents the carrier of the $n$th summand of $H'(D',c)$.
On this carrier the definition of $C(d,z)$ gives
\[
 c(\operatorname{node}_n(r,d_1,\ldots,d_n))=(i^{-1}q_nj_n)(r).
\]
Thus the constructor on this summand is a morphism over $F'$.

Apply the \hyperref[par:initial-lists]{list construction of Appendix~\ref*{app:categorical-hypotheses}}
using Proposition~\ref{prop:st-list-initiality}. Given $d$ satisfying
$P(d)$, process each node after its premise derivations, in premise order.
At a node for $(n,r)$, let $f_1,\ldots,f_n$ be the ordered premises
computed by $u_n$ and let $z$ be the conclusion computed by $v_n$.
If $s$ is the stack before the children are processed, induction on
the tree and~\eqref{eq:syntactic-derivation-domain} give the stack
$s[f_1,\ldots,f_n]$ after all the children. Record the edge
$(r,s):s[f_1,\ldots,f_n]\to s[z]$ in the $n$th coproduct summand
and continue with stack $s[z]$.
Thus the traversal starting at the empty stack ends at the singleton
containing the root conclusion.

Conversely, read a path from the empty stack to a singleton, keeping a
stack of tree codes. At each edge $(r,s)$ of arity $n$, replace the
last $n$ trees by the node with label $r$ and those children in order.
Induction on the path prefix shows that the conclusions of the trees
on the stack form the target of the prefix. Indeed, the source of the
next edge prescribes the ordered child conclusions, and
\eqref{eq:syntactic-derivation-domain} gives a tree with the required
parent conclusion. The final stack therefore contains one tree.

By Lemma~\ref{lem:st-finite-sigma1}, existential quantification over
the finite sequence of computation witnesses gives a $\Sigma_1$ graph
for each procedure. Since $T$ proves $u_n$ and $v_n$ total on $C_n$,
the two inductions prove totality in $T$.
Let $w$ be any stack of trees with list of conclusions $s$. Read the
path produced by $d$ from $s$, with initial tree stack $w$. Induction
on $d$ reconstructs its children in order and then their parent,
leaving the tree stack $w[d]$.
In the other direction, after each edge the traversals of the trees
on the stack, concatenated in order, record precisely the pairs $(n,r)$
read so far. Each step joins the traversals of the last $n$ trees
and appends $(n,r)$. Starting at the empty stack, these pairs determine
each successive edge, including its preceding stack $s$. Thus the final
tree reproduces the original path. Applying a rule composes the child
paths in premise order, each prefixed by the preceding conclusions,
and appends the rule edge. The two procedures therefore give an
algebra isomorphism over $F'$. In particular, for any algebra $\alpha$ of $H'$,
with components $\alpha_n$, the unique algebra morphism $h$ from the initial
algebra to $\alpha$ satisfies
\begin{equation}
 h(\operatorname{node}_n(r,d_1,\ldots,d_n))
   =\alpha_n(r,h(d_1),\ldots,h(d_n))
 \label{eq:syntactic-derivation-fold}
\end{equation}
on the summand in~\eqref{eq:syntactic-derivation-domain}.
Postcomposition with $i$ gives the initial algebra over $F$, with
conclusion morphism $ic$.
\end{proof}

\begin{theorem}\label{thm:syntactic-generated-theory}
Let $T$ be a consistent extension of $\PA$ and put
$\mathcal B_T=\Tot(\Split(S_T))$. Fix a nonnegative integer $d$, a
variable object $V$ of $\mathcal B_T$, and, for each $0\leq k\leq d$,
signature objects $\mathsf{Fun}_k,\mathsf{Rel}_k$ of $\mathcal B_T$.
The syntax, lists, and substitution of
Sections~\ref{sec:st-parameterized-syntax} and~\ref{sec:st-substitution-realization} realize
the first-order structure of Appendix~\ref{app:syntax-theories}
in $\mathcal B_T$. For every axiom subobject $i_A:A\hookrightarrow S$
of its sentence object, the inference endofunctor $H_A$ has an
initial algebra with conclusion morphism $c_A:D_A\to\Fm$.
Its image is the least subobject of $\Fm$ containing the logical
and nonlogical axioms and closed under generalization and modus
ponens. The inverse image of this subobject along the sentence inclusion
$j:S\hookrightarrow\Fm$ is the least sentence theory containing $A$.

Let $\operatorname{Sent}(z)$ assert that $z$ is a formula code with
empty free-variable list. Apply the construction in the proof of
Lemma~\ref{lem:syntactic-derivation-initiality} to the rules of $H_A$ with
$F' = F = \Fm$ and $i=1_{\Fm}$. Write $\mathrm{Prf}_A(p)$ and $e_A$
for the resulting derivation predicate $P(p)$ and conclusion index $e_c$. Put $\operatorname{Der}_A(z)\equiv\exists p\,G_{e_A}(p,z)$.
Then the restriction idempotent
\[
 t_A=[\operatorname{Sent}(z)\land\operatorname{Der}_A(z)]_T:
                  \omega\rightharpoonup\omega
\]
belongs to $S_T$. In $\mathcal B_T$ the inclusion
$(\omega,t_A)\hookrightarrow S$ represented by $t_A$ is the least
sentence theory containing $A$.
\end{theorem}
\begin{proof}
Lemma~\ref{lem:syntactic-total-category} supplies regularity,
disjoint stable finite coproducts, and partial inverses for
monomorphisms. Numerical equality gives decidable equality on $V$.
Propositions~\ref{prop:st-syntax-initiality} and
\ref{prop:st-list-initiality} give the required initial algebras,
stable under every parameter object.
Proposition~\ref{prop:st-substitution-realization} identifies
their free-variable and substitution morphisms with the specified
numerical operations.

Put $F=\Fm$ and write $\mathrm{pr}_1,\mathrm{pr}_2:F^2\to F$
for the first and second projections. Let $\lambda:L\to F$ be the copairing
of the seven logical axiom schemes of Appendix~\ref{app:first-order-derivations}.
The rule objects $R_n$ and the premise and conclusion morphisms
$p_n:R_n\to F^n$ and $q_n:R_n\to F$ are
\[
\begin{array}{lc|ccc}
 \text{rule} & n & R_n & p_n & q_n\\ \hline
 \text{axioms} & 0 & L+A & {!} & [\lambda,ji_A]\\
 \text{generalization} & 1 & V\times F & \pi_F & \forall\\
 \text{modus ponens} & 2 & F^2 & \langle\mathrm{pr}_1,{\Rightarrow}\rangle & \mathrm{pr}_2
\end{array}
\]
Lemma~\ref{lem:syntactic-derivation-initiality} applies with $N=2$
for every axiom subobject of $S$. Theorem~\ref{thm:first-order-theory}
identifies the least closed formula subobject as $\im(c_A)$ and gives
$\im(c_{A,S})=j^*\im(c_A)$, where $c_{A,S}$ is the pullback of $c_A$
along $j$. By Theorem~\ref{thm:first-order-reflection}, this image
in $S$ is the least sentence theory containing $A$.

The morphism $[e_A]_T:\omega\rightharpoonup\omega$
has restriction $[\mathrm{Prf}_A]_T$ and range $[\operatorname{Der}_A]_T$.
The graph $G_{e_A}(p,z)\land\operatorname{Sent}(z)$
is $\Sigma_1$ and PA-provably functional. By
Lemma~\ref{lem:syntactic-functional-search} it has a program
index $e_{A,S}$ with PA-provably equivalent graph.
Put $\mathrm{Prf}_{A,S}(p)\equiv\exists z\,
(G_{e_A}(p,z)\land\operatorname{Sent}(z))$.
In the predicate presentation, the pullback of $c_A$ and $j$ consists
of pairs $(p,z)$ satisfying $G_{e_A}(p,z)\land\operatorname{Sent}(z)$.
Projection to $p$ identifies this pullback with
$D_{A,S}=(\omega,[\mathrm{Prf}_{A,S}]_T)$, since $G_{e_A}$ determines
$z$ uniquely for each such $p$. Under this identification the second
projection $c_{A,S}:D_{A,S}\to S$ is represented by $e_{A,S}$.
The range of $[e_{A,S}]_T:\omega\rightharpoonup\omega$ in $S_T$ is $t_A$.
Since $t_A\leq[\operatorname{Sent}]_T$, $t_A$ defines the range
idempotent of $c_{A,S}$ on the split object $S$.
By Lemma~\ref{lem:range-regular-image}, its splitting represents
the regular image of $c_{A,S}$, hence the asserted sentence theory.
\end{proof}

Specialize to the arithmetic signature with $V=(\omega,1_\omega)$.
Fix a c.e.\ set of axiom sentences for $T$, and choose a $\Sigma_1$
formula $\operatorname{Ax}_T(z)$ whose solutions in $\N$ are the codes
of those sentences in the syntax above. Then
$\operatorname{Sent}(z)\land\operatorname{Ax}_T(z)$ presents an
axiom subobject $A\hookrightarrow S$ in $\mathcal B_T$.
The idempotent $t_A$ of Theorem~\ref{thm:syntactic-generated-theory}
represents the sentence theory generated by this presentation.

\section{Interpretation and soundness}\label{sec:models}

Let $T$ be a consistent extension of $\PA$ in the language of arithmetic.
A model $M\models T$ interprets the morphisms of $S_T$ as partial functions.
In $\Pfn$, the restriction product of sets $X$ and $Y$ has underlying set
$X\times Y$. The pairing of $f:W\rightharpoonup X$ and
$g:W\rightharpoonup Y$ sends $w$ to $(f(w),g(w))$ on
$\operatorname{dom}(f)\cap\operatorname{dom}(g)$. The coproduct
is the disjoint union $X\amalg Y$.

For each object expression $X\in\mathsf O$, define the set $X_M$ by
\[
 X_M=|M|\quad(X=\omega),\qquad
 (X\times Y)_M=X_M\times Y_M,\qquad
 (X+Y)_M=X_M\amalg Y_M.
\]
The recursive coding for each $X\in\mathsf O$ induces a bijection
$\gamma_X^M:X_M\to|M|$: use the identity for $\omega$, the
interpreted pairing for products, and the interpreted even and odd
codings for the two coproduct summands. The PA-provable coding
identities give the inverses. For $e\in\mathcal I(X,Y)$
and elements $x\in X_M$, $y\in Y_M$, define
\begin{equation}\label{eq:model-functor}
 \begin{aligned}
 F_M(X)&=X_M,\\
 F_M([e]_T)(x)=y
 &\quad\Longleftrightarrow\quad
 M\models G_e\bigl(\gamma_X^M(x),\gamma_Y^M(y)\bigr).
 \end{aligned}
\end{equation}
In $G_e$ the numeral $\underline e$ denotes the element
$(\underline e)^M$ of $|M|$. The computation code in $G_e$ and the
intermediate value in~\eqref{eq:composition} range over all of $|M|$.

\begin{proposition}\label{prop:model}
For every $M\models T$, \eqref{eq:model-functor} defines a functor
$F_M:S_T\to\Pfn$ preserving restrictions, zeros, binary
restriction products and coproducts, ranges, and finite joins of
restriction idempotents.
\end{proposition}
\begin{proof}
Since $\PA$ proves that $G_e$ is functional, its interpretation in
$M$ is the graph of a partial function. Equation \eqref{eq:uniform} makes the assignment
independent of the representative. In the interpretation of \eqref{eq:composition}
in $M$, the intermediate code $b\in|M|$ represents
$y=(\gamma_Y^M)^{-1}(b)\in Y_M$. Conversely, an intermediate
element $y$ gives the code $b=\gamma_Y^M(y)$. This proves preservation of composition. The identity
graph gives the identity function on $X_M$.

For $f=[e]_T:X\rightharpoonup Y$, the numerical predicate
$\exists b\,G_e(a,b)$ represents $\bar f$. Thus $F_M(\bar f)$ is
the partial identity on
$\{x\in X_M:M\models\exists b\,G_e(\gamma_X^M(x),b)\}$,
the set on which $F_M(f)$ is defined by \eqref{eq:model-functor}.
Put $R_e(b)\equiv\exists a\,G_e(a,b)$ as in Section~\ref{sec:syntactic}.
A witness $a\in|M|$ to $R_e(\gamma_Y^M(y))$ codes the element
$(\gamma_X^M)^{-1}(a)$ that $F_M([e]_T)$ sends to $y$. Thus
\[
 \{y\in Y_M:M\models R_e(\gamma_Y^M(y))\}
 =\operatorname{im}(F_M([e]_T)).
\]
Hence $F_M(\ran f)$ is the partial identity on $\operatorname{im}(F_M(f))$.
The false graph gives the empty partial function in each type.
Disjunction of predicates gives union of their interpretations, hence
binary joins of restriction idempotents. The numerical projections
and the even and odd injections interpret as the projections and
injections of the indicated sets. The product and coproduct graph
equations of Section~\ref{sec:syntactic} give, respectively,
pairing on the common set of definition and copairing on the disjoint union.
\end{proof}

\subsection{Lifting complementary conditionals}

\begin{lemma}\label{lem:switch}
Let $c,c'$ be complementary restriction idempotents on $X$ in $S_T$,
and let $i_0,i_1:X\to X+X$ be the coproduct injections.
There is a total morphism $s:X\to X+X$ with
\[
 sc=i_1c,\qquad sc'=i_0c'.
\]
For every $M\models T$, the morphism $\chi_{X,X}^{-1}F_M(s)$ is the
unique section of $\nabla_{X_M}(F_M(c')+F_M(c))$, where
$\chi_{X,X}:X_M+X_M\to F_M(X+X)$ is the coproduct isomorphism.
\end{lemma}
\begin{proof}
Choose $\Sigma_1$ predicates $C(x)$ and $C'(x)$ representing
$c$ and $c'$.
By complementarity, $T$ proves
$\forall x\,\neg(C(x)\land C'(x))$ and $\forall x\,(C(x)\lor C'(x))$.
For $j=0,1$, put $\iota_j(x)=2x+j$. The graph
$z=\iota_j(x)$ represents $i_j$ on numerical codes.
The $\Sigma_1$ relation
\[
 R(x,z)\equiv
 (C(x)\land z=\iota_1(x))\lor(C'(x)\land z=\iota_0(x))
\]
is $T$-provably functional and total.
Lemma~\ref{lem:syntactic-functional-search} supplies an index $e_s$
whose graph is $T$-provably equivalent to $R$. Thus $s=[e_s]_T$
is total in $S_T$, and its graph gives $sc=i_1c$ and $sc'=i_0c'$.

Interpret this graph equivalence in $M\models T$.
Under the coproduct isomorphism $\chi_{X,X}^{-1}$, $F_M(s)$ sends
$x$ to its image under the second coproduct injection when
$M\models C(\gamma_X^M(x))$ and under the first when
$M\models C'(\gamma_X^M(x))$.
At each $x\in X_M$ exactly one of the two conditions holds.
The restricted codiagonal $\nabla_{X_M}(F_M(c')+F_M(c))$ therefore
has exactly one preimage of $x$, the tagged copy selected by
$\chi_{X,X}^{-1}F_M(s)$. A section must select a preimage at every
point of the image, so this section is unique.
\end{proof}

\begin{corollary}\label{cor:model-pair}
For every $M\models T$, the functor $F_M$ satisfies the hypotheses of
Corollary~\ref{cor:source-conditionals}. Thus, for a Turing morphism
$\tau:\omega\times\omega\rightharpoonup\omega$ and an isomorphism
$\zeta:\omega\to\omega+\omega$ in $S_T$, the restriction idempotents
\[
 (\zeta\tau\Delta_\omega)^*(1_\omega+0_\omega),\qquad
 (\zeta\tau\Delta_\omega)^*(0_\omega+1_\omega)
\]
are inseparable in $S_T$.
\end{corollary}
\begin{proof}
Section~\ref{sec:syntactic} gives ranges and binary restriction
coproducts in the recursion category $S_T$. In $\Pfn$, ranges are
partial identities on images, zeros are empty partial functions, and
binary restriction coproducts are disjoint unions. By
Proposition~\ref{prop:model}, $F_M:S_T\to\Pfn$ is a range functor, and
$F_M(1_\omega)=1_{|M|}\ne0$ because $|M|$ is nonempty.
Lemma~\ref{lem:switch} with $X=\omega$ gives the total morphism required
for each complementary pair. Corollary~\ref{cor:source-conditionals}
therefore applies.
\end{proof}

\subsection{The total interpretation functor}

For a model $M\models T$ and a split object $(X,e)$, let
$D_e=\{x\in X_M:F_M(e)(x)=x\}$. The inclusion
$m_e:D_e\hookrightarrow X_M$ has partial inverse
$r_e:X_M\rightharpoonup D_e$ given by $r_e(x)=x$ exactly on $D_e$.
Then $r_em_e=1_{D_e}$ and $m_er_e=F_M(e)$. These splittings
give the functor $\widehat F_M:\Split(S_T)\to\Pfn$.
Its restriction to total morphisms is
\[
 \mathcal G_M:\mathcal B_T\longrightarrow\mathbf{Set},
 \qquad \mathcal B_T=\Tot(\Split(S_T)).
\]
A morphism
$f:(X,e)\rightharpoonup(Y,d)$ satisfies $f=dfe$.
Thus $\widehat F_M(X,e)=D_e$, and
$\widehat F_M(f):D_e\rightharpoonup D_d$ sends $x$ to $F_M(f)(x)$
where this value is defined. For a total split morphism,
$\bar f=e$, so $F_M(f)$ is defined on all of $D_e$. This restriction of
$F_M(f)$ is the function $\mathcal G_M(f):D_e\to D_d$.
For the equivalence $J_T:\mathcal P_T\to\mathcal B_T$ of Lemma~\ref{lem:syntactic-total-category}, $J_T(C)=(\omega,[C]_T)$. This splitting gives
\[
 \mathcal G_MJ_T(C)=C(M):=\{a\in |M|:M\models C(a)\}.
\]
If $f:C\to D$ in $\mathcal P_T$ is represented by $R(x,y)$, then
$\mathcal G_MJ_T(f):C(M)\to D(M)$ is the function whose graph
is defined by $R(x,y)$ in $M$.

\begin{proposition}\label{prop:model-total-regular}
For every $M\models T$, the total interpretation functor
$\mathcal G_M:\mathcal B_T\to\mathbf{Set}$ preserves finite limits,
finite coproducts, and regular images.
\end{proposition}
\begin{proof}
It suffices to work along the equivalence $J_T$.
The terminal predicate $x=0$ is interpreted as a singleton.
The numerical pairing bijection identifies the interpretation of
the product predicate with $C(M)\times D(M)$. For functional graphs
$R,R':C\to D$, the equalizer predicate
\[
 C(x)\land\exists y\,
             \bigl(R(x,y)\land R'(x,y)\bigr)
\]
is interpreted as the equalizer of the two functions. Hence $\mathcal G_M$
preserves finite limits. The even and odd coding bijections identify
the interpreted coproduct predicate with the disjoint union;
the false predicate is interpreted as the empty set. Finally,
the regular image of $R:C\to D$ has predicate
$\exists x\,R(x,y)$. Its interpretation is the image
of the interpreted function, since the quantified variable ranges
over all of $|M|$.
\end{proof}

\subsection{Soundness on standard codes}

For soundness, take $T=\PA$ and interpret the syntax and derivations in
the standard model $\N$. Fix the arithmetic signature and the variable object
$V=(\omega,1_\omega)\in\mathcal B_{\PA}$, so that
$\mathcal G_{\N}V=\N$. Use the syntax of
Section~\ref{sec:st-parameterized-syntax} and the proof-tree
algebra of Lemma~\ref{lem:syntactic-derivation-initiality}. Write $j:S\hookrightarrow\Fm$ for the sentence inclusion. Let $\Gamma$ be
a computably enumerable set of arithmetic sentences. Choose a
$\Sigma_1$ formula $\operatorname{Ax}_\Gamma(z)$ whose solutions
in $\N$ are the codes of the sentences in $\Gamma$, and let $i_A:A=A_\Gamma\hookrightarrow S$
be the subobject with carrier predicate
$\operatorname{Sent}(z)\land\operatorname{Ax}_\Gamma(z)$. Write
\[
 c_A:D_A\longrightarrow\Fm,\qquad
 c_{A,S}:D_{A,S}\longrightarrow S
\]
for the conclusion morphism of Theorem~\ref{thm:syntactic-generated-theory}
and its pullback to sentences. The predicate $\mathrm{Prf}_{A,S}$ presents
$D_{A,S}$ in $\mathcal B_{\PA}$.
The standard interpretation of $i_A$ is the inclusion of the
codes of the sentences in $\Gamma$.

For $s\in \mathcal G_{\N}S$, let $\varphi_s$ be the sentence with formula code
$\mathcal G_{\N}(j)(s)$. Let $K\models\Gamma$ be a nonempty first-order
structure for the arithmetic signature, with equality interpreted
as identity. Define a subobject in $\mathbf{Set}$ by
\[
 \iota_K:\operatorname{Th}(K)\hookrightarrow \mathcal G_{\N}S,
 \qquad
 \operatorname{Th}(K)=\{s\in \mathcal G_{\N}S:K\models\varphi_s\}.
\]
Thus $\N$ supplies the sentence codes, and $K$ determines which of the
sentences they denote are true.

Let $i_{\Adm}:\Adm\hookrightarrow\Fm\times V\times\Tm$
be the admissibility inclusion in $\mathcal B_{\PA}$.
Composing $\mathcal G_{\N}(i_{\Adm})$ with the product
comparison gives an injection of sets
\[
 m_{\Adm}:\mathcal G_{\N}\Adm\hookrightarrow
             \mathcal G_{\N}\Fm\times\N\times \mathcal G_{\N}\Tm.
\]
Write $\ulcorner t\urcorner\in \mathcal G_{\N}\Tm$ and
$\ulcorner\varphi\urcorner\in \mathcal G_{\N}\Fm$ for the codes of a finite term
$t$ and formula $\varphi$, respectively.

\begin{lemma}[Semantic substitution]\label{lem:semantic-substitution}
Let $K$ be a nonempty structure for the arithmetic signature and
$\sigma:\N\to |K|$ an assignment of values to variables.
For $x\in\N$ and $a\in|K|$, write
$\sigma[x\mapsto a]:\N\to|K|$ for the assignment obtained
by changing the value of $x$ to $a$. Write $\llbracket r\rrbracket^K_\sigma$
for the value of the term $r$ in $K$ under $\sigma$. For finite terms $r,t$,
\[
 \llbracket r[x:=t]\rrbracket^K_\sigma
 =\llbracket r\rrbracket^K_{
          \sigma[x\mapsto\llbracket t\rrbracket^K_\sigma]}.
\]
For a finite formula $\varphi$, if
$(\ulcorner\varphi\urcorner,x,\ulcorner t\urcorner)$ lies in
the image of $m_{\Adm}$, then
\begin{equation}\label{eq:semantic-substitution}
 K,\sigma\models\varphi[x:=t]
 \quad\Longleftrightarrow\quad
 K,\sigma[x\mapsto\llbracket t\rrbracket^K_\sigma]
             \models\varphi.
\end{equation}
Let $v\in\mathcal G_{\N}(\Tm\times(V\times\Tm))$ correspond to
$(\ulcorner r\urcorner,(x,\ulcorner t\urcorner))$ under the product
comparison. For the term-substitution morphism $a_T$ of
Proposition~\ref{prop:st-substitution-realization},
$\mathcal G_{\N}(a_T)(v)=\ulcorner r[x:=t]\urcorner$.
For an admissible triple $(\ulcorner\varphi\urcorner,x,\ulcorner t\urcorner)$,
let $u$ be its unique preimage under $m_{\Adm}$. The admissible
formula-substitution morphism $a_F:\Adm\to\Fm$ satisfies
$\mathcal G_{\N}(a_F)(u)=\ulcorner\varphi[x:=t]\urcorner$.
\end{lemma}
\begin{proof}
First, term values and formula truth depend only on the values
assigned to their free variables. For a variable this is the
definition of its value. The induction steps for function and
relation symbols, equality, negation, and implication follow from
their semantic clauses. For $\forall y\,\psi$, assignments agreeing
on its free variables yield, after changing $y$ to the same
$b\in|K|$, assignments agreeing on the free variables of $\psi$.
The induction hypothesis for $\psi$ therefore proves the assertion
for the quantified formula. The free-variable lists computed in
Proposition~\ref{prop:st-substitution-realization} record the free occurrences
used in this induction.

Induction on $r$ proves the term identity. At a variable it is the
two-case definition of substitution. At a function application it
follows by applying the interpretation of the function symbol to
the induction hypotheses for its arguments. The atomic cases of
\eqref{eq:semantic-substitution} follow from this term identity.
Negation and implication follow from their truth clauses and the
induction hypotheses.

Consider $\varphi=\forall y\,\psi$ and put
$a=\llbracket t\rrbracket^K_\sigma$. If $y=x$, substitution leaves $\varphi$ unchanged. For every
$b\in|K|$, the assignments $\sigma[x\mapsto b]$ and
$\sigma[x\mapsto a][x\mapsto b]$ are equal, so the quantified formula
has the same truth value at $\sigma$ and $\sigma[x\mapsto a]$. Suppose $y\ne x$. If $x$ is not free
in $\psi$, substitution leaves $\psi$ unchanged, by
Proposition~\ref{prop:st-substitution-realization}. Changing $x$ then
preserves the truth of $\forall y\,\psi$. Otherwise admissibility
requires that $y$ is not free in $t$ and that substitution into
$\psi$ is admissible. For every $b\in|K|$, independence of the value of $t$ from $y$ gives
$\llbracket t\rrbracket^K_{\sigma[y\mapsto b]}=a$. Since $x\ne y$,
\[
 \sigma[y\mapsto b][x\mapsto a]
   =\sigma[x\mapsto a][y\mapsto b].
\]
Apply the induction hypothesis to $\psi$ at
$\sigma[y\mapsto b]$ and then quantify over $b$.

On the standard input $v$, the term algorithm of
Proposition~\ref{prop:st-substitution-realization} computes
$\ulcorner r[x:=t]\urcorner$ by its constructor equations.
On $m_{\Adm}(u)$ the formula algorithm returns the image of
$\ulcorner\varphi[x:=t]\urcorner$ under the second coproduct injection.
The pullback defining
$a_F$ along that injection therefore gives
$\mathcal G_{\N}(a_F)(u)=\ulcorner\varphi[x:=t]\urcorner$.
\end{proof}

\begin{proposition}[Soundness on standard codes]
\label{prop:standard-code-soundness}
Let $\Gamma$ be a computably enumerable set of arithmetic sentences,
with axiom subobject $i_A:A\hookrightarrow S$ in
$\mathcal B_{\PA}$, and let $K\models\Gamma$.
There is a unique function
\[
 e_K:\mathcal G_{\N}D_{A,S}\longrightarrow \operatorname{Th}(K)
 \quad\text{such that}\quad
 \iota_K e_K=\mathcal G_{\N}c_{A,S}.
\]
If $\nu:S\to S$ is sentence negation, then the subobjects
$\iota_K$ and $(\mathcal G_{\N}\nu)^*\iota_K$ of $\mathcal G_{\N}S$ have empty
intersection.
\end{proposition}
\begin{proof}
Call a finite formula valid in $K$ if it holds under every
assignment $\N\to|K|$. We check validity for the seven logical
axiom schemes of Appendix~\ref{app:first-order-derivations}.
The truth tables for negation and implication give validity of
\eqref{eq:hilbert-one}--\eqref{eq:hilbert-three}.

For universal instantiation, if $\forall x\,\varphi$ holds at
$\sigma$, then $\varphi$ holds at
$\sigma[x\mapsto\llbracket t\rrbracket^K_\sigma]$.
Lemma~\ref{lem:semantic-substitution} gives
$\varphi[x:=t]$ at $\sigma$, since the parameters of universal
instantiation are restricted to admissible substitutions.
For universal distribution, suppose
$\forall x(\varphi\Rightarrow\psi)$ and $\varphi$ hold at
$\sigma$. The side condition says that $x$ is not free in
$\varphi$. Thus $\varphi$ holds at $\sigma[x\mapsto b]$ for
every $b\in|K|$, and the universally quantified implication gives
$\psi$ there. This proves $\forall x\,\psi$ at $\sigma$.
Reflexivity holds because the two occurrences of a term have the
same value. Finally, if $u=t$ holds at $\sigma$, the assignments
obtained by assigning $x$ the values of $u$ and $t$ are equal.
Applying Lemma~\ref{lem:semantic-substitution} to both admissible
substitutions proves the equality-substitution axiom.

Every nonlogical axiom is a sentence satisfied by $K$ and hence is valid in $K$. Modus ponens preserves validity
by the truth clause for implication. Generalization preserves
validity because validity of $\varphi$ includes its truth at
$\sigma[x\mapsto b]$ for every assignment $\sigma$ and every
$b\in|K|$.

The predicate $\mathrm{Prf}_A$ of Theorem~\ref{thm:syntactic-generated-theory}
is the tree predicate of Lemma~\ref{lem:syntactic-derivation-initiality}
for these rules. In $\N$ it represents finite derivation trees.
At each node the assigned conclusion is the conclusion of the rule
instance, and the conclusions assigned to its children are the premises
in order.
Induction on the tree, using validity of the axioms at the leaves
and preservation of validity by the two inference rules, proves
that the root formula is valid in $K$.
For $p\in\mathcal G_{\N}D_{A,S}$, put $s=\mathcal G_{\N}(c_{A,S})(p)$.
The root formula of the derivation coded by $p$ is the sentence
$\varphi_s$, so $K\models\varphi_s$. Thus $\mathcal G_{\N}c_{A,S}$
takes values in $\operatorname{Th}(K)$, and its corestriction is $e_K$. The inclusion $\iota_K$ is monic, proving
uniqueness.

The interpreted negation constructor $\mathcal G_{\N}\nu$ sends each
sentence code to the code of its negation. A sentence and its negation cannot
both hold in $K$. This proves the empty-intersection assertion.
\end{proof}

\subsection{Ultrapowers of the interpretation functor}

Work in the set-theoretic metatheory with choice. Fix a
nonempty set $I$ and a proper ultrafilter $\mathcal U$ on $I$.
For a set $X$, let
\[
 \operatorname{Ult}_{\mathcal U}(X)=X^I/{\sim_{\mathcal U}},
 \qquad
 (x_i)\sim_{\mathcal U}(y_i)
 \Longleftrightarrow\{i:x_i=y_i\}\in\mathcal U.
\]
For a
function $f:X\to Y$, put
$\operatorname{Ult}_{\mathcal U}(f)[x_i]=[f(x_i)]$.

For $A\subseteq X$, a class $[x_i]$ has a representative in $A^I$
precisely when $I_A=\{i\in I:x_i\in A\}$ belongs to $\mathcal U$.
Such a representative agrees with $(x_i)$ on a member of $\mathcal U$
contained in $I_A$, so $I_A\in\mathcal U$ by upward closure.
Conversely, if $I_A\in\mathcal U$, take
$j\in I_A$ and replace each entry outside $I_A$ by $x_j$.

\begin{lemma}\label{lem:ultrapower-regular}
For a proper ultrafilter $\mathcal U$ on a nonempty set $I$, the
ultrapower functor $\operatorname{Ult}_{\mathcal U}:\mathbf{Set}\to\mathbf{Set}$ preserves
finite limits, finite coproducts, and regular images.
\end{lemma}
\begin{proof}
Since $I$ is nonempty, $\varnothing^I=\varnothing$, and the ultrapower
of a singleton is a singleton. Coordinatewise pairing
gives a bijection
$\operatorname{Ult}_{\mathcal U}(X\times Y)\cong\operatorname{Ult}_{\mathcal U}(X)\times\operatorname{Ult}_{\mathcal U}(Y)$.
Let $E\hookrightarrow X$ be the equalizer of $f,g:X\to Y$.
An element $[x_i]\in\operatorname{Ult}_{\mathcal U}(X)$ equalizes
$\operatorname{Ult}_{\mathcal U}(f)$ and $\operatorname{Ult}_{\mathcal U}(g)$ precisely when
$\{i:f(x_i)=g(x_i)\}$ belongs to $\mathcal U$. This set is $I_E$,
so the condition is equivalent to $[x_i]$ having a representative in $E^I$.
The induced map from $\operatorname{Ult}_{\mathcal U}(E)$ is injective by the
definition of $\sim_{\mathcal U}$. Hence equalizers, and
therefore finite limits, are preserved.

For $(z_i)\in(X\amalg Y)^I$, the sets of indices with $z_i$ in the
first and second summands are complementary. Exactly one belongs to
$\mathcal U$, so $[z_i]$ has a representative with all entries in that
summand. This proves surjectivity of
\[
 \operatorname{Ult}_{\mathcal U}(X)\amalg\operatorname{Ult}_{\mathcal U}(Y)
       \longrightarrow\operatorname{Ult}_{\mathcal U}(X\amalg Y).
\]
Representatives in opposite summands agree at no index. Within either
summand equality is given by $\sim_{\mathcal U}$, so this map is injective.
By choice, every surjection of sets has a right inverse.
Applying $\operatorname{Ult}_{\mathcal U}$ preserves that inverse equation,
so it preserves surjections. Since $\operatorname{Ult}_{\mathcal U}$ preserves finite limits, it also preserves
monomorphisms. It therefore takes the image factorization of a function
to the image factorization of its ultrapower.
\end{proof}

Let $M=\N^I/\mathcal U$ be the arithmetic ultrapower.
By \L o\'s's theorem~\cite[Theorem~3.1]{Keisler}, $M\models\PA$.

\begin{lemma}[Comparison with the arithmetic ultrapower]
\label{lem:ultrapower-comparison}
Let $M=\N^I/\mathcal U$ for a proper ultrafilter $\mathcal U$ on
a nonempty set $I$. There is a natural isomorphism of functors
\[
 \eta:\operatorname{Ult}_{\mathcal U} \mathcal G_{\N}\xRightarrow{\ \cong\ }\mathcal G_M:
             \mathcal B_{\PA}\longrightarrow\mathbf{Set}.
\]
On a predicate object $J_{\PA}(C)$ the inclusion $C(\N)\subseteq\N$
induces the component
\begin{equation}\label{eq:ultrapower-predicate-comparison}
 \eta_{J_{\PA}(C)}:
 \operatorname{Ult}_{\mathcal U}(C(\N))\longrightarrow C(M),
 \qquad [c_i]\longmapsto[c_i].
\end{equation}
\end{lemma}
\begin{proof}
By \L o\'s's theorem, $[a_i]\in C(M)$ exactly when
$\{i:a_i\in C(\N)\}\in\mathcal U$. By the criterion for subsets,
this is equivalent to having a representative in $C(\N)^I$.
Thus $\eta_{J_{\PA}(C)}$ is well defined and surjective.
The definition of $\sim_{\mathcal U}$ gives injectivity.

Let $f:C\to D$ in $\mathcal P_{\PA}$ have graph $R(x,y)$. Write
$f_{\N}:C(\N)\to D(\N)$ and $f_M:C(M)\to D(M)$ for the functions
it defines. For $c_i\in C(\N)$ put $d_i=f_{\N}(c_i)$. Since
$\N\models R(c_i,d_i)$ for every $i$, \L o\'s's theorem gives
$M\models R([c_i],[d_i])$. Functionality in $M$ yields
\[
 f_M([c_i])=[f_{\N}(c_i)]\quad\text{in }D(M).
\]

To define the comparison on $\mathcal B_{\PA}$, for each
object $B$ choose an isomorphism
$u_B:J_{\PA}(C_B)\xrightarrow{\cong}B$, as supplied by
Lemma~\ref{lem:syntactic-total-category}, and set
\[
 \eta_B=\mathcal G_M(u_B)\,
       \eta_{J_{\PA}(C_B)}\,
       \operatorname{Ult}_{\mathcal U}(\mathcal G_{\N}(u_B^{-1})):
       \operatorname{Ult}_{\mathcal U}(\mathcal G_{\N}B)\longrightarrow \mathcal G_MB.
\]
For $f:B\to B'$, full faithfulness gives a unique
$g:C_B\to C_{B'}$ with $J_{\PA}(g)=u_{B'}^{-1}fu_B$.
Apply naturality on predicates to $g$, compose on the left with
$\mathcal G_M(u_{B'})$ and on the right with $\operatorname{Ult}_{\mathcal U}(\mathcal G_{\N}(u_B^{-1}))$.
This gives
\[
 \mathcal G_M(f)\eta_B=\eta_{B'}\operatorname{Ult}_{\mathcal U}(\mathcal G_{\N}(f)):
       \operatorname{Ult}_{\mathcal U}(\mathcal G_{\N}B)\longrightarrow \mathcal G_MB'.
\]
For two presentations $u:J_{\PA}(C)\xrightarrow{\cong}B$ and
$v:J_{\PA}(D)\xrightarrow{\cong}B$, take $f=1_B$ and the morphism
$g:C\to D$ with $J_{\PA}(g)=v^{-1}u$. The naturality equation
identifies the component computed using $u$ with the one computed
using $v$.
\end{proof}

\begin{theorem}[Ultrapower of the soundness factorization]
\label{thm:ultrapower-soundness}
Let $\Gamma$ be a computably enumerable set of arithmetic sentences.
Choose an axiom subobject $i_A:A\hookrightarrow S$ in $\mathcal B_{\PA}$
presented by $\operatorname{Sent}(z)\land\operatorname{Ax}_\Gamma(z)$
as in Proposition~\ref{prop:standard-code-soundness}, and let
$K\models\Gamma$. Let
$\nu:S\to S$ be syntactic negation in $\mathcal B_{\PA}$.
Let $\mathcal U$ be a proper ultrafilter on a nonempty set $I$ and put
$M=\N^I/\mathcal U$. Define
\[
 \begin{aligned}
 \iota_{K,\mathcal U}
   &=\eta_S\operatorname{Ult}_{\mathcal U}(\iota_K):\operatorname{Ult}_{\mathcal U}(\operatorname{Th}(K))\hookrightarrow \mathcal G_MS,\\
 e_{K,\mathcal U}
   &=\operatorname{Ult}_{\mathcal U}(e_K)\eta_{D_{A,S}}^{-1}:
       \mathcal G_MD_{A,S}\longrightarrow \operatorname{Ult}_{\mathcal U}(\operatorname{Th}(K)).
 \end{aligned}
\]
Then
\begin{equation}\label{eq:ultrapower-soundness-factorization}
 \iota_{K,\mathcal U}e_{K,\mathcal U}=\mathcal G_Mc_{A,S},
\end{equation}
and $\iota_{K,\mathcal U}$ has empty intersection with its inverse
image along $\mathcal G_M\nu$. Consequently the regular image of $\mathcal G_Mc_{A,S}$ and its
inverse image along $\mathcal G_M\nu$ have empty intersection.
For the restriction idempotent $t_A=\ran(c_{A,S})$ in
$\Split(S_{\PA})$, this disjointness of the theorem image and its
negation inverse image is the equation
\[
 \widehat F_M(t_A)\,
       (\widehat F_M\nu)^*\widehat F_M(t_A)=0.
\]
\end{theorem}
\begin{proof}
Lemma~\ref{lem:ultrapower-regular} shows that
$\operatorname{Ult}_{\mathcal U}(\iota_K)$ is monic, so $\iota_{K,\mathcal U}$ is monic.
Apply $\operatorname{Ult}_{\mathcal U}$ to the factorization in
Proposition~\ref{prop:standard-code-soundness}. Naturality of
$\eta$ for $c_{A,S}$ gives
\[
 \begin{aligned}
 \iota_{K,\mathcal U}e_{K,\mathcal U}
 &=\eta_S\operatorname{Ult}_{\mathcal U}(\iota_K e_K)\eta_{D_{A,S}}^{-1}\\
 &=\eta_S\operatorname{Ult}_{\mathcal U}(\mathcal G_{\N}c_{A,S})
                          \eta_{D_{A,S}}^{-1}
   =\mathcal G_Mc_{A,S}.
 \end{aligned}
\]
By Lemma~\ref{lem:ultrapower-regular}, $\operatorname{Ult}_{\mathcal U}$
preserves the pullbacks defining the intersection of $\iota_K$ and
$(\mathcal G_{\N}\nu)^*\iota_K$, and preserves the empty set.
The naturality equation
$(\mathcal G_M\nu)\eta_S=
\eta_S\operatorname{Ult}_{\mathcal U}(\mathcal G_{\N}\nu)$
identifies the transported inverse image with
$(\mathcal G_M\nu)^*\iota_{K,\mathcal U}$.
Its intersection with $\iota_{K,\mathcal U}$ is therefore empty.

Put $H=\im(\mathcal G_Mc_{A,S})$ and $B=\im(\iota_{K,\mathcal U})$.
The factorization gives $H\subseteq B$, whence
\[
 H\cap(\mathcal G_M\nu)^{-1}(H)
 \;\subseteq\;B\cap(\mathcal G_M\nu)^{-1}(B)=\varnothing.
\]
By Proposition~\ref{prop:model-total-regular}, $H$ is the
interpreted theorem subobject. Its partial identity is $\widehat F_M(t_A)$
by Proposition~\ref{prop:interpreted-theory}, so the partial identity
on the intersection on the left is the asserted zero product.
\end{proof}

For $s\in \mathcal G_MS$, choose a family $(s_i)_{i\in I}$ in
$\mathcal G_{\N}S$ such that $s=\eta_S([s_i])$. By naturality of $\eta$ for $c_{A,S}$ and preservation
of regular images by $\operatorname{Ult}_{\mathcal U}$, the subset criterion gives
\[
 s\in\im(\mathcal G_Mc_{A,S})
 \quad\Longleftrightarrow\quad
 \{i:s_i\in\im(\mathcal G_{\N}c_{A,S})\}\in\mathcal U.
\]
Applying the same subset criterion to
$\operatorname{Th}(K)\subseteq\mathcal G_{\N}S$ gives
\[
 s\in\im(\iota_{K,\mathcal U})
 \quad\Longleftrightarrow\quad
 \{i:K\models\varphi_{s_i}\}\in\mathcal U.
\]
Two families representing $s$ agree on a member of $\mathcal U$, so
both criteria are independent of the chosen family. In particular, the
map $\delta_S:\mathcal G_{\N}S\to \mathcal G_MS$, $t\mapsto\eta_S([(t)_{i\in I}])$,
satisfies
\[
  \delta_S(t)\in\im(\iota_{K,\mathcal U})
    \quad\Longleftrightarrow\quad K\models\varphi_t .
\]

Likewise, for $p\in \mathcal G_MD_{A,S}$, choose a family $(p_i)_{i\in I}$
in $\mathcal G_{\N}D_{A,S}$ such that $p=\eta_{D_{A,S}}([p_i])$.
Each $p_i$ codes a finite derivation with sentence conclusion,
and the definition of the factorization gives
$e_{K,\mathcal U}(p)=[e_K(p_i)]$.

\section{Essential incompleteness of arithmetic}\label{sec:arithmetic}

\subsection{Comparison in the fixed syntactic category}
\label{subsec:arithmetic-internal-comparison}

Fix the arithmetic signature and its realization in
$\mathcal B_{\PA}=\Tot(\Split(S_{\PA}))$ from
Theorem~\ref{thm:syntactic-generated-theory}.
Let $S=J_{\PA}(\operatorname{Sent})\in\mathcal B_{\PA}$ be
the sentence object, and let
$\nu:S\to S$ be syntactic negation.
We regard an object $X$ of $S_{\PA}$ as its identity splitting
$(X,1_X)$ when it occurs in $\mathcal B_{\PA}$.

Let $\Gamma$ be a computably enumerable set of arithmetic
sentences. Choose a $\Sigma_1$ formula
$\operatorname{Ax}_\Gamma(z)$ whose solutions in $\N$ are the codes of sentences in $\Gamma$.
The predicate
$\operatorname{Sent}(z)\land\operatorname{Ax}_\Gamma(z)$
defines an axiom subobject $A_\Gamma\hookrightarrow S$ in
$\mathcal B_{\PA}$. Write
\[
 D_{\Gamma,S}=D_{A_\Gamma,S},\qquad
 c_\Gamma=c_{A_\Gamma,S}:D_{\Gamma,S}\to S,\qquad
 t_\Gamma=\ran(c_\Gamma):S\rightharpoonup S.
\]
Here $c_\Gamma$ is the pullback of the conclusion morphism for all
formulas along $S\hookrightarrow\Fm$, and $t_\Gamma$ is its range in
$\Split(S_{\PA})$.
Choose an index $e_{\Gamma,S}$ representing $c_\Gamma$
as in Theorem~\ref{thm:syntactic-generated-theory}, and put
$\operatorname{Prov}_\Gamma(z)\equiv\exists p\,G_{e_{\Gamma,S}}(p,z)$.
This predicate is $\Sigma_1$ and implies
$\operatorname{Sent}(z)$ in PA. The morphism on $\omega$
representing $t_\Gamma$ is $[\operatorname{Prov}_\Gamma]_{\PA}$.
The identity of $S$ is $[\operatorname{Sent}]_{\PA}$.

Under the standard interpretation, the set
$\mathcal G_{\N}D_{\Gamma,S}$ consists of the codes of finite derivations from $\Gamma$
whose conclusions are sentences. Consequently
\[
 \mathrm{Thm}_\Gamma
   =\{s\in \mathcal G_{\N}S:\N\models\operatorname{Prov}_\Gamma(s)\}
\]
is the set of codes of sentences derivable from $\Gamma$.
The codes of sentences refutable from $\Gamma$ form the set
$\mathrm{Ref}_\Gamma=(\mathcal G_{\N}\nu)^{-1}(\mathrm{Thm}_\Gamma)$.
The partial identities on these sets are
$\widehat F_{\N}(t_\Gamma)$ and
$(\widehat F_{\N}\nu)^*\widehat F_{\N}(t_\Gamma)$,
respectively.

Use the Turing morphism
$\tau_{\PA}=[u]_{\PA}:\omega\times\omega\rightharpoonup\omega$
and the coproduct isomorphism
$\zeta:\omega\to\omega+\omega$ given by the even and odd codings.
In numerical coordinates the graph of $\zeta$ is $y=x$; its standard
interpretation sends $2m$ to the first copy of $m$ and $2m+1$
to the second. Put
\[
 h=\zeta\tau_{\PA}\Delta_\omega:\omega\rightharpoonup\omega+\omega,
 \qquad
 a_0=h^*(1_\omega+0_\omega),\qquad
 a_1=h^*(0_\omega+1_\omega).
\]
Thus $a_0,a_1:\omega\rightharpoonup\omega$ are restriction
idempotents in $S_{\PA}$.
Choose an index $e_d$ representing
$\tau_{\PA}\Delta_\omega$ and define
\[
 \alpha(x)\equiv\exists m\,G_{e_d}(x,2m),\qquad
 \beta(x)\equiv\exists m\,G_{e_d}(x,2m+1).
\]
By the PA-provable coproduct coding equations, the inverse images
of the two summands under $h$ have predicates $\alpha$ and $\beta$.
Thus $a_0=[\alpha]_{\PA}$ and $a_1=[\beta]_{\PA}$ in $S_{\PA}$.
In $\Pfn$, $F_{\N}(a_0)$ and $F_{\N}(a_1)$ are the partial
identities on $D_0=\{n\in\N:\N\models\alpha(n)\}$ and
$D_1=\{n\in\N:\N\models\beta(n)\}$, respectively.
Let $\Theta:\N\to\N$ be the primitive-recursive function
$\Theta(n)=\ulcorner\alpha(\underline n)\urcorner$, and choose a
primitive-recursive extension $\operatorname{Neg}:\N\to\N$
of negation on formula codes. On a formula code $s$,
$\operatorname{Neg}(s)$ adjoins the negation constructor
at the root. The values of $\Theta$ belong to the sentence-code
subset $\mathcal G_{\N}S$.
In arithmetic formulas,
these functions abbreviate their PA-provably total graph definitions.

\Needspace{11\baselineskip}
\begin{lemma}[Representation of the diagonal restriction idempotents]
\label{lem:arithmetic-diagonal-representation}
There is a total morphism
$\theta:\omega\to S$ in $\mathcal B_{\PA}$ such that
$(\mathcal G_{\N}\theta)(n)=\ulcorner\alpha(\underline n)\urcorner$.
Suppose that every axiom of PA is derivable from the c.e.\
sentence set $\Gamma$. For every $M\equiv\N$, the following
inequalities hold in $\Pfn$:
\begin{align*}
 F_M(a_0)&\le
   (\widehat F_M\theta)^*\widehat F_M(t_\Gamma),\\
 F_M(a_1)&\le
   (\widehat F_M\theta)^*(\widehat F_M\nu)^*
                   \widehat F_M(t_\Gamma).
\end{align*}
\end{lemma}
\begin{proof}
Numeral construction and substitution in the fixed formula
$\alpha(x)$ compute $\Theta$ primitive-recursively.
PA proves that the numeral is a closed term, so it is admissible
for substitution, and that the resulting formula is a sentence.
The substitution realization of
Proposition~\ref{prop:st-substitution-realization} therefore gives
the stated total morphism $\theta$.

PA-provable functionality of $G$ and disjointness of even and odd
numbers give $\PA\vdash\forall x\,\neg(\alpha(x)\land\beta(x))$.
If $n\in D_0$, a finite computation trace ending in an even
output can be verified by a finite PA-proof. The trace and half its even output witness the existential quantifiers in $\alpha(\underline n)$, giving $\PA\vdash\alpha(\underline n)$.
If $n\in D_1$, the same argument gives a PA-proof of
$\beta(\underline n)$; the disjointness theorem then gives
a PA-proof of $\neg\alpha(\underline n)$.
Replacing each PA-axiom in either proof by its derivation from
$\Gamma$ gives a proof from $\Gamma$.
By the description of $\operatorname{Prov}_\Gamma$, the
universal closures of
\[
 \alpha(x)\longrightarrow\operatorname{Prov}_\Gamma(\Theta(x)),
 \qquad
 \beta(x)\longrightarrow
       \operatorname{Prov}_\Gamma(\operatorname{Neg}(\Theta(x)))
\]
are true in $\N$.
These two sentences hold in every $M\equiv\N$.
Interpreting their predicates gives the two inequalities, because $\widehat F_M$ preserves the range of
$c_\Gamma$ and inverse images.
\end{proof}

\begin{lemma}[A lift constructed by proof search]
\label{lem:arithmetic-proof-search}
For every c.e.\ sentence set $\Gamma$, there is a morphism
$\ell_\Gamma:\omega\rightharpoonup\omega+\omega$ in
$S_{\PA}$ with the following property. In any $M\models\PA$
for which
\[
 C(x)\equiv\operatorname{Prov}_\Gamma(\Theta(x)),\qquad
 C'(x)\equiv\operatorname{Prov}_\Gamma(\operatorname{Neg}(\Theta(x)))
\]
have disjoint truth sets, the partial function
\[
 s_\Gamma=\chi_{\omega,\omega}^{-1}F_M(\ell_\Gamma):
       F_M\omega\rightharpoonup F_M\omega+F_M\omega
\]
in $\Pfn$ satisfies
\[
 s_\Gamma^*(1_{F_M\omega}+0_{F_M\omega})=[C'(M)],\qquad
 s_\Gamma^*(0_{F_M\omega}+1_{F_M\omega})=[C(M)].
\]
Here $[C(M)]$ denotes the partial identity on
$C(M)=\{x\in|M|:M\models C(x)\}$, and $[C'(M)]$ is defined in the
same way.
\end{lemma}
\begin{proof}
The formula
\[
 R(x,z)\equiv
   (C(x)\land z=2x+1)\lor(C'(x)\land z=2x)
\]
is $\Sigma_1$. Lemma~\ref{lem:syntactic-functional-search}
gives an index $a_R$ for which PA proves
\[
 G_{a_R}(x,z)\longrightarrow R(x,z),\qquad
 \exists z\,G_{a_R}(x,z)\longleftrightarrow C(x)\lor C'(x).
\]
Set $\ell_\Gamma=[a_R]_{\PA}:\omega\rightharpoonup\omega+\omega$.

In a model where $C,C'$ are disjoint, $R$ is functional. If
$M\models R(x,z)$, then $M\models C(x)\lor C'(x)$.
Choose $z'$ with $M\models G_{a_R}(x,z')$. Then $M\models R(x,z')$,
so functionality of $R$ gives $z'=z$. Thus the interpreted graph is $R$. Decoding the even and odd outputs gives the
two inverse-image equations.
\end{proof}

\begin{theorem}[Incompleteness of an internal arithmetic theory]
\label{thm:arithmetic-internal-comparison}
Let $\Gamma$ be a consistent c.e.\ set of arithmetic sentences
from which every PA-axiom is derivable. For the chosen presentation
of $\Gamma$, the sentence theory $t_\Gamma$ in $\Split(S_{\PA})$
is incomplete, that is, $t_\Gamma\vee\nu^*t_\Gamma\ne1_S$.
Let $M=\N$ or $M=\N^I/\mathcal U$ for a proper ultrafilter
$\mathcal U$ on a nonempty set $I$. Put
$H_M=\{s\in\mathcal G_M S:M\models\operatorname{Prov}_\Gamma(s)\}$
and $R_M=(\mathcal G_M\nu)^{-1}(H_M)$. Then
$H_M\cap R_M=\varnothing$ and $H_M\cup R_M\subsetneq\mathcal G_M S$.
For the standard interpretation, there is a total morphism
$g:\omega\to\omega$ in $S_{\PA}$ such that, writing
$k=F_{\N}(g):\N\to\N$, the sentence $\alpha(\underline{k(n)})$ is undecidable from $\Gamma$ for every $n\in\N$.
\end{theorem}
\begin{proof}
By first-order completeness, choose $K\models\Gamma$. Let
$\iota_K:\operatorname{Th}(K)\hookrightarrow\mathcal G_{\N}S$
include the codes of the arithmetic sentences true in $K$.
By Proposition~\ref{prop:standard-code-soundness}, the conclusion
function $\mathcal G_{\N}c_\Gamma$ on standard derivation codes
factors through $\iota_K$. No sentence and its negation are both
true in $K$, so $\iota_K$ and $(\mathcal G_{\N}\nu)^*\iota_K$ are
disjoint. Proposition~\ref{prop:interpreted-theory} gives
\[
 \widehat F_{\N}(t_\Gamma)
    (\widehat F_{\N}\nu)^*\widehat F_{\N}(t_\Gamma)=0.
\]
For $M=\N^I/\mathcal U$, Theorem~\ref{thm:ultrapower-soundness}
transports the factorization and disjointness to the ultrapower.

Take $M=\N$ or one of these ultrapowers. In either case $M\equiv\N$,
so Lemma~\ref{lem:arithmetic-diagonal-representation} gives the two
inequalities for $t_M=\widehat F_M(t_\Gamma)$. Since the partial identities
$t_M$ and $(\widehat F_M\nu)^*t_M$ on $H_M$ and $R_M$ are disjoint,
so are their inverse images $P=(\widehat F_M\theta)^*t_M$ and
$N=(\widehat F_M\theta)^*(\widehat F_M\nu)^*t_M$.
In the notation of Lemma~\ref{lem:arithmetic-proof-search},
$P=[C(M)]$ and $N=[C'(M)]$. The lemma therefore gives a conditional
$s_\Gamma$ for $N,P$ with $F_M(\ell_\Gamma)=\chi_{\omega,\omega}s_\Gamma$.
By Proposition~\ref{prop:model}, $F_M$ preserves restrictions, ranges,
zeros, restriction products, coproducts and finite joins of restriction
idempotents. Since $\Pfn$ is split and $F_M(1_\omega)=1_{|M|}\ne0$,
Theorem~\ref{thm:logical-comparison} applied to $F_M:S_{\PA}\to\Pfn$ gives
\[
 t_M\vee(\widehat F_M\nu)^*t_M\ne1_{\widehat F_M S},
 \qquad t_\Gamma\vee\nu^*t_\Gamma\ne1_S.
\]
For $M=\N$, the same theorem supplies a total morphism $g:\omega\to\omega$
in $S_{\PA}$. With $k=F_{\N}(g)$, the two inverse-image
equalities in that theorem become
\[
 \bigl((\mathcal G_{\N}\theta)k\bigr)^{-1}(\mathrm{Thm}_\Gamma)
 =\varnothing,
 \qquad
 \bigl((\mathcal G_{\N}\theta)k\bigr)^{-1}(\mathrm{Ref}_\Gamma)
 =\varnothing.
\]
Thus neither $\alpha(\underline{k(n)})$ nor its negation
is derivable from $\Gamma$, for any $n\in\N$.
\end{proof}

Di Paola and Heller record the following implication for a consistent
arithmetical theory $H$ \cite[p.~595, (3)]{DPH}. Suppose that for
each recursive set $B\subseteq\N$ there is a formula $\psi_B(x)$
such that $H\vdash\psi_B(\underline n)$ whenever $n\in B$ and
$H\vdash\neg\psi_B(\underline n)$ whenever $n\notin B$.
Then the sets of codes of the provable and the refutable sentences
of $H$ are recursively inseparable
\cite[Chapter~III, \S16, Theorem~22, p.~59]{Smullyan}.
Under this definability hypothesis,
every consistent computably enumerable extension of $H$ in the same language
is incomplete
\cite[Chapter~III, \S15, corollary to Theorem~21, p.~58]{Smullyan}.

Smullyan also proves that if a consistent system strongly separates a
recursively inseparable pair, then its sets of theorem and refutation
codes are recursively inseparable
\cite[Chapter~III, \S17, Theorem~23(b), pp.~59--60]{Smullyan}.
In each consistent c.e.\ extension of PA, $\alpha(x)$ strongly separates
$D_0$ from $D_1$ because the sentence with code $\Theta(n)$ is provable
for $n\in D_0$ and refutable for $n\in D_1$
(Lemma~\ref{lem:arithmetic-diagonal-representation}).

\begin{corollary}[Essential incompleteness of arithmetic]
\label{cor:arithmetic}
\label{thm:arithmetic-comparison-inseparability}
Let $T$ be a consistent c.e.\ extension of PA in the arithmetic
language. The sets of codes of
sentences provable in $T$ and of sentences refutable in $T$ are
recursively inseparable. Consequently every consistent c.e.\ extension
of $T$ in that language is incomplete.
\end{corollary}
\begin{proof}
Choose a c.e.\ sentence presentation $\Gamma$ of $T$.
Suppose a recursive set $R\subseteq\N$ contains
$\mathrm{Thm}_\Gamma$ and is disjoint from
$\mathrm{Ref}_\Gamma$. The recursive set
$C=\{n\in\N:\Theta(n)\in R\}$
contains $D_0$ and is disjoint from $D_1$, by
Lemma~\ref{lem:arithmetic-diagonal-representation}.
Let $P$ and $N$ be the partial identities on $C$ and its complement in $\N$, respectively. The total recursive function that sends
$n\in C$ to the second copy of $n$ and $n\notin C$ to the
first is a conditional for $N,P$ in $\Pfn$.
Using the fixed numerical coproduct coding, choose an index $e$ for this
function. Then $\ell=[e]_{\PA}:\omega\rightharpoonup\omega+\omega$ is
a morphism of $S_{\PA}$ whose standard interpretation is this conditional.
Corollary~\ref{cor:separator}, applied to $F_{\N}$ with the
partial lift $\ell$, gives a contradiction.

Let $\Gamma'$ be a c.e.\ axiom set for a consistent extension of $T$.
Then $\mathrm{Thm}_\Gamma\subseteq\mathrm{Thm}_{\Gamma'}$ and
$\mathrm{Ref}_\Gamma\subseteq\mathrm{Ref}_{\Gamma'}$. If this extension
were complete, the disjoint c.e.\ sets $\mathrm{Thm}_{\Gamma'}$ and $\mathrm{Ref}_{\Gamma'}$ would cover the recursive set of
sentence codes. Parallel enumeration would decide which set contains
each sentence code. Assigning false to nonsentence codes would make
$\mathrm{Thm}_{\Gamma'}$ a recursive separator of
$\mathrm{Thm}_\Gamma$ and $\mathrm{Ref}_\Gamma$, contradicting
the first assertion.
\end{proof}

\subsection{An indexed family of arithmetic theories}
\label{subsec:indexed-arithmetic-theories}

We construct one derivation object for all computably enumerable
axiom sets containing the chosen sentence axioms of PA. Put
$\mathcal B=\Tot(\Split(S_{\PA}))$, and let
$\iota_{\PA}:S_{\PA}\to\Split(S_{\PA})$ be the inclusion
$\iota_{\PA}(X)=(X,1_X)$ on objects and $\iota_{\PA}(f)=f$ for
$f:X\rightharpoonup Y$ in $S_{\PA}$.
Use the syntax realized in $\mathcal B$ by
Theorem~\ref{thm:syntactic-generated-theory}. In particular,
$S,\Fm\in\mathcal B$, and $j:S\hookrightarrow\Fm$ is the
sentence inclusion. We take products, coproducts and pullbacks in
$\mathcal B$.
The parameter object is $E=\iota_{\PA}(\omega)=(\omega,1_\omega)$.
The interpretation $\mathcal G_{\N}:\mathcal B\to\mathbf{Set}$ of
Section~\ref{sec:models} satisfies $\mathcal G_{\N}E=\N$.

Choose a $\Sigma_1$ formula $\operatorname{Ax}_{\PA}(z)$
for the codes of the chosen sentence axioms of PA. Define
\[
 W(e,z)\equiv\exists y\,G(e,z,y),\qquad
 \operatorname{Ax}(e,z)\equiv
 \operatorname{Sent}(z)\land
       \bigl(\operatorname{Ax}_{\PA}(z)\lor W(e,z)\bigr).
\]
As $e$ varies over $\N$, the sets
$\{z\in\N:\N\models W(e,z)\}$ are precisely the c.e.\ subsets of
$\N$. Let $\Gamma_e$ be the set of sentences whose codes
satisfy $\operatorname{Ax}(e,z)$ in $\N$.
For each $e\in\N$, let $A_e\hookrightarrow S$ be the axiom subobject
presented by $\operatorname{Ax}(\underline e,z)$, where $\underline e$ is the numeral
for $e$. Write $D_{A_e,S}$ for its object of derivations with sentence conclusions,
$c_e:D_{A_e,S}\to S$ for their conclusion morphism, and $\operatorname{Prov}_e$
for the provability predicate of this presentation. Different indices can
give the same axiom set in $\N$ without PA proving their axiom predicates
equivalent.

Let $J=J_{\PA}:\mathcal P_{\PA}\to\mathcal B$ be the
equivalence of Lemma~\ref{lem:syntactic-total-category}.
Put $\operatorname{Top}(x)\equiv(x=x)$, so that
$J(\operatorname{Top})=E$, and use the object
$S=J(\operatorname{Sent})$.
Let $\pi_0^{\mathrm{num}},\pi_1^{\mathrm{num}}:\N\to\N$
be the projections of the numerical pairing, and put
\[
 D(w)\equiv\operatorname{Sent}(\pi_1^{\mathrm{num}}w),\qquad
 \widetilde{\operatorname{Ax}}(w)\equiv\operatorname{Ax}
            (\pi_0^{\mathrm{num}}w,\pi_1^{\mathrm{num}}w).
\]
Let $r_0:D\to\operatorname{Top}$ and
$r_1:D\to\operatorname{Sent}$ in $\mathcal P_{\PA}$ be
represented, respectively, by
$D(w)\land e=\pi_0^{\mathrm{num}}w$ and
$D(w)\land z=\pi_1^{\mathrm{num}}w$.
The pairing identities give the product isomorphism
$v=\langle J(r_0),J(r_1)\rangle:J(D)\xrightarrow{\cong}E\times S$.
The predicate inclusion $a:\widetilde{\operatorname{Ax}}\hookrightarrow D$ in
$\mathcal P_{\PA}$ has graph $\widetilde{\operatorname{Ax}}(w)\land w'=w$.
Define the axiom subobject for the family in $\mathcal B$ by
$A=J(\widetilde{\operatorname{Ax}})$ and $i=vJ(a):A\hookrightarrow E\times S$.

Let $L,R_1,R_2\in\mathcal B$ and
\[
 \lambda:L\to\Fm,\qquad
 p_n:R_n\to\Fm^n,\qquad q_n:R_n\to\Fm\quad(n=1,2)
\]
be the realized logical-axiom and rule morphisms of
Appendix~\ref{app:first-order-derivations}.
Put $F_E=E\times\Fm$ and define
\[
 R^E_0=(E\times L)+A,\qquad
 R^E_n=E\times R_n\quad(n=1,2).
\]
The nullary premise morphism is $p^E_0:R^E_0\to1$, the
unique morphism to the terminal object. The conclusion morphism for the nullary rules is
\[
 q^E_0=[1_E\times\lambda,(1_E\times j)i]:R^E_0\to F_E.
\]
For $n=1,2$, write
$\pi_E:E\times\Fm^n\to E$ and
$\pi_{\Fm^n}:E\times\Fm^n\to\Fm^n$ for the product projections,
and $\pi_{n,k}:\Fm^n\to\Fm$ for the $k$th projection,
where $1\le k\le n$.
Define $d_n:E\times\Fm^n\to F_E^n$ by its components
$\langle\pi_E,\pi_{n,k}\pi_{\Fm^n}\rangle:E\times\Fm^n\to F_E$,
and put
\[
 p^E_n=d_n(1_E\times p_n):R_n^E\to F_E^n,\qquad
 q^E_n=1_E\times q_n:R_n^E\to F_E.
\]
Every premise and the conclusion of a rule have the same
$E$-coordinate. These morphisms define the inference endofunctor
$H^{\mathrm{all}}:\mathcal B/F_E\to\mathcal B/F_E$
of Appendix~\ref{app:closed-subobjects}.
Lemma~\ref{lem:syntactic-derivation-initiality} gives its
initial algebra
\[
 \mathfrak P=((D^{\mathrm{all}},c^{\mathrm{all}}),\delta_E),
 \qquad c^{\mathrm{all}}:D^{\mathrm{all}}\to F_E,
\]
where
$\delta_E:H^{\mathrm{all}}(D^{\mathrm{all}},c^{\mathrm{all}})
             \to(D^{\mathrm{all}},c^{\mathrm{all}})$
is a morphism in $\mathcal B/F_E$.
Let $c:D^{S}\to E\times S$ be the pullback of $c^{\mathrm{all}}$
along $1_E\times j:E\times S\to F_E$, and let
$m:\mathcal T\hookrightarrow E\times S$ be the regular image
of $c$. Theorem~\ref{thm:least-theorem-subobject} identifies
the image of $c^{\mathrm{all}}$ as the least subobject closed
under these rules. Stability of regular images identifies
$m$ with the pullback of that image along $1_E\times j$.
By Lemmas~\ref{lem:syntactic-total-category} and~\ref{lem:range-regular-image},
$m$ has a partial inverse $r:E\times S\rightharpoonup\mathcal T$
with $\ran(c)=mr$ in $\Split(S_{\PA})$.

For $e\in\N$, let $\epsilon_e:1\to E$ be the numeral
morphism. For $X\in\mathcal B$, let $!_X:X\to1$ be the
terminal morphism, and define
$k_e^X=\langle\epsilon_e!_X,1_X\rangle:X\to E\times X$.

\begin{proposition}[Fibers of the derivation family]
\label{prop:arithmetic-theory-fibers}
For every $e\in\N$, the pullback of $c^{\mathrm{all}}$ along
$k_e^{\Fm}$ is the underlying conclusion morphism of an initial
$H_{A_e}$-algebra in $\mathcal B/\Fm$.
There is an induced morphism $\iota_e:D_{A_e,S}\to D^{S}$
in $\mathcal B$, and the square
\[
\begin{tikzcd}
 D_{A_e,S}\arrow[r,"\iota_e"]
       \arrow[d,"c_e"'] & D^{S}\arrow[d,"c"]\\
 S\arrow[r,"k_e^S"'] & E\times S
\end{tikzcd}
\]
is a pullback in $\mathcal B$. Consequently
$(k_e^S)^*m$ is the sentence theory generated by $A_e$.
\end{proposition}
\begin{proof}
Regard $F_E=E\times\Fm$ as an object of $\mathcal B/E$ by its first
projection. The slice of $\mathcal B/E$ over this object is canonically
isomorphic to $\mathcal B/F_E$. Under this identification the rules
defining $H^{\mathrm{all}}$ are the inference rules in $\mathcal B/E$.
For $b:B\to F_E$ and $n=1,2$ there is a canonical isomorphism
\[
 R_n^E\times_{F_E^n}B^n
 \;\cong\;
 R_n^E\times_{(F_E)^{\times_E n}}B^{\times_E n},
\]
where $(-)^{\times_E n}$ denotes the $n$th power over $E$.
The premise morphism $p_n^E=d_n(1_E\times p_n)$ factors through
$(F_E)^{\times_E n}\hookrightarrow F_E^n$. The projection from the pullback
on the left to $B^n$ therefore factors through $B^{\times_E n}\hookrightarrow B^n$.
The pullback universal property gives the displayed isomorphism,
natural in $b$. The nullary summand is $R_0^E$ in both descriptions.

Lemma~\ref{lem:syntactic-total-category} and
Proposition~\ref{prop:st-list-initiality} make $\mathcal B$ a regular
locos. The \hyperref[par:initial-lists]{construction in
Appendix~\ref*{app:categorical-hypotheses}} gives an initial algebra
for these rules in $\mathcal B/E$ over $F_E$, preserved by change of
parameter. By uniqueness of initial algebras it is isomorphic to
$\mathfrak P$. Pullback along $\epsilon_e:1\to E$ sends the nullary
rules to $L+A_e$, since the axiom predicate becomes
$\operatorname{Ax}(\underline e,z)$. It sends each positive-arity
rule object to $R_n$ with premise and conclusion morphisms $p_n,q_n$.
The reindexed algebra is thus initial for $H_{A_e}$, and its
conclusion morphism is $(k_e^{\Fm})^*c^{\mathrm{all}}$.

Pull the isomorphism with the initial derivation algebra for $A_e$
back along $j:S\hookrightarrow\Fm$. Since
$(1_E\times j)k_e^S=k_e^{\Fm}j$, pullback pasting gives
$D_{A_e,S}\cong S\times_{E\times S}D^{S}$ over $S$. Composition
with the projection to $D^{S}$ gives $\iota_e$ in the displayed square.
Regular images are stable under pullback, so $(k_e^S)^*m$ is the image
of $c_e$, the sentence theory generated by $A_e$.
\end{proof}

Choose a $\Sigma_1$ predicate $P_0(d)$ and an
isomorphism $b:J(P_0)\xrightarrow{\cong}D^{S}$ in $\mathcal B$.
By fullness of $J$, there is a morphism
$\gamma_c:P_0\to D$ in $\mathcal P_{\PA}$ satisfying
\[
 J(\gamma_c)=v^{-1}cb:J(P_0)\longrightarrow J(D).
\]
Choose a program index $a_c\in\N$ whose graph
$G_{a_c}(d,w)$ represents $\gamma_c$, as in
Lemma~\ref{lem:syntactic-functional-search}. The defining conditions
\eqref{eq:syntactic-support} and \eqref{eq:syntactic-totality}
for $\gamma_c:P_0\to D$ give
\[
 \PA\vdash\forall d\,
     \bigl(\exists w\,G_{a_c}(d,w)\leftrightarrow P_0(d)\bigr).
\]
Define $\operatorname{Prov}(e,z)
\equiv\exists d\,G_{a_c}(d,\langle e,z\rangle)$.
The product isomorphism $v$ makes this a $\Sigma_1$
predicate for $m:\mathcal T\hookrightarrow E\times S$.
Fix $e\in\N$. By Proposition~\ref{prop:arithmetic-theory-fibers},
$\operatorname{Prov}(\underline e,z)$ and $\operatorname{Prov}_e(z)$
present the same subobject of $S$. In $\mathcal P_{\PA}$ each predicate
inclusion therefore factors through the other over $\operatorname{Sent}$.
Each factor is total on its source, and commutation with the inclusions
forces its output to equal its input. Thus PA proves both implications
between the predicates on sentence codes.
Since $G_{a_c}(d,w)$ implies $D(w)$ in PA and
$D(\langle u,z\rangle)$ is PA-provably equivalent to $\operatorname{Sent}(z)$, we have
$\PA\vdash\forall u\,\forall z\,(\operatorname{Prov}(u,z)\to\operatorname{Sent}(z))$.
The target $S$ of $c_e$ likewise gives
$\PA\vdash\forall z\,(\operatorname{Prov}_e(z)\to\operatorname{Sent}(z))$. Hence
\[
 \PA\vdash\forall z\,
   \bigl(\operatorname{Prov}(\underline e,z)
       \leftrightarrow\operatorname{Prov}_e(z)\bigr).
\]

\subsection{Uniform independent sentences}
\label{subsec:uniform-independent-sentences}

Pour-El presents a theory by a c.e.\ set $A$ of sentence axioms and a
uniformly c.e.\ sequence $\mathcal R$ of inference relations on formulas, each
with a fixed positive number of premises. Write $\Gamma\vdash_{\mathcal R}\varphi$
when the rules $\mathcal R$ derive the formula $\varphi$ from the axioms $\Gamma$.
Pour-El assumes that the theory is \emph{essentially consistent} with
respect to the presentation. Thus for every c.e.\ set $W$ of additional sentences, if $\Gamma=A\cup W$ is
consistent and $\Gamma\nvdash_{\mathcal R}\neg\sigma$ for a sentence $\sigma$,
then $\Gamma\cup\{\sigma\}$ is consistent under $\mathcal R$
\cite[p.~60, Definitions~5--7 and Remark~2]{PourEl}.

A presentation $(A,\mathcal R)$ of a consistent theory is \emph{effectively
extensible} if there is a total recursive $f:\N\to\N$ with the following
property. Let $W$ be a c.e.\ set of sentences in the same language,
and suppose $\Gamma=A\cup W$ is consistent under $\mathcal R$. For every program
index $e$ whose halting set is the set of G\"odel numbers of $W$,
$f(e)$ codes a sentence $\sigma_e$ such that
\[
 \Gamma\nvdash_{\mathcal R}\sigma_e\qquad\text{and}\qquad
 \Gamma\nvdash_{\mathcal R}\neg\sigma_e .
\]
The rules $\mathcal R$ are fixed as $W$ varies
\cite[p.~61, Definition~8 and note~9]{PourEl}.

The arithmetic syntax also satisfies Pour-El's conditions on G\"odel
codes \cite[pp.~56, 59]{PourEl}. The parser and the free-variable test
decide the sets of formula and sentence codes. Let $d>0$ code the
one-record word for negation. For a word code $s$, take the least
$k\ge 0$ such that $2^k>s$. Prepending a record of code $a$ to
a word of code $t$ gives $2^a(2t+1)$
(Section~\ref{sec:st-parameterized-syntax}). Thus appending the negation
record places the binary digits of $d$ starting at position $k$ and gives
$s+d\,2^k$. This primitive-recursive function is strictly increasing
and exceeds its input. On formula codes it agrees with
$\operatorname{Neg}$ of Section~\ref{subsec:arithmetic-internal-comparison}.
Iterating negation on $0=0$ and on $x=x$ for a variable $x$ gives
infinitely many sentence codes and infinitely many open formula codes,
respectively. Enumerating the sentence conclusions of finite derivations
gives the c.e.\ set of theorem codes. Classical logic proves each
sentence equivalent to its double negation.

For $\PA$, let $A$ be the chosen sentence axioms and fix $b\in A$.
Take as $\mathcal R$ generalization, modus ponens and the rule that from $b$
one may infer any logical axiom instance of
Appendix~\ref{app:first-order-derivations}. Write $\vdash$ for derivability
in that appendix. For every set $W$ of additional sentences and every
formula $\varphi$,
\[
 A\cup W\vdash_{\mathcal R}\varphi\quad\Longleftrightarrow\quad
 A\cup W\vdash\varphi .
\]
Replace each logical axiom leaf by an inference from the axiom $b$.
In the reverse direction replace each use of this rule by the logical
axiom at its conclusion. If adjoining a sentence $\sigma$ to $A\cup W$
yields a contradiction, the deduction theorem for sentence assumptions
gives $A\cup W\vdash_{\mathcal R}\neg\sigma$. This proves essential consistency.
The following theorem uses the Turing morphism of $S_{\PA}$ to construct
a morphism whose standard interpretation supplies $f$.

\begin{theorem}[Uniform independent sentences]
\label{thm:uniform-independent-sentences}
Let $E=(\omega,1_\omega)$ and let $S$ be the arithmetic sentence
object in $\mathcal B=\Tot(\Split(S_{\PA}))$. For each $e\in\N$,
let $\Gamma_e$ consist of the chosen PA axioms and all arithmetic
sentences on whose codes program $e$ halts. There is a morphism
$q:E\to S$ in $\mathcal B$ such that, for every $e\in\N$ with
$\Gamma_e$ consistent, the
sentence with code $(\mathcal G_{\N}q)(e)$ is neither provable nor
refutable from $\Gamma_e$.
\end{theorem}
\begin{proof}
Use the provability predicate $\operatorname{Prov}(e,z)$ of
Section~\ref{subsec:indexed-arithmetic-theories}, the morphism
$\theta:E\to S$ of Lemma~\ref{lem:arithmetic-diagonal-representation},
and the function $\Theta:\N\to\N$ defined in
Section~\ref{subsec:arithmetic-internal-comparison}.
Define the arithmetic formulas
\[
 C(e,x)\equiv\operatorname{Prov}(e,\Theta(x)),\qquad
 C'(e,x)\equiv\operatorname{Prov}(e,\operatorname{Neg}(\Theta(x))),
\]
and
\[
 R(e,x,z)\equiv
   (C(e,x)\land z=2x+1)\lor(C'(e,x)\land z=2x).
\]
Lemma~\ref{lem:syntactic-functional-search}, with input
$\langle e,x\rangle$, gives a standard index
$a_\ell\in\mathcal I(\omega\times\omega,\omega+\omega)$
such that
\[
 \begin{aligned}
 \PA&\vdash\forall e\,\forall x\,\forall z\,
   \bigl(G_{a_\ell}(\langle e,x\rangle,z)\to R(e,x,z)\bigr),\\
 \PA&\vdash\forall e\,\forall x\,
   \bigl(\exists z\,G_{a_\ell}(\langle e,x\rangle,z)
                     \leftrightarrow C(e,x)\lor C'(e,x)\bigr).
 \end{aligned}
\]
Put $\ell=[a_\ell]_{\PA}:\omega\times\omega\rightharpoonup
\omega+\omega$ in $S_{\PA}$.

Recall the Turing morphism
$\tau_{\PA}:\omega\times\omega\rightharpoonup\omega$,
the isomorphism $\zeta:\omega\to\omega+\omega$, and
$h=\zeta\tau_{\PA}\Delta_\omega:\omega\rightharpoonup\omega+\omega$
in $S_{\PA}$ from Section~\ref{subsec:arithmetic-internal-comparison}.
Since $\zeta^{-1}$ preserves numerical codes, $a_\ell$ also represents
$\zeta^{-1}\ell$ with target $\omega$. By
Lemma~\ref{lem:arithmetized-evaluation}, the total morphism
$g=[k_{a_\ell}]_{\PA}:\omega\to\omega$ computes the specialization
$e\mapsto\operatorname{s}(a_\ell,e)$. The number
$\operatorname{s}(a_\ell,e)$ indexes the proof search with parameter
$e$ fixed. The specialization equation gives
\[
 \tau_{\PA}(g\times1_\omega)=\zeta^{-1}\ell:
                    \omega\times\omega\rightharpoonup\omega.
\]
Precomposing with $\langle1_\omega,g\rangle:\omega\to\omega\times\omega$
and using $(g\times1_\omega)\langle1_\omega,g\rangle
=\langle g,g\rangle=\Delta_\omega g$ gives
\[
 hg=\ell\langle1_\omega,g\rangle:
                  \omega\rightharpoonup\omega+\omega.
\]
The total morphism $q=\theta\iota_{\PA}(g):E\to S$ in $\mathcal B$ satisfies
$(\mathcal G_{\N}q)(e)=\Theta(\operatorname{s}(a_\ell,e))$ for every $e\in\N$.

Fix $e\in\N$ with $\Gamma_e$ consistent, and put
$n=F_{\N}(g)(e)\in\N$. By Proposition~\ref{prop:arithmetic-theory-fibers}
and the description of standard derivations in
Section~\ref{subsec:arithmetic-internal-comparison}, $C(e,x)$ holds in $\N$ exactly
when $\Gamma_e$ proves the sentence with code $\Theta(x)$, and $C'(e,x)$
holds exactly when $\Gamma_e$ proves its negation. Consistency of
$\Gamma_e$ therefore makes their truth sets disjoint.
Write $\ell_e:\N\rightharpoonup\N\amalg\N$ for the partial function
$\ell_e(x)=F_{\N}(\ell)(e,x)$ and
let $i_0,i_1$ be the coproduct injections. For every $x\in\N$ the
graph and domain equations for $a_\ell$, together with disjointness, give
\[
 \begin{aligned}
 (x,i_0(x))\in\operatorname{graph}(\ell_e)
     &\quad\Longleftrightarrow\quad \N\models C'(e,x),\\
 (x,i_1(x))\in\operatorname{graph}(\ell_e)
     &\quad\Longleftrightarrow\quad \N\models C(e,x).
 \end{aligned}
\]
Evaluating $F_{\N}(hg)=F_{\N}(\ell\langle1_\omega,g\rangle)$
at $e$ gives $F_{\N}(h)(n)\simeq\ell_e(n)$, where the two values
are either both undefined or both defined and equal. Apply the two
graph equivalences at $x=n$.
If $C(e,n)$ holds, the second equivalence gives $n\in D_1$,
so Lemma~\ref{lem:arithmetic-diagonal-representation} gives
$C'(e,n)$. If $C'(e,n)$ holds, the first gives $n\in D_0$,
so the same lemma gives $C(e,n)$. Disjointness rules out both cases.
For the sentence $\varphi$ with code
$(\mathcal G_{\N}q)(e)=\Theta(n)$, a finite derivation of $\varphi$ or
$\neg\varphi$ from $\Gamma_e$ would witness $C(e,n)$ or $C'(e,n)$,
respectively. Hence $\varphi$ is independent of $\Gamma_e$.
\end{proof}

\subsection{The numerical realization}
\label{subsec:numerical-realization}

For each c.e.\ axiom presentation containing the chosen PA axioms,
we construct a computable bijection preserving conclusions between
numerical codes for derivations ending in sentences and codes in the
standard interpretation of the corresponding syntactic derivation object.

For $X,Y\in\mathsf O$ and $e\in\mathcal I(X,Y)$, define
$\varphi_e:|X|\rightharpoonup|Y|$ by
\[
 \varphi_e(x)=y\quad\Longleftrightarrow\quad
 \N\models G_e\bigl(\gamma_X(x),\gamma_Y(y)\bigr).
\]
Let $\mathrm{Rec}$ have the terms in $\mathsf O$ as objects and
these partial functions as morphisms, with extensional equality.
The numerical indexing represents every partial recursive function,
so this is a presentation of the recursion category of partial recursive
functions on these objects.
Its restriction idempotents are partial identities on c.e.\ subsets;
the complemented ones are partial identities on recursive subsets.

Write $\mathcal C=\mathcal C_{\mathrm{rec}}$,
$\mathscr S_{\mathrm{rec}}=\Split(\mathrm{Rec})$, and
$\mathcal B_{\mathrm{rec}}=\Tot(\mathscr S_{\mathrm{rec}})$.
An object $C$ of $\mathcal C$ is a pair $(m,A)$, where $m\ge0$ is its
\emph{dimension} and $A\subseteq\N^m$ is computably enumerable. Write $|C|=A$
for its carrier. A morphism $f:C\to D$ is
specified by a function $|f|:|C|\to|D|$ computed by a partial
recursive program on tuple codes, defined on every input from
$|C|$. Equality is equality of these functions. In computations,
$f(x)$ abbreviates $|f|(x)$. Identities and composition are
identities and composition of the represented functions.

For each $m\geq0$, choose an injective recursive tuple coding
$\kappa_m:\N^m\to\N$ with recursive image and recursive inverse
on its image. Take $\kappa_0(())=0$ and $\kappa_1=1_{\N}$;
iterated numerical pairing gives such codings for $m\geq2$.
For $C$ of dimension $m$, put $\widehat C=\kappa_m(|C|)$.
For a c.e.\ subset $U\subseteq\N$, let $e_U:\omega\rightharpoonup\omega$
be the partial identity on $U$ in $\mathrm{Rec}$.

\begin{proposition}\label{prop:numerical-structure}
There is an equivalence
\[
 \operatorname{Tot}(\operatorname{Split}(\mathrm{Rec}))
       \simeq\mathcal C_{\mathrm{rec}}.
\]
The category $\mathcal C_{\mathrm{rec}}$ is regular, with finite
coproducts that are disjoint and stable under pullback. Under the
displayed equivalence, every monomorphism of $\mathcal C_{\mathrm{rec}}$
corresponds to a restriction monomorphism in
$\operatorname{Split}(\mathrm{Rec})$. There is a restriction equivalence
\[
 \operatorname{Par}(\mathcal C_{\mathrm{rec}},\operatorname{Mono})
       \simeq\operatorname{Split}(\mathrm{Rec}).
\]
\end{proposition}
\begin{proof}
For $C$ of dimension $r$, $D$ of dimension $s$ and $f:C\to D$, define
$Q:\mathcal C\to\mathcal B_{\mathrm{rec}}$ by
\[
 Q(C)=(\omega,e_{\widehat C}),\qquad
 Q(f)=\kappa_s |f|\kappa_r^{-1}:
     (\omega,e_{\widehat C})\longrightarrow
     (\omega,e_{\widehat D}).
\]
The program for $Q(f)$ first semidecides membership
in $\widehat C$, then decodes its input, computes $f$, and encodes
the output. Its domain is $\widehat C$, so the displayed
split morphism is total. The inverse coding equations prove
$Q(1_C)=1_{Q(C)}$ and $Q(gf)=Q(g)Q(f)$.

For $(X,e)\in\mathcal B_{\mathrm{rec}}$, let
$\widehat D_e=\gamma_X(\operatorname{dom}e)\subseteq\N$, and define
$F:\mathcal B_{\mathrm{rec}}\to\mathcal C$ by
\[
 F(X,e)=(1,\widehat D_e),\qquad
 |F(f)|=\gamma_Y f\gamma_X^{-1}|_{\widehat D_e}:\widehat D_e\longrightarrow \widehat D_d
\]
for a total split morphism $f:(X,e)\to(Y,d)$, so that
$F(f):F(X,e)\to F(Y,d)$ belongs to $\mathcal C$.
The restriction equation $\bar f=e$ makes the displayed function defined
on all of $\widehat D_e$, and $f=dfe$ makes its values belong to $\widehat D_d$. In the composite $F(g)F(f)$ the intermediate coding and its inverse
cancel, so $F(g)F(f)=F(gf)$. The identity of $(X,e)$ restricts to
the identity function on $\widehat D_e$.
Tuple decoding gives isomorphisms
\[
 u_C:FQ(C)\xrightarrow{\cong}C
       \quad\text{in }\mathcal C,\qquad
       |u_C|=\kappa_r^{-1}|_{\widehat C}.
\]
The restriction of $\gamma_X^{-1}$ to $\widehat D_e$ gives isomorphisms
\[
 v_{(X,e)}:QF(X,e)\xrightarrow{\cong}(X,e)
       \quad\text{in }\mathcal B_{\mathrm{rec}}.
\]
For $f:C\to D$ in $\mathcal C$ and
$a:(X,e)\to(Y,d)$ in $\mathcal B_{\mathrm{rec}}$,
the coding equations give
\[
 f u_C=u_DFQ(f),\qquad
 a v_{(X,e)}=v_{(Y,d)}QF(a).
\]
Thus $u:FQ\Rightarrow1_{\mathcal C}$ and
$v:QF\Rightarrow1_{\mathcal B_{\mathrm{rec}}}$ are natural
isomorphisms, proving the first equivalence.

The singleton $(0,\{()\})$ is terminal in $\mathcal C$.
For objects of dimensions $r,s$, the product has the Cartesian product
of their carriers, represented by concatenated tuples in $\N^{r+s}$.
Pairing concatenates the two output tuples. If $f,g:C\to D$ are
parallel morphisms, their
equalizer is the object of the same dimension as $C$ with carrier
$\{x\in|C|:f(x)=g(x)\}$, included in $C$. This carrier is c.e.:
enumerate $|C|$, run the two computations in parallel, and compare
their outputs. A morphism $h:Z\to C$
with $fh=gh$ factors through the equalizer by the same program for $h$,
with its values regarded as elements of the equalizer carrier.

The object $(1,\varnothing)$ is initial. For $C,D$ of dimensions $r,s$, choose
their coproduct as the object of dimension one with carrier
\[
 |C+D|=\{2\kappa_r(c):c\in|C|\}
        \cup\{2\kappa_s(d)+1:d\in|D|\}\subseteq\N,
\]
with the two displayed encoding functions as injections.
For $f:C\to Z$ and $g:D\to Z$, parity determines the unique
copairing: $[f,g](2\kappa_r(c))=f(c)$ and
$[f,g](2\kappa_s(d)+1)=g(d)$.
For $f:A\to C+D$ in $\mathcal C$, let $A_C,A_D$ be the
objects of the same dimension as $A$ whose carriers are the
inverse images in $|A|$ of the even and odd summands. Both are c.e. The even and odd summands have empty intersection,
so the coproduct injections are disjoint. The copairing
$A_C+A_D\to A$ of the two pullback inclusions is an isomorphism:
its inverse sends $x$ to its image under the injection determined
by the parity of $f(x)$. This proves stability under pullback.

For $f:C\to D$ in $\mathcal C$, define the image object
$\operatorname{Im}(f)$ to have the dimension of $D$ and carrier
$|\operatorname{Im}(f)|=|f|(|C|)\subseteq|D|$. This carrier is
c.e. by enumerating $|C|$ and dovetailing the computations of $f$. Its image factorization
is
\[
 C\xrightarrow{e_f}\operatorname{Im}(f)
       \xrightarrow{m_f}D,
\]
where $e_f$ is surjective and $m_f$ is the inclusion.
For any surjective morphism $q:C\to D$, define a morphism
$s_q:D\to C$ by preimage search. On input $y\in|D|$, enumerate
$|C|$ and dovetail the computations of $q$ until a value
$q(x)=y$ appears, then return $x$. Surjectivity ensures termination
on $|D|$, and $qs_q=1_D$.
If $h:C\to Z$ is constant on the fibers of $q$, put
$h'=hs_q:D\to Z$. For $x\in|C|$, the elements $s_q(q(x))$ and
$x$ lie in the same fiber of $q$, so $h'q=h$. Surjectivity gives
uniqueness of $h'$. Hence $q$ is the coequalizer of its kernel pair.
Conversely, a regular epimorphism
cannot factor through a proper image monomorphism, so regular
epimorphisms are exactly the surjections. For a surjection $q:C\to D$ and a morphism $g:B\to D$,
the pullback projection $B\times_D C\to B$ is surjective. This proves regularity.

Each $b\in|B|$ defines a computable morphism $1\to B$ with value $b$.
If $m:B\to C$ is monic and $m(b)=m(b')$, cancellation gives $b=b'$.
Conversely, every injective morphism is monic. Enumerating $|B|$ and
searching for a preimage computes the partial inverse of $m$ on
$|m|(|B|)$. In numerical coordinates this gives
\[
 \mu_m:Q(C)\rightharpoonup Q(B)
       \quad\text{in }\mathscr S_{\mathrm{rec}},
\]
with
\[
 \mu_mQ(m)=1_{Q(B)},\qquad
 Q(m)\mu_m=\overline{\mu_m}.
\]
The right-hand side is the partial identity on the coded image
of $m$ in $Q(C)$.

Define a functor
\[
 \widetilde Q:\operatorname{Par}(\mathcal C,\operatorname{Mono})
                 \longrightarrow\mathscr S_{\mathrm{rec}}
\]
on objects by $\widetilde Q(C)=Q(C)$ and on a monic span by
\[
 \widetilde Q[\,C\xleftarrow{m}B\xrightarrow{g}D\,]
       =Q(g)\mu_m:Q(C)\rightharpoonup Q(D).
\]
This function is defined on the coded image of $m$ and sends
the code of $m(b)$ to the code of $g(b)$ for $b\in|B|$. An isomorphism of spans therefore leaves it
unchanged. For a second span $D\xleftarrow{n}B'\xrightarrow{h}E$, the
pullback selects the pairs $(b,b')$ with $g(b)=n(b')$. Thus the partial function of the composite span and the composite of the two
partial functions are defined on the same inputs, the codes of $m(b)$
for which such a $b'$ exists. Both return the code of $h(b')$. Identity spans give identities, and
the restriction span $(m,m)$ gives the partial identity on the coded image of $m$.

Define a quasi-inverse
\[
 \mathsf Q_{\mathrm{num}}:\mathscr S_{\mathrm{rec}}
       \longrightarrow\mathcal K_{\mathrm{rec}},
 \qquad
 \mathcal K_{\mathrm{rec}}
       =\operatorname{Par}(\mathcal C,\operatorname{Mono}).
\]
On objects, put $\mathsf Q_{\mathrm{num}}(X,e)=F(X,e)=(1,\widehat D_e)$.
For a partial morphism $f:(X,e)\rightharpoonup(Y,d)$, put
\[
 \widehat f=\gamma_Y f\gamma_X^{-1}:\N\rightharpoonup\N,
 \qquad U_f=\operatorname{dom}(\widehat f)\subseteq \widehat D_e.
\]
The equation $f=dfe$ gives $\widehat f(U_f)\subseteq \widehat D_d$.
Let $\iota_f:(1,U_f)\hookrightarrow(1,\widehat D_e)$ be the inclusion,
and let $g_f:(1,U_f)\to(1,\widehat D_d)$ be the morphism with underlying
function $\widehat f|_{U_f}$. Define
\[
 \mathsf Q_{\mathrm{num}}(f)=
 [\,(1,\widehat D_e)\xleftarrow{\iota_f}(1,U_f)
                      \xrightarrow{g_f}(1,\widehat D_d)\,].
\]
The carrier $U_f$ is c.e., and $g_f$ is computable and total on it,
so both legs are morphisms of $\mathcal C$.
The identity on $(X,e)$ has $U_e=\widehat D_e$ and $g_e=1_{F(X,e)}$,
so its image is the identity span.
For $g:(Y,d)\rightharpoonup(Z,c)$,
\[
 U_{gf}=\{z\in U_f:\widehat f(z)\in U_g\},\qquad
 \widehat{gf}(z)=\widehat g(\widehat f(z))\quad(z\in U_{gf}).
\]
The pullback composing the two spans is
$P_{f,g}=(2,\{(z,w)\in U_f\times U_g:\widehat f(z)=w\})$.
Projection to the first coordinate gives an isomorphism
$P_{f,g}\to(1,U_{gf})$ in $\mathcal C$. Its inverse
$(1,U_{gf})\to P_{f,g}$ sends $z$ to $(z,\widehat f(z))$.
Both functions are computable and total on their source carriers.
This isomorphism commutes with both span legs, proving
preservation of composition.
The restriction of $f$ is the partial identity on its domain,
so $\mathsf Q_{\mathrm{num}}(\bar f)$ is the span
$(\iota_f,\iota_f)$. Thus $\mathsf Q_{\mathrm{num}}$ preserves
restrictions. On total morphisms it restricts to $F$, followed by
the canonical inclusion of $\mathcal C$ into $\mathcal K_{\mathrm{rec}}$.

Regard each $u_C:FQ(C)\to C$ as a total isomorphism in
$\mathcal K_{\mathrm{rec}}$. For a partial morphism $k:C\rightharpoonup D$
represented by $C\xleftarrow{m}B\xrightarrow{h}D$, its underlying
partial function has domain $|m|(|B|)$ and value
$|h|(|m|^{-1}(x))$ at $x$ in that domain. The inverse of $|m|$
on its image is computable by preimage search. Write $k(x)$ for
the value of this represented partial function. If a second span
$C\xleftarrow{m'}B'\xrightarrow{h'}D$ has the same domain and values,
then these spans are isomorphic. The functions $|m'|^{-1}|m|$ and $|m|^{-1}|m'|$
define inverse morphisms $w:B\to B'$ and $w':B'\to B$ in
$\mathcal C$. They satisfy $m'w=m$, $h'w=h$, $mw'=m'$, and
$hw'=h'$ by equality of the represented domains and values.
Both sides of
\[
 k u_C=u_D\mathsf Q_{\mathrm{num}}\widetilde Q(k)
       :FQ(C)\rightharpoonup D
\]
are defined at $z\in\widehat C$ exactly when
$\kappa_r^{-1}(z)$ belongs to the domain of $k$, where $r$ is the dimension of $C$.
There they have value $k(\kappa_r^{-1}(z))$. The span criterion gives equality of these morphisms.
For $a:(X,e)\rightharpoonup(Y,d)$, both sides of
\[
 a v_{(X,e)}
   =v_{(Y,d)}\widetilde Q\mathsf Q_{\mathrm{num}}(a)
   :QF(X,e)\rightharpoonup(Y,d)
\]
are defined at $z\in \widehat D_e$ exactly when $z\in U_a$, and their
value there is $a(\gamma_X^{-1}(z))$.
The components $u_C$ and $v_{(X,e)}$ therefore give natural
isomorphisms
\[
 u:\mathsf Q_{\mathrm{num}}\widetilde Q
             \Rightarrow1_{\mathcal K_{\mathrm{rec}}},\qquad
 v:\widetilde Q\mathsf Q_{\mathrm{num}}
             \Rightarrow1_{\mathscr S_{\mathrm{rec}}}.
\]
Thus $\widetilde Q$ and $\mathsf Q_{\mathrm{num}}$ are
quasi-inverse restriction functors.
\end{proof}

\paragraph{Parameterized lists.}\label{par:numerical-parameterized-lists}
For any $X$ in $\mathcal C_{\mathrm{rec}}$, take the dimension-one
object of finite sequence codes with entries in $\widehat X$.
Running the membership semidecision for $\widehat X$ on each of the
finitely many entries semidecides the carrier of $\List X$. The empty
list $[]$ and the operation $x::w$ of prepending the code of $x$ to
$w$ are computable. In the slice over $P$, let $q:Y\to P$ carry a
list algebra with base $b:P\to Y$ and step $c:X\times Y\to Y$,
where $qb=1_P$ and $qc=q\pi_2$. Define $h:P\times\List X\to Y$ by
\[
 h(p,[])=b(p),\qquad h(p,x::w)=c(x,h(p,w)).
\]
Reading the entries from last to first computes $h$. Induction on list
length gives $qh=\pi_1$ and shows that the equations determine $h$
uniquely.

\begin{proposition}\label{prop:arithmetic-theory-realization}
Fix $d\ge0$, let $V=(1,\N)$, and let
$\mathsf{Fun}_k=(1,\mathsf{Fun}_{k,0})$ and $\mathsf{Rel}_k=(1,\mathsf{Rel}_{k,0})$
have recursive carriers for $0\le k\le d$. Then the
syntax and list algebras of Definition~\ref{def:categorical-syntax}
exist in $\mathcal C_{\mathrm{rec}}$ and are stable under parameters.
For every axiom subobject of the sentence object, the inference
endofunctor of Theorem~\ref{thm:first-order-theory} has an initial
algebra of finite derivations.
\end{proposition}
\begin{proof}
By Proposition~\ref{prop:numerical-structure} and the preceding
list construction, \hyperref[par:initial-lists]{Appendix~\ref*{app:categorical-hypotheses}}
gives the initial two-sorted syntax algebra in every parameter slice.
Take the syntax codes of Section~\ref{sec:st-parameterized-syntax}.
Parsing and membership in the recursive signature objects decide the
carriers of $\Tm$ and $\Fm$. Recording and erasing the intermediate
sort stacks are the inverse constructor-preserving recodings of
Proposition~\ref{prop:st-syntax-initiality}. They identify $\Tm$ and $\Fm$ with the term and formula objects
constructed in Appendix~\ref{app:categorical-hypotheses}.
Let $W$ be the numerical list object on $V$, and $w_0$ its empty-list code.

The free-variable and substitution algorithms in
Propositions~\ref{prop:st-list-initiality} and
\ref{prop:st-substitution-realization} use these same codes.
Their primitive-recursive traversals therefore give morphisms
\[
 \FV_{\Tm}:\Tm\to W,\quad \FV_{\Fm}:\Fm\to W,\quad
 a_T:\Tm\times(V\times\Tm)\to\Tm,\quad
 b_F:\Fm\times(V\times\Tm)\to1+\Fm
\]
in $\mathcal C_{\mathrm{rec}}$.
The free-variable traversal concatenates the argument lists in order
and deletes every occurrence of the bound variable at a quantifier.
Substitution rebuilds the constructors with their
function and relation labels unchanged, and each term inserted at a
variable already belongs to $\Tm$. Thus on valid inputs the traversals
preserve the chosen carriers and satisfy the constructor equations of
Proposition~\ref{prop:st-substitution-realization}.
Uniqueness of the algebra morphisms in the parameter slices
identifies these numerical morphisms with the categorical ones.
In particular,
$\Adm=b_F^{-1}(\Fm\hookrightarrow1+\Fm)$ is the admissibility
subobject, and $a_F:\Adm\to\Fm$ is the induced substitution
morphism. The sentence object is
$j:S\hookrightarrow\Fm$, where
$|S|=\{s\in|\Fm|:\FV_{\Fm}(s)=w_0\}$.

Fix an axiom subobject $i_A:A\hookrightarrow S$ in
$\mathcal C_{\mathrm{rec}}$. Use $A$ as the object of axiom labels. The realized
rule data of Appendix~\ref{app:first-order-derivations} are
\[
 p_n:R_n\to\Fm^n,\qquad q_n:R_n\to\Fm\quad(0\le n\le2),
\]
and define
$H_A:\mathcal C_{\mathrm{rec}}/\Fm\to
\mathcal C_{\mathrm{rec}}/\Fm$ as in that appendix.
Use the finite derivation-tree codes of
Lemma~\ref{lem:syntactic-derivation-initiality} with these rule labels.
If $R_n$ has dimension $m_n$, represent a label by a number
$r\in\widehat{R_n}$ and decode it by $\kappa_{m_n}^{-1}$
before applying $p_n$ or $q_n$. A code is valid when each numerical
label belongs to $\widehat{R_n}$ for its node's arity $n$ and the
conclusions of its immediate premise derivations, in order, are the
premises of the decoded rule instance.
There are finitely many nodes. Dovetailing their membership and
computation tests semidecides validity, giving an object
$D_A$ of dimension one whose carrier is the
c.e.\ set of valid derivation codes. Reading the root rule and computing its conclusion
gives $c_A^{\mathrm{all}}:D_A\to\Fm$.
The node constructors give an algebra
\[
 \delta_A:H_A(D_A,c_A^{\mathrm{all}})
           \to(D_A,c_A^{\mathrm{all}})
 \quad\text{in }\mathcal C_{\mathrm{rec}}/\Fm.
\]

As in Lemma~\ref{lem:syntactic-derivation-initiality}, process each
node after its premise derivations, in their given order. For the
decoded rule label $u\in |R_n|$, remove the premises $p_n(u)$ from
the end of the stack, record the edge $(u,s)$ with the remaining
stack $s$, and append the conclusion $q_n(u)$.
Conversely, at each edge of arity $n$, apply the rule with its encoded
label to the last $n$ derivations on the stack, in their given order. These procedures
are computable on the indicated carriers, inverse by induction on
the number of rule applications processed, and preserve constructors and conclusions.
Hence the displayed algebra is isomorphic to the initial rule
algebra of \hyperref[par:initial-lists]{Appendix~\ref*{app:categorical-hypotheses}}.
\end{proof}

\paragraph{Numerical and interpreted syntactic derivation codes.}
For arithmetic, choose the signature labels and numerical
syntax codes used in Section~\ref{sec:st-parameterized-syntax}.
For a c.e.\ axiom presentation $T$ containing the chosen PA sentence
axioms, use the same axiom predicate as in
Section~\ref{subsec:arithmetic-internal-comparison}, with $\Gamma=T$.
Let
$c_T^{\mathrm{all}}:D_T^{\mathrm{num}}\to\Fm$
be the conclusion morphism for all formulas given by Proposition~\ref{prop:arithmetic-theory-realization} for the axiom subobject of $T$.
Its restriction to sentence conclusions is the pullback in $\mathcal C_{\mathrm{rec}}$
\[
\begin{tikzcd}
 D_{T,S}^{\mathrm{num}}\arrow[r,hook]\arrow[d,"c_T"'] &
 D_T^{\mathrm{num}}\arrow[d,"c_T^{\mathrm{all}}"]\\
 S\arrow[r,hook,"j"'] & \Fm.
\end{tikzcd}
\]
Choose this pullback as the dimension-one object with carrier
\[
 |D_{T,S}^{\mathrm{num}}|
  =\{d\in|D_T^{\mathrm{num}}|:
                 c_T^{\mathrm{all}}(d)\in |S|\}.
\]
Its upper leg is inclusion and $c_T(d)=c_T^{\mathrm{all}}(d)$
in $|S|$. Theorem~\ref{thm:first-order-theory}
identifies the regular image $m_T:\mathcal T_T\hookrightarrow S$
of $c_T$ as the sentence part of the least deductively closed
formula subobject containing the axioms of $T$.

To compare with the syntactic category, write
$S^{\mathrm{syn}}\in\mathcal B_{\PA}$ and
$c_T^{\mathrm{syn}}:D_{T,S}^{\mathrm{syn}}\to S^{\mathrm{syn}}$
for the sentence object and conclusion morphism denoted by $S,c_\Gamma$
in Section~\ref{subsec:arithmetic-internal-comparison}, at $\Gamma=T$.
Let $\Fm^{\mathrm{syn}}\in\mathcal B_{\PA}$ be the formula object
with the syntax codes fixed above. In the syntactic construction the axiom subobject is defined by
$\operatorname{Sent}(z)\land\operatorname{Ax}_T(z)$.
In the numerical construction use the inclusion of its standard truth set
in $|S|$. Let
$R_n^{\mathrm{num}}$ and $R_n^{\mathrm{syn}}$ be the resulting
rule objects in $\mathcal C_{\mathrm{rec}}$ and $\mathcal B_{\PA}$,
respectively, for $0\le n\le2$. Their rule morphisms are
\[
 \begin{aligned}
 p_n^{\mathrm{num}}&:R_n^{\mathrm{num}}\to\Fm^n,&
 q_n^{\mathrm{num}}&:R_n^{\mathrm{num}}\to\Fm,\\
 p_n^{\mathrm{syn}}&:R_n^{\mathrm{syn}}\to(\Fm^{\mathrm{syn}})^n,&
 q_n^{\mathrm{syn}}&:R_n^{\mathrm{syn}}\to\Fm^{\mathrm{syn}}.
 \end{aligned}
\]
Let $m_n$ be the dimension of $R_n^{\mathrm{num}}$.
The finite-product, coproduct, and pullback comparisons for these
rule constructions give bijections
\[
 \rho_n:|R_n^{\mathrm{num}}|\xrightarrow{\cong}
                  \mathcal G_{\N}R_n^{\mathrm{syn}}\quad(0\le n\le2).
\]
Here $\rho_1$ sends the generalization label $(x,\varphi)$ to the
interpreted pair with entries $x,\varphi$. For modus ponens,
$\rho_2$ sends $(\varphi,\psi)$ to the pair with these entries;
the ordered premises are $\varphi,\varphi\Rightarrow\psi$ and the
conclusion is $\psi$ in both presentations.
For $n=0$, retain the coproduct tag of the axiom.
On a nonlogical axiom, retain its sentence code.
For a logical scheme, decode its parameters and encode them in the
target product. Instantiation requires that substitution succeed,
equality substitution requires success for both terms, and quantifier
distribution in \eqref{eq:hilbert-distribution} requires that $x$ not
occur free in $\varphi$. The free-variable and substitution computations
preserve these conditions in both directions. Reversing the product
encodings therefore gives the inverse on each summand. These
procedures are computable on the carriers.
Tuple coordinates identify $|\Fm^n|$ with $|\Fm|^n$, using the
empty tuple for $n=0$. Let
$\chi_n:\mathcal G_{\N}((\Fm^{\mathrm{syn}})^n)\xrightarrow{\cong}|\Fm|^n$
be the finite-product comparison, using the fixed equality
$\mathcal G_{\N}\Fm^{\mathrm{syn}}=|\Fm|$. The definitions give
\[
 \chi_n(\mathcal G_{\N}p_n^{\mathrm{syn}})\rho_n=|p_n^{\mathrm{num}}|,
 \qquad
 (\mathcal G_{\N}q_n^{\mathrm{syn}})\rho_n=|q_n^{\mathrm{num}}|.
\]
Let $J_{\PA}:\mathcal P_{\PA}\to\mathcal B_{\PA}$ be the
predicate equivalence of Lemma~\ref{lem:syntactic-total-category}.
For each $n$, use the predicate $C_n$ presenting the transported rule
object and the isomorphism $j_n:J_{\PA}(C_n)\xrightarrow{\cong}R_n^{\mathrm{syn}}$
from the proof of
Lemma~\ref{lem:syntactic-derivation-initiality}. Put
\[
 C_n(\N)=\{r\in\N:\N\models C_n(r)\},\qquad
 \eta_n=\mathcal G_{\N}(j_n):C_n(\N)\xrightarrow{\cong}
                                      \mathcal G_{\N}R_n^{\mathrm{syn}}.
\]
Both $\eta_n$ and its inverse are computable on their carriers,
by the representing programs of $j_n$ and $j_n^{-1}$.
At a numerical derivation node of arity $n$ with numerical label $r$,
replace that label by
$\eta_n^{-1}\rho_n(\kappa_{m_n}^{-1}(r))\in C_n(\N)$ and
recursively relabel the derivations of its premises in order. The inverse replaces a
syntactic label $s\in C_n(\N)$ by
$\kappa_{m_n}\rho_n^{-1}(\eta_n(s))\in\widehat{R_n^{\mathrm{num}}}$.
The two rule comparison equations show by induction on tree size
that each procedure sends a derivation to a derivation with the same
conclusion. The relabelings are inverse at each node, so the two
procedures are inverse.
Restricting to sentence conclusions gives a computable bijection
\[
 \rho_T:|D_{T,S}^{\mathrm{num}}|\xrightarrow{\cong}\mathcal G_{\N}D_{T,S}^{\mathrm{syn}},
 \qquad
 (\mathcal G_{\N}c_T^{\mathrm{syn}})\rho_T=|c_T|.
\]
The sentence comparison is $\mathcal G_{\N}S^{\mathrm{syn}}=|S|$.
In particular, the image of $c_T$ has underlying carrier
$\{s\in|S|:\N\models\operatorname{Prov}_T(s)\}$, where $\operatorname{Prov}_T$ is $\operatorname{Prov}_\Gamma$ of Section~\ref{subsec:arithmetic-internal-comparison} with $\Gamma=T$.

Transport these objects and total maps along $Q$.
Define
\[
 E=Q(V)=(\omega,1_\omega),\qquad
 S_Q=Q(S),\qquad
 t_T=\ran(Q(c_T)):S_Q\rightharpoonup S_Q.
\]
The partial inverse of $Q(m_T)$ and
Lemma~\ref{lem:range-regular-image} identify $t_T$ with the partial
identity on the numerical image of $c_T$.
Negation and numeral substitution are the morphisms
\[
 \nu_{\mathrm{num}}:S\to S,\quad
    \nu_{\mathrm{num}}(s)=\operatorname{Neg}(s),\qquad
 \theta_{\mathrm{num}}:V\to S,\quad
    \theta_{\mathrm{num}}(n)=\Theta(n)
\]
in $\mathcal C_{\mathrm{rec}}$. Set
$\nu_Q=Q(\nu_{\mathrm{num}}):S_Q\to S_Q$
and $\theta_Q=Q(\theta_{\mathrm{num}}):E\to S_Q$
in $\mathscr S_{\mathrm{rec}}$.
Because the syntax codes coincide, their underlying functions are
$\mathcal G_{\N}(\nu^{\mathrm{syn}})$ and $\mathcal G_{\N}(\theta^{\mathrm{syn}})$,
where $\nu^{\mathrm{syn}}:S^{\mathrm{syn}}\to S^{\mathrm{syn}}$ is negation and
$\theta^{\mathrm{syn}}:\omega\to S^{\mathrm{syn}}$ substitutes a numeral
in the fixed formula $\alpha(x)$ as in
Lemma~\ref{lem:arithmetic-diagonal-representation}.

\subsection{Numerical incompleteness}
\label{sec:numerical-incompleteness}
\label{subsec:numerical-incompleteness}

Use the numerical realization and comparison functors of
Section~\ref{subsec:numerical-realization}. Let
$\iota_{\mathrm{rec}}:\mathrm{Rec}\to\mathscr S_{\mathrm{rec}}$ be the full restriction
functor $\iota_{\mathrm{rec}}(X)=(X,1_X)$, $\iota_{\mathrm{rec}}(f)=f$. It preserves the restriction
idempotents on each object of $\mathrm{Rec}$, their order, and their
complements. Put $E=\iota_{\mathrm{rec}}(\omega)=Q(V)$.

The denotation
$\tau_{\mathrm{rec}}=\varphi_u:\omega\times\omega\rightharpoonup\omega$
is a Turing morphism in $\mathrm{Rec}$ by the specialization identity
of Lemma~\ref{lem:arithmetized-evaluation}. Let the isomorphism
$\zeta:\omega\to\omega+\omega$ in $\mathrm{Rec}$ send $2m$ to
the image of $m$ under the first coproduct injection and $2m+1$
to the image of $m$ under the second. The formulas $\alpha,\beta$ of
Section~\ref{subsec:arithmetic-internal-comparison} define the sets
$D_0,D_1$ of inputs on which the diagonal computation has even and
odd output, respectively. The partial identities
$e_{D_0},e_{D_1}:\omega\rightharpoonup\omega$ in $\mathrm{Rec}$ are
therefore the two diagonal restriction idempotents for
$\tau_{\mathrm{rec}}$ and $\zeta$.

The functor $J_{\mathrm{rec}}:\mathrm{Rec}\to\Pfn$ has
$J_{\mathrm{rec}}(X)=|X|$ and $J_{\mathrm{rec}}(f)=f$.
It preserves restrictions, ranges, zero morphisms, and the chosen
products and coproducts by their numerical descriptions.
For complementary restriction idempotents $c,c':W\rightharpoonup W$
in $\mathrm{Rec}$, let $C,C'\subseteq|W|$ be their domains. For
$x\in|W|$, enumerate $\gamma_W(C)$ and $\gamma_W(C')$ in parallel.
Exactly one enumeration contains $\gamma_W(x)$. Let
$i_0,i_1:W\to W+W$ be the coproduct injections. The morphism
$s:W\to W+W$ in $\mathrm{Rec}$
given by
\[
 s(x)=
 \begin{cases}
  i_1(x),&x\in C,\\
  i_0(x),&x\in C'
 \end{cases}
\]
is total recursive and satisfies $sc=i_1c$ and $sc'=i_0c'$.
Since $J_{\mathrm{rec}}(1_\omega)\ne0$,
Corollary~\ref{cor:source-conditionals} gives inseparability
of $e_{D_0},e_{D_1}$ in $\mathrm{Rec}$. A recursive separator of $D_0,D_1$ would
give complementary restriction idempotents separating $e_{D_0},e_{D_1}$, so
$D_0,D_1$ are recursively inseparable. A restriction idempotent on
$E=(\omega,1_\omega)$ in $\mathscr S_{\mathrm{rec}}$ is precisely
a partial identity on a c.e.\ subset of $\N$, with meet and join
given by intersection and union. Hence any complementary pair
separating $\iota_{\mathrm{rec}}(e_{D_0}),\iota_{\mathrm{rec}}(e_{D_1})$ would separate $e_{D_0},e_{D_1}$ in $\mathrm{Rec}$.

Let $T$ be a c.e.\ arithmetic presentation containing the PA sentence
axioms. By Section~\ref{subsec:numerical-realization}, $t_T$ is the
partial identity on the codes of sentences derivable from $T$, and
$t_{\PA}$ is its instance for the PA axioms. In the same coding,
$\theta_Q(n)=\Theta(n)$ and $\nu_Q(s)=\operatorname{Neg}(s)$ for
$n\in\N$ and sentence codes $s$. For $n\in D_0$,
PA proves $\alpha(\underline n)$, and for $n\in D_1$, PA proves
$\neg\alpha(\underline n)$. Every PA derivation is also a derivation
from the axioms of $T$. Thus
\begin{equation}\label{eq:arithmetic-domain-inclusions}
 \iota_{\mathrm{rec}}(e_{D_0})\le\theta_Q^*t_{\PA},\qquad
 \iota_{\mathrm{rec}}(e_{D_1})\le\theta_Q^*\nu_Q^*t_{\PA},\qquad t_{\PA}\le t_T.
\end{equation}
In $\mathscr S_{\mathrm{rec}}$, the first two inequalities compare restriction
idempotents on $E$ and the third compares restriction idempotents on
$S_Q$.
For consistent $T$, its sentence theorem set and refutation set
are disjoint, so $t_T\nu_Q^*t_T=0_{S_Q}$.
Joins of restriction idempotents on $S_Q$ in $\mathscr S_{\mathrm{rec}}$ are partial identities on unions of c.e.\ subsets,
and inverse images along total morphisms preserve these joins. Corollary~\ref{cor:domain-incompleteness}
therefore gives inseparability of $t_T,\nu_Q^*t_T$ and
$t_T\vee\nu_Q^*t_T\ne1_{S_Q}$.

\subsection{Numeral instances and theory extension}

Use the numerical objects of Section~\ref{subsec:numerical-incompleteness}.
For a consistent c.e.\ theory $T$ extending $\PA$ in the arithmetic
language, define
\[
 \mathrm{Thm}_T^\alpha=\{n:T\vdash\alpha(\underline n)\},\qquad
 \mathrm{Ref}_T^\alpha=\{n:T\vdash\neg\alpha(\underline n)\}.
\]
Choose a c.e.\ axiomatization of $T$ containing the PA axioms.
By the comparison of sentence conclusions in
Section~\ref{subsec:numerical-realization}, $\theta_Q^*t_T$ and
$\theta_Q^*\nu_Q^*t_T$ are the partial identities on these two
sets for every such axiomatization. Consistency makes the
sets disjoint. Both are c.e.\ by proof search, and both increase
under inclusion of theories.
Let $\operatorname{Pair}(\mathrm{Rec})$ have objects $(X,A,B)$,
where $X\in\mathsf O$ and $A,B\subseteq J_{\mathrm{rec}}(X)$
are disjoint computably enumerable subsets.
A morphism $(X,A,B)\to(Y,P,N)$ is a total morphism $f:X\to Y$
of $\mathrm{Rec}$ satisfying $J_{\mathrm{rec}}(f)(A)\subseteq P$ and
$J_{\mathrm{rec}}(f)(B)\subseteq N$. Identities and composition are inherited
from $\mathrm{Rec}$. The assignment
$T\mapsto(\omega,\mathrm{Thm}_T^\alpha,\mathrm{Ref}_T^\alpha)$, with the identity function for theory
inclusions, is a functor from the poset of consistent
computably enumerable extensions of $\PA$ to
$\operatorname{Pair}(\mathrm{Rec})$.
The inclusions in \eqref{eq:arithmetic-domain-inclusions} give the morphism
\[
 1_\omega:(\omega,D_0,D_1)\to
                (\omega,\mathrm{Thm}_T^\alpha,\mathrm{Ref}_T^\alpha).
\]
A recursive separator of $\mathrm{Thm}_T^\alpha,\mathrm{Ref}_T^\alpha$
would also separate $D_0,D_1$, contrary to
Section~\ref{subsec:numerical-incompleteness}.

Bernardi's numerical argument uses a precomplete equivalence
relation $R$ on $\N$: for every partial recursive function $f$
there is a total recursive function $g$ such that
$f(n)\mathord\downarrow$ implies $f(n)\,R\,g(n)$.
Distinct $R$-classes are recursively inseparable
\cite[p.~126, Proposition~2(b)]{Bernardi}. A separator of two disjoint
nonempty unions of classes would separate any class in the first union
from any class in the second.
Bernardi gives PA-provable equality of partial recursive functions as
an example of precompleteness \cite[p.~125]{Bernardi}. On numerical
program indices, \eqref{eq:uniform} expresses this equality as
PA-provable equivalence of the two program graphs.
Section~\ref{subsec:numerical-incompleteness} obtains the inseparability of $D_0,D_1$ from
Corollary~\ref{cor:source-conditionals} and uses finite PA-proofs to
establish $D_0\subseteq \mathrm{Thm}_T^\alpha$ and $D_1\subseteq \mathrm{Ref}_T^\alpha$.

\subsection{The associated recursion categories}
\label{subsec:arithmetic-associated-categories}

Put $\mathscr C_{\PA}=\Split(S_{\PA})$, with total category
$\mathcal B_{\PA}$. In $\mathcal B_{\PA}$ take the first-order language
with equality whose only nonlogical symbols are nullary predicates
indexed by $\omega$. Its variable object is also $\omega$.
Let $\Fm^{\pm}$ and $S^{\pm}$ be its formula and sentence objects, and
let $\nu^{\pm}:S^{\pm}\to S^{\pm}$ be negation. The atomic sentence
constructor $\theta^{\pm}:\omega\to S^{\pm}$ sends a generalized element
$x:W\to\omega$ to the sentence $P_x=\theta^{\pm}x:W\to S^{\pm}$
over $W$. Theorem~\ref{thm:syntactic-generated-theory} constructs
this syntax and its finite derivations in
$\mathcal B_{\PA}$.

The splitting objects $A_i=(\omega,a_i)$ of the syntactic idempotents
$a_i$ are $J_{\PA}(\alpha)$ for $i=0$ and $J_{\PA}(\beta)$ for $i=1$.
Write $m_i:A_i\hookrightarrow\omega$ for the splitting inclusions.
The nonlogical axioms have the presentation
\[
 \mathrm{ax}=[\theta^{\pm}m_0,\nu^{\pm}\theta^{\pm}m_1]:
 A_0+A_1\longrightarrow S^{\pm}.
\]
Its image is $\im(\theta^{\pm}m_0)\vee\im(\nu^{\pm}\theta^{\pm}m_1)$.
In the chosen syntax codes the outer constructor distinguishes
$P_n$ from $\neg P_n$, and the atom supplies its index $n$.
This decoding inverts $\mathrm{ax}$ on its image, so a nonlogical axiom
leaf carries an index in the indicated summand.
Let $t_{\pm}:T_{\pm}\hookrightarrow S^{\pm}$ be the sentence subobject generated as a theory by $\im(\mathrm{ax})$.
For $x:W\to\omega$, the sentence $P_x$ factors through $t_{\pm}$
if $x$ factors through $m_0$, and $\nu^{\pm}P_x$ factors through
$t_{\pm}$ if $x$ factors through $m_1$.

\begin{lemma}[The theory generated by the diagonal pair]
\label{lem:arithmetic-signed-theory}
Assume that $\PA$ is consistent. The pair $a_0,a_1$ is inseparable
in $\mathscr C_{\PA}$, and the internal theory $t_{\pm}$ is
consistent and essentially incomplete.
\end{lemma}
\begin{proof}
Apply Corollary~\ref{cor:model-pair} with $T=\PA$, $M=\N$, the Turing morphism
$\tau_{\PA}$ and the coproduct isomorphism $\zeta$. On $(\omega,1_\omega)$ the restriction
idempotents, their order and their complements are those of $S_{\PA}$.
Thus $a_0,a_1$ remain inseparable in $\mathscr C_{\PA}$.

By Lemma~\ref{lem:syntactic-total-category} and
Proposition~\ref{prop:st-list-initiality}, $\mathscr C_{\PA}$ satisfies
the categorical hypotheses of Theorem~\ref{thm:free-first-order-adjunction}.
Numerical equality is decidable on $\omega$, which indexes both variables
and atoms. The proof of Lemma~\ref{lem:arithmetic-diagonal-representation}
gives $\PA\vdash\forall n\,\neg(\alpha(n)\land\beta(n))$, so
$A_0$ and $A_1$ are disjoint. Since $t_{\pm}$ is generated by their
positive and negative atomic axioms, Proposition~\ref{prop:finite-support-consistency}
gives $t_{\pm}\wedge(\nu^{\pm})^*t_{\pm}=0$.
Corollary~\ref{cor:signed-first-order-incompleteness} now gives essential
incompleteness.
\end{proof}

Appendix~\ref{app:reading-lean-proofs} gives an arithmetic proof of
consistency for derivations encoded as words in which each rule
application follows its premises.

\begin{corollary}[Arithmetic instance of the extension theorem]
\label{cor:arithmetic-associated-categories}
Assume that $\PA$ is consistent. Let
$u:U\hookrightarrow S^{\pm}$ be any consistent internal sentence
theory containing $t_{\pm}$, and write $t_{\pm}=ui$.
Then
\[
 \Sigma_i:
 \Par(\mathcal B_{\PA}/T_{\pm})
 \longrightarrow
 \Par(\mathcal B_{\PA}/U)
\]
is fully faithful, and is not essentially surjective when $i$ is
proper. Both categories are split Turing categories, and the
theory
\[
 1_U\times u:U\times U\hookrightarrow U\times S^{\pm}
\]
is essentially incomplete in $\Par(\mathcal B_{\PA}/U)$. The partial
Boolean morphism $\widetilde\delta_u:U\times S^{\pm}\rightharpoonup
U\times\Two$ over $U$, true on $1_U\times u$ and false on
$1_U\times(\nu^{\pm})^*u$, has no total extension.

Let $\mathscr R_{\PA}[U]$ be the full restriction subcategory of
$\Par(\mathcal B_{\PA}/U)$ on the objects
$U\times X\to U$, for $X$ in $S_{\PA}$.
It is a recursion category, with
$\Split(\mathscr R_{\PA}[U])\simeq\Par(\mathcal B_{\PA}/U)$.
The functor
\[
 S_{\PA}\longrightarrow\mathscr R_{\PA}[U],\qquad
 X\longmapsto(U\times X\to U),\qquad
 f\longmapsto1_U\times f
\]
is faithful and sends $\tau_{\PA}$ to $1_U\times\tau_{\PA}$,
a Turing morphism in $\mathscr R_{\PA}[U]$.
\end{corollary}
\begin{proof}
Lemma~\ref{lem:syntactic-total-category} supplies regularity,
disjoint stable finite coproducts, and the partial inverses of
monomorphisms. The syntax of Theorem~\ref{thm:syntactic-generated-theory}
is stable under parameters. By Proposition~\ref{prop:st-list-initiality},
$\mathcal B_{\PA}$ has parameterized lists. For any $P$ and any axiom
subobject $A\hookrightarrow P\times S^{\pm}$ over $P$, apply
the \hyperref[par:initial-lists]{criterion of Appendix~\ref*{app:categorical-hypotheses}}
in $\mathcal B_{\PA}/P$ to the rule objects of
Appendix~\ref{app:first-order-derivations}. The nullary rule object
is $(P\times L)+A$, with $L$ the object of logical axiom instances.
This gives the required initial derivation algebra over $P\times\Fm^{\pm}$.

Let $v_0$ be the variable with code $0$. The equality axiom
\eqref{eq:hilbert-reflexivity} gives $v_0=v_0$. Generalization gives
the closed theorem $\forall v_0\,(v_0=v_0)$ of $t_{\pm}$. Its code
$\lambda:1\to S^{\pm}$ factors as $t_{\pm}\lambda_{\pm}$ for a point
$\lambda_{\pm}:1\to T_{\pm}$. Since $t_{\pm}=ui$, the composite
$\lambda_U=i\lambda_{\pm}:1\to U$ is a point of the extension.
Theorem~\ref{thm:theory-extension} gives the assertions about $\Sigma_i$.
Lemma~\ref{lem:arithmetic-signed-theory} gives consistency of $t_{\pm}$
and inseparability of $a_0,a_1$. By the two signed axioms,
$\theta^{\pm}m_0$ and $\nu^{\pm}\theta^{\pm}m_1$ both factor through $t_{\pm}$.
The final assertion of Theorem~\ref{thm:associated-incompleteness}
therefore gives essential incompleteness of $1_U\times u$ and
rules out a total extension of $\widetilde\delta_u$.
Lemma~\ref{lem:partial-slice-turing} gives the Turing morphism and the
equivalence with the restriction idempotent completion. Pullback along
$\lambda_U$ recovers each $f$ from $1_U\times f$ up to the
canonical isomorphisms, so the functor from $S_{\PA}$ is faithful.
\end{proof}

\section{Miller sequences and essential incompleteness}\label{sec:miller}

Each binary representation of a Miller sequence $a:\N\to[0,1]$
computes a separator of the index sets
$L_a=\{n:a(n)<1/2\}$ and $R_a=\{n:a(n)>1/2\}$. No single set
separating $L_a$ and $R_a$ is decidable by one program from every
representation of $a$. Adjoin to the theory of real closed ordered fields
the rational bounds on constants denoting the coordinates of $a$.
Every consistent extension in the same language is incomplete if one
oracle program semidecides its axioms from every representation of $a$.

Let $2^{\N}=\{0,1\}^{\N}$ be Cantor space, the set of infinite binary
sequences with the product topology of the discrete space $\{0,1\}$.
Fix a recursive bijection $\langle-,-\rangle:\N^2\to\N$ and an
acceptable enumeration $(\Phi_e^p)_{e\in\N}$ of partial numerical
oracle computations, where $p\in2^{\N}$. Tuple inputs and outputs use
fixed recursive codings. Let $(q_j)_{j\in\N}$ be a recursive enumeration
of the rationals. An oracle program with index $d\in\N$
\emph{computes a real $r$ from $p$}
if $\Phi_d^p(k)$ is defined and
$|q_{\Phi_d^p(k)}-r|<2^{-k}$ for every $k\in\N$.
Give $Q=[0,1]^{\N}$ its product topology and define
\[
 \rho:2^{\N}\longrightarrow Q,\qquad
 \rho(p)(n)=\sum_{j\geq0}p(\langle n,j\rangle)2^{-j-1}.
\]
For each $n$, the subsequence $j\mapsto p(\langle n,j\rangle)$
is a binary expansion of $\rho(p)(n)$.
A \emph{binary representation} of $z\in Q$ is a sequence
$p\in2^{\N}$ with $\rho(p)=z$. Write
$P_z=\rho^{-1}(\{z\})$ for the set of these representations.
The map $\rho$ is continuous and onto, so every $P_z$ is nonempty
and compact.

Miller's fixed-point argument uses names of points in the computable
metric space $Q$ \cite[Lemma~6.2, proof of Theorem~6.3 and the following paragraph]{Miller2004}.
For binary representations, Bauer and Hanson associate to each
$z\in Q$ and program index $d$ a closed interval $J_d(z)\subseteq[0,1]$.
If program $d$ computes $r\in[0,1]$ from every $p\in P_z$, then
$J_d(z)=\{r\}$. Their fixed point is a sequence $a\in Q$ with
$a(d)\in J_d(a)$ for every $d$
\cite[pp.~6--10, (2.2), Definition~2.1 and proof of Theorem~2.2]{BauerHanson}.
Thus for every $d\in\N$ and $r\in[0,1]$,
\begin{equation}\label{eq:miller-property}
 \left[
  (\forall p\in P_a)(\forall k\in\N)(\exists j\in\N)\;
  \bigl(\Phi_d^p(k)\mathord\downarrow=j
       \ \land\ |q_j-r|<2^{-k}\bigr)
 \right]\ \Longrightarrow\ a(d)=r.
\end{equation}
Such an $a$ is called a \emph{Miller sequence}. The program index $d$
is fixed. The rational approximation $q_j$ may depend on both the
representation $p$ and the precision $k$.

\subsection{Computation independent of the binary representation}
\label{sec:miller-category}

\begin{lemma}\label{lem:miller-unanimity}
There is an oracle program with index $u$ such that for every $z\in Q$,
$p\in P_z$ and $e,n,m\in\N$,
\[
 \Phi_u^p(\langle e,n\rangle)\mathord\downarrow=m
 \quad\Longleftrightarrow\quad
 (\forall p'\in P_z)\;\Phi_e^{p'}(n)\mathord\downarrow=m.
\]
Write $\tau_z:\N^2\rightharpoonup\N$ for the partial function
so defined on pairs $(e,n)$.
\end{lemma}
\begin{proof}
For a finite binary sequence $\sigma$, let $[\sigma]$ be the set of its
infinite extensions, a cylinder in Cantor space. For fixed $e,n,m$, finite halting computations
enumerate cylinders whose union is
$\{p'\in2^{\N}:\Phi_e^{p'}(n)\mathord\downarrow=m\}$.
Let $H^t_{e,n,m}$ be the finite union enumerated by stage $t$, starting
with $H^0_{e,n,m}=\varnothing$, and put
\[
 K^t_{e,n,m}=\rho(2^{\N}\setminus H^t_{e,n,m}).
\]
To compute $K^t_{e,n,m}$, refine the listed cylinders to a common
length, using length zero for the empty list. The remaining cylinders
of that length form the complement. The image of each remaining
cylinder $[\sigma]$ is a finite union of closed dyadic boxes in $Q$.
Indeed, on each coordinate $i$ affected by $\sigma$, fill the
unspecified digits through the largest $j$ with
$\langle i,j\rangle<|\sigma|$. Each filling gives a closed dyadic
interval on that coordinate. Take products of the resulting intervals,
leaving unaffected coordinates unrestricted. This gives a finite list
of boxes for $K^t_{e,n,m}$, uniformly in $e,n,m,t$.

Given $p\in P_z$, put
\[
 b_{i,N}(p)=\sum_{j<N}p(\langle i,j\rangle)2^{-j-1}.
\]
Then $b_{i,N}(p)\le z(i)\le b_{i,N}(p)+2^{-N}$. For $\lambda\in\mathbb Q$,
\[
 \begin{aligned}
 \lambda<z(i)&\iff(\exists N)\ \lambda<b_{i,N}(p),\\
 z(i)<\lambda&\iff(\exists N)\ b_{i,N}(p)+2^{-N}<\lambda .
 \end{aligned}
\]
These tests work with either expansion of a dyadic coordinate. They
semidecide $z\notin K^t_{e,n,m}$ by searching for a violated bound
in every listed box. The test succeeds immediately if the list is empty.

By definition, $z\notin K^t_{e,n,m}$ exactly when $P_z\subseteq H^t_{e,n,m}$.
The sets $H^t_{e,n,m}$ are open and increase with $t$. By compactness,
some stage satisfies this inclusion if and only if
$\Phi_e^{p'}(n)\mathord\downarrow=m$ for every $p'\in P_z$. Dovetail the tests over $m,t$ and return
the first successful $m$. Since $P_z$ is nonempty, at most one $m$
can succeed.
\end{proof}

Fix a Miller sequence $a$. The objects of $\mathcal E_a$ are generated from $\N$ by binary
Cartesian products and disjoint unions. Fix for each object $X$ a
recursive bijection $\gamma_X:X\to\N$. Take $\gamma_{\N}=1_{\N}$
and $\gamma_{X\times Y}(x,y)=\langle\gamma_X(x),\gamma_Y(y)\rangle$.
For $X+Y$, code the left summand by $2\gamma_X(x)$ and the right
summand by $2\gamma_Y(y)+1$.
For a partial function
$f:X\rightharpoonup Y$, write $\widehat f=\gamma_Y f\gamma_X^{-1}$.
Then
\[
 f\in\mathcal E_a(X,Y)
 \quad\Longleftrightarrow\quad
 (\exists e\in\N)(\forall p\in P_a)(\forall n\in\N)\;
       \Phi_e^p(n)\simeq\widehat f(n).
\]
Here $u\simeq v$ means that both sides are undefined or both are
defined with the same value. Thus a single index must compute the
entire partial function from each representation of $a$. Two morphisms
are equal when their partial functions are equal.

\begin{proposition}\label{prop:miller-category}
The category $\mathcal E_a$ is a locally connected recursion category
with ranges, binary restriction coproducts, and finite compatible joins.
It satisfies weak choice, and $\tau_a:\N\times\N\rightharpoonup\N$
is a Turing morphism.
\end{proposition}
\begin{proof}
Composition of the representing programs gives the same composite
partial function for every binary representation of $a$.
The projections and coproduct injections are recursive. To pair two
morphisms, run both programs and pair their outputs when both halt.
To copair morphisms, run the program selected by the summand tag.
These operations give the restriction products and coproducts. For $f\in\mathcal E_a(X,Y)$, compute
$\bar f$ at $x\in X$ by running a program for $f(x)$ and returning $x$
if it halts. To compute $\ran(f)$ at $y\in Y$, dovetail the computations $f(x)$ over all coded inputs $x$ and
return $y$ when one returns $y$. Different representations may yield different preimages in this search.
For every representation it returns $y$ exactly when $y\in\im(f)$. Thus $\ran(f)$ belongs to $\mathcal E_a$; its leastness and
agreement law follow from those of set-theoretic images.
Dovetailing compatible computations gives their union;
compatibility ensures that the output is independent of which
computation finishes first. These operations also give zero morphisms and
the prodominical law $f\times0=0$.

For every input $x$, the singleton partial identity $1_{\{x\}}$ is
recursive. The only restriction idempotents below it are zero and itself,
so it is connected. Two partial functions agreeing on every singleton
agree on their domains and values. Thus the category is locally connected.
A partial monomorphism here is injective on its domain of definition: a failure of
injectivity would be detected by two recursive constant morphisms. For an
injective morphism $f$, the same preimage search returns the unique $x$
with $f(x)=y$. Its output is consequently independent of the representation and
gives the partial inverse. This proves weak choice.

By Lemma~\ref{lem:miller-unanimity}, a single oracle program computes
$\tau_a$ from every $p\in P_a$, so $\tau_a$ is a morphism of $\mathcal E_a$.
Let $f:X\times\N\rightharpoonup\N$ be a morphism of $\mathcal E_a$,
and let $d$ be an index representing $f$ from every $p\in P_a$.
The parameter theorem for oracle programs gives a total recursive map
$s_d:\N\to\N$ with
\[
 \Phi_{s_d(v)}^p(n)\simeq\Phi_d^p(\langle v,n\rangle)
 \qquad(v,n\in\N,\ p\in2^{\N}).
\]
Put $p_f=s_d\gamma_X:X\to\N$. For $x\in X$, the specialized program
with index $p_f(x)$ computes the partial function $f(x,-)$ from every
$p\in P_a$, with the same domain and values. Lemma~\ref{lem:miller-unanimity}
therefore gives $f=\tau_a(p_f\times1_{\N})$.
Finally, the chosen recursive codings make the category isotypical.
\end{proof}

For $p\in P_a$, let $\mathrm{Rec}^{p}$ be the recursion category on
the same numerical objects, with partial $p$-recursive functions as
morphisms. The identity interpretation of partial functions defines a
faithful range functor $J_p:\mathcal E_a\to\mathrm{Rec}^{p}$.
It also preserves restriction products and finite compatible joins.
Write $\mathcal K_p=\operatorname{Split}(\mathrm{Rec}^{p})$ and let
$I_p:\mathrm{Rec}^{p}\to\mathcal K_p$ be the full inclusion.
This inclusion is a range functor.
A presentation of $\mathcal K_p$ has $p$-c.e. subsets of the
numerical objects as objects and partial $p$-recursive functions between
these carriers as morphisms. A restriction idempotent splits through its
$p$-c.e. domain of definition.
Ranges are the partial identities on images.

If $c,c':X\rightharpoonup X$ are complementary restriction
idempotents in $\mathcal E_a$, let $i_0,i_1:X\to X+X$ be the
coproduct injections. Propositions~\ref{prop:miller-category}
and~\ref{prop:disjoint-joins} give a total morphism
$\ell_c=(i_1c)\vee(i_0c'):X\to X+X$ with $\ell_cc=i_1c$ and
$\ell_cc'=i_0c'$.
Since $(I_pJ_p)(1_{\N})\ne0$, each composite
$I_pJ_p$ satisfies the hypotheses of Corollary~\ref{cor:source-conditionals}.
For $X=\N$, define the recursive bijection $\zeta:\N\to\N+\N$ by
$\zeta(2n)=i_0(n)$ and $\zeta(2n+1)=i_1(n)$. Applying that corollary with $\zeta$ gives inseparable
restriction idempotents that are the partial identities on the sets
\begin{equation}\label{eq:miller-diagonal-pair}
 A_i=\{e:\tau_a(e,e)\mathord\downarrow=m
                   \text{ for some }m\equiv i\pmod2\},
 \qquad i=0,1.
\end{equation}

\subsection{The index sets below and above \texorpdfstring{$1/2$}{1/2}}
\label{sec:miller-cuts}

The partial identities on $L_a$ and $R_a$ belong to $\mathcal E_a$
by the two finite-prefix tests in Lemma~\ref{lem:miller-unanimity}
with bound $1/2$.

\begin{lemma}\label{lem:miller-cut-reduction}
There is a total recursive map $h:\N\to\N$ such that
\[
 h^{-1}(L_a)=A_0,\qquad h^{-1}(R_a)=A_1.
\]
\end{lemma}
\begin{proof}
Fix $e\in\N$. We shall construct a computable function $r_e$ on $Q$
and use the Miller property to obtain $r_e(a)$ at a specified coordinate of $a$.
For $i=0,1$, the finite-stage test in Lemma~\ref{lem:miller-unanimity}
gives
\begin{align*}
 U_e^i
 &:=\{z\in Q:\tau_z(e,e)\mathord\downarrow=m
                      \text{ for some }m\equiv i\pmod2\}\\
 &=\bigcup_{\substack{m\equiv i\pmod2\\t\in\N}}
       (Q\setminus K^t_{e,e,m}).
\end{align*}
The two sets are disjoint because $\tau_z(e,e)$ has at most one value.
The complement of a finite union of closed dyadic boxes is a computable
finite union of open rational boxes relative to $Q$, so both sets are
effectively open.

The product topology on $Q$ is induced by the metric
\[
 d_Q:Q\times Q\to[0,1],\qquad
 d_Q(z,w)=\sum_{n\geq0}2^{-n-1}|z(n)-w(n)|.
\]
For a nonempty box restricting finitely many coordinates to closed
rational intervals $I_n$, the distance from $z$ to the box is the
finite sum
$\sum_n2^{-n-1}\operatorname{dist}(z(n),I_n)$ over those coordinates.
Distance to a nonempty finite union is the minimum of these distances.
Define $\delta_{e,m,t}:Q\to[0,1]$ by
$\delta_{e,m,t}(z)=d_Q(z,K^t_{e,e,m})$ when $K^t_{e,e,m}$ is nonempty, and
$\delta_{e,m,t}(z)=1$ when it is empty. In each box formula, replacing
$z(n)$ by $b_{n,N}(p)$ changes the distance by at most
$2^{-N}\sum_{n\geq0}2^{-n-1}=2^{-N}$, since distance to an interval is
$1$-Lipschitz. Taking a finite minimum preserves this error bound.
Thus the distances are computable uniformly in $e,m,t$ from each
$p\in P_z$. They are continuous, and $\delta_{e,m,t}(z)>0$ exactly
when $z\notin K^t_{e,e,m}$.
For each $i\in\{0,1\}$, fix a recursive enumeration
$(m^i_\ell,t^i_\ell)_{\ell\geq0}$ of the pairs $(m,t)\in\N^2$
with $m\equiv i\pmod2$, and define
\[
 g_e^i:Q\to[0,1],\qquad
 g_e^i(z)=\sum_{\ell\geq0}2^{-\ell-1}\delta_{e,m^i_\ell,t^i_\ell}(z).
\]
Since $0\le\delta_{e,m,t}\le1$, the tail from $\ell=N$ onward is at most
$2^{-N}$. Approximating each of the first $N$ distances to within $2^{-N}$
gives a rational approximation to $g_e^i(z)$ with error at most
$2^{1-N}$. This proves computability from every $p\in P_z$, and uniform
convergence gives continuity. The sum belongs to $[0,1]$ and is positive
exactly on $U_e^i$. The computable continuous function
\[
 r_e:Q\to[1/4,3/4],\qquad
 r_e(z)=\frac12+\frac{g_e^1(z)-g_e^0(z)}4
\]
is below $1/2$ exactly on $U_e^0$, and
is above $1/2$ exactly on $U_e^1$.

Given $e,k$ and $p\in2^{\N}$, take $N=k+1$ in the two
approximations to $g_e^i(\rho(p))$. Substituting them in the formula for
$r_e$ gives a rational $v$ with error at most
$2(2^{1-N})/4=2^{-N}=2^{-k-1}<2^{-k}$.
Search for the least $j$ with $q_j=v$. This gives one oracle
program $\Psi$ with
\[
 \bigl|q_{\Psi^p(e,k)}-r_e(\rho(p))\bigr|<2^{-k}
 \qquad(e,k\in\N,\ p\in2^{\N}).
\]
The oracle parameter theorem gives a total recursive $h$ such that
$\Phi_{h(e)}^p(k)=\Psi^p(e,k)$. For $p\in P_a$ these computations
represent the same real $r_e(a)$, so the Miller property gives
$a(h(e))=r_e(a)$.
Together with $a\in U_e^i\Longleftrightarrow e\in A_i$, this proves
the asserted inverse-image equalities.
\end{proof}

\begin{corollary}\label{cor:miller-cuts-inseparable}
The restriction idempotents $1_{L_a},1_{R_a}:\N\rightharpoonup\N$ are inseparable in
$\mathcal E_a$. Every $p\in P_a$ computes a separator
of the underlying sets $L_a,R_a$.
\end{corollary}
\begin{proof}
If complementary restriction idempotents in $\mathcal E_a$ separated
$1_{L_a},1_{R_a}$, their inverse images under $h$ would separate
$1_{A_0},1_{A_1}$, contrary to
Corollary~\ref{cor:source-conditionals} as applied above.
For $p\in P_a$, put $C_p=\{n:p(\langle n,0\rangle)=0\}$. A binary
expansion beginning with $0$ represents a number at most $1/2$,
and one beginning with $1$ represents a number at least $1/2$. Hence
\[
 L_a\subseteq C_p\subseteq\N\setminus R_a
 \qquad(p\in P_a).
\]
One program decides $C_p$ by reading the first digit. If program $d$ ignores its oracle and returns a code for $1/2$ at every precision,
\eqref{eq:miller-property} gives $a(d)=1/2$. Its two binary
expansions $0.0111\ldots$ and $0.1000\ldots$ give representations
whose separators differ at $d$. If a single set $C$ separating $L_a$ and $R_a$ were decided by one
program for every $p\in P_a$, the complementary partial identities
$1_C$ and $1_{\N\setminus C}$ would separate $1_{L_a}$ and $1_{R_a}$ in $\mathcal E_a$.
\end{proof}

Fix $p\in P_a$. If $J_p\tau_a$ were a Turing morphism, Corollary~\ref{cor:source-conditionals},
applied to $I_p:\mathrm{Rec}^{p}\to\mathcal K_p$ and to the
$p$-recursive conditionals for complementary restriction idempotents
in $\mathrm{Rec}^{p}$, would make $1_{A_0},1_{A_1}$ inseparable in
$\mathrm{Rec}^{p}$. The $p$-decidable set $h^{-1}(C_p)$ separates
$A_0,A_1$. Hence $J_p\tau_a$ is not a Turing
morphism, although $\mathrm{Rec}^{p}$ has a Turing morphism.

\subsection{A theory of real closed fields}
\label{subsec:miller-field-theory}

For an object $X$ of $\mathcal E_a$, a subset $D\subseteq X$ is \emph{$\mathcal E_a$-semidecidable} if
its partial identity $1_D$ belongs to $\mathcal E_a$. In the chosen
coding this says
\[
 (\exists e\in\N)(\forall p\in P_a)\quad
 \operatorname{dom}(\Phi_e^p)=\gamma_X(D).
\]
Indeed, a computation with this domain computes the partial identity
if it returns its input whenever it halts.

We use the presentation of $\operatorname{Split}(\mathcal E_a)$
in which such a subset $D\subseteq X$ represents $(X,1_D)$.
For another $\mathcal E_a$-semidecidable subset $E\subseteq Y$,
a morphism $D\rightharpoonup E$ is represented by
a morphism $f:X\rightharpoonup Y$ of $\mathcal E_a$ satisfying
$f=1_Ef1_D$; it is total when $\bar f=1_D$.
Put $\mathcal D_a=\operatorname{Tot}(\operatorname{Split}(\mathcal E_a))$.

\begin{proposition}\label{prop:miller-theory-realization}
The category $\mathcal D_a$ is regular, with finite coproducts that
are disjoint and stable under pullback. Every monomorphism of
$\mathcal D_a$ has a partial inverse in
$\operatorname{Split}(\mathcal E_a)$, and there is a restriction equivalence
\[
 \operatorname{Par}(\mathcal D_a,\operatorname{Mono})
       \simeq\operatorname{Split}(\mathcal E_a).
\]
The category $\mathcal D_a$ has parameterized list objects.
For $V=\N$ and a recursive signature of bounded finite arity, the
syntax and list algebras of Definition~\ref{def:categorical-syntax}
exist in $\mathcal D_a$ and are stable under parameters.
For every axiom subobject of the sentence object, the inference
endofunctor of Theorem~\ref{thm:first-order-theory} has an initial
algebra of finite derivations.
\end{proposition}
\begin{proof}
A singleton is terminal. Products have carriers $C\times D$, and the
equalizer of $f,g:C\to D$ has carrier $\{x\in C:f(x)=g(x)\}$.
Parallel semidecision and numerical equality semidecide these carriers.
The empty carrier and disjoint unions give finite coproducts.
For $f:C\to D+E$, write $i_D,i_E$ for the coproduct injections and put
\[
 C_D=f^{-1}(i_D(D)),\qquad C_E=f^{-1}(i_E(E)).
\]
To semidecide $C_D$ on input $x$, run the program for $f(x)$ and
halt if it returns a value in the left summand. The right summand gives
the corresponding test for $C_E$.
They are disjoint. The inclusions induce an isomorphism
$C_D+C_E\to C$ whose inverse sends $x$ to the summand determined by
$f(x)$. Thus pulling back the coproduct injections along $f$ gives a
coproduct decomposition of $C$.

For $f:C\to D$, semidecide $f(C)$ on input $y$ by dovetailing
$f(x)$ over all coded inputs $x$ until one computation returns $y$.
This gives the image factorization
$C\twoheadrightarrow f(C)\hookrightarrow D$. For a surjection
$e:C\to D$, the kernel pair has carrier
\[
 C\times_D C=\{(x,x')\in C\times C:e(x)=e(x')\}.
\]
Let $p_1,p_2:C\times_D C\to C$ be its projections. If $h:C\to Z$
satisfies $hp_1=hp_2$, then there is a unique $k:D\to Z$ with
\[
 k(y)=h(x)\quad\text{whenever } e(x)=y.
\]
Indeed, on input $y$, dovetail the computations of $e(x)$ until one
returns $y$, then return $h(x)$. The search succeeds exactly on $D$.
Different binary representations of $a$ may yield different witnesses
$x$, but $hp_1=hp_2$ makes the returned value independent of the
witness. Thus $k$ is a morphism of $\mathcal D_a$, and $e$ is the coequalizer
of its kernel pair. Conversely, if $f$ is a regular epimorphism, its
extremality makes the inclusion $f(C)\hookrightarrow D$ an
isomorphism, so $f$ is surjective. For any $g:B\to D$, the projection
$B\times_D C\to B$ is surjective when $e$ is. Hence regular
epimorphisms are stable under pullback, proving regularity.

Morphisms from the terminal singleton detect failure of injectivity, so the monomorphisms
of $\mathcal D_a$ are the injections. For an injection $m:B\to C$,
preimage search computes the partial inverse
$m^\dagger:C\rightharpoonup B$, defined on $m(B)$, with
\[
 m^\dagger m=1_B,\qquad mm^\dagger=1_{m(B)}.
\]
The construction at the beginning of Section~\ref{sec:theory-extensions}
gives the stated restriction equivalence by sending a span
$C\xleftarrow{m}B\xrightarrow{g}D$ to $gm^\dagger:C\rightharpoonup D$.

For every carrier $X$ of $\mathcal D_a$, let $\List X$ consist of the
codes of finite lists of elements of $X$. One oracle program diverges on malformed list codes.
On a list code it runs the semidecision for $X$ on each entry and
halts when all entries have been accepted. Its halting domain is
$\List X$ for every representation of $a$. The recursive nil and cons
operations restrict to these carriers. Let $b:B\to P$ be the carrier of
a list algebra over $P$, with nil section $\epsilon:P\to B$ and cons
operation $\kappa:X\times B\to B$ satisfying $b\kappa=b\pi_2$.
Here $X\times B$ represents $(P\times X)\times_P B$.
On input $(w,l)$, first semidecide $w\in P$ and $l\in\List X$.
For the empty list $[]$ and the list $x::l$ with head $x$ and tail $l$, set
\[
 v(w,[])=\epsilon(w),\qquad v(w,x::l)=\kappa(x,v(w,l)).
\]
Recursion on list length computes $v$ from every representation of $a$.
Since $b\epsilon=1_P$ and $b\kappa=b\pi_2$, induction gives $b v(w,l)=w$.
The two equations determine $v:P\times\List X\to B$ uniquely.

Thus $\mathcal D_a$ is a regular locos. The list construction of
\hyperref[par:initial-lists]{Appendix~\ref*{app:categorical-hypotheses}}
gives the initial syntax and derivation algebras. For a recursive
signature, the term and formula trees have recursive sets of codes.
Testing whether the free-variable list is empty decides the sentence
predicate. Decidable equality on $V=\N$ makes the substitution test of
Proposition~\ref{prop:categorical-substitution} recursive for these codes.

Represent an axiom monomorphism $i_A:A\hookrightarrow S$ by the
inclusion of its image. The image is $\mathcal E_a$-semidecidable,
and $i_A^\dagger$ identifies it with $A$. At each nonlogical axiom
leaf, semidecide membership of its sentence code in that image. At
the other nodes check the logical rule instance and its ordered
premises. Together these tests semidecide the finite derivation codes
from every representation of $a$.

To identify these trees with the paths of Appendix~\ref{app:categorical-hypotheses},
process each node after its children, taking the children in premise order.
Record its constructor or rule instance together with the stack below its premises, as in
Proposition~\ref{prop:st-syntax-initiality} and
Lemma~\ref{lem:syntactic-derivation-initiality}. Conversely, at an
edge of arity $n$ apply the recorded constructor or rule to the last
$n$ trees in order. Induction on the number of nodes processed gives
inverse conversions preserving the constructors and conclusions.
Restrict each program to its source carrier by first running the
semidecision for that carrier.
\end{proof}

\begin{lemma}\label{lem:miller-parameterized-deduction}
Let $X$ be an object of $\mathcal D_a$. The first-order language
with variable object $\N$, equality, and $X$ as its object of
nullary predicate symbols has the syntax and list algebras of
Definition~\ref{def:categorical-syntax}, stable under parameters.
For this language and for every recursive signature covered by
Proposition~\ref{prop:miller-theory-realization}, finite derivation
algebras are also stable under parameters. More precisely, if $P$
is an object of $\mathcal D_a$, $\mathsf{Fm}$ is the formula object,
$S$ is the sentence object, and
$i_A:A\hookrightarrow P\times S$ is an axiom subobject over $P$, the
corresponding inference endofunctor on
$\mathcal D_a/(P\times\mathsf{Fm})$ has an initial algebra.
For every $g:P'\to P$, pullback along $g\times1_{\mathsf{Fm}}$
takes this algebra to an initial algebra for the rules over $P'$ with axiom subobject
$(g\times1_S)^*i_A$.
\end{lemma}
\begin{proof}
For the language with atom object $X$, let $Y$ and $Z$ be term and
formula carriers, respectively. The syntax endofunctor $K$ on $\mathcal D_a^2$
is given by
\[
 K(Y,Z)=(\N,\;Y^2+X+Z+Z^2+\N\times Z).
\]
Its constructors have arity at most two, so
\hyperref[par:initial-lists]{Appendix~\ref*{app:categorical-hypotheses}}
applies with the lists of Proposition~\ref{prop:miller-theory-realization}.
In the numerical realization, check the shape of a formula tree and
semidecide membership in $X$ for each atom label.

For either language, write $L$ for the coproduct of the seven logical
axiom-scheme objects and $R_1,R_2$ for the generalization and
modus-ponens rule objects of Appendix~\ref{app:first-order-derivations}.
Over $P$, their rule objects, including the additional axioms, are
\[
 R_0^P=(P\times L)+A,\qquad R_1^P=P\times R_1,\qquad
 R_2^P=P\times R_2.
\]
For $n=1,2$, let $p_n:R_n\to\mathsf{Fm}^n$ and
$q_n:R_n\to\mathsf{Fm}$ give the ordered premises and conclusion.
In the slice over $P$, these morphisms are
$1_P\times p_n:P\times R_n\to P\times\mathsf{Fm}^n$ and
$1_P\times q_n:P\times R_n\to P\times\mathsf{Fm}$.
The comparison $P\times\mathsf{Fm}^n\to(P\times\mathsf{Fm})^n$
repeats the parameter in each premise. Hence the premise pullback
agrees with the one formed using powers over $P$, as in the proof
of Proposition~\ref{prop:arithmetic-theory-fibers}. For arity zero both
constructions give $(P\times L)+A$. The list construction of
Appendix~\ref{app:categorical-hypotheses} in $\mathcal D_a/P$ therefore
gives an initial derivation algebra with conclusion morphism
$c_P:D_P\to P\times\mathsf{Fm}$.

Represent $i_A$ by its image inclusion. Using the tree representation of Proposition~\ref{prop:miller-theory-realization},
a code in $D_P$ is a pair
$(w,d)$, where $d$ records a tree of rule instances with sentence codes
at its nonlogical axiom leaves. Check the tree shape, the syntactic side conditions and the ordered premises.
In parallel semidecide $w\in P$ and $(w,s)\in\im(i_A)$ for each
nonlogical axiom leaf $s$. In the language with atom object $X$, also
semidecide membership in $X$ for every atom label in the rule instances. If $d$ has
root conclusion $f$, then $c_P(w,d)=(w,f)$.
Over $P'$, a nonlogical axiom with label $s$ is available at $w'\in P'$
exactly when $(g(w'),s)\in\im(i_A)$. The logical rule objects pull
back to $P'\times L$, $P'\times R_1$, and $P'\times R_2$.
Write $D_{P'}$ for the derivation object of these rules.
The morphism
\[
 (P'\times\mathsf{Fm})\times_{P\times\mathsf{Fm}}D_P
       \longrightarrow D_{P'},\qquad
 \bigl((w',f),(g(w'),d)\bigr)\longmapsto (w',d)
\]
is an isomorphism over $P'\times\mathsf{Fm}$. Its inverse computes
$g(w')$ and the root conclusion of $d$. Both programs first
semidecide their source carriers. They preserve each rule application
because they retain its label and its ordered premise trees. Thus the
pulled-back algebra is initial.
\end{proof}

Consider the language of ordered fields with additional constants
$(c_n)_{n\in\N}$. Its symbol carriers are recursive and its arities
are at most two, so Proposition~\ref{prop:miller-theory-realization}
applies. Write $S$ for the object of sentence codes. Choose a ring
numeral $\underline j$ for each integer $j$, recursively in $j$.
In field formulas we abbreviate $\underline{1}$ and $\underline{2}$ by $1$ and $2$.
To a recursive axiomatization of real closed ordered fields adjoin
the following sentences for $n\in\N$, $u\in\mathbb Z$, and positive
integers $v$:
\begin{equation}\label{eq:miller-theory}
 \underline{u}<\underline{v}\,c_n\quad\text{if }u/v<a(n),\qquad
 \underline{v}\,c_n<\underline{u}\quad\text{if }a(n)<u/v.
\end{equation}
Let $\Gamma_a\subseteq S$ be the set of codes of the field axioms and
the bounds in~\eqref{eq:miller-theory}.
From any $p\in P_a$, enumerate the codes of the field axioms and
dovetail the two strict-inequality tests of
Lemma~\ref{lem:miller-unanimity} over all $n,u,v$ with $v>0$.
Whenever a test succeeds, enumerate the code of its sentence. For each $p\in P_a$
this enumerates exactly $\Gamma_a$, so $\Gamma_a$ is
$\mathcal E_a$-semidecidable. Let $T_a$ be the sentence theory
generated by $\Gamma_a$. The real field with $c_n$ interpreted as $a(n)$
is a model of $T_a$.

\begin{theorem}\label{thm:miller-incompleteness}
Let $a$ be a Miller sequence as in~\eqref{eq:miller-property}.
In the language of ordered fields with constants $c_n$ for $n\in\N$,
let $T_a$ be the deductive closure of the axioms for real closed
ordered fields together with the rational bounds in~\eqref{eq:miller-theory}.
For every consistent extension of $T_a$ in the same language with
an $\mathcal E_a$-semidecidable axiom set, the partial identities on its
theorem and refutation sets are inseparable in
$\operatorname{Split}(\mathcal E_a)$.
In particular, every such extension is incomplete.
\end{theorem}
\begin{proof}
The recursive set $S$ of sentence codes is an
object of $\operatorname{Split}(\mathcal E_a)$. Negation and insertion
of a constant into an inequality give recursive total morphisms
\[
 \nu:S\to S,\qquad
 \nu(\ulcorner\varphi\urcorner)=\ulcorner\neg\varphi\urcorner,
 \qquad
 \theta:\N\to S,\qquad
 \theta(n)=\ulcorner 2c_n<1\urcorner.
\]
For a theory $T$ with an $\mathcal E_a$-semidecidable axiom set,
let $A_T\hookrightarrow S$ be its axiom subobject. By
Proposition~\ref{prop:miller-theory-realization}, the inference
endofunctor $H_{A_T}$ has an initial derivation algebra. Pulling its
conclusion morphism $c_{A_T}:D_{A_T}\to\mathsf{Fm}$ back along the sentence
inclusion $S\hookrightarrow\mathsf{Fm}$ gives
$D_{A_T,S}=D_{A_T}\times_{\mathsf{Fm}}S$ with projection
$c_T:D_{A_T,S}\to S$.
Theorem~\ref{thm:first-order-theory} identifies its image with the
sentence theory generated by $A_T$.
Proposition~\ref{prop:miller-theory-realization} supplies a partial
inverse for this image monomorphism in
$\operatorname{Split}(\mathcal E_a)$.
Lemma~\ref{lem:range-regular-image} therefore identifies
$t_T=\ran(c_T)$ with the partial identity on the theorem set in
$\operatorname{Split}(\mathcal E_a)$.
The inverse image $\nu^*t_T$ is the partial identity on the set of
sentence codes whose negations are provable in $T$.

Let $T\supseteq T_a$ be a consistent extension with
$\mathcal E_a$-semidecidable axioms. Every axiom coded in $\Gamma_a$ is derivable in $T$. Replacing the uses of those
axioms in a finite derivation gives $t_{T_a}\le t_T$. For $n\in L_a$, the
code $\theta(n)$ of $2c_n<1$ belongs to $\Gamma_a$. For $n\in R_a$, the
axiom $1<2c_n$ and asymmetry of the strict order give
$\neg(2c_n<1)$.
Thus
\[
 1_{L_a}\le\theta^*t_{T_a}\le\theta^*t_T,\qquad
 1_{R_a}\le\theta^*\nu^*t_{T_a}\le\theta^*\nu^*t_T .
\]
The partial identities on $L_a$ and $R_a$ remain inseparable in
$\Split(\mathcal E_a)$ by
Corollary~\ref{cor:miller-cuts-inseparable}, since the restriction
idempotents and their order on $(\N,1_{\N})$ are those of $\mathcal E_a$.
Consistency gives $t_T\nu^*t_T=0_S$. Corollary~\ref{cor:domain-incompleteness}
applied to $\theta$ now gives inseparability of $t_T,\nu^*t_T$ and
$t_T\vee\nu^*t_T\ne1_S$. If $T$ decided every sentence $2c_n<1$,
the disjoint restriction idempotents $\theta^*t_T$ and
$\theta^*\nu^*t_T$ would cover $\N$. By the two inclusions above
they would separate $1_{L_a}$ from $1_{R_a}$. Thus some $n$ satisfies
\[
 T\nvdash 2c_n<1 \qquad\text{and}\qquad T\nvdash\neg(2c_n<1).
\]
The first assertion excludes $n\in L_a$ and the second excludes
$n\in R_a$. Hence $a(n)=1/2$.
\end{proof}

\subsection{Turing categories associated with the field theories}

Write $\mathscr C_a=\Split(\mathcal E_a)$, and let
$t_a:\mathsf T_a\hookrightarrow S$ be the inclusion of the theorem
codes of $T_a$, with partial identity $t_{T_a}$. A sentence theory $u:U\hookrightarrow S$ in
$\mathcal D_a$ is understood to be closed under the field-language
deduction rules above.

\begin{corollary}\label{cor:miller-associated-categories}
Let $a$ be a Miller sequence, and let $u:U\hookrightarrow S$ be a
consistent internal sentence theory extending $t_a$. The category
\[
 \mathscr C_a[U]=\Par(\mathcal D_a/U,\Mono)
\]
is a Turing category, and its internal theory
\[
 1_U\times u:U\times U\hookrightarrow U\times S
\]
is essentially incomplete. The theorem and refutation subobjects of this family,
$1_U\times u$ and $1_U\times(\nu^*u)$, are inseparable in
$\mathscr C_a[U]$. Let $\delta_u:S\rightharpoonup\Two$ be the
partial Boolean morphism true on $u$ and false on $\nu^*u$, with
restriction represented by $u\vee\nu^*u$. Then
$1_U\times\delta_u:U\times S\rightharpoonup U\times\Two$
has no total extension in $\mathscr C_a[U]$.

If $u':U'\hookrightarrow S$ is another consistent internal
sentence theory and $u=u'i$ for $i:U\hookrightarrow U'$, then
postcomposition induces a fully faithful restriction functor
\[
 \Sigma_i:\mathscr C_a[U]\longrightarrow\mathscr C_a[U'].
\]
This functor is not essentially surjective when $i$ is proper.
\end{corollary}
\begin{proof}
Proposition~\ref{prop:miller-theory-realization} supplies regularity,
disjoint stable finite coproducts, and the partial inverses of
monomorphisms. Lemma~\ref{lem:miller-parameterized-deduction}
gives an initial derivation algebra for every family of field-language
axioms over every parameter object.

Soundness in the real-field model of $T_a$ makes $t_a$ disjoint
from its refutation subobject. The total morphism
$\theta:\N\to S$, $\theta(n)=\ulcorner 2c_n<1\urcorner$,
sends $L_a$ into the theorem codes of $T_a$ and $R_a$ into its
refutation codes, as in the proof of
Theorem~\ref{thm:miller-incompleteness}.
Corollary~\ref{cor:domain-incompleteness} therefore applies to
every consistent internal sentence theory extending $t_a$.
Thus $u$ and $\nu^*u$ are inseparable. Every consistent internal
extension of $u$ also extends $t_a$ and is therefore incomplete.

Equality reflexivity gives a point $\lambda_U:1\to U$ for which
$u\lambda_U:1\to S$ selects the code of $0=0$. Theorem~\ref{thm:associated-incompleteness}
therefore gives essential incompleteness of $1_U\times u$ and excludes
a total extension of $1_U\times\delta_u$. The constant Boolean values true and false on the two summands of
a complementary separator in the slice would define a total extension of
$1_U\times\delta_u$. Lemma~\ref{lem:partial-slice-turing} gives the Turing
category, and Theorem~\ref{thm:theory-extension} gives the assertions
about $\Sigma_i$.
\end{proof}

\section{A recursion category from a three-point space}\label{sec:cosheaves}

A set-valued cosheaf on the three-point space $X$ below is determined,
up to isomorphism, by a diagram of shape $J=(1\leftarrow 0\to 2)$.
From diagrams of this shape in the category of computably enumerable
sets and computable functions we construct a recursion category
$\mathscr R_X$. Its restriction idempotent completion admits a consistent,
essentially incomplete first-order theory. At each endpoint $i=1,2$,
the sets of labels of provable and refutable propositional atoms
are recursively inseparable. Every consistent extension of the endpoint
first-order theory with c.e.\ axioms in the same language leaves a nullary
atom undecided. The propositional fragment has the same property for
extensions in the propositional language.

For a topological space $X$, let $\mathcal O(X)$ be the category
of open sets and inclusions. A \emph{set-valued cosheaf}~\cite[Definition~2.6]{CurryCosheaves}
is a covariant functor $C:\mathcal O(X)\to\mathbf{Set}$ for which
every open cover $(O_\lambda)_\lambda$ of $O$ gives a coequalizer
\[
 \coprod_{\lambda,\mu} C(O_\lambda\cap O_\mu)
 \rightrightarrows \coprod_\lambda C(O_\lambda)
 \longrightarrow C(O).
\]
On the summand $C(O_\lambda\cap O_\mu)$, the two parallel morphisms are
induced by the inclusions into $O_\lambda$ and $O_\mu$, respectively.
The empty cover requires $C(\varnothing)=\varnothing$.

Let $X=\{a,b,c\}$ have the topology of upper sets for the order
$a<c$ and $b<c$, with $a$ and $b$ incomparable.
Its nonempty proper opens are the principal upsets
$U_c=\{c\}$, $U_a=\{a,c\}$ and $U_b=\{b,c\}$.
Each of $U_a$ and $U_b$ has just three open subsets:
the empty set, $U_c$, and the subspace itself.
Thus $X$ is obtained by gluing two copies of the
Sierpi\'nski space along their common open singleton $U_c$.

Let $J$ have objects $0,1,2$ and nonidentity morphisms
$0\to1$ and $0\to2$. The equivalence from set-valued cosheaves
on $X$ to $\mathbf{Set}^J$ sends $C$ to the diagram
\[
 C(U_a)\xleftarrow{C(U_c\hookrightarrow U_a)}
 C(U_c)\xrightarrow{C(U_c\hookrightarrow U_b)}C(U_b).
\]
The center is vertex $0$, and the left and right endpoints are
vertices $1$ and $2$, respectively. The pushout of this diagram in
$\mathbf{Set}$ is $C(X)$ (Proposition~\ref{prop:fork-cosheaves}).

Use the category $\mathcal C_{\mathrm{rec}}$ of
Section~\ref{subsec:numerical-realization}. Its objects are pairs
$C=(m,|C|)$, where $m\ge0$ and the carrier $|C|$ is a c.e.\ subset of $\N^m$.
A morphism $C\to C'$ is a function $|C|\to|C'|$ computed by a
partial recursive program defined on every input in $|C|$.
When the ambient power is fixed, we use the same notation for a
numerical object and its carrier.

Put $\mathcal E=\mathcal C_{\mathrm{rec}}^J$.
An object is a covariant functor $Y:J\to\mathcal C_{\mathrm{rec}}$,
given by the objects $Y_j=Y(j)$, for $j=0,1,2$, and the
morphisms $r_i^Y=Y(0\to i):Y_0\to Y_i$, for $i=1,2$.
A morphism $f:Y\to Z$ is a natural transformation: its components
are morphisms $f_j:Y_j\to Z_j$ of $\mathcal C_{\mathrm{rec}}$ satisfying
$r_i^Zf_0=f_i r_i^Y$.
A \emph{c.e.\ subfunctor} $D\subseteq Y$ has component objects
$D_j=(m_j,|D_j|)$, where $Y_j=(m_j,|Y_j|)$ and
$|D_j|\subseteq|Y_j|$ is c.e.\ for each $j\in\{0,1,2\}$.
The conditions $r_i^Y(|D_0|)\subseteq|D_i|$, for $i=1,2$,
define its morphisms $r_i^D:D_0\to D_i$ by restriction.
The component inclusions give a natural transformation $D\hookrightarrow Y$.
The underlying sets and functions define a functor
$\mathcal E\to\mathbf{Set}^J$. Composing with the quasi-inverse of
the cosheaf equivalence above assigns a set-valued cosheaf to each
object of $\mathcal E$ and a natural transformation to each morphism.

Put
$\mathcal A=\operatorname{Par}(\mathcal E,\operatorname{Mono})$.
By Proposition~\ref{prop:fork-total}, a morphism in $\mathcal E$ is
monic exactly when all its components are injective. Each such morphism
is isomorphic over its codomain to the inclusion of its image:
preimage search computes the inverse at each component.
Thus a partial morphism $Y\rightharpoonup Z$ in $\mathcal A$ is
represented by a c.e.\ subfunctor $D\hookrightarrow Y$ and a
natural transformation $f:D\to Z$. Its restriction is the partial
identity on $D$, and its range is the partial identity on the
subfunctor with components $f_j(D_j)$
(Proposition~\ref{prop:fork-structure}).

Define an object $V:J\to\mathcal C_{\mathrm{rec}}$ of $\mathcal E$
by the following objects $V_j=V(j)$ and morphisms
$r_i^V=V(0\to i)$:
\begin{equation}\label{eq:universal-fork}
 \begin{gathered}
 V_0=\N^4,\qquad V_1=V_2=\N^2,\\
 r_i^V:V_0\to V_i,\qquad r_i^V(k,z,x_1,x_2)=(k,x_i)
 \quad(i=1,2).
 \end{gathered}
\end{equation}
For $A=(m,|A|)$ in $\mathcal C_{\mathrm{rec}}$, put
$m(A)=m$, the dimension of $A$. Thus $|A|\subseteq\N^{m(A)}$,
$m(V_0)=4$, and $m(V_1)=m(V_2)=2$.
Fix recursive numerical encodings of nonempty finite sequences of tuples,
\[
 \operatorname{code}_m:
 \coprod_{n\ge1}(\N^m)^n\xrightarrow{\cong}W_m\subseteq\N
 \qquad(m\ge0),
\]
where each $W_m$ is recursive and the length and entry operations
are recursive. For $A$ in $\mathcal C_{\mathrm{rec}}$, define $A^\#$
to be the dimension-one numerical object with c.e.\ carrier
\[
 |A^\#|=\{\operatorname{code}_{m(A)}(a_1,\ldots,a_n):
                 n\ge1,\ a_1,\ldots,a_n\in |A|\}\subseteq W_{m(A)}.
\]
For $Y\in\mathcal E$, put $(Y^\#)_j=(Y_j)^\#$ and let
$(Y^\#)(0\to i):(Y_0)^\#\to(Y_i)^\#$ apply $r_i^Y$ to each entry
of a word.
Use the isomorphisms
$V\cong V\times V$, $V\cong V+V$, and $V\cong V^\#$ constructed in
Lemma~\ref{lem:fork-frames}. Together with their inverses, they form
a \emph{frame} at $V$~\cite[Section 3]{Heller}.
Let $\mathscr R_X$ be the full subcategory of $\mathcal A$ on the
objects obtained from $V$ by finitely many applications of the chosen
binary restriction products, binary coproducts, and nonempty-word
formation. The frame makes every such object isomorphic to $V$,
so $\mathscr R_X$ is isotypical.

Theorem~\ref{thm:fork-turing} constructs a Turing morphism
$\tau:V\times V\rightharpoonup V$ in $\mathcal A$.
For every object $Y$ of $\mathcal A$ and every morphism
$F:Y\times V\rightharpoonup V$ in $\mathcal A$, there is a
total morphism $p_F:Y\to V$ such that $\tau(p_F\times1_V)=F$.
By fullness this property holds in $\mathscr R_X$ when
$Y$ belongs to $\mathscr R_X$. Together with the inherited
prodominical structure, it makes $\mathscr R_X$ a recursion category.

Every object $Y$ of $\mathcal E$ admits a total morphism $s_Y:Y\to V$ in
$\mathcal A$ with partial inverse $s_Y^\dagger:V\rightharpoonup Y$
satisfying $s_Y^\dagger s_Y=1_Y$ and
$s_Ys_Y^\dagger=\overline{s_Y^\dagger}$
(Lemma~\ref{lem:fork-dominance}). Thus $V$ is a
\emph{universal object} of $\mathcal A$.
Proposition~\ref{prop:fork-recursion} uses these morphisms to give a
restriction equivalence $\Split(\mathscr R_X)\simeq\mathcal A$.
Every idempotent in $\mathcal A$ splits through its image, so the
inclusion also extends to a restriction equivalence
$Q:\operatorname{Kar}(\mathscr R_X)\to\mathcal A$
(Corollary~\ref{cor:fork-karoubi}). We identify $\mathcal E$ with $\Tot(\mathcal A)$.
The formula and derivation objects constructed in $\mathcal E$ thus
give internal theories in $\Split(\mathscr R_X)$ and in
$\operatorname{Kar}(\mathscr R_X)$. If $L$ is a quasi-inverse to
$Q$, choose a counit $QL\cong1_{\mathcal A}$. At each endpoint $i$
its component at an object $Y$ induces an isomorphism $(QLY)_i\cong Y_i$.

\subsection{Complementary restriction idempotents and inseparability}
\label{subsec:fork-complementary-domains}

Let $\zeta:V\to V+V$ be the coproduct isomorphism of
Lemma~\ref{lem:fork-frames}. At each component $j$, the map
$\zeta_j$ sends a tuple to summand $0$ if its first coordinate is even
and to summand $1$ if it is odd. Define complementary restriction idempotents
$\varepsilon^V_0,\varepsilon^V_1:V\rightharpoonup V$ by
\[
 \varepsilon^V_0=\zeta^{-1}(1_V+0_V)\zeta,\qquad
 \varepsilon^V_1=\zeta^{-1}(0_V+1_V)\zeta.
\]
Put $d=\tau\Delta_V:V\rightharpoonup V$,
$a=d^*\varepsilon^V_0$, and $b=d^*\varepsilon^V_1$.
Write $A,B\subseteq V$ for the c.e.\ subfunctors on which $a,b$
are the partial identities, respectively.

Let $e,e'$ be complementary restriction idempotents on $V$ in
$\mathscr R_X$. Write $\mathrm{in}_C:C\hookrightarrow V$ and
$\mathrm{in}_{C'}:C'\hookrightarrow V$ for the inclusions in $\mathcal E$
through which $e,e'$ split in $\mathcal A$.
The component carriers $C_j,C'_j$ are disjoint c.e.\ subsets whose union
is $V_j$ for each $j\in\{0,1,2\}$. Consequently the copairing
$\chi=[\mathrm{in}_C,\mathrm{in}_{C'}]:C+C'\to V$ has bijective components
$\chi_j:C_j+C'_j\to V_j$. Each inverse is
computable by running the membership searches for $C_j$ and $C'_j$ in
parallel and returning the element in the corresponding coproduct
summand. Since $\chi$ is natural, these component inverses define
$\chi^{-1}:V\to C+C'$ in $\mathcal E$.
For the injections $i_0,i_1:V\to V+V$, define
$\ell_e=[i_1\mathrm{in}_C,i_0\mathrm{in}_{C'}]\chi^{-1}:V\to V+V$.
It satisfies $\ell_e e=i_1e$ and $\ell_e e'=i_0e'$ and belongs to
$\mathscr R_X$ by fullness. The full inclusion
$I:\mathscr R_X\hookrightarrow\mathcal A$ is a range functor by
Proposition~\ref{prop:fork-recursion}, and $I(1_V)\ne0$ since $V_0$ is nonempty.
For $h=\zeta d$, the diagonal idempotents of
Corollary~\ref{cor:source-conditionals} are
\[
 h^*(1_V+0_V)=a,\qquad h^*(0_V+1_V)=b.
\]
The corollary therefore gives inseparability of $a,b$ in $\mathscr R_X$.
By fullness the restriction idempotents on $V$, their order, and their
complements are the same in the two categories. Hence $a,b$ are
inseparable in $\mathcal A$ as well.
The category $\mathscr R_X$ is not restriction-equivalent to the
recursion category of partial recursive functions
(Proposition~\ref{prop:fork-distinction}).

\subsection{Evaluation functors}

Let
$\mathcal K_{\mathrm{rec}}=\operatorname{Par}(\mathcal C_{\mathrm{rec}},\operatorname{Mono})$.
Its objects are those of $\mathcal C_{\mathrm{rec}}$. A morphism
$C\rightharpoonup D$ is a partial recursive function $|C|\rightharpoonup|D|$
defined precisely on a c.e.\ subset of $|C|$.
The functor
$\mathsf Q_{\mathrm{num}}:\operatorname{Split}(\mathrm{Rec})\to\mathcal K_{\mathrm{rec}}$
constructed in Proposition~\ref{prop:numerical-structure} is a
restriction equivalence.
For $j\in\{0,1,2\}$, component evaluation defines
\begin{equation}\label{eq:endpoint-functor}
 E_j:\mathcal A\longrightarrow\mathcal K_{\mathrm{rec}},\qquad
 E_j(Y)=Y_j,\qquad
 E_j(Y\xleftarrow{\mathrm{in}_D}D\xrightarrow{f}Z)
   =(Y_j\xleftarrow{(\mathrm{in}_D)_j}D_j\xrightarrow{f_j}Z_j).
\end{equation}
Write $\tau_j=E_j(\tau):V_j\times V_j\rightharpoonup V_j$ for $j=0,1,2$.

\begin{proposition}\label{prop:endpoint}
The covariant functors $E_j$ preserve restrictions, zeros, ranges,
binary restriction products and coproducts, and finite joins of
restriction idempotents.
For $i=1,2$, the functor $E_i$ sends the Turing morphism
$\tau:V\times V\rightharpoonup V$ of Theorem~\ref{thm:fork-turing}
to a Turing morphism $\tau_i:\N^2\times\N^2\rightharpoonup\N^2$
in $\mathcal K_{\mathrm{rec}}$.
\end{proposition}
\begin{proof}
Component evaluation preserves identities, monomorphisms, and
pullbacks in the total categories. Consequently \eqref{eq:endpoint-functor}
is independent of the representative span and preserves partial-map
composition. At vertex $j$, a span represented by $D\hookrightarrow Y$ and
$f:D\to Z$ has restriction the partial identity on $D_j$ and range
the partial identity on $f_j(D_j)$. Zeros use empty subfunctors,
products and coproducts are computed componentwise, and finite
joins of restriction idempotents correspond to componentwise unions.

Use the recursive bijection $\operatorname{encode}_2:\N^2\to\N$,
its inverse $\operatorname{decode}_2:\N\to\N^2$, and the acceptable numbering
$(\varphi_p)_{p\in\N}$ chosen in the construction of $\tau$ in
Appendix~\ref{app:fork-turing}. For $i=1,2$, equation
\eqref{eq:fork-turing-endpoint} gives
\[
 \tau_i((k,p),x)\simeq
 \operatorname{decode}_2\bigl(\varphi_p(\operatorname{encode}_2(x))\bigr)
 \qquad((k,p),x\in\N^2).
\]
Let $Z=(m,|Z|)$ be a numerical object and let
$F:Z\times\N^2\rightharpoonup\N^2$ be a partial morphism with
defining c.e.\ subset $D_F\subseteq |Z|\times\N^2$.
On input $(z,t)\in\N^m\times\N$, wait for
$(z,\operatorname{decode}_2(t))$ to appear in an enumeration of $D_F$,
then compute and encode the value of $F$ there. The parameter theorem
gives a total recursive $s:\N^m\to\N$ such that, for $z\in |Z|$,
\[
 \varphi_{s(z)}
 =\operatorname{encode}_2\circ F(z,-)\circ\operatorname{decode}_2
 :\N\rightharpoonup\N .
\]
Thus $p_F(z)=(0,s(z))$ defines a total morphism
$p_F:Z\to\N^2$ with $\tau_i(p_F\times1_{\N^2})=F$.
\end{proof}

For $i\in\{1,2\}$, let $H_i:J\to\mathcal C_{\mathrm{rec}}$
have component $\{*\}$ at $i$ and empty components elsewhere.
For $Y\in\mathcal E$ and $y\in Y_i$, let $p_y:H_i\to Y$ be the total morphism
whose component at $i$ sends $*$ to $y$. Every total morphism
$H_i\to Y$ has this form for a unique $y\in Y_i$. A partial
morphism from $H_i$ is either total or zero, since $H_i$ has
two restriction idempotents. For a partial morphism $f:Y\rightharpoonup Z$
and a total morphism $p:H_i\to Y$, define
\[
 \Phi_i(Y)=\operatorname{Tot}(\mathcal A)(H_i,Y),\qquad
 \Phi_i(f)(p)=fp\quad\hbox{when }fp\hbox{ is total}.
\]
When $fp$ is zero, $\Phi_i(f)$ is undefined at $p$.
Let $\lvert-\rvert:\mathcal K_{\mathrm{rec}}\to\Pfn$ send a numerical object to its
carrier and a morphism to its underlying partial function.
If $E_i(f)(y)$ is defined, then $fp_y=p_{E_i(f)(y)}$. Otherwise $fp_y=0$.
The bijections $p_y\mapsto y$ thus identify the displayed assignments with
$\lvert-\rvert\circ E_i$, so $\Phi_i:\mathcal A\to\Pfn$ is a functor and
$\Phi_i\cong\lvert-\rvert\circ E_i$ naturally.
For a restriction idempotent $e$ on $Y$, put
\begin{equation}\label{eq:probe-domain}
 |e|_i:=\{y\in Y_i:ep_y=p_y\}
       =\{y\in Y_i:E_i(e)(y)=y\}.
\end{equation}
This is the c.e.\ subset on which $E_i(e)$ is the partial identity.

The morphism $E_0(\tau)$ is not a Turing morphism. For the parameter
object $1$, its universal property would represent each partial recursive
$F:V_0\rightharpoonup V_0$ by a total point $1\to V_0$, using
$1\times V_0\cong V_0$. The total function $F:V_0\to V_0$ given by
$F(k,z,x_1,x_2)=(0,0,z,0)$ cannot equal $\tau_0(P,-)$ for any $P\in V_0$.
Let $D_\tau\hookrightarrow V\times V$ be the domain subfunctor of
$\tau$ constructed in Appendix~\ref{app:fork-turing}.
If $F=\tau_0(P,-)$, totality of $F$ gives $(P,x)\in D_{\tau,0}$
for every $x\in V_0$. Naturality of $D_\tau\to V$ then gives
\[
 r_1^V F(x)=\tau_1(r_1^V P,r_1^Vx).
\]
For fixed $P$, the right-hand side depends only on $r_1^Vx$.
For $x=(0,0,0,0)$ and $x'=(0,1,0,0)$, the images
$r_1^Vx$ and $r_1^Vx'$ agree, whereas
$r_1^V F(x)=(0,0)$ and $r_1^V F(x')=(0,1)$. This contradicts the
displayed equation.

\subsection{Propositional theories and component theorem sets}
\label{subsec:fork-propositional-theories}

Write $A_j=A(j)$ and $B_j=B(j)$ for the components of the disjoint
subfunctors $A,B\subseteq V$ of Section~\ref{subsec:fork-complementary-domains}.
At either endpoint $i=1,2$, the diagonal map $d_i=E_i(d)$ sends
$x$ to $\tau_i(x,x)$ when this value is defined. Put
$h_i=\zeta_i d_i:V_i\rightharpoonup V_i+V_i$.
By Proposition~\ref{prop:endpoint}, the inverse images of the two summand
idempotents are $h_i^*(1_{V_i}+0_{V_i})=E_i(a)$ and
$h_i^*(0_{V_i}+1_{V_i})=E_i(b)$. The respective domains are
\begin{align*}
 A_i&=\{x\in\N^2:d_i(x)\text{ is defined with even first coordinate}\},\\
 B_i&=\{x\in\N^2:d_i(x)\text{ is defined with odd first coordinate}\}.
\end{align*}
These sets are recursively inseparable. Suppose a recursive set $C$
contains $A_i$ and is disjoint from $B_i$. Define the total recursive
function $g:\N^2\to\N^2$ by $g(x)=(1,0)$ for $x\in C$ and
$g(x)=(0,0)$ otherwise. The Turing property of $\tau_i$ with
parameter object $1$ gives a point $p\in\N^2$ with
$\tau_i(p,x)=g(x)$ for every $x$. In particular, $d_i(p)=g(p)$.
If $p\in C$, then $d_i(p)$ has odd first coordinate, so $p\in B_i$.
If $p\notin C$, then $d_i(p)$ has even first coordinate, so $p\in A_i$.
Both cases contradict the choice of $C$.

The category $\mathcal E$ is regular with finite coproducts, and its
images are componentwise images (Proposition~\ref{prop:fork-total}).
Apply the propositional construction of
Appendix~\ref{app:propositional-theories} in this category, with atom
object $V$ and additional axioms determined by $A,B\subseteq V$.

For $j=0,1,2$, let $S_j$ be the set of finite rooted ordered formula trees
with constructors
\[
 \theta_j(x)\quad(x\in V_j),\qquad
 \nu_j(\varphi)\quad(\varphi\in S_j),\qquad
 \varphi\Rightarrow_j\psi\quad(\varphi,\psi\in S_j).
\]
The constructor images are pairwise disjoint. Recursive encodings with
recursive parsing make $S_j$ a recursive numerical carrier, since
$V_j$ is recursive. For $i=1,2$, replacing every atom label $x$ by
$r_i^V(x)$ and retaining the constructors gives a total recursive map
$\sigma_i:S_0\to S_i$. These maps define a functor
$S:J\to\mathcal C_{\mathrm{rec}}$. The constructors commute with
relabeling, so they define morphisms $\theta:V\to S$,
$\nu:S\to S$, and ${\Rightarrow}:S\times S\to S$ of $\mathcal E$.
Define $G:\mathcal E\to\mathcal E$ by
$G(Z)=V+Z+(Z\times Z)$ and $G(f)=1_V+f+(f\times f)$.
Its constructor algebra is $\iota=[\theta,\nu,\Rightarrow]:G(S)\to S$.

\begin{proposition}\label{prop:fork-syntax-initial}
The category $\mathcal E$ has parameterized list objects. The algebra
$\iota$ is initial: for every
$\alpha:G(Z)\to Z$ in $\mathcal E$, there is a unique morphism
$u:S\to Z$ in $\mathcal E$ satisfying $u\iota=\alpha G(u)$.
\end{proposition}
\begin{proof}
For $X\in\mathcal E$, take $\List X=1+X^\#$, with nil the empty
word and cons given by prepending an entry. For a parameter diagram
$Z$ and a list algebra with carrier $q:Y\to Z$ in $\mathcal E/Z$,
write $b:Z\to Y$ for nil and $a:X\times Y\to Y$ for cons, with
$qb=1_Z$ and $qa=q\pi_2$. At vertex $j$ define $v_j:Z_j\times(\List X)_j\to Y_j$ by
\[
 v_j(z,[])=b_j(z),\qquad
 v_j(z,xw)=a_j(x,v_j(z,w)),
\]
where $xw$ has first entry $x$ and tail $w$. Recursion on word length
computes $v_j$. Induction gives $q_j v_j(z,w)=z$ and, by naturality
of $a$ and $b$,
\[
 r_i^Y v_0(z,w)=v_i(r_i^Z z,(\List X)(0\to i)(w))\qquad(i=1,2).
\]
The two recursion equations determine each $v_j$ uniquely. Thus
$Z\times\List X\to Z$, with its nil and cons operations, is the
initial list algebra on $Z\times X\to Z$ in $\mathcal E/Z$.

For a $G$-algebra $\alpha:G(Z)\to Z$, let $u_j:S_j\to Z_j$ evaluate
a formula tree by applying the atom, negation, or implication
operation of $\alpha_j$ after evaluating the immediate subformulas.
For example, if $h_j:Z_j^2\to Z_j$ is its implication operation, then
$u_j(\varphi\Rightarrow_j\psi)=h_j(u_j(\varphi),u_j(\psi))$.
These evaluations are computable by recursion on finite trees.
Induction on the tree and naturality of $\alpha$ give
$r_i^Z u_0=u_i\sigma_i$ for $i=1,2$. The three constructor equations
give $u\iota=\alpha G(u)$ and determine $u$ uniquely.
\end{proof}

The three propositional axiom schemes define morphisms
$\Lambda_1,\Lambda_3:S^2\to S$ and $\Lambda_2:S^3\to S$.
For $\alpha,\beta,\gamma\in S_j$, their components are
\begin{align*}
 \Lambda_{1,j}(\alpha,\beta)
   &=\alpha\Rightarrow_j(\beta\Rightarrow_j\alpha),\\
 \Lambda_{2,j}(\alpha,\beta,\gamma)
   &=(\alpha\Rightarrow_j(\beta\Rightarrow_j\gamma))
     \Rightarrow_j((\alpha\Rightarrow_j\beta)
                         \Rightarrow_j(\alpha\Rightarrow_j\gamma)),\\
 \Lambda_{3,j}(\alpha,\beta)
   &=(\nu_j\beta\Rightarrow_j\nu_j\alpha)
                         \Rightarrow_j(\alpha\Rightarrow_j\beta).
\end{align*}
The morphism
$[\theta|_A,\nu\theta|_B]:A+B\to S$ inserting the positive and negative
atomic axioms is monic: each component is
injective, because the constructors are
injective and the atom and negation constructors have disjoint images.
Its image is the subobject of signed axioms. Put
\[
 \begin{gathered}
 \mathrm{Ax}=S^2+S^3+S^2+A+B,\\
 \lambda=[\Lambda_1,\Lambda_2,\Lambda_3,\theta|_A,\nu\theta|_B]:
                 \mathrm{Ax}\longrightarrow S.
 \end{gathered}
\]
Each element of $\mathrm{Ax}_j$ specifies an axiom instance.
The morphism $\lambda_j$ gives its conclusion.

Write $\pi_1,\pi_2:S^2\to S$ for the projections and put
$\mu=\langle\pi_1,\Rightarrow\rangle:S^2\to S^2$.
For $h:Y\to S$ in $\mathcal E/S$, let $M(Y,h)$ be the pullback
\[
\begin{tikzcd}[column sep=large]
 M(Y,h)\arrow[r,"v_h"]\arrow[d,"w_h"'] &
 Y\times Y\arrow[d,"h\times h"]\\
 S\times S\arrow[r,"\mu"'] & S\times S.
\end{tikzcd}
\]
An element $(p_1,p_2,\alpha,\beta)$ of $M(Y,h)_j$ satisfies
$h_j(p_1)=\alpha$ and $h_j(p_2)=\alpha\Rightarrow_j\beta$.
The conclusion morphism is
$\kappa_h=\pi_2w_h:M(Y,h)\to S$. Define
\[
 \mathsf H:\mathcal E/S\longrightarrow\mathcal E/S,
 \qquad
 \mathsf H(Y,h)=
       (\mathrm{Ax}+M(Y,h),[\lambda,\kappa_h]).
\]
For $f:(Y,h)\to(Y',h')$ over $S$, the equality $h'f=h$ gives a
morphism $M(f):M(Y,h)\to M(Y',h')$ with components
$(p_1,p_2,\alpha,\beta)\mapsto(f_j(p_1),f_j(p_2),\alpha,\beta)$.
Put $\mathsf H(f)=1_{\mathrm{Ax}}+M(f)$. These assignments preserve
identities and composition. The nullary and binary rules of
Appendix~\ref{app:closed-subobjects} are $(R_0,q_0)=(\mathrm{Ax},\lambda)$
and $(R_2,p_2,q_2)=(S^2,\mu,\pi_2)$. There are no unary rules.

At component $j$, write $(D_{\mathrm p})_j$ for the finite ordered
derivation trees. A leaf labeled $\xi\in\mathrm{Ax}_j$ concludes
$\lambda_j(\xi)$. An application of modus ponens to derivations concluding
$\alpha$ and $\alpha\Rightarrow_j\beta$, in that order, concludes
$\beta$. The recursive syntax codes allow us to check the tree shape, the logical
axiom instances and premise matching. Run the membership searches in
$A_j$ or $B_j$ for all signed axiom leaves in parallel. This
semidecides membership in $(D_{\mathrm p})_j$.

Relabel formula parameters by $\sigma_i$ and atomic labels by $r_i^V$.
Since $A,B$ are subfunctors and $\sigma_i$ preserves the constructors,
relabeling preserves rule instances and sends each derivation to one
with the relabeled conclusion. Thus reading the conclusion gives a
morphism $c_{\mathrm p}:D_{\mathrm p}\to S$ of $\mathcal E$. Forming
a leaf and adjoining a modus-ponens root give the algebra
$\delta:\mathsf H(D_{\mathrm p},c_{\mathrm p})\to(D_{\mathrm p},c_{\mathrm p})$
over $S$.

\begin{proposition}\label{prop:fork-proof-initial}
The algebra $\delta$ is initial. For every
$\eta:\mathsf H(Y,h)\to(Y,h)$ in $\mathcal E/S$, there is a
unique morphism $u:D_{\mathrm p}\to Y$ of $\mathcal E$ with
$hu=c_{\mathrm p}$ and $u\delta=\eta\mathsf H(u)$.
\end{proposition}
\begin{proof}
At vertex $j$ define $u_j:(D_{\mathrm p})_j\to Y_j$ by recursion
on derivations. At a leaf with label $\xi$, apply the
$\mathrm{Ax}_j$-summand of $\eta_j$ to $\xi$. At a modus-ponens node with
premise derivations $p_1,p_2$ concluding $\alpha$ and
$\alpha\Rightarrow_j\beta$, apply the other summand to
$(u_j(p_1),u_j(p_2),\alpha,\beta)$. Inductively the first two
entries have the required images under $h_j$, so this tuple belongs
to $M(Y,h)_j$. Since $\eta$ lies over $S$, the value at the node
has image $\beta$. This recursive evaluation is computable and
satisfies $h_j u_j=c_{\mathrm p,j}$. Naturality of $\eta$ shows by
induction on derivations that evaluation commutes with both
transitions. The leaf and modus-ponens equations give
$u\delta=\eta\mathsf H(u)$ and determine $u$ on every derivation.
\end{proof}

Let $T_{\mathrm p}=\im(c_{\mathrm p})\hookrightarrow S$ be the
subfunctor of derivable formulas. Images in $\mathcal E$ are
componentwise by Proposition~\ref{prop:fork-total}, so
$(T_{\mathrm p})_j=c_{\mathrm p,j}((D_{\mathrm p})_j)$.
In $\mathcal A$, the range $t_{\mathrm p}=\ran(c_{\mathrm p})$ is
the partial identity on $T_{\mathrm p}$ by Lemma~\ref{lem:range-regular-image}.

\begin{theorem}\label{thm:fork-proof-presentation}
The subfunctor $T_{\mathrm p}\subseteq S$ is the least c.e.\ subfunctor
containing the logical and signed axioms and closed under modus ponens.
Its component theories are consistent, and its partial identity satisfies
\begin{equation}\label{eq:atomic-inequalities}
 a\le\theta^*t_{\mathrm p},\qquad
 b\le\theta^*\nu^*t_{\mathrm p},\qquad
 t_{\mathrm p}\nu^*t_{\mathrm p}=0_S.
\end{equation}
\end{theorem}
\begin{proof}
By Proposition~\ref{prop:fork-proof-initial} and
Theorem~\ref{thm:least-theorem-subobject} in the regular category
$\mathcal E$, the image of $c_{\mathrm p}$
is the least subobject closed under axiom introduction and modus ponens.
The one-node derivations give morphisms $A\to D_{\mathrm p}$ and
$B\to D_{\mathrm p}$ whose composites with $c_{\mathrm p}$ are
$\theta|_A$ and $\nu\theta|_B$, respectively. This proves the two inequalities.

For consistency, fix $j$ and suppose derivations $p,p'$ conclude
$\varphi$ and $\nu_j\varphi$. Let $L\subseteq A_j$ be the finite
set of labels at positive leaves of either derivation. Assign truth
value $1$ precisely to atoms with labels in $L$, and value $0$ to
all other atoms. Extend this assignment by Boolean negation and
implication. Every positive leaf is true. The label of each negative leaf lies
in $B_j$, which is disjoint from $L$. Thus the atom with that label is
false and its negation is true. The three logical schemes are Boolean tautologies, and
modus ponens preserves truth. Induction on both derivations would
make $\varphi$ and its negation true, a contradiction. Thus
$(T_{\mathrm p})_j\cap\nu_j^{-1}((T_{\mathrm p})_j)=\varnothing$ at every component, which
is $t_{\mathrm p}\nu^*t_{\mathrm p}=0_S$ because restriction operations in
$\mathcal A$ are componentwise.
\end{proof}

A compatible family of c.e.\ theory extensions consists of c.e.\ sets
$T_j\subseteq S_j$ containing $(T_{\mathrm p})_j$ and closed
under modus ponens, with $\sigma_i(T_0)\subseteq T_i$ for $i=1,2$.
Write $T\subseteq S$ for the resulting subfunctor and
$t_T:S\rightharpoonup S$ for its partial identity. Then $t_{\mathrm p}\le t_T$.
At vertex $j$ the refutation set is $\nu_j^{-1}(T_j)$.
The family is consistent precisely when $t_T\nu^*t_T=0_S$,
and all three components are complete precisely when
$t_T\vee\nu^*t_T=1_S$.

\begin{theorem}\label{thm:cosheaf-observation}
Let $T\subseteq S$ be a compatible family of consistent c.e.\ extensions of
$T_{\mathrm p}$. Its theorem and refutation idempotents $t_T,\nu^*t_T$ are
inseparable in $\mathcal A$. At each endpoint $i=1,2$, let
\[
 P_{i,T}=\{x\in\N^2:\theta_i(x)\in T_i\},\qquad
 N_{i,T}=\{x\in\N^2:\nu_i\theta_i(x)\in T_i\}
\]
be the sets of labels of provable and refutable atoms. These are
disjoint, recursively inseparable c.e.\ sets with $A_i\subseteq P_{i,T}$
and $B_i\subseteq N_{i,T}$. Some atom $\theta_i(x)$ is undecided by $T_i$.

Let $\omega\times\omega$ be the object of $\mathrm{Rec}$ with carrier $\N^2$.
For fixed $i$, the assignment $T\mapsto(\omega\times\omega,P_{i,T},N_{i,T})$
defines a covariant functor from the poset of these families under
componentwise inclusion to $\operatorname{Pair}(\mathrm{Rec})$.
It sends each inclusion to the identity on $\omega\times\omega$.
\end{theorem}
\begin{proof}
A complementary pair separating $t_T$ and $\nu^*t_T$ would pull back along
$\theta$ to a complementary pair separating $a,b$, by
$t_{\mathrm p}\le t_T$ and \eqref{eq:atomic-inequalities}.
Indeed, inverse images along total morphisms in $\mathcal A$ preserve
meets, joins, zero and identity. This contradicts the inseparability of $a,b$
(Corollary~\ref{cor:domain-incompleteness}).

At endpoint $i$, write $1_D$ for the partial identity on $\N^2$
defined on $D\subseteq\N^2$. By \eqref{eq:probe-domain},
\[
 E_i(\theta^*t_T)=1_{P_{i,T}},\qquad
 E_i(\theta^*\nu^*t_T)=1_{N_{i,T}}.
\]
Indeed, $P_{i,T}=\theta_i^{-1}(|t_T|_i)$ and
$N_{i,T}=\theta_i^{-1}(|\nu^*t_T|_i)$. These inverse images
are c.e. because $\theta_i$ is total recursive, and consistency
makes them disjoint. Applying $E_i$ to the two signed-axiom
inequalities in \eqref{eq:atomic-inequalities} and using $t_{\mathrm p}\le t_T$ gives
$A_i\subseteq P_{i,T}$ and $B_i\subseteq N_{i,T}$. A recursive
separator of $P_{i,T},N_{i,T}$ would therefore separate $A_i,B_i$.
If $P_{i,T}\cup N_{i,T}=\N^2$, parallel enumeration of the two
sets would decide membership in $P_{i,T}$, giving such a separator.
Hence some $x$ belongs to neither set. Neither $\theta_i(x)$ nor
$\nu_i\theta_i(x)$ belongs to $T_i$.

An inclusion $T\subseteq T'$ gives $P_{i,T}\subseteq P_{i,T'}$
and $N_{i,T}\subseteq N_{i,T'}$. Thus the identity on
$\omega\times\omega$ is a morphism of the indicated pairs, and these
identity maps respect composition.
\end{proof}

\begin{corollary}\label{cor:cosheaf-essential-incompleteness}
At each endpoint $i=1,2$, the propositional theory $(T_{\mathrm p})_i$
is essentially incomplete. Every consistent extension in the same
language with a computably enumerable axiom set leaves an atom undecided.
\end{corollary}
\begin{proof}
Let $U\subseteq S_i$ be the set of theorems of such an extension.
Enumerate finite derivations by dovetailing the tests for axiom
membership and checking modus ponens. Their conclusions enumerate $U$.
Set $T_i=U$ and $T_j=(T_{\mathrm p})_j$ for $j\ne i$.
Each component is consistent. Both transitions start at vertex $0$,
so enlarging the component at $i$ preserves
$\sigma_1(T_0)\subseteq T_1$ and $\sigma_2(T_0)\subseteq T_2$.
Theorem~\ref{thm:cosheaf-observation} now gives an atom undecided by $U$.
\end{proof}

\subsection{First-order theories in the functor category}
\label{subsec:fork-first-order}

Let $N_\Delta=\Delta\N$ be the constant functor on $J$ with value
$\N$ and identity transition morphisms. We use $N_\Delta$ as the
object of variables. For an object $D$ of $\mathcal E$, consider
the first-order language with equality whose only nonlogical symbols
are nullary predicates indexed by $D$. Its terms are variables.

\begin{proposition}\label{prop:fork-first-order-realization}
For every atom object $D\in\mathcal E$, the first-order language above
has a term object $N_\Delta$, a formula object $F_D$ and a sentence
subobject $S_D\hookrightarrow F_D$, with substitution on admissible
inputs as in Appendix~\ref{app:syntax-theories}. The initial syntax
algebra is stable under parameters. For every $Z\in\mathcal E$ and
axiom subobject $\Gamma\hookrightarrow Z\times S_D$, the inference
endofunctor over $Z\times F_D$ has an initial derivation algebra.
For $g:Z'\to Z$, pullback of this derivation algebra along
$g\times1_{F_D}$ gives an initial derivation algebra for
$(g\times1_{S_D})^*\Gamma$.
\end{proposition}
\begin{proof}
With variable object $N_\Delta$ and atom object $D$, the two-sorted
syntax endofunctor is
\[
 K(X,Y)=(N_\Delta,\;X^2+D+Y+Y^2+N_\Delta\times Y).
\]
Proposition~\ref{prop:fork-syntax-initial} supplies the parameterized
lists. The criterion of
\hyperref[par:initial-lists]{Appendix~\ref*{app:categorical-hypotheses}}
applies to $K$. Its initial algebra has term object $N_\Delta$ and
formula object $F_D$. In a target algebra with variable interpretation
$a:N_\Delta\to X$ and equality $e:X^2\to Y$, the term component is $a$
and the formula component interprets equality by $e(a\times a)$.
In a parameter slice the same equation uses the product in that slice.

At vertex $j$, terms are variable names and formulas are finite trees
with atom labels in $D_j$. The transitions fix variable names and
act on atom labels by $r_i^D$. Equality on $N_\Delta$ is decidable, so
Proposition~\ref{prop:categorical-substitution} gives substitution on
admissible inputs. Let $\FV:F_D\to\List N_\Delta$ give the list
of free-variable occurrences. In
$\FV(\forall x\,\varphi)=\del(x,\FV(\varphi))$, deletion removes
every occurrence of $x$ and keeps the other entries in order.
By Definition~\ref{def:sentence-object}, $S_D$ is the inverse image
of the empty list under $\FV$.

Represent $\Gamma\hookrightarrow Z\times S_D$ by its componentwise
image inclusion (Proposition~\ref{prop:fork-total}).
In $\mathcal E/Z$ use the seven logical schemes, generalization, and
modus ponens of Appendix~\ref{app:first-order-derivations}, and
adjoin $\Gamma$ to the nullary rules. Let the component of $D_\Gamma$ at
vertex $j$ consist of pairs $(z,t)$ with $z\in Z_j$ and $t$ a finite
derivation tree whose rules all have parameter $z$. Record $z$ once
for the entire tree. A nonlogical axiom leaf
labeled $\varphi$ requires $(z,\varphi)\in\Gamma_j$.
On well-formed syntax codes, tree shape, premise matching, and the
free-variable and admissibility tests of the logical schemes are
decidable. Membership in $Z_j$, membership in $D_j$ of the atom
labels occurring in the tree and its rule parameters, and membership
in $\Gamma_j$ at the nonlogical leaves are c.e. Run these finitely
many tests in parallel to semidecide the derivation carrier.
The transition along $0\to i$ applies $r_i^Z$ to the parameter and
$r_i^D$ to the atom labels. It preserves the constructors, rule
instances, and membership of the nonlogical leaves in $\Gamma$.
The conclusion morphism sends $(z,t)$ to $(z,\varphi)$, where $\varphi$
is the conclusion at the root. Forming a leaf or adjoining a rule to its
premise trees makes this morphism a derivation algebra. Given any target
algebra, evaluate the tree recursively by its operations, as in
Proposition~\ref{prop:fork-proof-initial}. At each node the values of the
premises lie over their common parameter and their required formulas, so
the target operation applies. Induction gives a computable evaluation
that preserves parameters and conclusions and commutes with both
transitions. The algebra equations determine the value at every node,
so the resulting algebra morphism is unique.

For $g:Z'\to Z$, put $\Gamma'=(g\times1_{S_D})^*\Gamma$.
A tree $t$ at $z'\in Z'_j$ uses the same logical rules, and a
nonlogical leaf $\varphi$ is allowed exactly when
$(g_j(z'),\varphi)\in\Gamma_j$. Thus $(z',t)$ belongs to
$(D_{\Gamma'})_j$ exactly when $(g_j(z'),t)$ belongs to
$(D_\Gamma)_j$. The maps
\[
 (z',t)\longmapsto\bigl(z',(g_j(z'),t)\bigr)
\]
give a computable isomorphism $D_{\Gamma'}\cong Z'\times_Z D_\Gamma$
over $Z'\times F_D$. The inverse forgets the repeated parameter $g_j(z')$.
Both maps commute with the transitions and the derivation constructors,
so this is an isomorphism of algebras. The construction over $Z'$
makes $D_{\Gamma'}$ initial for $\Gamma'$. Thus the pullback of the
algebra on $D_\Gamma$ is initial for $\Gamma'$ as well.
\end{proof}

Take $D=V$. Write $F_{\mathrm f}$ for the formula object,
$s_{\mathrm f}:S_{\mathrm f}\hookrightarrow F_{\mathrm f}$ for
the sentence inclusion, $\nu_{\mathrm f}:S_{\mathrm f}\to S_{\mathrm f}$
for sentence negation, and $\theta_{\mathrm f}:V\to S_{\mathrm f}$
for the nullary atom constructor. Preserving atoms, negation, and
implication defines a monomorphism
$\mathrm{in}_{\mathrm p}:S\hookrightarrow S_{\mathrm f}$.
Let $T_{\mathrm f}^F\hookrightarrow F_{\mathrm f}$ be the formula
theory generated by the atoms with labels in $A$ and the negations
of atoms with labels in $B$. Its sentence theory is
$T_{\mathrm f}=s_{\mathrm f}^*T_{\mathrm f}^F$. By
Proposition~\ref{prop:fork-first-order-realization} and the
componentwise image construction, $(T_{\mathrm f})_j$ consists of
the sentence conclusions of finite proofs from these signed axioms
at vertex $j$.

\begin{proposition}\label{prop:fork-first-order-conservative}
The first-order theory $T_{\mathrm f}$ is consistent and essentially
incomplete in $\mathcal A$. Its restriction to the propositional
language is $T_{\mathrm p}$, that is,
\[
 \mathrm{in}_{\mathrm p}^*T_{\mathrm f}=T_{\mathrm p}.
\]
At either endpoint $i=1,2$, every consistent extension of
$(T_{\mathrm f})_i$ in its first-order language with a c.e.\ axiom set
leaves a nullary atom undecided.
\end{proposition}
\begin{proof}
The components
$(0,0,0,0)$, $(0,0)$, and $(0,0)$ give a global element of $V$.
Composing this point with $\theta$ gives a propositional atom
$p_*:1\to S$. Put
$\top=(p_*\Rightarrow p_*)$. In a one-element structure every equality
is true, and quantification preserves the truth value of its body.
Treating the nullary predicates as propositional atoms gives a
morphism $r:F_{\mathrm f}\to S$. Writing $P_v$ for the first-order atom with label $v$,
define $r$ by
\[
\begin{aligned}
 r(P_v)&=\theta(v),& r(x=y)&=\top,\\
 r(\neg\varphi)&=\nu r(\varphi),&
 r(\varphi\Rightarrow\psi)&=r(\varphi)\Rightarrow r(\psi),\\
 r(\forall x\,\varphi)&=r(\varphi).
\end{aligned}
\]
The clauses commute with transitions and satisfy
$r s_{\mathrm f}\mathrm{in}_{\mathrm p}=1_S$. Induction on formulas gives
\[
 r(\varphi[x:=y])=r(\varphi)
\]
whenever the substitution is admissible.

The subobject $r^*T_{\mathrm p}$ contains each generating positive
atom and the negation of each atom labeled in $B$. It is closed under modus ponens. Since $r(\forall x\,\varphi)=r(\varphi)$,
it is also closed under generalization. The three schemes
\eqref{eq:hilbert-one}--\eqref{eq:hilbert-three} map to the
corresponding propositional schemes. For formula parameters $\varphi,\psi$, put
$\alpha=r(\varphi)$ and $\beta=r(\psi)$. By substitution invariance of $r$, the images of
\eqref{eq:hilbert-instantiation}--\eqref{eq:hilbert-equality}, in
that order, are
\[
 \alpha\Rightarrow \alpha,\qquad
 (\alpha\Rightarrow \beta)\Rightarrow(\alpha\Rightarrow \beta),\qquad
 \top,\qquad
 \top\Rightarrow(\alpha\Rightarrow \alpha).
\]
Each has a finite propositional derivation, uniformly in $\alpha,\beta$.
For example, the first two propositional schemes give
\[
\begin{aligned}
 &\alpha\Rightarrow((\alpha\Rightarrow \alpha)\Rightarrow \alpha),\\
 &\alpha\Rightarrow(\alpha\Rightarrow \alpha),\\
 &\bigl(\alpha\Rightarrow((\alpha\Rightarrow \alpha)\Rightarrow \alpha)\bigr)
   \Rightarrow
   \bigl((\alpha\Rightarrow(\alpha\Rightarrow \alpha))
                   \Rightarrow(\alpha\Rightarrow \alpha)\bigr).
\end{aligned}
\]
Two applications of modus ponens yield $\alpha\Rightarrow \alpha$.
Taking $\alpha\Rightarrow \beta$ or $p_*$ in place of $\alpha$ proves
$(\alpha\Rightarrow \beta)\Rightarrow(\alpha\Rightarrow \beta)$ or $\top$, respectively. The first
propositional scheme and modus ponens applied to $\alpha\Rightarrow \alpha$ give
$\top\Rightarrow(\alpha\Rightarrow \alpha)$.
Leastness of the generated formula theory proves
\[
 T_{\mathrm f}^F\le r^*T_{\mathrm p}.
\]
The inclusion $\mathrm{in}_{\mathrm p}$ preserves the signed axioms, the three propositional
schemes, and modus ponens, so $T_{\mathrm p}\le \mathrm{in}_{\mathrm p}^*T_{\mathrm f}$.
Put $k=r s_{\mathrm f}:S_{\mathrm f}\to S$. Pulling
$T_{\mathrm f}^F\le r^*T_{\mathrm p}$ back along $s_{\mathrm f}$ gives $T_{\mathrm f}\le k^*T_{\mathrm p}$.
Since $k\mathrm{in}_{\mathrm p}=1_S$, this gives $\mathrm{in}_{\mathrm p}^*T_{\mathrm f}\le T_{\mathrm p}$.
The equations defining $r$ give
$k\nu_{\mathrm f}=\nu k$, and hence
\[
 T_{\mathrm f}\wedge\nu_{\mathrm f}^*T_{\mathrm f}
 \le k^*(T_{\mathrm p}\wedge\nu^*T_{\mathrm p})=\bot .
\]

For the construction of Section~\ref{sec:free-first-order-theories},
take the signed axiom subobject $\im(\theta_{\mathrm f}|_A)\vee
\im((\nu_{\mathrm f}\theta_{\mathrm f})|_B)$, with variable object
$N_\Delta$ and atom object $V$. Its generated sentence theory is
$T_{\mathrm f}$, and the preceding calculation proves consistency.
The category $\mathcal E$ is regular and extensive by
Proposition~\ref{prop:fork-total} and has parameterized lists by
Proposition~\ref{prop:fork-syntax-initial}. Its monomorphisms have
partial inverses in $\mathcal A$. Since $A,B$ are inseparable in
$\mathcal A$ by Section~\ref{subsec:fork-complementary-domains},
Corollary~\ref{cor:signed-first-order-incompleteness} gives essential
incompleteness of $T_{\mathrm f}$.

At endpoint $i$, let $U_i\subseteq(S_{\mathrm f})_i$ be the set of
sentence consequences of a consistent c.e.\ axiom set, with
$(T_{\mathrm f})_i\subseteq U_i$. Enumerating finite derivations
and retaining their closed conclusions enumerates $U_i$.
Its inverse image under $(\mathrm{in}_{\mathrm p})_i$ is a consistent
c.e.\ propositional theory containing $(T_{\mathrm p})_i$, since the
inclusion preserves the propositional schemes, modus ponens and
negation. This theory is its own c.e.\ axiom set. By
Corollary~\ref{cor:cosheaf-essential-incompleteness} it leaves an atom
undecided. The corresponding nullary atom and its negation therefore
both lie outside $U_i$.
\end{proof}

For the morphism $k=r s_{\mathrm f}:S_{\mathrm f}\to S$, the inclusion
$T_{\mathrm f}\leq k^*T_{\mathrm p}$ is strict at each endpoint.
Take distinct variables $x,y$ and put $\chi=\forall x\,\forall y\,(x=y)$.
At either endpoint $i$, $k_i(\chi)=\top_i\in(T_{\mathrm p})_i$.
In a structure with two elements, interpret equality as identity and $P_v$ as
true exactly when $v\in A_i$. Since $A_i\cap B_i=\varnothing$, this
structure satisfies all signed axioms at $i$ and falsifies $\chi$.
Soundness gives $\chi\notin(T_{\mathrm f})_i$.

\subsection{Turing categories associated with theory extensions}

\begin{corollary}\label{cor:fork-associated-theories}
Let $t:T_{\mathrm f}\hookrightarrow S_{\mathrm f}$ be the
first-order theory above, and let
$u:U\hookrightarrow S_{\mathrm f}$ be any consistent internal
sentence theory with $t=un$ for a monomorphism
$n:T_{\mathrm f}\hookrightarrow U$. Then
\[
 \mathcal A[T_{\mathrm f}]=\Par(\mathcal E/T_{\mathrm f},\Mono),
 \qquad
 \mathcal A[U]=\Par(\mathcal E/U,\Mono)
\]
are Turing categories, and postcomposition gives the fully
faithful functor
\[
 \Sigma_n:\mathcal A[T_{\mathrm f}]\longrightarrow\mathcal A[U]
\]
of Theorem~\ref{thm:theory-extension}. It is not essentially
surjective when $n$ is not an isomorphism. The theory
\[
 1_U\times u:U\times U\hookrightarrow U\times S_{\mathrm f}
\]
is essentially incomplete in $\mathcal A[U]$. The subobjects $1_U\times u$ and $1_U\times(\nu_{\mathrm f}^*u)$
of $U\times S_{\mathrm f}\to U$ are inseparable.
\end{corollary}
\begin{proof}
Propositions~\ref{prop:fork-total} and
\ref{prop:fork-structure} identify $\mathcal E$ as regular and
extensive and $\mathcal A$ as its split partial-map category.
Proposition~\ref{prop:fork-recursion} identifies
$\mathcal A\simeq\Split(\mathscr R_X)$.
Proposition~\ref{prop:fork-first-order-realization} supplies the
syntax and derivation algebras in the parameter slices.
Lemma~\ref{lem:partial-slice-turing} gives the two Turing categories.
Theorem~\ref{thm:theory-extension} gives full faithfulness of
$\Sigma_n$ and the failure of essential surjectivity for a proper
inclusion $n$.

Every consistent extension of $u$ extends $t$, so
Proposition~\ref{prop:fork-first-order-conservative} gives essential
incompleteness of $u$. The propositional proof of $p_*\Rightarrow p_*$
gives a point $\lambda_T:1\to T_{\mathrm f}$ with
$t\lambda_T=\mathrm{in}_{\mathrm p}\top$. Put
$\lambda_U=n\lambda_T:1\to U$. Since
$u\lambda_U=\mathrm{in}_{\mathrm p}\top$, this is the point of the theorem object
$U$ required for the converse in Theorem~\ref{thm:associated-incompleteness}.
It follows that $1_U\times u$ is essentially incomplete in $\mathcal A[U]$.

Axiom introduction and $t=un$ give
$a\leq\theta_{\mathrm f}^*u$ and
$b\leq\theta_{\mathrm f}^*\nu_{\mathrm f}^*u$, identifying subobjects
with their partial identities. By Corollary~\ref{cor:domain-incompleteness}, $u$ and
$\nu_{\mathrm f}^*u$ are inseparable.
Pullback along $\lambda_U:1\to U$ takes a complementary pair in
$\mathcal E/U$ to a complementary pair in $\mathcal E/1\simeq\mathcal E$,
since finite coproducts are disjoint and stable under pullback.
It takes $1_U\times u$ and $1_U\times(\nu_{\mathrm f}^*u)$ to
$u$ and $\nu_{\mathrm f}^*u$, respectively. A separator in the slice
would therefore give a separator in $\mathcal E$.
\end{proof}

\appendix

\section{Syntax and deductively closed theories}
\label{app:syntax-theories}
\label{app:fork-proofs}

The sentence object is the subobject of formulas whose list of free
variables is empty. For each axiom subobject, the image of the
conclusion morphism on derivations ending in sentences is the
generated sentence theory.

\subsection{Categorical hypotheses and notation}
\label{app:categorical-hypotheses}

Let $\mathcal D$ be a regular category with finite coproducts.
Thus $\mathcal D$ has finite limits, every morphism factors as a
regular epimorphism followed by a monomorphism, and regular
epimorphisms are stable under pullback. The monomorphism in this factorization represents
the image.
For the constructions of syntax and of first-order theories, assume
that finite coproducts are disjoint and stable under pullback. In particular,
a morphism into $X+Y$ decomposes its source as the coproduct of its
inverse images of the two coproduct injections.

Composition is $gf=g\circ f$. Finite products and coproducts are
chosen and parenthesized to the left. Rebracketing uses the canonical
associativity isomorphisms determined by their projections or injections. We suppress terminal factors using the
product unit isomorphisms.
Write $0$ for the initial object, $1$ for the terminal object, and $!_X:X\to1$ for the unique morphism.
For $X\in\mathcal D$, put $X^0=1$, $X^1=X$, and
$X^{n+1}=X^n\times X$ for $n\geq1$.
For $f:X\to Y$, the morphism $f^n:X^n\to Y^n$ is the corresponding
product morphism, with $f^0=1_1$ and $f^1=f$.

Put $\Two=1+1$, with injections
$\mathbf{f},\mathbf{t}:1\to\Two$. Pulling this coproduct back along
$\pi_1:\Two\times\Two\to\Two$ decomposes $\Two\times\Two$ into two copies of
$\Two$. Decomposing each copy as $1+1$ gives the isomorphism
\[
 \gamma=[\langle\mathbf{f},\mathbf{f}\rangle,
          \langle\mathbf{f},\mathbf{t}\rangle,
          \langle\mathbf{t},\mathbf{f}\rangle,
          \langle\mathbf{t},\mathbf{t}\rangle]:
          1+1+1+1\xrightarrow{\cong}\Two\times\Two.
\]
Define $\neg_2=[\mathbf{t},\mathbf{f}]:\Two\to\Two$ and
$\wedge_2,\vee_2:\Two\times\Two\to\Two$ by
\[
 \wedge_2=[\mathbf{f},\mathbf{f},\mathbf{f},\mathbf{t}]\gamma^{-1},
 \qquad
 \vee_2=[\mathbf{f},\mathbf{t},\mathbf{t},\mathbf{t}]\gamma^{-1}.
\]
These morphisms make $\Two$ a Boolean algebra object in $\mathcal D$.
Distributivity expresses each finite power $\Two^n$ as a
coproduct of $2^n$ copies of $1$, indexed by the ordered choices of
$\mathbf{f}$ or $\mathbf{t}$ in each coordinate. These
coproduct injections are jointly epimorphic. On each summand the
copairings give the Boolean operations on the two truth values.
Hence every Boolean algebra identity holds as an equality of morphisms.

For $p:X\to\Two$, let $[p=\mathbf{t}]\hookrightarrow X$ and
$[p=\mathbf{f}]\hookrightarrow X$ be the pullbacks along $p$ of
$\mathbf{t}:1\to\Two$ and $\mathbf{f}:1\to\Two$, respectively.
Denote these inclusions by $i_{\mathbf{t}}$ and $i_{\mathbf{f}}$.
The coproduct hypotheses give the isomorphism
$\delta_p=[i_{\mathbf{t}},i_{\mathbf{f}}]:
[p=\mathbf{t}]+[p=\mathbf{f}]\xrightarrow{\cong}X$.
For branches $f,g:X\to Y$, define the conditional by
\[
 \mathsf{if}(p;f,g)=
 [f i_{\mathbf{t}},g i_{\mathbf{f}}]\delta_p^{-1}:X\to Y.
\]
It is the unique morphism $h:X\to Y$ satisfying
$h i_{\mathbf{t}}=f i_{\mathbf{t}}$ and
$h i_{\mathbf{f}}=g i_{\mathbf{f}}$.

In formulas for morphisms, variables denote generalized elements over
a common parameter object. For variables subject to a pullback
condition, the projections of the pullback give the universal such
family. Equations express equalities of morphisms on these objects. A morphism $c:1\to Y$ used
on a source $X$ denotes $c!_X:X\to Y$.

Fix an object $V\in\mathcal D$ of variable names and a morphism
$\epsilon:V\times V\to\Two$ in $\mathcal D$ such that the square
\[
\begin{tikzcd}
 V\arrow[r,"{!_V}"]\arrow[d,hook,"\Delta_V"'] &
 1\arrow[d,hook,"\mathbf{t}"]\\
 V\times V\arrow[r,"\epsilon"'] & \Two
\end{tikzcd}
\]
is a pullback. Thus $V$ has decidable equality. Its diagonal
is a complemented subobject of $V\times V$, with
complement given by the pullback of $\mathbf{f}:1\to\Two$
along $\epsilon$.
Fix a nonnegative integer $d$. For $0\leq k\leq d$, fix objects
$\mathsf{Fun}_k,\mathsf{Rel}_k\in\operatorname{Ob}(\mathcal D)$ of $k$-ary function and relation symbols, respectively.
Equality is a logical symbol.

Identify $\mathcal D$ with $\mathcal D/1$, and let $P\in\mathcal D$.
Pullback along $!_P:P\to1$ sends $X$ to $\pi_1:P\times X\to P$ and $f$ to
$1_P\times f$. For a nonnegative integer $r$ and an endofunctor $K$ on
$\mathcal D^r$ built from
finite products, coproducts, and constants, form $K_P$ on
$(\mathcal D/P)^r$ using slice products and coproducts and replacing
each constant $X$ by $!_P^*X$. Pullback preserves finite products
and, by the coproduct hypotheses, finite coproducts. For a $K$-algebra $\iota:KA\to A$, the induced algebra in the slice is the composite
\[
 \iota_P:K_P(!_P^*A)\xrightarrow{\sim} !_P^*(KA)
          \xrightarrow{!_P^*\iota} !_P^*A
\]
in $(\mathcal D/P)^r$. An initial $K$-algebra is
\emph{stable under parameters} if $\iota_P$ is initial for every
$P\in\mathcal D$.

\paragraph{Initial algebras from parameterized lists.}
\label{par:initial-lists}
Suppose that every object $X$ of $\mathcal D$ has a parameterized list
object $\List X$, an initial algebra for $Y\mapsto1+X\times Y$
stable under parameters
\cite[Lemma~2.2 and Definition~2.3]{CockettLists}.
Under the standing hypotheses $\mathcal D$ is then a regular locos
(Section~\ref{subsec:intro-generated}). Each slice $\mathcal D/P$ is
again a regular locos, and pullback between slices preserves this
structure \cite[Proposition~2.7]{MaiettiLists}. We construct the initial
syntax algebras of Definition~\ref{def:categorical-syntax} and the
initial derivation algebras of Appendix~\ref{app:closed-subobjects} in
these slices and show that pullback preserves them.

Work in $\mathcal D/P$. Fix an object $F$ and an integer $N\geq0$.
For $0\leq n\leq N$, let $p_n:R_n\to F^n$ and $q_n:R_n\to F$
give the ordered premises and conclusion of a rule of arity $n$.
The inference endofunctor $H$ on $(\mathcal D/P)/F$ sends
$b:B\to F$ to the coproduct of the morphisms
$q_n\pi_1:R_n\times_{F^n}B^n\to F$, where the pullback is taken
along $p_n$ and $b^n$. A morphism over $F$ induces the morphism
between these pullbacks on each summand.

Write $[]$ for the empty list, $[f]$ for a singleton list and
$vw$ for the concatenation of lists $v,w$. Form the internal graph
with vertex object $G_0=\List F$ and edge object
$G_1=\coprod_{n=0}^N (R_n\times\List F)$. If
$p_n(r)=(f_1,\ldots,f_n)$, the edge $(r,s)$ has source and target
\[
 (r,s):s[f_1,\ldots,f_n]\longrightarrow s[q_n(r)].
\]
Maietti constructs the free internal category on a graph and proves
that each graph action extends uniquely to an action of this
category. Her proofs apply in a regular locos
\cite[Section~7, p.~70 and Propositions~7.3 and~7.5]{MaiettiLists}.
Let $C_1$ be the object of morphisms of the free internal category on this graph. The identity paths form
the summand $G_0$ of $C_1$. The other summand is the equalizer of
two morphisms from nonempty edge lists to $\List G_0$. The first deletes
the last entry of the list of targets. The second deletes the first
entry of the list of sources \cite[Definition~7.2]{MaiettiLists}.
Pullback between slices preserves the list operations, this equalizer,
and the coproduct. It therefore preserves the path category, whose
composition concatenates composable paths in the order traversed.
Write $\operatorname{src},\operatorname{tgt}:C_1\to G_0$ for source
and target. Given $\rho:I\to G_0$, let $U=C_1\times_{G_0}I$
be the pullback of $\operatorname{src}$ and $\rho$. Its projections
give a path $p$ and an element of $I$ over the source of $p$.
In the slice over $U$, let $k$ range over the natural numbers object
$\List 1$. Take the prefix of $p$ consisting of its first
$\min(k,\operatorname{length}(p))$ edges, with the identity at its
source as the prefix of length zero. Each prefix is composable.
At the successor step, decompose the remaining edge list into the
empty list or a head and a tail. In the first case the prefix
is unchanged. In the second case append the head edge to it. An equation that holds for the
identity and is preserved by appending an edge therefore holds for
every prefix by induction on $k$. Taking $k=\operatorname{length}(p)$ gives
the equation for $p$.

Pull back $\langle\operatorname{src},\operatorname{tgt}\rangle:C_1\to G_0^2$ along $f\mapsto([],[f])$ to obtain $c:T\to F$. Thus a path $t$
over $f$ starts at $[]$ and ends at $[f]$. In the slice over
$\List F$, prefixing by the parameter $s$ sends a vertex $w$ to
$sw$ and an edge $(r,w)$ to $(r,sw)$. The induced functor on
paths sends $p:w\to w'$ to $\operatorname{pref}_s(p):sw\to sw'$.
Concatenation of prefixes gives
$\operatorname{pref}_v\operatorname{pref}_s=\operatorname{pref}_{vs}$,
since the two functors agree on vertices and edges.

For $p_n(r)=(f_1,\ldots,f_n)$ and $t_i:[]\to[f_i]$, put
$s_i=[f_1,\ldots,f_i]$ for $0\leq i\leq n$, with $s_0=[]$.
Follow $\operatorname{pref}_{s_{i-1}}(t_i):s_{i-1}\to s_i$ in
order and then the edge $(r,[]):s_n\to[q_n(r)]$. Denote the
composite by $\tau_r(t_1,\ldots,t_n)$. For $n=0$ it consists of
the single edge $(r,[])$. These operations give an $H$-algebra on $T$.

For an $H$-algebra on $b:B\to F$, let
$\beta_n:R_n\times_{F^n}B^n\to B$ be its operation of arity $n$.
Write $\beta_r(\vec x)=\beta_n(r,\vec x)$, so that
$b\beta_r(\vec x)=q_n(r)$. Let $\List b:\List B\to\List F$ apply
$b$ to each entry. Reversing the lists in the constructor isomorphism gives
$\List B\cong1+(\List B\times B)$, where the second injection is
$(v,x)\mapsto v[x]$. Under these decompositions $\List b$ is
$1_1+(\List b\times b)$. By extensivity both squares on the
coproduct injections are pullbacks. In particular only $[]$ maps to
$[]$, and iterating the second square $n$ times gives a unique
decomposition of a list over $s[f_1,\ldots,f_n]$ as
$v[x_1,\ldots,x_n]$ with $(\List b)(v)=s$ and $b(x_i)=f_i$.
The edge $(r,s)$ acts on this list by replacing the displayed suffix
with $[\beta_r(x_1,\ldots,x_n)]$. The result lies over $s[q_n(r)]$.
Write $a_B(p,w)$ for the action along a path $p$ starting at
$(\List b)(w)$. For $t$ in $T$, the list $a_B(t,[])$ lies over
$[c(t)]$. The two pullback squares give a unique morphism
$e_B:T\to B$ over $F$ such that $a_B(t,[])=[e_B(t)]$.

Prefixing the input of an edge by $v$ and the edge itself by
$(\List b)(v)$ prefixes its output by $v$. Induction on the prefixes
of $p$ gives
\[
 a_B(\operatorname{pref}_{(\List b)(v)}(p),vw)=v\,a_B(p,w)
 \qquad\bigl(p\text{ starts at }(\List b)(w)\bigr).
\]
Thus, after the first $i$ premise paths in $\tau_r(t_1,\ldots,t_n)$,
the list is $[e_B(t_1),\ldots,e_B(t_i)]$. The last edge gives
$e_B(\tau_r(t_1,\ldots,t_n))=\beta_r(e_B(t_1),\ldots,e_B(t_n))$,
also when $n=0$. Hence $e_B$ is an algebra morphism.

Let $Z$ be the object of paths starting at $[]$. The morphism
$E:\List T\to Z$ composes a list of proof paths in order, prefixing
each path by the conclusions of its predecessors. List reversal lets
us define $E$ recursively by adjoining the last entry.
Set $E([])=1_{[]}$ and, if $E(w):[]\to s$, put
$E(w[u])=\operatorname{pref}_s(u)E(w)$. Induction gives
$(\List c)(w)$ as the target of $E(w)$. Apply the path action
to the algebra $(T,\tau)$. On an edge $(r,s)$ with input
$w=v[t_1,\ldots,t_n]$ and $(\List c)(v)=s$, the output is
$v[\tau_r(t_1,\ldots,t_n)]$. By the recursion for $E$ and
composition of prefixes,
\[
 E\bigl(v[\tau_r(t_1,\ldots,t_n)]\bigr)=(r,s)E(w).
\]
This equation includes $n=0$. Induction on the edges of any path $p$
starting at $(\List c)(w)$ now gives $E(a_T(p,w))=pE(w)$.
Taking $w=[]$ and $p=t$ in $T$ gives $E([e_T(t)])=t$.
Since $E([u])=u$, we have $e_T=1_T$. If $h:T\to B$ is an algebra
morphism, its operation equations give
$(\List h)(a_T(p,w))=a_B(p,(\List h)(w))$ on each edge and hence
on each path. At $w=[]$ and $p=t$ this gives $[h(t)]=[e_B(t)]$.
Thus $h=e_B$, proving initiality. For $g:P'\to P$, pullback
preserves the path category, the pullback defining $T$, prefixing,
and composition. The pulled-back operations therefore give the same
construction for $g^*p_n,g^*q_n$ over $g^*F$, and $g^*T$ is initial
for those rules.

For the syntax endofunctor $K$ of
\eqref{eq:term-functor}--\eqref{eq:formula-functor}, take
$F=1_P+1_P$, where $1_P$ is terminal in $\mathcal D/P$. Write
$\iota_s:1_P\to F$ for the injection of sort $s$ (term or formula).
A summand of the syntax endofunctor with coefficient $B$, input
sorts $s_1,\ldots,s_n$ and output sort $s$ has rule morphisms
$\langle\iota_{s_1},\ldots,\iota_{s_n}\rangle !_B:B\to F^n$
and $\iota_s !_B:B\to F$. At arity zero the premise morphism is $!_B$.
For example, quantification has coefficient $!_P^*V$ and one input
of formula sort, which is also its output sort. For each arity take
the coproduct of the coefficients and the copairings of the premise
and conclusion morphisms. This gives $R_n,p_n,q_n$ for
$0\le n\le\max(d,2)$. By extensivity,
$(\mathcal D/P)/F$ is equivalent to $(\mathcal D/P)^2$, under which
$H$ corresponds to $K_P$. At $P=1$ this gives the initial algebra
for $K$, and pullback gives its initiality over every $P$. The
variable list object is $\List V$.

\paragraph{Lists from syntax.}
\label{par:lists-from-syntax}
Conversely, fix the variable object $V$. For each object $A$, take
the signature whose only nonlogical symbols are nullary predicates
indexed by $1+A$. Suppose its term and formula endofunctor has an initial
algebra stable under parameters. We construct a parameterized list object
for $A$. The term constructor identifies the term object with $V$,
since the term component of the syntax endofunctor is constant at $V$.
In the formula object $F$, let $*:1\to F$ and $\ell:A\to F$
be the nullary predicate constructors on the two summands, and let
$I:F^2\to F$ be implication. The atom $*$ represents the empty list. If $v$ represents a tail,
then $I(\ell(x),v)$ represents the list with head $x$ and that tail.

Write $i_0:1\to1+A$ and $i_1:A\to1+A$ for the coproduct injections,
and put $\chi=[\mathbf f,\mathbf t!_A]:1+A\to\Two$.
Define $(\alpha,\beta):F\to(1+A)\times\Two$ by syntax recursion,
with term component $1_V$. Set $\alpha\ell=i_1$ and
$\alpha=i_0!$ on $*$, equality, negation, implication and
quantification. Set $\beta\circ *=\mathbf t$ and
$\beta I(u,v)=\chi(\alpha(u))\wedge_2\beta(v)$.
On $\ell$, equality, negation and quantification set $\beta=\mathbf f!$.
By Lambek's lemma the syntax algebra is an isomorphism. Its
constructor summands are therefore disjoint, and the pullback of $i_1$
along $\alpha$ is $\ell:A\hookrightarrow F$.
Let $j:L\hookrightarrow F$ be the true fiber of $\beta$.
Its pullback along $I$ is $\ell\times j:A\times L\hookrightarrow F^2$.
Among the remaining constructor summands only $*$ lies in this fiber.
Thus $*$ and $I(\ell\times j)$ induce the two components of an
isomorphism $1+A\times L\xrightarrow{\sim}L$.

For a list algebra $[z,c]:1+A\times Z\to Z$, adjoin a third
component $g:F\to Z$ to the recursion defining $(\alpha,\beta)$.
On the implication summand, project the left argument to $1+A$
and the right argument to $\Two\times Z$. On the summand
with coordinates $(i_1(x),\mathbf t,w)$, use $c(x,w)$.
Use $z$ on the complementary summands and on all other constructors.
Thus $g\circ *=z$. On $A\times L$ we have
$g I(\ell(x),j(v))=c(x,g j(v))$.
These equations make $gj$ a list algebra morphism.
Conversely, any such morphism $h:L\to Z$ extends to
$\bar h:F\to Z$ by $z$ on the false fiber of $\beta$.
The list algebra equations for $h$ give the constructor equations
for $\bar h$ at $*$ and on $\ell\times j$ in the implication
summand. On every other summand the prescribed value is $z$.
Thus $(\alpha,\beta,\bar h)$ satisfies all the recursion
equations, so $\bar h=g$ by initiality and $h=gj$.

For any $B$, pullback along $B\to1$ preserves these products,
coproducts and fibers. The pulled-back syntax algebra is initial
by hypothesis. The same construction and uniqueness proof in
$\mathcal D/B$ therefore apply to every list algebra for
$B\times A\to B$. Hence the list algebra on $B\times L\to B$ is initial in the slice.

\paragraph{Sequential colimits.}
\label{par:initial-chain}
If $\mathcal D$ has sequential colimits commuting with finite limits,
then it has parameterized list objects. For any $X$, the functor
$X\times(-)$ preserves sequential colimits by the finite-limit hypothesis.
A cocone from the sequence $1+Y_n$ to $Z$ consists of a single
morphism $1\to Z$ and a cocone from $Y_n$ to $Z$, since the
connecting morphisms are the identity on the first summand.
It follows that $1+(-)$ preserves these colimits, as does
$J_X(Y)=1+X\times Y$. The colimit of
$0\to J_X0\to J_X^2 0\to\cdots$ is an initial $J_X$-algebra
\cite[pp.~590--593]{Adamek1974}. Sequential colimits in a slice are
computed on underlying objects. Pullback preserves them by the
finite-limit hypothesis, and preserves $0$, finite products and finite
coproducts. It therefore carries the initial chain and its colimit
to the corresponding chain and colimit in the slice.

\subsection{Terms, formulas, and free variables}
\label{app:first-order-syntax}

Goguen, Thatcher, Wagner, and Wright use initial many-sorted algebras
to specify abstract syntax~\cite[Section 2]{GTWW}.
Goguen and Burstall~\cite[Section 4]{GoguenBurstall} apply this method
to the term and sentence sorts of logical languages.
Here the signature objects, syntax objects, and constructor morphisms
lie in $\mathcal D$.

Fiore, Plotkin, and Turi~\cite[Sections 2--4]{FPT} and
Gabbay and Pitts~\cite[Section 6]{GabbayPitts} use initial algebras to describe
binding and substitution.
Katsumata~\cite[Section 2, Example 1(3)]{Katsumata} gives a first-order
signature with an existential quantifier. These treatments identify expressions up to
renaming of bound variables. The syntax defined below retains variable
names, and formula substitution is defined on an admissibility subobject.

Write $\Tm$ and $\Fm$ for the term and formula objects.
Define $K:\mathcal D^2\to\mathcal D^2$ by
$K(X,Y)=\bigl(K_1(X,Y),K_2(X,Y)\bigr)$, where
\begin{align}
 K_1(X,Y)&=V+\coprod_{k=0}^{d}\mathsf{Fun}_k\times X^k,
                                                        \label{eq:term-functor}\\
 K_2(X,Y)&=X^2+\coprod_{k=0}^{d}\mathsf{Rel}_k\times X^k
                  +Y+Y^2+V\times Y.                    \label{eq:formula-functor}
\end{align}
On a morphism $(f,g):(X,Y)\to(X',Y')$, use
$1_V$, $1_{\mathsf{Fun}_k}\times f^k$, $f^2$,
$1_{\mathsf{Rel}_k}\times f^k$, $g$, $g^2$, and $1_V\times g$ on
the respective summands.

\begin{definition}\label{def:categorical-syntax}
A named-variable syntax object for this signature is an initial
$K$-algebra $\iota:K(\Tm,\Fm)\to(\Tm,\Fm)$ stable under parameters.
Fix also the variable-list object $W=\List V$ with initial algebra
$[\nil,\cons]:1+V\times W\to W$ stable under parameters.
\end{definition}

The summands of $K$ give the constructor morphisms
\begin{gather*}
 \eta:V\to\Tm,\qquad f_k:\mathsf{Fun}_k\times\Tm^k\to\Tm,\\
 {\mathsf{eq}}:\Tm^2\to\Fm,\qquad
 r_k:\mathsf{Rel}_k\times\Tm^k\to\Fm,\\
 \neg:\Fm\to\Fm,\qquad
 {\Rightarrow}:\Fm^2\to\Fm,\qquad
 {\forall}:V\times\Fm\to\Fm.
\end{gather*}
The morphism $\eta$ is the variable constructor.
The quantifier constructor $\forall$ is indexed
by $V$. The free-variable and substitution morphisms below specify
which occurrences it binds.
For every $K$-algebra $\alpha:K(X,Y)\to(X,Y)$ there is a unique
$(u,v):(\Tm,\Fm)\to(X,Y)$ making the square
\[
\begin{tikzcd}[column sep=large]
 K(\Tm,\Fm)\arrow[r,"\iota"]\arrow[d,"{K(u,v)}"'] &
 (\Tm,\Fm)\arrow[d,"{(u,v)}"]\\
 K(X,Y)\arrow[r,"\alpha"'] & (X,Y)
\end{tikzcd}
\]
commute. For every $P$, the induced algebra $\iota_P$ has this
universal property in $(\mathcal D/P)^2$.
For a subalgebra inclusion $m:B\hookrightarrow(\Tm,\Fm)$,
initiality gives an algebra morphism $h:(\Tm,\Fm)\to B$.
Then $mh=1_{(\Tm,\Fm)}$ by uniqueness and $hm=1_B$ by monicity. The same
argument applied to $\iota_P$ gives induction in the slice over $P$.

Since interchanging the factors of $V\times V$ preserves its
diagonal, the morphisms $\epsilon(x,y)$ and $\epsilon(y,x)$ have
the same true fiber and hence are equal.
List initiality with parameters gives concatenation
$+\!+:W^2\to W$, membership $\mem:V\times W\to\Two$, and
deletion $\del:V\times W\to W$ by
\begin{align*}
 \nil+\!+w&=w,&
 \cons(y,w)+\!+w'&=\cons(y,w+\!+w'),\\
 \mem(x,\nil)&=\mathbf{f},&
 \mem(x,\cons(y,w))&=\epsilon(x,y)\vee_2\mem(x,w),\\
 \del(x,\nil)&=\nil,&
 \del(x,\cons(y,w))&=
 \mathsf{if}\bigl(\epsilon(x,y);\del(x,w),
                         \cons(y,\del(x,w))\bigr).
\end{align*}
Write $[x]=\cons(x,\nil)$.
Parameterized list induction gives the identities
\begin{align*}
 \mem(x,w+\!+w')&=\mem(x,w)\vee_2\mem(x,w'),\\
 \mem(x,\del(y,w))&=\neg_2\epsilon(x,y)\wedge_2\mem(x,w).
\end{align*}
For the deletion identity at $\cons(z,w)$, on
$[\epsilon(y,z)=\mathbf t]$ we have $y=z$. Thus
$\neg_2\epsilon(x,y)\wedge_2\epsilon(x,z)=\mathbf f$,
and the induction hypothesis gives the equality for the tail.
On $[\epsilon(y,z)=\mathbf f]$ the identity
$\epsilon(x,z)\wedge_2\neg_2\epsilon(x,y)=\epsilon(x,z)$ follows
by the diagonal pullback on the true fiber of $\epsilon(x,z)$.
The right side then reduces to
$\epsilon(x,z)\vee_2\mem(x,\del(y,w))$ by the induction hypothesis.
These two fibers cover $V^3\times W$.

Give $(W,W)$ the $K$-algebra defined by singleton lists at variables,
ordered concatenation at function and relation symbols and equality,
the identity at negation, concatenation at implication, and deletion
at quantification. Its unique algebra morphism from $(\Tm,\Fm)$
defines $\FV_{\Tm}:\Tm\to W$ and $\FV_{\Fm}:\Fm\to W$ by
\begin{align*}
 \FV_{\Tm}(\eta x)&=[x],&
 \FV_{\Tm}(f_k(s,\vec t))&=\FV_{\Tm}(t_1)+\!+\cdots+\!+\FV_{\Tm}(t_k),\\
 \FV_{\Fm}(\mathsf{eq}(u,t))&=\FV_{\Tm}(u)+\!+\FV_{\Tm}(t),&
 \FV_{\Fm}(r_k(s,\vec t))&=\FV_{\Tm}(t_1)+\!+\cdots+\!+\FV_{\Tm}(t_k),\\
 \FV_{\Fm}(\neg\varphi)&=\FV_{\Fm}(\varphi),&
 \FV_{\Fm}(\varphi\Rightarrow\psi)&=\FV_{\Fm}(\varphi)+\!+\FV_{\Fm}(\psi),\\
 \FV_{\Fm}(\forall x\,\varphi)&=\del(x,\FV_{\Fm}(\varphi)).&&
\end{align*}
An empty concatenation is $\nil$. These are lists of free-variable
occurrences; repetitions are retained.

\begin{definition}\label{def:sentence-object}
The sentence object $S$ and its inclusion $j:S\hookrightarrow\Fm$
are given by the pullback
\[
\begin{tikzcd}
 S\arrow[r,hook,"j"]\arrow[d] & \Fm\arrow[d,"\FV_{\Fm}"]\\
 1\arrow[r,"\nil"'] & W.
\end{tikzcd}
\]
\end{definition}
Negation restricts to $\nu:S\to S$ by the equation for
$\FV_{\Fm}(\neg\varphi)$. Existential quantification is the derived morphism
$\exists=\neg\circ\forall\circ(1_V\times\neg):V\times\Fm\to\Fm$.

\subsection{Admissible substitution}
\label{app:substitution}

To construct substitution of one term for one variable, we retain
the original expression together with the recursive result, as in the
structural recursion of Gabbay and Pitts~\cite[proof of Corollary 6.7]{GabbayPitts}. Put $E=V\times\Tm$, with projections
$x:E\to V$ and $t:E\to\Tm$. For an object $Y$, write
$O(Y)=1+Y$, with injections $\fail_Y:1\to O(Y)$ and
$\ok_Y:Y\to O(Y)$. A morphism $g:Y\to Z$ induces
$O(g)=1_1+g$. For a binary operation $h:Y^2\to Y$, let
$\widehat h:O(Y)^2\to O(Y)$ restrict to $\ok_Yh$ on the
$Y\times Y$ summand and to $\fail_Y$ on the other three summands.
Define $\widehat\forall:V\times O(\Fm)\to O(\Fm)$ by
$\fail_{\Fm}\,!_{V\times1}$ on $V\times1$ and $\ok_{\Fm}\forall$ on
$V\times\Fm$.
These coproduct decompositions exist by distributivity.

In $(\mathcal D/E)^2$, use the carriers
\[
 X_T=E\times(\Tm\times\Tm)\longrightarrow E,
 \qquad
 X_F=E\times(\Fm\times O(\Fm))\longrightarrow E.
\]
In each carrier, the first component after the parameter records
the original term or formula. Define a $K_E$-algebra over the
parameter $(x,t)$. Every constructor acts on the original
components by the corresponding syntax constructor. For a variable $v$, the second component is
$\mathsf{if}(\epsilon(v,x);t,\eta v)$. Write $u_i'$ for the second
component of a term argument and $\vec u\,'=(u_1',\dots,u_k')$.
For a function symbol $s$ the result is $f_k(s,\vec u\,')$, and for a
relation symbol $s$ the result is $\ok_{\Fm}r_k(s,\vec u\,')$.
For equality the second component is $\ok_{\Fm}\mathsf{eq}(u_1',u_2')$.
For negation and implication, write $z_i$ for the second component of
a formula argument. The results are $O(\neg)(z_1)$ and
$\widehat{\Rightarrow}(z_1,z_2)$, respectively.

Put $X_{\forall}=V\times\Fm\times E$, with coordinates $(y,\varphi,x,t)$,
and define the quantifier test $\chi_{\forall}:X_{\forall}\to\Two$ by
\[
 \chi_{\forall}(y,\varphi,x,t)=
 \neg_2\mem(x,\FV_{\Fm}(\varphi))
 \vee_2\neg_2\mem(y,\FV_{\Tm}(t)).
\]
At the quantifier the input is $(x,t,y,\varphi,z)$ in
$E\times V\times\Fm\times O(\Fm)$. The test uses the projection
$(x,t,y,\varphi,z)\mapsto(y,\varphi,x,t)$ to $X_{\forall}$. The original
component is $\forall y\,\varphi$ and the result component is
\begin{equation}\label{eq:quantifier-fold}
 \mathsf{if}\left(\epsilon(y,x);
   \ok_{\Fm}(\forall y\,\varphi),
   \mathsf{if}\bigl(\chi_{\forall}(y,\varphi,x,t);
          \widehat\forall(y,z),\fail_{\Fm}\bigr)\right).
\end{equation}

\begin{proposition}\label{prop:categorical-substitution}
The $K_E$-algebra on $(X_T,X_F)$ and parameterized initiality determine morphisms
$a_T:\Tm\times E\to\Tm$ and
$b_F:\Fm\times E\to O(\Fm)$.
Admissibility and formula substitution are defined by the pullback
\[
\begin{tikzcd}
 \Adm\arrow[r,"a_F"]\arrow[d,hook,"i_{\Adm}"'] &
 \Fm\arrow[d,hook,"\ok_{\Fm}"]\\
 \Fm\times E\arrow[r,"b_F"'] & O(\Fm).
\end{tikzcd}
\]
The monomorphism $i_{\Adm}$ is complemented.
\end{proposition}
\begin{proof}
The projections to the original term and formula components preserve
each syntax constructor. Their composite with the unique
$K_E$-algebra morphism into $(X_T,X_F)$ is therefore an endomorphism of the
initial $K_E$-algebra, hence the identity. The result components,
after interchanging the parameter and syntax factors, give $a_T$ and
$b_F$. The pullback of $\fail_{\Fm}$ along $b_F$ complements
$i_{\Adm}$ by extensivity.
\end{proof}

Write $y:X_{\forall}\to V$ for the binder projection.
The morphisms $\forall\times1_E$ and
$\pi=\langle\pi_{\Fm},\pi_E\rangle:X_{\forall}\to\Fm\times E$
send $(y,\varphi,x,t)$ to $(\forall y\,\varphi,x,t)$ and
$(\varphi,x,t)$, respectively.
Let $D_=$ and $D_{\ne}$ be the true and false fibers of $\epsilon(y,x)$
in $X_{\forall}$. Equation~\eqref{eq:quantifier-fold} gives
\begin{equation}\label{eq:admissibility-subobjects}
 (\forall\times1_E)^*\Adm=D_=\;\vee\;
    (D_{\ne}\wedge [\chi_{\forall}=\mathbf{t}]\wedge \pi^*\Adm).
\end{equation}
Here meet is pullback intersection, and the disjoint join is the
coproduct inclusion into $X_{\forall}$. On $D_=$ the substitution
result is $\forall y\,\varphi$. If $i:Z\hookrightarrow X_{\forall}$
represents the second summand, the inclusion $Z\hookrightarrow\pi^*\Adm$ induces
$\widetilde\pi:Z\to\Adm$ with $i_{\Adm}\widetilde\pi=\pi i$.
The result on $Z$ is $\forall\langle y\circ i,a_F\widetilde\pi\rangle$.
When $y\ne x$, the test $\chi_{\forall}$ rejects the substitution
if $x$ occurs free in $\varphi$ and $y$ occurs in $t$.

Write $\varphi[x:=t]$ for the value of $a_F$ on $\Adm$, and $u[x:=t]$ for
$a_T(u,x,t)$. Define
\[
 e_T=\langle\pi_{\Tm},\pi_V,\eta\pi_V\rangle:
          \Tm\times V\to\Tm\times E,
 \qquad
 e_F=\langle\pi_{\Fm},\pi_V,\eta\pi_V\rangle:
          \Fm\times V\to\Fm\times E.
\]
Identity substitution satisfies $a_Te_T=\pi_{\Tm}$ and
$b_Fe_F=\ok_{\Fm}\pi_{\Fm}$. The second equality asserts
that identity substitution is admissible. For substitution at
an absent variable, use the subobjects
\begin{align*}
 N_T&=[\mem(x,\FV_{\Tm}(u))=\mathbf{f}]
                            \hookrightarrow\Tm\times E,\\
 N_F&=[\mem(x,\FV_{\Fm}(\varphi))=\mathbf{f}]
                            \hookrightarrow\Fm\times E.
\end{align*}
On $N_T$, $a_T$ is the term projection. On $N_F$, $b_F$ is
$\ok_{\Fm}$ composed with the formula projection, so substitution
is admissible and fixes the formula.

For identity substitution, induct on terms and formulas in
$\mathcal D/V$, with $x$ as parameter. Take the equalizer of $a_Te_T$ and $\pi_{\Tm}$ on terms and
the equalizer of $b_Fe_F$ and $\ok_{\Fm}\pi_{\Fm}$ on formulas.
For absence, work over $E$. On the complement of $N_T$ take the
whole summand, and on $N_T$ take the equalizer of $a_T$ and the
term projection restricted to $N_T$. On the formula side use the
complement of $N_F$ and the equalizer on $N_F$ of $b_F$ and
$\ok_{\Fm}\pi_{\Fm}$. It suffices to show that the constructors
preserve these subobjects.

At a variable $v$, identity substitution returns $\eta v$ on both fibers of $\epsilon(v,x)$. If $x$ is absent from $[v]$, the equality test is
false and the result is $\eta v$. Absence from a concatenation of
occurrence lists implies absence from each argument. Hence the
induction hypotheses apply to all arguments in the absence case. In the identity case they apply without an occurrence
condition. At a function symbol the constructor applied to the
unchanged terms gives the original term. At equality or a relation
symbol it gives the original formula in the $\ok_{\Fm}$ summand.
Negation and implication send unchanged, successful subformula
results to the original compound formula in the $\ok_{\Fm}$ summand.
On the fiber where the binder equals the replaced variable,
\eqref{eq:quantifier-fold} gives $\ok_{\Fm}(\forall y\,\varphi)$.
For identity substitution with distinct names,
$\FV_{\Tm}(\eta x)=[x]$ and $\mem(y,[x])=\epsilon(y,x)=\mathbf f$ give
$\chi_{\forall}(y,\varphi,x,\eta x)=\mathbf t$.
For an absent variable with distinct names, the deletion identity
gives $\mem(x,\FV_{\Fm}(\varphi))=\mathbf f$ for the body,
so $\chi_{\forall}=\mathbf t$. In both cases with $y\ne x$, the
induction hypothesis gives $z=\ok_{\Fm}(\varphi)$ for the body.
Equation~\eqref{eq:quantifier-fold} therefore gives the result
$\widehat\forall(y,z)=\ok_{\Fm}(\forall y\,\varphi)$.

\subsection{Inference rules and deductively closed subobjects}
\label{app:closed-subobjects}

Aczel~\cite[Propositions 1.1.4 and 1.4.5]{Aczel} describes finitary
inductive closure by the conclusions of finite proofs. We construct
the least subobject closed under a given family of rules.
Let $\mathcal D$ be regular with finite coproducts, and fix an object
$F$ and an integer $N\geq0$. For $0\leq n\leq N$, morphisms
$p_n:R_n\to F^n$ and $q_n:R_n\to F$ specify the ordered premises
and conclusions of the rule instances $R_n$.
The nullary rule instances specify axioms.
For an object $q:Q\to F$ of the slice category $\mathcal D/F$,
form the pullback
\[
\begin{tikzcd}
 B_n(Q,q)\arrow[r,"{b_{n,q}}"]\arrow[d,"{a_{n,q}}"'] &
 Q^n\arrow[d,"q^n"]\\
 R_n\arrow[r,"p_n"'] & F^n.
\end{tikzcd}
\]
Put
\[
 H(Q,q)=\left(\coprod_{n=0}^N B_n(Q,q),\kappa_q\right),\qquad
 \kappa_q=[q_na_{n,q}]_{n=0}^N.
\]
Here $B_0(Q,q)\cong R_0$ since $Q^0=F^0=1$ and $q^0=1_1$.
For a slice morphism $h:(Q,q)\to(Q',q')$, define $B_n(h)$ by
$a_{n,q'}B_n(h)=a_{n,q}$ and
$b_{n,q'}B_n(h)=h^n b_{n,q}$.
The first projection equation gives $\kappa_{q'}H(h)=\kappa_q$
for $H(h)=\coprod_nB_n(h)$. Pullback uniqueness gives the identity
and composition laws.

\begin{definition}\label{def:deductively-closed}
A subobject $m:T\hookrightarrow F$ is closed under these rules if
there is a morphism $\alpha:\coprod_nB_n(T,m)\to T$ with
$m\alpha=\kappa_m$. Equivalently, $(T,m)$ admits an $H$-algebra
structure in $\mathcal D/F$. When $F$ and the rule morphisms specify
a logical calculus, such a subobject is a deductively closed theory
of formulas for that calculus.
\end{definition}

The algebra structure is unique because $m$ is monic. Closure at
arity $n$ means that $q_na_{n,m}$ factors through $m$. At arity
zero this is the factorization of $q_0$ through $m$. If
$h:(T,m)\to(U,u)$ is an inclusion of closed subobjects with algebra
operations $\alpha,\beta$, then
$u h\alpha=\kappa_m=u\beta H(h)$. Since $u$ is monic,
$h\alpha=\beta H(h)$.

The image construction below is an instance of Wi\ss{}mann's lifting of a
factorization system to algebras for an endofunctor preserving its left
class~\cite[Lemma 3.6]{Wissmann}.

\begin{theorem}\label{thm:least-theorem-subobject}
Let $H$ be the inference endofunctor of the rule morphisms
$p_n:R_n\to F^n$ and $q_n:R_n\to F$ for $0\le n\le N$ in a regular
category $\mathcal D$ with finite coproducts. Suppose that
$\delta:H(D,c)\to(D,c)$ is an initial algebra in $\mathcal D/F$.
The image of its conclusion morphism $c:D\to F$ is the least
subobject of $F$ closed under the rules.
\end{theorem}
\begin{proof}
Factor $c=me$ with $e:D\twoheadrightarrow T$ regular epic and
$m:T\hookrightarrow F$ monic. Pullback pasting gives
$B_n(D,c)\cong B_n(T,m)\times_{T^n}D^n$, with $B_n(e)$ the
projection to $B_n(T,m)$. The morphism $e^n$ is a regular
epimorphism, since finite products preserve regular epimorphisms.
At arity zero it is $1_1$. Pullback stability now gives that each
$B_n(e)$ is a regular epimorphism. The coproduct of their kernel-pair
coequalizers is a coequalizer, so $H(e)=\coprod_n B_n(e)$ is a
regular epimorphism.

Writing $|H(D,c)|$ for the underlying object of the slice object,
the equations $c\delta=\kappa_c$ and
$\kappa_mH(e)=\kappa_c$ give the commuting square
\[
\begin{tikzcd}[column sep=large]
 \lvert H(D,c)\rvert\arrow[r,"e\delta"]\arrow[d,two heads,"H(e)"'] &
 T\arrow[d,hook,"m"]\\
 \lvert H(T,m)\rvert\arrow[r,"\kappa_m"']\arrow[ur,dashed,"\alpha"] & F.
\end{tikzcd}
\]
Since $m$ is monic, $e\delta$ coequalizes the kernel pair of $H(e)$.
The regular epimorphism $H(e)$ is its kernel-pair coequalizer, so
there is a unique $\alpha$ with $\alpha H(e)=e\delta$.
Then $m\alpha H(e)=\kappa_m H(e)$, and cancellation gives
$m\alpha=\kappa_m$. Thus the image is closed. If $u:U\hookrightarrow F$ is another
closed subobject, initiality gives an algebra morphism
$v:(D,c)\to(U,u)$, hence $uv=c$. The image factorization gives
a unique $w:T\to U$ with $uw=m$.
\end{proof}

\subsection{First-order theories}
\label{app:first-order-derivations}

Suppose that the finite coproducts of $\mathcal D$ are disjoint and
stable under pullback. Fix the syntax of
Definition~\ref{def:categorical-syntax} with formula object
$F=\Fm$ and sentence inclusion $j:S\hookrightarrow F$.
The propositional axiom schemes are those of
H\'ajek and Pudl\'ak~\cite[0.10, p.~7]{HP}:
\begin{align}
 &\varphi\Rightarrow(\psi\Rightarrow\varphi),
                                                        \label{eq:hilbert-one}\\
 &(\varphi\Rightarrow(\psi\Rightarrow\chi))
   \Rightarrow((\varphi\Rightarrow\psi)
   \Rightarrow(\varphi\Rightarrow\chi)),
                                                        \label{eq:hilbert-two}\\
 &(\neg\psi\Rightarrow\neg\varphi)
   \Rightarrow(\varphi\Rightarrow\psi).
                                                        \label{eq:hilbert-three}
\end{align}
The named-variable quantifier axioms follow
Hirst and Hirst~\cite[Sections 2.11--2.12]{HH}. For equality, we use
their reflexivity and substitutivity principles with terms as
parameters~\cite[Section 3.1]{HH}. Instantiation requires an
admissible substitution. Distribution requires that $x$ not
occur free in $\varphi$. The equality scheme requires both
displayed substitutions to be admissible.
\begin{align}
 &(\forall x\,\varphi)\Rightarrow\varphi[x:=t],
                                                        \label{eq:hilbert-instantiation}\\
 &\forall x(\varphi\Rightarrow\psi)
       \Rightarrow(\varphi\Rightarrow\forall x\,\psi),
                                                        \label{eq:hilbert-distribution}\\
 &t=t,                                                   \label{eq:hilbert-reflexivity}\\
 &(u=t)\Rightarrow
       (\varphi[x:=u]\Rightarrow\varphi[x:=t]).           \label{eq:hilbert-equality}
\end{align}
Each scheme denotes a morphism from its parameter object to $F$.
For the first three these objects are $F^2,F^3,F^2$.
For \eqref{eq:hilbert-instantiation}, use the pullback of
$i_{\Adm}:\Adm\hookrightarrow F\times V\times\Tm$ along the
permutation $V\times F\times\Tm\to F\times V\times\Tm$.
For \eqref{eq:hilbert-distribution}, use
$[\mem(x,\FV_{\Fm}(\varphi))=\mathbf{f}]
\hookrightarrow V\times F^2$.
For \eqref{eq:hilbert-reflexivity}, use $\Tm$.
For \eqref{eq:hilbert-equality}, intersect the pullbacks of $i_{\Adm}$
along
\[
 (x,\varphi,u,t)\longmapsto(\varphi,x,u),\qquad
 (x,\varphi,u,t)\longmapsto(\varphi,x,t)
\]
from $V\times F\times\Tm^2$ to $F\times E$.
Let $L$ be the coproduct of the seven parameter objects and
$\lambda:L\to F$ the copairing of the seven axiom-scheme morphisms.

Fix a subobject $i_A:A\hookrightarrow S$ of nonlogical axioms. Define rule objects
and their premise and conclusion morphisms by
\begin{gather*}
 R_0=L+A,\quad p_0=!_{R_0},\quad q_0=[\lambda,ji_A]:L+A\to F,\\
 R_1=V\times F,\quad p_1=\pi_F:R_1\to F,
             \quad q_1=\forall:R_1\to F,\\
 R_2=F^2,\quad p_2=\langle\pi_1,\Rightarrow\rangle:R_2\to F^2,
             \quad q_2=\pi_2:R_2\to F.
\end{gather*}
The nullary rule introduces the logical axioms $\lambda$ and
the nonlogical axioms $ji_A$. The unary rule is generalization,
and the binary rule is modus ponens.
Let $H_A:\mathcal D/F\to
\mathcal D/F$ be the resulting inference endofunctor.

\begin{theorem}\label{thm:first-order-theory}
For an axiom subobject $i_A:A\hookrightarrow S$, suppose that the
first-order inference endofunctor $H_A$ has an initial algebra with conclusion morphism
$c_A:D_A\to F$. Its image $T_A\hookrightarrow F$ is the least
subobject containing the logical and nonlogical axioms and closed
under generalization and modus ponens. In the pullback
\[
\begin{tikzcd}
 D_{A,S}\arrow[r]\arrow[d,"c_{A,S}"'] & D_A\arrow[d,"c_A"]\\
 S\arrow[r,hook,"j"'] & F
\end{tikzcd}
\]
the image of $c_{A,S}$ is $T_{A,S}=S\times_F T_A\hookrightarrow S$.
\end{theorem}
\begin{proof}
Theorem~\ref{thm:least-theorem-subobject} gives the first assertion
for the three rules just defined. Pullback of the regular-image
factorization of $c_A$ along $j$ gives a regular epimorphism
$D_{A,S}\twoheadrightarrow S\times_F T_A$ followed by the
monomorphism $S\times_F T_A\hookrightarrow S$.
\end{proof}

Suppose these initial derivation algebras exist for every axiom
subobject of $S$. For $u:U\hookrightarrow S$, let $c_{U,S}$ be
the sentence conclusion morphism for axioms $u$. The subobject
$U$ is a \emph{sentence theory} if $c_{U,S}$ factors through $u$,
equivalently, if $T_{U,S}\leq U$. Since axiom introduction gives
$U\leq T_{U,S}$, this condition is $T_{U,S}=U$.
Theorem~\ref{thm:first-order-reflection} therefore identifies $T_{A,S}$
as the least sentence theory containing $A$.

\begin{lemma}[Regular images and ranges]\label{lem:range-regular-image}
Let $\mathcal S$ be a restriction category with ranges in which every
restriction idempotent splits. Suppose $\mathcal D=\Tot(\mathcal S)$
is regular, and let $f:X\to Y$ have regular-image factorization
$f=me$ in $\mathcal D$, with $e:X\twoheadrightarrow I$ and
$m:I\hookrightarrow Y$.
If $m$ has a partial inverse $r:Y\rightharpoonup I$ in $\mathcal S$,
then $\ran(f)=mr=\bar r$.
\end{lemma}
\begin{proof}
The restriction idempotent $mr=\bar r$ satisfies $mrf=mrme=f$.
Since $\ran(f)$ is the least restriction idempotent fixing $f$,
$\ran(f)\leq mr$. For the reverse inequality, let $a:Y\rightharpoonup Y$
be any restriction idempotent with $af=f$. Choose a splitting
$a=i_a s_a$, where $i_a:Y_a\to Y$ is total, $s_a:Y\rightharpoonup Y_a$,
and $s_a i_a=1_{Y_a}$. Then $f=i_a(s_a f)$, and $s_a f:X\to Y_a$ is
total since $\overline{s_a f}=\overline{i_a s_a f}=\bar f=1_X$.
The identity $s_a i_a=1_{Y_a}$ makes $i_a$ monic in $\mathcal D$.
The universal property
of the regular image gives a unique $u:I\to Y_a$ with $i_a u=m$.
Since $a i_a=i_a$, we have $am=m$ and $a(mr)=mr$. Thus $mr\leq a$.
Taking $a=\ran(f)$ gives $mr\leq\ran(f)$.
\end{proof}

Cockett, Guo, and Hofstra obtain a factorization system on the total
category of a split range category. Its right class consists of the
restriction monomorphisms \cite[Theorem 4.7]{CGHRangeI}. In a category
with finite limits, if the right class of a pullback-stable factorization
system consists of all monomorphisms, then its left class consists of
the regular epimorphisms
\cite[Section 3.16 and Proposition 3.17]{CGHRangeII}.

In a regular category $\mathcal D$, the factorization into a regular
epimorphism followed by a monomorphism is stable under pullback.
Thus $\Par(\mathcal D,\Mono)$ is a split restriction category with
ranges \cite[Theorem 4.5]{CGHRangeI}. The left factors are
epimorphisms, so the range also satisfies the agreement law
\cite[Section 4.11]{CGHRangeI}. The total subcategory of
$\Par(\mathcal D,\Mono)$ is canonically isomorphic to $\mathcal D$. Write
$m_A:T_{A,S}\hookrightarrow S$ for the sentence theory inclusion.
Its partial identity is
\[
 t_A=[S\xleftarrow{m_A}T_{A,S}\xrightarrow{m_A}S]:S\rightharpoonup S.
\]
Every monomorphism in $\mathcal D$ has a partial inverse in this
partial-map category. Lemma~\ref{lem:range-regular-image} therefore
gives $t_A=\ran(c_{A,S})$.
If instead $\mathcal D=\Tot(\Split(\mathcal R))$ for a restriction
category $\mathcal R$ for which $\Split(\mathcal R)$ has ranges, suppose that
$m_A$ has a partial inverse
$r_A:S\rightharpoonup T_{A,S}$ in $\Split(\mathcal R)$.
The same lemma gives $\ran(c_{A,S})=m_A r_A=\bar r_A$.

In Lemma~\ref{lem:range-regular-image}, a range-preserving
restriction functor $\mathsf F:\mathcal S\to\mathcal S'$ sends
$m:I\to Y$ and $r:Y\rightharpoonup I$ to a splitting of the
range of $\mathsf F(f):\mathsf F(X)\to\mathsf F(Y)$, since
\[
 \mathsf F(m)\mathsf F(r)=\mathsf F(\ran(f))=\ran(\mathsf F(f)),
 \qquad \mathsf F(r)\mathsf F(m)=1_{\mathsf F(I)}.
\]

\subsection{Propositional theories}
\label{app:propositional-theories}

Let $\mathcal D$ be regular with finite coproducts, fix an
object $X$ of $\mathcal D$, and suppose that
$G(Z)=X+Z+Z^2$ has an initial algebra
$S$ with constructors $\theta:X\to S$, $\nu:S\to S$, and
${\Rightarrow}:S^2\to S$ for atoms, negation and implication.
For an axiom subobject
$i_A:A\hookrightarrow S$, let $L=S^2+S^3+S^2$ and let
$\lambda:L\to S$ be given by
\eqref{eq:hilbert-one}--\eqref{eq:hilbert-three}, with $\nu$ for
negation. Use $R_0=L+A$, $q_0=[\lambda,i_A]$, and $R_1=0$.
The unary premise and conclusion morphisms coincide, since both
are the unique morphism $0\to S$. Hence for every $q:Q\to S$, the
pullback projection $b_{1,q}:B_1(Q,q)\to Q$ satisfies
$q b_{1,q}=p_1a_{1,q}=q_1a_{1,q}$. This gives the unary operation
for every subobject, even when the initial object of $\mathcal D$ is
not strict. The binary rule has $R_2=S^2$, premise morphism
$p_2=\langle\pi_1,\Rightarrow\rangle:S^2\to S^2$, and conclusion
morphism $q_2=\pi_2:S^2\to S$.
If the resulting inference endofunctor has an initial algebra,
Theorem~\ref{thm:least-theorem-subobject} gives the least subobject
$m:T\hookrightarrow S$ containing the axioms and closed under modus
ponens. The span $[S\xleftarrow{m} T\xrightarrow{m} S]$ represents its
partial identity in $\Par(\mathcal D,\Mono)$.
In particular, subobjects $i_+:A_+\hookrightarrow X$ and
$i_-:A_-\hookrightarrow X$ specify axioms asserting the atoms indexed
by $A_+$ and negating those indexed by $A_-$. Their axiom subobject
is the image of $[\theta i_+,\nu\theta i_-]:A_++A_-\to S$.

\subsection{Finite supports for signed axioms}
\label{app:finite-support-consistency}

Under the hypotheses of Proposition~\ref{prop:finite-support-consistency},
write $i_a:a\hookrightarrow X$ and $i_b:b\hookrightarrow X$ for the
two inclusions. Put $F=\Phi_X$ and $A=A_{a,b}$. Let $c:D\to F$ be
the conclusion morphism of the initial $H_A$-algebra of
Appendix~\ref{app:first-order-derivations}. Let $j_X:S_X\hookrightarrow F$ be the sentence inclusion.
The morphisms $j_X\theta_X=r_0$ and $j_X\nu_X\theta_X=\neg r_0$
are monic, and their images lie in the disjoint constructor summands
for nullary predicates and negation. By extensivity the copairing
$[r_0 i_a,\neg r_0 i_b]$ is monic. Its factorization through
$j_X$ is therefore a monomorphism
$[\theta_X i_a,\nu_X\theta_X i_b]:a+b\hookrightarrow S_X$
representing $A$.

Give the projection $F\times\List a\times\List b\to F$ an
$H_A$-algebra structure by taking the conclusion of each rule as the
first coordinate. On the positive axiom summand $a$, an index $u:W\to a$ gives
the conclusion $j_X\theta_X i_a u$ and lists $([u],\nil)$. On the
negative axiom summand $b$, an index $w:W\to b$ gives the conclusion
$j_X\nu_X\theta_X i_b w$ and lists $(\nil,[w])$. On the logical
axiom summand both lists are empty.
Generalization retains the lists of its premise. Modus ponens
concatenates the positive lists of its premises and concatenates
their negative lists. The unique algebra morphism from $(D,c)$
has components $c$, $P:D\to\List a$, and $N:D\to\List b$.
The last two record the indices of the positive and negative
nonlogical axioms of each derivation.

Put $L=\List X$. The equality test $\epsilon_X:X^2\to\Two$ gives the membership
morphism $\mem:X\times L\to\Two$ by list recursion.
For $K$ in $L$, interpret the atom with index $x$ by $\mem(x,K)$.
In $\mathcal D/L$, interpret terms in the terminal object $1_L:L\to L$
and formulas in $L\times\Two\to L$. Interpret equality by $\mathbf t$,
negation by $\neg_2$, implication by
$u\Rightarrow_2 v=\neg_2 u\vee_2 v$, and quantification by projection
to the truth value of the body. Syntax recursion gives the valuation
$v:L\times F\to\Two$ with $v(K,j_X\theta_X x)=\mem(x,K)$.

Define $C_+:L\times\List a\to\Two$ and $C_-:L\times\List b\to\Two$
by the following equations for list recursion with parameter $K$.
\[
\begin{aligned}
 C_+(K,[])&=\mathbf t,&
 C_+(K,\cons(u,p))&=\mem(i_a u,K)\wedge_2 C_+(K,p),\\
 C_-(K,[])&=\mathbf t,&
 C_-(K,\cons(w,n))&=\neg_2\mem(i_b w,K)\wedge_2 C_-(K,n).
\end{aligned}
\]
Thus $C(K,p,n)=C_+(K,p)\wedge_2 C_-(K,n)$ tests whether all the
signed axioms with indices in the lists $p,n$ are true.

We show that a derivation has a true conclusion whenever the signed
axioms it uses are true. Pull the rule data back along $!_L:L\to1$.
By Appendix~\ref{app:categorical-hypotheses}, the initial algebra for
these rules has conclusion morphism $1_L\times c:L\times D\to L\times F$,
under the identification of $(\mathcal D/L)/(L\times F\to L)$
with $\mathcal D/(L\times F)$. Let $E\hookrightarrow L\times D$
be the true fiber of the morphism
\[
 (K,d)\longmapsto C(K,P(d),N(d))\Rightarrow_2 v(K,c(d)).
\]
We check that the rules restrict to $E$. At a signed axiom the
singleton support test equals the truth value of the axiom.
The substitution induction in Corollary~\ref{cor:signed-first-order-incompleteness},
with $K$ as an additional parameter, gives
$v(K,\varphi[x:=t])=v(K,\varphi)$ on $L\times\Adm_X$.
Thus instantiation and substitutivity of equality have value
$\mathbf t$. Reflexivity has this value by the interpretation of equality.
Quantifier distribution has value $h\Rightarrow_2 h$,
where $h=v(K,\varphi)\Rightarrow_2 v(K,\psi)$, and the three
propositional schemes are Boolean tautologies.
Generalization preserves both the support test and the conclusion's
truth value. For modus ponens, list induction gives
\[
 C(K,p+\!+p',n+\!+n')=C(K,p,n)\wedge_2 C(K,p',n').
\]
Let $(K,d_1)$ and $(K,d_2)$ in $E$ be the premises of a modus ponens
instance, with $c(d_1)=\varphi$ and $c(d_2)=\varphi\Rightarrow\psi$.
On the true fiber of the combined support test, both premise tests are
true. By the definition of $E$, we have
$v(K,\varphi)=\mathbf t$ and
$v(K,\varphi)\Rightarrow_2 v(K,\psi)=\mathbf t$. Hence
$v(K,\psi)=\mathbf t$. On the false fiber of the combined test the
implication defining $E$ is true.
Thus $E$ is a subalgebra of the initial algebra. Its inclusion is
an isomorphism, so on $L\times D$ we have
\[
 C(K,P(d),N(d))\Rightarrow_2 v(K,c(d))=\mathbf t .
\]

It remains to give two derivations a common valuation. Write
$J=\List i_a:\List a\to L$ for entrywise application of $i_a$.
Since $\mem(y,\cons(x,K))=\epsilon_X(y,x)\vee_2\mem(y,K)$,
induction on $s$ gives $C_+(K,s)\leq C_+(\cons(x,K),s)$
in the Boolean order. Hence
$C_+(Jr,r)=\mathbf t$ by induction on $r$. The empty list has this
value. At $r=\cons(u,s)$ the head test is true by reflexivity, and
the inequality gives $C_+(\cons(i_a u,Js),s)\geq C_+(Js,s)=\mathbf t$.
On $a\times b$ the true fiber of the equality test for $X$ is
$a\times_X b=0$. Induction on $r$ gives
$\mem(i_b w,Jr)=\mathbf f$ on $b\times\List a$, and induction
on $n$ gives $C_-(Jr,n)=\mathbf t$.

For two derivations $d,e$ over the same parameter object, put
$r=P(d)+\!+P(e)$ and $K=Jr$. The concatenation identity with
empty negative lists gives
$C_+(K,P(d))\wedge_2 C_+(K,P(e))=C_+(K,r)=\mathbf t$.
Both negative lists also have test value $\mathbf t$. Applying the
equation on $L\times D$ to each derivation gives
$v(K,c(d))=v(K,c(e))=\mathbf t$, as required in
Proposition~\ref{prop:finite-support-consistency}.

\section{The three-point cosheaf construction}\label{app:fork-structure}

\subsection{Cosheaves and functor categories}

Write $O_0=\{c\}$, $O_1=\{a,c\}$, and $O_2=\{b,c\}$ for the nonempty
proper opens of $X$. Morphisms of the set-valued cosheaves defined in
Section~\ref{sec:cosheaves} are natural transformations.

\begin{proposition}\label{prop:fork-cosheaves}
Restriction to $O_0,O_1,O_2$ defines an equivalence from the category
$\operatorname{CoSh}(X,\mathbf{Set})$ of set-valued cosheaves on $X$
to $\mathbf{Set}^{J}$,
where $J=(1\leftarrow0\to2)$. A quasi-inverse sends a diagram
$Y_1\xleftarrow{r_1^Y}Y_0\xrightarrow{r_2^Y}Y_2$ to the cosheaf
with value $Y_j$ at $O_j$ and $Y_1\amalg_{Y_0}Y_2$ at $X$.
\end{proposition}
\begin{proof}
Let $F:\mathcal O(X)\to\mathbf{Set}$ satisfy $F(\varnothing)=\varnothing$.
Every cover of $O_j$ contains $O_j$. A cover of $X$ that omits $X$
contains both $O_1$ and $O_2$. Each member lies in $O_1$ or $O_2$.
A family of maps from the values of $F$ on the cover to a set $S$,
compatible on pairwise intersections, amounts to a pair
$u_i:F(O_i)\to S$ $(i=1,2)$ with
$u_1F(O_0\hookrightarrow O_1)=u_2F(O_0\hookrightarrow O_2)$.
The remaining cosheaf condition is therefore that the canonical map
\[
 F(O_1)\amalg_{F(O_0)}F(O_2)\longrightarrow F(X)
\]
be a bijection.

Extend $Y$ by sending $O_i\subseteq X$ to the coprojection
$\iota_i^Y:Y_i\to Y_1\amalg_{Y_0}Y_2$ for $i=1,2$. A morphism $f:Y\to Z$ of diagrams consists of functions
$f_j:Y_j\to Z_j$ satisfying $f_i r_i^Y=r_i^Z f_0$ for $i=1,2$.
It induces the unique map
\[
 f_X:Y_1\amalg_{Y_0}Y_2\longrightarrow Z_1\amalg_{Z_0}Z_2,
 \qquad f_X\iota_i^Y=\iota_i^Z f_i\quad(i=1,2).
\]
Uniqueness gives preservation of identities and composition.
Restriction of this extension recovers the original diagram and
its morphisms. For a cosheaf $F$, the comparison from the extension
of its restriction to $F$ is the identity on the proper opens and
the canonical bijection above at $X$. Naturality at $X$ follows
from the equations for $f_X$.
\end{proof}

For an object $Y$ of $\mathcal E$, the pushout has a
quotient presentation on the disjoint union $Y_1+Y_2$: identify
$(1,r_1^Yy)$ with $(2,r_2^Yy)$ for every $y\in Y_0$ and take the
equivalence relation $\sim_Y$ generated by these pairs. Enumerate the
generating pairs in both directions and the diagonal on $Y_1+Y_2$.
Enumerating finite paths in these edges and returning each pair of endpoints
enumerates $\sim_Y$.
For $f:Y\to Z$ in $\mathcal E$, the component at $X$ of the associated
cosheaf morphism is
\[
 (Y_1+Y_2)/{\sim_Y}\longrightarrow (Z_1+Z_2)/{\sim_Z},\qquad
 [(i,y)]\longmapsto [(i,f_i(y))]\quad(i=1,2).
\]
Indeed, $f_i r_i^Y=r_i^Z f_0$, so each generating pair maps to a
generating pair.

Products and subobjects are taken in $\mathcal E$. The cosheaf
associated with $Y\times Z$ has value
$(Y_1\times Z_1)\amalg_{Y_0\times Z_0}(Y_2\times Z_2)$ at $X$.
This need not be the product of the values at $X$ of
the cosheaves associated with $Y$ and $Z$. Write $\varnothing$, $\mathbf 1$, and $\mathbf 2$
for empty, singleton, and two-element numerical carriers, respectively.
For example,
the object $H=(\mathbf 1\leftarrow\varnothing\to\mathbf 1)$ of $\mathcal E$ satisfies
$H\times H\cong H$,
and the cosheaf associated with $H$ has two elements at $X$,
whereas the Cartesian square of that set has four.
Likewise $H\to(\mathbf 1\leftarrow\mathbf 1\to\mathbf 1)$ is a monomorphism in $\mathcal E$,
although the associated cosheaf morphism has component $\mathbf 2\to\mathbf 1$ at $X$.
We use regularity and regular images as in
Appendix~\ref{app:categorical-hypotheses}.
Finite coproducts are \emph{extensive} when, for every finite family
$(Y_k)_k$, copairing defines an equivalence
\[
 \prod_k(\mathcal E/Y_k)\longrightarrow
 \mathcal E/\Bigl(\coprod_kY_k\Bigr).
\]

\begin{proposition}\label{prop:fork-total}
The categories $\mathcal C_{\mathrm{rec}}$ and
$\mathcal E=\mathcal C_{\mathrm{rec}}^J$ have finite limits and
finite coproducts. The category $\mathcal E$ is regular and
extensive. Its monomorphisms are componentwise injections, and its
regular images are the componentwise c.e.\ images.
\end{proposition}
\begin{proof}
Proposition~\ref{prop:numerical-structure} gives finite limits,
disjoint pullback-stable finite coproducts, regular images, and
computable sections of surjections in $\mathcal C_{\mathrm{rec}}$.

Compute each finite limit and each finite coproduct in $\mathcal E$
componentwise. Their universal morphisms are natural because their
components are uniquely determined by the corresponding numerical
universal properties. For a natural transformation $f:Y\to Z$,
the equations $r_i^Zf_0=f_i r_i^Y$ show that its component images
form a subfunctor of $Z$.
For a componentwise surjection $q:Y\to Z$, a natural transformation
$u:Y\to W$ coequalizing the kernel pair of $q$ descends componentwise.
For each $j$, let $v_j:Z_j\to W_j$ be the unique morphism satisfying
$v_jq_j=u_j$. Then
\[
 r_i^Wv_0q_0=r_i^Wu_0=u_i r_i^Y
 =v_iq_i r_i^Y=v_i r_i^Zq_0.
\]
Surjectivity of $q_0$ gives $r_i^Wv_0=v_i r_i^Z$, so the
descent is a natural transformation. These image factorizations are stable under pullback because
pullbacks and images in $\mathcal E$ are computed componentwise and
images in $\mathcal C_{\mathrm{rec}}$ are stable under pullback. They give regularity of $\mathcal E$.

For the objects
\[
 H_0=(\mathbf 1\leftarrow\mathbf 1\to\mathbf 1),\qquad
 H_1=(\mathbf 1\leftarrow\varnothing\to\varnothing),\qquad
 H_2=(\varnothing\leftarrow\varnothing\to\mathbf 1)
\]
of $\mathcal E$, evaluation at the unique element of $(H_j)_j$ gives a
bijection between morphisms $H_j\to Y$ and elements of $Y_j$.
The components of these morphisms are computable since each nonempty
component of $H_j$ is a singleton. If $f:Y\to Z$ is monic and
$f_j(y)=f_j(y')$, the corresponding morphisms $H_j\to Y$ have equal
composites with $f$. Monicity makes the morphisms equal, hence $y=y'$.
Conversely, componentwise injections are monic.
An injective morphism of $\mathcal C_{\mathrm{rec}}$ has a partial recursive inverse
on its c.e.\ image, obtained by preimage search.

For a finite family $(A_k)_{k\in K}$ and a morphism $f:Y\to\coprod_k A_k$,
let $Y^k$ be the inverse image of the $k$th summand. Each $Y^k$ is a
c.e.\ subfunctor. The copairing $\coprod_kY^k\to Y$ has a computable
inverse sending $y\in Y_j$ to the copy of $y$ indexed by the summand
of $f_j(y)$. Morphisms over $\coprod_k A_k$ restrict to morphisms over
each $A_k$, and copairing inverts this assignment. For $K=\varnothing$,
a morphism $Y\to0$ forces all $Y_j$ to be empty, so $\mathcal E/0$
is equivalent to the terminal category.
\end{proof}

\subsection{Partial maps, ranges, and connected restriction idempotents}

\begin{proposition}\label{prop:fork-structure}
The category $\mathcal A=\operatorname{Par}(\mathcal E,
\operatorname{Mono})$ is a split prodominical restriction category
with binary restriction products, restriction coproducts, weak
choice, and ranges satisfying the agreement law. The range of a morphism
represented by $Y\hookleftarrow D\xrightarrow{v}Z$ is the partial
identity on the regular image of $v$.
The join of a finite family of restriction idempotents is the partial
identity on the union of their domain subfunctors. Inverse image along
every partial morphism preserves binary meets and finite joins. Ranges commute with products and
are stable under pullback along total morphisms.
\end{proposition}
\begin{proof}
Replace the monic leg of a representing span by its image
inclusion, using its computable inverse on that image. A partial
morphism $f:Y\rightharpoonup Z$ is then represented by a c.e.\ subfunctor
$D_f\subseteq Y$ and a natural transformation $D_f\to Z$.
For $j\in\{0,1,2\}$, write $f_j:Y_j\rightharpoonup Z_j$ for the
partial recursive function with domain $(D_f)_j$ whose restriction
to $(D_f)_j$ is the $j$-component of this natural transformation.
Use the same convention for other partial morphisms.
If $g:Z\rightharpoonup W$ has domain subfunctor $D_g$, the domain of $gf$
at component $j$ is
\[
 \{y\in(D_f)_j:f_j(y)\in(D_g)_j\},
\]
and its value there is $g_j(f_j(y))$. These carriers are c.e.\
and form a subfunctor by naturality. This is the
pullback composition of the representing spans. Associativity
and identities follow from these domain and value formulas.

The restriction $\bar f$ is the partial identity on $D_f$.
The restriction axioms reduce componentwise to the corresponding
identities of partial functions. Every restriction idempotent
splits through its domain subfunctor: the inclusion is total,
and its partial inverse is the identity with that domain.
Empty domains give restriction zeros. The restriction product
uses componentwise Cartesian products. For $f:W\rightharpoonup Y$
and $g:W\rightharpoonup Z$, the projection equations determine the pairing by
\[
 (D_{\langle f,g\rangle})_j=(D_f)_j\cap(D_g)_j,\qquad
 \langle f,g\rangle_j(w)=(f_j(w),g_j(w))
 \quad(w\in (D_f)_j\cap(D_g)_j).
\]
Coproducts use disjoint unions of carriers. The domain of a partial copairing is
the disjoint union of the two domains. A product with an empty domain
is empty, which proves the prodominical zero law.

The component images $f_j((D_f)_j)$ form a c.e.\ subfunctor
$I_f\subseteq Z$. Its partial identity satisfies $1_{I_f}f=f$.
If a restriction idempotent $e$ on $Z$ satisfies $ef=f$, its domain
contains $f_j((D_f)_j)$ at each $j$. Thus $1_{I_f}\leq e$, and
$\ran(f)=1_{I_f}$. For $g,h:Z\rightharpoonup W$ with
$gf=hf$, choose a preimage of each $z\in(I_f)_j$. Equality of the two partial composites shows
that $g_j$ is defined at $z$ exactly when $h_j$ is, and their
values there agree. Hence $g\ran(f)=h\ran(f)$, including
equality of domains.

For a total $u:W\to Z$, the projection
$D_f\times_Z W\to W$ has component image
$u_j^{-1}(f_j((D_f)_j))$. Thus its range is $u^*\ran(f)$,
which is the asserted pullback law. The image of a product
of two representing morphisms is the product of their images, giving
$\ran(f\times g)=\ran(f)\times\ran(g)$.
Binary intersections and finite unions of domain subfunctors are again
c.e.\ subfunctors; their partial identities give the meets and joins
of the corresponding restriction idempotents. For a restriction idempotent
$e$ on $Z$ with domain subfunctor $D_e$, the inverse image $f^*e$
has component carrier
\[
 \{y\in(D_f)_j:f_j(y)\in(D_e)_j\}.
\]
This formula proves preservation of binary meets and finite joins,
including the empty join.

Suppose that $p:Y\rightharpoonup Z$ is a partial monomorphism
and let $D_p$ be its domain subfunctor. If two elements of $(D_p)_j$
have the same image, their corresponding total morphisms
$H_j\to D_p\to Y$ have equal composites with $p$.
Partial monicity makes the original morphisms equal, since their
images lie in $D_p$. Thus each $p_j$ is injective on $(D_p)_j$.
Preimage search gives recursive inverse components on $I_p$;
they form a natural transformation by injectivity and naturality of
the representing morphism $D_p\to Z$.
The resulting partial morphism $p^\dagger:Z\rightharpoonup Y$ has
domain $I_p$ and satisfies $pp^\dagger=\overline{p^\dagger}$ and
$pp^\dagger p=p$.
This proves weak choice.
\end{proof}

\begin{proposition}\label{prop:fork-local}
The category $\mathcal A$ is locally connected.
\end{proposition}
\begin{proof}
Let $Y$ be an object of $\mathcal E$. For $y\in Y_0$, take the
finite subfunctor $D\subseteq Y$ with
\[
 D_0=\{y\},\qquad D_1=\{r_1^Yy\},\qquad D_2=\{r_2^Yy\}.
\]
The partial identity on $D$ is connected: in any partition of $D$
into two disjoint subfunctors, the part containing $y$ in component
$0$ must contain its images in components $1$ and $2$, and hence
must equal $D$. The partial identity on a singleton subfunctor
in component $i\in\{1,2\}$, with the other components empty,
is connected as well.

Suppose that partial morphisms $f,g:Y\rightharpoonup Z$ agree
after composition with every connected restriction idempotent.
Let $e_D$ be the partial identity on the subfunctor generated by
$y\in Y_0$. At $y$, the equality $fe_D=ge_D$ implies that $f_0(y)$
and $g_0(y)$ are both undefined or both defined with the same value.
The same equality for the singleton at $y\in Y_i$ gives agreement
there for $i=1,2$. Thus $f=g$.
\end{proof}

\subsection{A universal object and a frame}

Let $V$ be the object of $\mathcal A$ defined in
\eqref{eq:universal-fork}.
\begin{lemma}\label{lem:fork-dominance}
Every object $Y$ of $\mathcal E$ admits a restriction monomorphism
$s_Y:Y\to V$ in $\mathcal A$.
\end{lemma}
\begin{proof}
For $j=0,1,2$, choose a recursive injection $c_j:Y_j\to\N$
with a partial recursive inverse on its image, using a tuple
coding of the ambient finite power. Define
\[
 s_{Y,i}(y_i)=(0,c_i(y_i))\quad(i=1,2),\qquad
 s_{Y,0}(y)=(0,c_0(y),c_1(r_1^Yy),c_2(r_2^Yy)).
\]
These maps are total and injective, and satisfy
$r_i^Vs_{Y,0}=s_{Y,i} r_i^Y$ for $i=1,2$.
Their images form a c.e.\ subfunctor $I\subseteq V$. The inverses
$s_{Y,j}^{-1}:I_j\to Y_j$ are computable and satisfy
$r_i^Y s_{Y,0}^{-1}=s_{Y,i}^{-1}r_i^I$. They define a partial morphism
$s_Y^\dagger:V\rightharpoonup Y$ with $s_Y^\dagger s_Y=1_Y$ and
$s_Ys_Y^\dagger=\overline{s_Y^\dagger}$, the partial identity on $I$.
\end{proof}

For $Y\in\mathcal E$, let $Y^\#$ be the object of nonempty words
defined in Section~\ref{sec:cosheaves}.
For a partial morphism $f:Y\rightharpoonup Z$ of $\mathcal A$
with domain subfunctor $D_f$, define
$f^\#:Y^\#\rightharpoonup Z^\#$ to have, at component $j$, domain
\[
 \{\operatorname{code}_{m(Y_j)}(y_1,\ldots,y_n):
          n\ge1,\ y_1,\ldots,y_n\in(D_f)_j\}\subseteq(Y^\#)_j.
\]
Its component at $j$ decodes a sequence, applies $f_j$ to every
entry, and encodes the resulting sequence in $(Z_j)^\#$.
These assignments preserve identities and composition and define
a functor $(-)^\#:\mathcal A\to\mathcal A$.
Concatenation and singleton insertion give morphisms
$\mu_Y:Y^\#\times Y^\#\to Y^\#$ and $\eta_Y:Y\to Y^\#$
in $\mathcal E$.
For an internal semigroup $(M,\mu)$ in $\mathcal E$, with
associative multiplication $\mu:M\times M\to M$, and a morphism
$f:Y\to M$, define $\widehat f:Y^\#\to M$ componentwise. Write $[y]$
for the singleton word with entry $y\in Y_j$. For $w\in(Y^\#)_j$,
write $w[y]$ for $w$ followed by $y$. Put
$\widehat f_j([y])=f_j(y)$ and
$\widehat f_j(w[y])=\mu_j(\widehat f_j(w),f_j(y))$.
Recursion on word length computes
these components, and naturality of $f$ and $\mu$ gives naturality
of $\widehat f$ by induction. Associativity gives preservation of
concatenation by induction on the length of the second word.
Every semigroup morphism extending $f$ along $\eta_Y$ satisfies
the same recursion, so $\widehat f$ is unique.

Fix a recursive pairing bijection
$\pi:\N^2\to\N$. For $n\ge1$ choose tuple bijections
$\operatorname{encode}_n:\N^n\to\N$ and their inverses
$\operatorname{decode}_n:\N\to\N^n$, both computable uniformly in $n$.
Define the recursive bijection $w:\coprod_{n\ge1}\N^n\to\N$ by
$w(k_1,\ldots,k_n)=\pi(n-1,\operatorname{encode}_n(k_1,\ldots,k_n))$.

\begin{lemma}\label{lem:fork-frames}
There are isomorphisms in $\mathcal E$
$V\cong V\times V$, $V\cong V+V$, and $V\cong V^\#$.
\end{lemma}
\begin{proof}
For the product isomorphism, decode each of $k,z,x_1,x_2$ into a
pair using $\pi^{-1}$. Send $(k,z,x_1,x_2)$ to the resulting pair
of four-tuples. At component $i\in\{1,2\}$, decode $(k,x)$ into
the resulting pair of two-tuples. The naturality equations hold
coordinatewise, and coordinatewise pairing gives the inverse.

For the coproduct isomorphism, write $k=2q+t$ with
$t\in\{0,1\}$. Send a tuple with first coordinate $k$ to
summand $t$, replace $k$ by $q$, and retain its remaining
coordinates. This rule is the same at all three components.
The inverse replaces $q$ in summand $t$ by $2q+t$.

For the word isomorphism, take the nonempty word
$(k_1,\ldots,k_n)=w^{-1}(k)$. Apply $\operatorname{decode}_n$ to $z,x_1,x_2$
to obtain $(z_\ell)_{\ell=1}^n,(x_{1,\ell})_{\ell=1}^n,(x_{2,\ell})_{\ell=1}^n$, respectively. Send $(k,z,x_1,x_2)$ to the numerical code
\[
 \operatorname{code}_4
 ((k_1,z_1,x_{1,1},x_{2,1}),\ldots,(k_n,z_n,x_{1,n},x_{2,n}))
 \in(V^\#)_0.
\]
At endpoint $i$, the input is $(k,x_i)$. The same decodings give
\[
 \operatorname{code}_2((k_1,x_{i,1}),\ldots,(k_n,x_{i,n}))\in(V^\#)_i.
\]
These maps form a natural transformation. To invert them, decode
the sequence, apply $w$ to its word of first coordinates, and apply
the tuple encodings to the remaining coordinate sequences.
These inverses are total recursive.
\end{proof}

\subsection{A Turing morphism}\label{app:fork-turing}

We construct a Turing morphism $\tau:V\times V\rightharpoonup V$
in $\mathcal A$ by giving a monomorphism $D_\tau\hookrightarrow V\times V$
and a natural transformation $D_\tau\to V$.

We use an acceptable numbering
$\varphi:\N\times\N\rightharpoonup\N$ of the partial recursive
functions and write $\varphi_p(t)=\varphi(p,t)$.
Write $\simeq$ for equality of partial values, including simultaneous
undefinedness. By the $s$-$m$-$n$ theorem,
if $m\geq0$, $n\geq1$, and
$G:\N^m\times\N^n\rightharpoonup\N$ is partial recursive,
there is a total recursive map $s:\N^m\to\N$ such that
\[
 \varphi_{s(y)}(\operatorname{encode}_n x)\simeq G(y,x).
\]
For $m=0$, the parameter map selects a single program index.

\begin{theorem}\label{thm:fork-turing}
The object $V$ of
$\mathcal A=\operatorname{Par}(\mathcal C_{\mathrm{rec}}^J,
\operatorname{Mono})$ admits a Turing morphism
$\tau:V\times V\rightharpoonup V$: for every object $Y$ of
$\mathcal A$ and every morphism $F:Y\times V\rightharpoonup V$
in $\mathcal A$, there is a total morphism
$p_F:Y\to V$ such that $\tau(p_F\times1_V)=F$.
At component $i\in\{1,2\}$, this Turing morphism is given by
\begin{equation}\label{eq:fork-turing-endpoint}
 \tau_i((k,p),(\ell,x))
 \simeq\operatorname{decode}_2
     \varphi_p(\operatorname{encode}_2(\ell,x)).
\end{equation}
\end{theorem}

\begin{proof}
For $i=1,2$, let $D_{\tau,i}\subseteq V_i\times V_i$ be the c.e.\ set
on which the numerical computation in
\eqref{eq:fork-turing-endpoint} halts, and define
$\tau_i:V_i\times V_i\rightharpoonup V_i$ with domain $D_{\tau,i}$
by that equation. The first coordinate $k$
of the parameter has no effect on this computation.

At component $0$, write the parameter as
$P=(k,p_0,p_1,p_2)\in V_0$ and the input as
$x=(\ell,x_0,x_1,x_2)\in V_0$.
Define partial recursive maps $\psi_j:V_0\times V_0\rightharpoonup V_j$
for $j=0,1,2$ by the following parallel computations:
\begin{align*}
 \psi_0(P,x)&\simeq
   \operatorname{decode}_4
      \varphi_{p_0}(\operatorname{encode}_4 x),\\
 \psi_i(P,x)&\simeq
   \operatorname{decode}_2
      \varphi_{p_i}(\operatorname{encode}_2(\ell,x_i))
      \qquad(i=1,2).
\end{align*}
Let $D_{\tau,0}\subseteq V_0\times V_0$ consist of those pairs $(P,x)$
for which all three computations halt and
\begin{equation}\label{eq:fork-turing-check}
 \psi_i(P,x)=r_i^V \psi_0(P,x)\qquad(i=1,2).
\end{equation}
Define $\tau_0:V_0\times V_0\rightharpoonup V_0$ with domain
$D_{\tau,0}$ by $\tau_0(P,x)=\psi_0(P,x)$.
Dovetailing the three computations and testing \eqref{eq:fork-turing-check}
semidecides membership in $D_{\tau,0}$ and computes $\tau_0$ there.

If $(P,x)\in D_{\tau,0}$, then
$(r_i^V P,r_i^V x)=((k,p_i),(\ell,x_i))\in D_{\tau,i}$.
Thus $D_\tau=(D_{\tau,0},D_{\tau,1},D_{\tau,2})$ is a c.e.\ subfunctor of $V\times V$.
Equation~\eqref{eq:fork-turing-check} gives
\[
 r_i^V\tau_0(P,x)
   =\tau_i(r_i^V P,r_i^V x)
 \qquad((P,x)\in D_{\tau,0}).
\]
The restrictions $\tau_j|_{D_{\tau,j}}:D_{\tau,j}\to V_j$, for $j=0,1,2$,
therefore form a morphism $D_\tau\to V$ in $\mathcal E$.
Together with the inclusion $D_\tau\hookrightarrow V\times V$,
they define the required partial morphism $\tau$.

Now let $F:Y\times V\rightharpoonup V$ be any partial morphism.
Choose its representation by a c.e.\ subfunctor
$D\subseteq Y\times V$ and a morphism $D\to V$ in
$\mathcal E$. Its components are the restrictions
$F_j|_{D_j}:D_j\to V_j$, where $j=0,1,2$.
Let $d_j=m(V_j)$, so $d_0=4$ and $d_1=d_2=2$.
For each component define a partial recursive numerical function
\[
 G_j:\N^{m(Y_j)}\times\N^{d_j}\rightharpoonup\N
\]
as follows. On input $(y,x)$, wait until $(y,x)$ appears in an
enumeration of $D_j$; then compute $F_j(y,x)$ and return its
$\operatorname{encode}_{d_j}$-code. This function has domain
exactly $D_j$.
Specialization gives total recursive maps
$s_j:\N^{m(Y_j)}\to\N$ satisfying
\begin{equation}\label{eq:fork-specialization}
 \operatorname{decode}_{d_j}
   \varphi_{s_j(y)}(\operatorname{encode}_{d_j}x)
 \simeq F_j(y,x) \qquad(y\in |Y_j|).
\end{equation}
For every $y\in\N^{m(Y_j)}$, the computation on the left has domain
$\{x\in\N^{d_j}:(y,x)\in D_j\}$.

Define the component maps of $p_F:Y\to V$ by
\begin{align*}
 p_{F,i}(y_i)&=(0,s_i(y_i)) &&(i=1,2),\\
 p_{F,0}(y)&=(0,s_0(y),s_1(r_1^Yy),s_2(r_2^Yy)).
\end{align*}
These maps are recursive and total on their respective carriers:
the maps $s_j$ are total on the ambient numerical powers and the
maps $r_i^Y$ are total on $Y_0$. Moreover,
$r_i^Vp_{F,0}(y)=(0,s_i(r_i^Yy))=p_{F,i}(r_i^Yy)$,
so $p_F$ is a natural transformation in $\mathcal E$, hence total in
$\mathcal A$.

At component $i\in\{1,2\}$, equations
\eqref{eq:fork-turing-endpoint} and
\eqref{eq:fork-specialization} show that the partial function
\[
 (y_i,v_i)\longmapsto\tau_i(p_{F,i}(y_i),v_i)
 :Y_i\times V_i\rightharpoonup V_i
\]
has domain $D_i$ and agrees there with $F_i$.
At component $0$, fix $(y,x)\in Y_0\times V_0$.
If $(y,x)\in D_0$, the computation $\psi_0(p_{F,0}(y),x)$ returns $F_0(y,x)$.
Since $D$ is a subfunctor,
$(r_i^Yy,r_i^Vx)\in D_i$ for $i=1,2$.
The computations $\psi_i(p_{F,0}(y),x)$, for $i=1,2$, consequently
halt, and naturality of the morphism $D\to V$ gives
\[
 F_i(r_i^Yy,r_i^Vx)=r_i^VF_0(y,x).
\]
Both tests in \eqref{eq:fork-turing-check} succeed, so
$\tau_0(p_{F,0}(y),x)=F_0(y,x)$.
Conversely, if $\tau_0(p_{F,0}(y),x)$ is defined, the computation
$\psi_0(p_{F,0}(y),x)$ has halted. Equation~\eqref{eq:fork-specialization}
then implies $(y,x)\in D_0$.
Thus $\tau(p_F\times1_V)=F$, with equality of domains and values
at each component.
\end{proof}

\subsection{The recursion category and its splitting}

\begin{proposition}\label{prop:fork-recursion}
Let $\mathscr R_X$ be the full subcategory of $\mathcal A$
whose objects are obtained from $V$ by finitely many applications
of the chosen binary restriction products, binary coproducts, and nonempty-word formation.
Then $\mathscr R_X$ is a recursion category. Its inclusion into $\mathcal A$
is a range functor and induces a restriction equivalence
$\Split(\mathscr R_X)\simeq\mathcal A$.
\end{proposition}
\begin{proof}
The isomorphisms of Lemma~\ref{lem:fork-frames}, applied inductively,
show that every object of $\mathscr R_X$ is isomorphic to $V$.
The binary restriction products, coproducts, and prodominical
zero law restrict from $\mathcal A$ to this full subcategory.
The Turing morphism of Theorem~\ref{thm:fork-turing} has
source $V\times V$ and target $V$ in the subcategory.
Its total parameter morphisms for objects of $\mathscr R_X$ belong
to $\mathscr R_X$ by fullness. Hence it retains its Turing
universal property there, proving that $\mathscr R_X$ is a
recursion category.

By fullness, the restriction idempotents on each object of $\mathscr R_X$
are the same as in $\mathcal A$. For each morphism $f$ of $\mathscr R_X$, its range is the least
restriction idempotent $e$ satisfying $ef=f$ in either category. The inclusion preserves restrictions,
ranges, zeros, and the chosen coproducts, so it is a range functor.

For a restriction idempotent $e$ on an object $Y$ of $\mathscr R_X$,
write $\iota_e:D_e\to Y$ and $r_e:Y\rightharpoonup D_e$ for its
domain inclusion and partial inverse. Send $(Y,e)$ to $D_e$
and a morphism $f:(Y,e)\rightharpoonup(Z,d)$, represented by
$f:Y\rightharpoonup Z$ satisfying $f=dfe$, to
$r_d f \iota_e:D_e\rightharpoonup D_d$.
The equations $\iota_er_e=e$ and $r_e\iota_e=1_{D_e}$ show that
identities and composition are preserved. Conversely, send a
partial map $g:D_e\rightharpoonup D_d$ to $\iota_d g r_e$.
This morphism belongs to $\mathscr R_X$ by fullness and satisfies
$d(\iota_d g r_e)e=\iota_d g r_e$. The two assignments are inverse on
each hom-set, so the functor is fully faithful.
It preserves restrictions, since
$\overline{r_d f \iota_e}=r_e\bar f \iota_e$.
For every $Z\in\mathcal A$, Lemma~\ref{lem:fork-dominance}
provides a restriction monomorphism $s_Z:Z\to V$ with partial inverse
$s_Z^\dagger:V\rightharpoonup Z$. The domain subfunctor of
$s_Zs_Z^\dagger$ is isomorphic to $Z$,
so the functor is essentially surjective.
\end{proof}

\begin{corollary}\label{cor:fork-karoubi}
Every idempotent in $\mathcal A$ splits, and the inclusion
$\mathscr R_X\hookrightarrow\mathcal A$ extends, up to natural
isomorphism, to a restriction equivalence
$Q:\operatorname{Kar}(\mathscr R_X)\to\mathcal A$.
\end{corollary}
\begin{proof}
Let $p:Y\rightharpoonup Y$ satisfy $p^2=p$, and let
$D\subseteq Y$ be its domain subfunctor. For $j=0,1,2$, put
$I_j=p_j(D_j)\subseteq Y_j$. These sets are c.e., and naturality
of $p:D\to Y$ gives $r_i^Y(I_0)\subseteq I_i$ for $i=1,2$.
Thus $I\subseteq Y$ is an object of $\mathcal E$.
Let $\iota_I:I\to Y$ be the inclusion, and let
$r_p:Y\rightharpoonup I$ have domain $D$ and component functions $p_j$.
The equation $p^2=p$ implies that $I_j\subseteq D_j$ and that
$p_j$ fixes every element of $I_j$. Hence $\iota_I r_p=p$ and $r_p\iota_I=1_I$.

For each idempotent $e:Y\rightharpoonup Y$ in $\mathscr R_X$, write
$I_e$ for its image subfunctor and
$\iota_e:I_e\to Y$, $r_e:Y\rightharpoonup I_e$ for the splitting just
constructed. Define
$Q:\operatorname{Kar}(\mathscr R_X)\to\mathcal A$ by
$Q(Y,e)=I_e$ and
$Q(f)=r_d f \iota_e:I_e\rightharpoonup I_d$ for
$f:(Y,e)\rightharpoonup(Z,d)$.
The equations $\iota_er_e=e$ and $r_e\iota_e=1_{I_e}$ prove the functor
laws. As in Proposition~\ref{prop:fork-recursion}, the inverse
assignment on hom-sets is $g\mapsto \iota_d g r_e$, so $Q$ is fully faithful.
For $f:(Y,e)\rightharpoonup(Z,d)$, restriction preservation follows from
$\overline{r_d f \iota_e}=r_e\bar f e \iota_e$, since $e$ fixes its image
and $f=dfe$ takes values in the image of $d$.
Every object of $\mathcal A$ is isomorphic to the image of a restriction
idempotent on $V$, so this functor is essentially surjective.
\end{proof}

Use the restriction equivalence
\[
 \mathsf Q_{\mathrm{num}}:\Split(\mathrm{Rec})
       \longrightarrow\mathcal K_{\mathrm{rec}}
       =\operatorname{Par}(\mathcal C_{\mathrm{rec}},\operatorname{Mono})
\]
constructed in Proposition~\ref{prop:numerical-structure}.
Sending a total morphism of $\mathcal K_{\mathrm{rec}}$ to its underlying
function gives the isomorphism
$\Tot(\mathcal K_{\mathrm{rec}})\cong\mathcal C_{\mathrm{rec}}$.
Under this identification, restriction to total categories gives the
equivalence $F:\mathcal B_{\mathrm{rec}}\to\mathcal C_{\mathrm{rec}}$
of that proposition.

Decidable equality on $V$ has the meaning fixed in
Appendix~\ref{app:categorical-hypotheses}: it is a morphism
$\epsilon:V\times V\to\Two$ in $\mathcal E$ whose inverse image
of $\mathbf t:1\to\Two$ is the diagonal subfunctor.

\begin{proposition}\label{prop:fork-distinction}
The recursion category $\mathscr R_X$ is not equivalent, as a
restriction category, to the recursion category of partial recursive functions.
The object $V$ has no decidable equality in $\mathcal E$.
\end{proposition}
\begin{proof}
The terminal object of $\mathcal E$ is the constant functor at a singleton.
A subobject with empty component $0$ has independently empty or
singleton components $1$ and $2$, giving four subobjects. A
subobject with singleton component $0$ must also have singleton
components $1$ and $2$, giving one more. Thus the terminal object of $\mathcal E$ has five subobjects up to isomorphism, whereas
the terminal singleton of $\mathcal C_{\mathrm{rec}}$ has two.
A restriction equivalence $\mathscr R_X\simeq\mathrm{Rec}$ would induce
an equivalence of their restriction idempotent completions, hence of their
total categories $\mathcal E$ and $\mathcal C_{\mathrm{rec}}$.
Equivalences preserve terminal objects and their subobject orders,
so this is impossible.

Suppose that $\epsilon$ decides equality on $V$. The functor $1+1$
is constant and sends both nonidentity morphisms of $J$ to
identity functions. Choose distinct $u,v\in V_0$ differing only
in their $z$ coordinate. Then $r_1^Vu=r_1^Vv$, so
$\epsilon_1(r_1^Vu,r_1^Vv)=\mathbf t_1(*)$.
Naturality gives $\epsilon_0(u,v)=\mathbf t_0(*)$, contrary to $u\ne v$.
\end{proof}

\section{Necessity of section lifting for inseparability}
\label{app:lifting-counterexample}

The lifting hypothesis in Theorem~\ref{thm:comparison} cannot be
omitted, even for a faithful range functor that preserves restriction
products and reflects zero morphisms. We construct a source category
containing the partial identities on a nonrecursive set $A\subseteq\N$
and its complement. In the target category of partial functions, the
codiagonal restricted to $A^c$ in the left summand and $A$ in the right
has a section $\N\to\N+\N$. Its value at $n$ lies in the right summand
exactly when $n\in A$. Every total source morphism is recursive in the
chosen codings, so reading the output summand of a lift would decide
membership in $A$. This example disproves the earlier comparison theorem
as stated \cite[Theorem~4.1]{Lengyel2006}.

Fix an acceptable numbering $(\varphi_e)_{e\in\N}$ of the ordinary
partial recursive functions $\N\rightharpoonup\N$. For a partial
numerical function $f$, write $f(x)\mathord\downarrow$ when $f$ is
defined at $x$. Put $K=\{e:\varphi_e(e)\mathord\downarrow\}$.
The set $K$ is not recursive.
Fix an effective Gödel numbering of finite oracle-machine programs. For an
oracle $B\subseteq\N$, let $W_m^B$ be the domain of program $m$ run with oracle $B$.
Fix a recursive bijective pairing function
$\langle-,-\rangle:\N^2\to\N$, with projections $\pi_0,\pi_1$.

The objects of $\mathcal C_K$ are generated from $\N$ by binary
products and disjoint unions. For each such object $X$, let
$\gamma_X:X\to\N$ be the coding bijection obtained from the identity
on $\N$, the pairing function for products, and the even and odd
tags for disjoint unions. For a partial function $f:X\rightharpoonup Y$,
write $D_f\subseteq X$ for its domain of definition. Such an $f$ is a
morphism if and only if $\gamma_X(D_f)$ is c.e.\ relative to $K$ and
$f$ has an ordinary partial recursive extension in the chosen codings.
For each such $f$, write $f_0:X\rightharpoonup Y$ for one such extension,
so $\gamma_Y f_0\gamma_X^{-1}$ is ordinary partial recursive.
Two morphisms are equal if their graphs are equal. The total morphisms of $\mathcal C_K$ are exactly
the total functions $f:X\to Y$ for which
$\gamma_Y f\gamma_X^{-1}:\N\to\N$ is recursive.

Let $F:\mathcal C_K\to\Pfn$ be the inclusion.

Write $\simeq$ for equality of partial values, including simultaneous
undefinedness. The endomorphisms of $\N$ in $\mathcal C_K$ are precisely
the functions $f_{e,m}:\N\rightharpoonup\N$, for $e,m\in\N$, given by
\[
 f_{e,m}(x)\simeq
 \begin{cases}
  \varphi_e(x),&x\in W_m^K,\\
  \text{undefined},&x\notin W_m^K.
 \end{cases}
\]
The domain of $f_{e,m}$ is $W_m^K\cap\operatorname{dom}(\varphi_e)$.
Conversely, each endomorphism has this form by taking an index of its
extension and an oracle index of its domain.

\Needspace{18\baselineskip}
\begin{proposition}\label{prop:missing-lift}
The category $\mathcal C_K$ is a recursion category with
binary restriction coproducts and ranges. The functor $F$ is a faithful range functor, preserves restriction products and
reflects zero morphisms, and $F(1_{\N})\ne0$. Inverse images along
total morphisms in its target preserve binary joins of restriction idempotents.
There are a Turing morphism
$\tau_K:\N\times\N\rightharpoonup\N$ and an isomorphism
$\zeta:\N\to\N+\N$ for which the restriction idempotents
\[
 a_0=(\zeta\tau_K\Delta_{\N})^*(1_{\N}+0_{\N}),\qquad
 a_1=(\zeta\tau_K\Delta_{\N})^*(0_{\N}+1_{\N})
\]
are separated by the partial identities on $A$ and $A^c$ for some
nonrecursive set $A\subseteq\N$. Both partial identities belong to
$\mathcal C_K$, and $D_{a_0}\subseteq A$, $D_{a_1}\subseteq A^c$.
There exists a partial function $s:\N\rightharpoonup\N+\N$ with
\[
 s^{-1}(i_0(\N))=A^c,\qquad s^{-1}(i_1(\N))=A.
\]
For every such $s$, there is no morphism
$\ell:\N\rightharpoonup\N+\N$ in $\mathcal C_K$ with $F(\ell)=s$.
Moreover, there are parallel morphisms in $\mathcal C_K$
with disjoint restriction idempotents and no common upper bound in
the restriction order, although finite joins of restriction idempotents
exist.
\end{proposition}

\begin{proof}
For morphisms $f:X\rightharpoonup Y$ and $g:Y\rightharpoonup Z$,
the composite has extension $g_0f_0$ and domain
$D_{gf}=D_f\cap f_0^{-1}(D_g)$.
This domain is c.e.\ relative to $K$: enumerate $D_f$, compute the
corresponding $f_0$-values, and test for their appearance in the
enumeration of $D_g$, using dovetailing. Identities and associativity
are inherited from partial functions. Restriction is the partial
identity on $D_f$, which has the identity as an extension.
Empty partial functions give restriction zeros.

For $f:X\rightharpoonup Y$ and $g:X\rightharpoonup Z$, the
restriction pairing $\langle f,g\rangle:X\rightharpoonup Y\times Z$
has domain $D_f\cap D_g$ and ordinary partial recursive extension
$\langle f_0,g_0\rangle$. For $u:X\rightharpoonup Z$ and
$v:Y\rightharpoonup Z$, the copairing $[u,v]:X+Y\rightharpoonup Z$
has domain $D_u+D_v$ and extension $[u_0,v_0]$. These domains are
c.e.\ relative to $K$. The projections and injections are recursive,
so the restriction product and coproduct of partial functions have
their universal properties in $\mathcal C_K$. Product with a zero morphism is zero, and the chosen
recursive coding isomorphisms make the category isotypical.

The set $f(D_f)$ is c.e.\ relative to $K$: enumerate $D_f$ and run
$f_0$ on its elements. The partial identity on this image belongs to
$\mathcal C_K$ and is the range of $f$. Leastness and the agreement law
hold for partial functions: equality after $f$ gives equality on
every value in its image, including equality of definedness.
Ranges commute with restriction products because images of products
of partial functions are products of images. Restriction idempotents
are the partial identities on the subsets c.e.\ relative to $K$;
their order corresponds to inclusion, and their finite joins are
partial identities on unions.

Define $\tau_K:\N\times\N\rightharpoonup\N$ by
$\tau_K(\langle e,m\rangle,x)\simeq f_{e,m}(x)$.
Its domain consists of the pairs $(\langle e,m\rangle,x)$ such that
$x\in W_m^K$ and $\varphi_e(x)\mathord\downarrow$. Running the two
computations in parallel semidecides this set relative to $K$.
The function $(\langle e,m\rangle,x)\mapsto\varphi_e(x)$ is an
ordinary partial recursive extension.
To prove its Turing property, let
$v:\N\times\N\rightharpoonup\N$ be a morphism, with ordinary
partial recursive extension $v_0:\N\times\N\rightharpoonup\N$ and
domain $D_v$ c.e.\ relative to $K$. Specializing the ordinary program
for $v_0$ gives a total recursive function $t:\N\to\N$ such that
$\varphi_{t(z)}(x)\simeq v_0(z,x)$.
For oracle programs, let $\operatorname{spec}(m,z)$ be the index of the program that,
on input $x$, computes $\langle z,x\rangle$ and runs program $m$
on that input with the same oracle. The function $\operatorname{spec}:\N^2\to\N$ is
total recursive and satisfies, for every oracle $B\subseteq\N$,
\[
 x\in W_{\operatorname{spec}(m,z)}^B\quad\Longleftrightarrow\quad
 \langle z,x\rangle\in W_m^B.
\]
Choose an oracle-machine index $m_v$ with
$W_{m_v}^K=\{\langle z,x\rangle:(z,x)\in D_v\}$.
Then $W_{\operatorname{spec}(m_v,z)}^K=\{x:(z,x)\in D_v\}$.
Thus $r(z)=\langle t(z),\operatorname{spec}(m_v,z)\rangle$ defines a total
morphism $r:\N\to\N$ of $\mathcal C_K$, and
$v=\tau_K(r\times1_{\N})$, with equality of domains and values.
For $w:X\times\N\rightharpoonup\N$, apply this construction to
$v=w(\gamma_X^{-1}\times1_{\N})$. The parameter for $w$ is
$r\gamma_X:X\to\N$, since
$\tau_K((r\gamma_X)\times1_{\N})=v(\gamma_X\times1_{\N})=w$.
Hence $\tau_K$ is a Turing morphism.

The functor $F$ is faithful and preserves restrictions, zeros,
ranges, binary restriction products, and coproducts. It also reflects
zero morphisms. Inverse images along total morphisms in $\Pfn$ preserve unions,
and $F(1_{\N})\ne0$.

Use the total recursive isomorphism
\[
 \zeta:\N\longrightarrow\N+\N,\qquad
 \zeta(2n)=i_0(n),\quad \zeta(2n+1)=i_1(n).
\]
Put $d=\tau_K\Delta_{\N}:\N\rightharpoonup\N$ and
$a_0=(\zeta d)^*(1_{\N}+0_{\N})$,
$a_1=(\zeta d)^*(0_{\N}+1_{\N})$.
For $q\in\N$, write
$p(q)\simeq\varphi_{\pi_0(q)}(q)$. These restriction idempotents
are the partial identities on the sets
\[
 \begin{aligned}
 D_{a_0}&=\{q:q\in W_{\pi_1(q)}^K,
                    \ p(q)\mathord\downarrow\text{ with an even value}\},\\
 D_{a_1}&=\{q:q\in W_{\pi_1(q)}^K,
                    \ p(q)\mathord\downarrow\text{ with an odd value}\}.
 \end{aligned}
\]
Let $A=\{q:p(q)\mathord\downarrow\text{ with an even value}\}$.
This is an ordinary c.e.\ set and is decidable relative to $K$.
For the latter assertion, uniformly construct a program that ignores
its input, simulates $p(q)$, and halts precisely when the output is
even; membership of its index in $K$ decides membership of $q$ in $A$.
Thus $A$ and $A^c$ are c.e.\ relative to $K$, and their partial
identities are complementary restriction idempotents in $\mathcal C_K$.
They separate $a_0,a_1$ because
$D_{a_0}\subseteq A$ and $D_{a_1}\subseteq A^c$.

The set $A$ is not recursive. Choose an ordinary
total recursive function $h:\N\to\N$ such that $\varphi_{h(n)}$
ignores its input, simulates $\varphi_n(n)$, and returns $0$ if that
simulation halts. For every $n,m\in\N$,
\[
 n\in K\quad\Longleftrightarrow\quad
 \langle h(n),m\rangle\in A.
\]
Thus any fixed $m$ gives a many-one reduction of $K$ to $A$.
For a subset $B$ of a set $Y$, write $1_B:Y\rightharpoonup Y$ for
the partial identity on $B$. The source morphism
$p_A=\nabla_{\N}(1_{A^c}+1_A):\N+\N\rightharpoonup\N$
is a partial injection. Its unique section $s_A:\N\to\N+\N$ in $\Pfn$ is
\[
 s_A(n)=
 \begin{cases}
  i_1(n),&n\in A,\\
  i_0(n),&n\notin A.
 \end{cases}
\]
Take $P=F(1_A)$ and $N=F(1_{A^c})$ in Theorem~\ref{thm:comparison}.
Since $A\cup A^c=\N$, we have $P\vee N=1_{\N}=F(1_{\N})\ne0$.
Thus the conclusion $P\vee N\ne1_{\N}$ fails if the lifting
hypothesis is omitted. For any
$s:\N\rightharpoonup\N+\N$ with
$s^{-1}(i_0(\N))=A^c$ and $s^{-1}(i_1(\N))=A$,
these inverse images cover $\N$, so $s$ is total. Here the coproduct
comparison $\chi_{\N,\N}$ is the identity on the tagged union. A source
lift $\ell$ would therefore be a total recursive function. Let
$\operatorname{tag}:\N+\N\to\N$ send $i_j(k)$ to $j$ for $j=0,1$.
Then $\operatorname{tag}\,\ell$ would be the characteristic function of
$A$: its value is $1$ exactly on $s^{-1}(i_1(\N))=A$.
This contradicts the nonrecursiveness of $A$.

The morphisms $i_1 1_A$ and $i_0 1_{A^c}$ belong to
$\mathcal C_K$: they have the total recursive extensions $i_1$
and $i_0$, respectively. Their domains are disjoint. Any common
upper bound would agree with the first morphism on $A$ and the second
on $A^c$. It would therefore be the total function $s_A$, which
is not a source morphism. Thus no such upper bound exists.
\end{proof}

The target $\Pfn$ is split because each partial identity splits through
its domain. Singleton partial identities are connected and jointly
epimorphic, so the target is locally connected. For a partial
monomorphism $p:X\rightharpoonup Y$, testing on maps $1\to X$
shows that $p$ is injective on $D_p$. Define $s:Y\rightharpoonup X$
on $p(D_p)$ by $s(p(x))=x$ for $x\in D_p$. Then
$ps=1_{p(D_p)}=\bar s$ and $psp=p$, as weak choice requires.
For every endomorphism $u$ of $\N$ in $\mathcal C_K$, choose $e,m$
with $u=f_{e,m}$. The constant morphism $r_u:\N\to\N$ of value
$\langle e,m\rangle$ satisfies $r_u^2=r_u$ and
$\tau_K(r_u\times1_{\N})=u\,\mathrm{pr}_2$, where
$\mathrm{pr}_2:\N^2\to\N$ is the second projection.
Thus $\tau_K$ satisfies the weak Turing hypothesis. Nevertheless $1_A$ and $1_{A^c}$ separate
the diagonal pair in $\mathcal C_K$. The earlier proof
\cite[p.~11]{Lengyel2006} chooses a Turing index for $\zeta^{-1}f$, where
$f$ is the section of the restricted codiagonal. Here the corresponding
target endomorphism is $F(\zeta)^{-1}s_A:\N\to\N$. A source morphism
$u:\N\rightharpoonup\N$ with $F(u)=F(\zeta)^{-1}s_A$ would give a lift
$\ell=\zeta u:\N\rightharpoonup\N+\N$, since $F(\zeta u)=s_A$.
Proposition~\ref{prop:missing-lift} excludes such a lift.

\section{Faithful model interpretations and theory extension}\label{app:faithful-family}

All theories in this appendix are in the language of arithmetic.
Fix a consistent extension $T$ of $\PA$, and let $\mathcal M_T$ be the
set of models of $T$ with underlying set $\N$.
Completeness and
the downward L\"owenheim--Skolem theorem imply
$\mathcal M_T\ne\varnothing$: every model of $T$ is infinite, and a
countably infinite model can be transported to the carrier $\N$.

Define the product category
$\mathcal D_T=\prod_{M\in\mathcal M_T}\Pfn$.
An object is a family of sets $A=(A_M)_M$. A morphism
$f:A\rightharpoonup B$ is a family
$(f_M:A_M\rightharpoonup B_M)_M$. Composition and the
restriction, range, restriction-product, and coproduct operations are coordinatewise.
The functors of Proposition~\ref{prop:model} combine to give
$F_T:S_T\to\mathcal D_T$, defined by $F_T(X)=(X_M)_M$ and
$F_T([e]_T)=(F_M[e]_T)_M$.

\begin{theorem}\label{thm:faithful}
The functor $F_T$ is faithful and preserves restrictions, zeros, binary
restriction products and coproducts, ranges, and finite joins of
restriction idempotents. The category
$\mathcal D_T$ is split and locally connected, satisfies weak choice,
and has inverse images preserving binary joins of restriction
idempotents. Moreover,
$F_T(1_\omega)\ne0$.
\end{theorem}
\begin{proof}
Preservation follows coordinatewise from Proposition~\ref{prop:model}.
Suppose $[e]_T,[e']_T:X\rightharpoonup Y$ are distinct. By
\eqref{eq:uniform}, $T$ does not prove the sentence
$\forall x\forall y\,(G_e(x,y)\leftrightarrow G_{e'}(x,y))$.
Its negation is therefore consistent with $T$.
Completeness and downward L\"owenheim--Skolem give
$M\in\mathcal M_T$ in which the two graphs differ. Hence
$F_M([e]_T)\ne F_M([e']_T)$, so $F_T([e]_T)\ne F_T([e']_T)$.

A restriction idempotent in $\mathcal D_T$ is a family of partial
identities on subsets. Its splitting uses those subsets as the
coordinate sets. For $M\in\mathcal M_T$ and $x\in A_M$, let $1_{M,x}$ be the
partial identity on $\{x\}$ at $M$ and zero elsewhere.
Every idempotent below $1_{M,x}$ is zero or $1_{M,x}$, since a subset
of $\{x\}$ is empty or all of $\{x\}$. Hence $1_{M,x}$ is connected.
For $f,g:A\rightharpoonup B$, equality
$f\,1_{M,x}=g\,1_{M,x}$ means $f_M(x)$ and $g_M(x)$ are both undefined
or are defined and equal. If these equations hold for every $M,x$,
then $f_M=g_M$ for every $M$, whence $f=g$.
This proves local connectedness.

Let $p:A\rightharpoonup B$ be a partial monomorphism. If
$p_M(x)=p_M(x')$ is defined, take the family with a singleton at $M$
and the empty set elsewhere. The two total maps from this family to $A$
selecting $x,x'$ have equal composites with $p$. Their composites with
$\bar p$ are therefore equal, so $x=x'$. For each $M$, invert the
injection $p_M|_{\operatorname{dom}(p_M)}$ on its image. These
partial inverses form a section of $p$.
Inverse images commute with unions coordinatewise. Since
$\mathcal M_T$ and each $X_M$ are nonempty, $F_T(1_X)\ne0$ for
every object $X$, in particular for $X=\omega$.
\end{proof}

For consistent computably enumerable $T\supseteq\PA$, the source $S_T$
is not locally connected \cite[Corollary 4.4, pp.~657--658]{DPM}.

For an inclusion $T\subseteq T'$ of consistent theories, the quotient
functor $\mathsf{quot}_{T,T'}:S_T\to S_{T'}$ fixes objects and sends
$[e]_T$ to $[e]_{T'}$. Every $T$-proof of graph equivalence is a
$T'$-proof. Composition uses the same program index in both quotients,
and the range formula $R_e(y)=\exists x\,G_e(x,y)$ depends only on $e$.
The functor preserves restrictions, zeros, ranges, binary restriction
products and coproducts, and satisfies $\mathsf{quot}_{T,T'}(\tau_T)=\tau_{T'}$.
Since $\mathcal M_{T'}\subseteq\mathcal M_T$, restriction of families
defines the projection
$\pi_{T,T'}:\mathcal D_T\to\mathcal D_{T'}$. Fixing the assignments
$X\mapsto X_M$ once for each arithmetic structure gives a strictly
commuting square:
\[
\begin{tikzcd}[column sep=large]
 S_T \arrow[r,"\mathsf{quot}_{T,T'}"] \arrow[d,"F_T"'] &
 S_{T'} \arrow[d,"F_{T'}"]\\
 \mathcal D_T \arrow[r,"\pi_{T,T'}"'] & \mathcal D_{T'}.
\end{tikzcd}
\]
On a morphism $[e]_T$, both composites have, at every
$M\in\mathcal M_{T'}$, the partial function defined by interpreting
$G_e$ in $M$. For $T\subseteq T'\subseteq T''$, the quotient
functors satisfy $\mathsf{quot}_{T',T''}\mathsf{quot}_{T,T'}=\mathsf{quot}_{T,T''}$, and the coordinate
projections satisfy
$\pi_{T',T''}\pi_{T,T'}=\pi_{T,T''}$.
The identity cases follow from the same definitions.

\subsection{Inseparable pairs under theory extension}

\begin{corollary}\label{cor:pair}
Let $T\supseteq\PA$ be consistent.
Fix a Turing morphism $\tau:\omega\times\omega\rightharpoonup\omega$ in $S_T$.
Choose an isomorphism $\zeta_0:\omega\to\omega+\omega$ in $S_{\PA}$ and put
$\zeta=\mathsf{quot}_{\PA,T}(\zeta_0)$. Define
\[
 d=\tau\Delta_\omega,\qquad
 a_0=(\zeta d)^*(1_\omega+0_\omega),\qquad a_1=(\zeta d)^*(0_\omega+1_\omega).
\]
Then $a_0,a_1$ are inseparable in $S_T$. For every consistent
extension $T'\supseteq T$, let $Q=\mathsf{quot}_{T,T'}$. The pair
$Q(a_0),Q(a_1)$ is the inseparable diagonal pair for $Q(\tau)$ and
$Q(\zeta)$ in $S_{T'}$.
\end{corollary}
\begin{proof}
Corollary~\ref{cor:model-pair} gives the first assertion, since
$\mathcal M_T\ne\varnothing$.
Given $f:X\times\omega\rightharpoonup\omega$ in $S_{T'}$, choose an index
$e$ with $f=[e]_{T'}$. Then $\tilde f=[e]_T:X\times\omega\rightharpoonup\omega$
satisfies $Q(\tilde f)=f$. Choose a total $g:X\to\omega$ in $S_T$
with $\tilde f=\tau(g\times1_\omega)$. Then $Q(g)$ is
total and $f=Q(\tau)(Q(g)\times1_\omega)$.
Thus $Q(\tau)$ is a Turing morphism in $S_{T'}$. Since
$Q$ preserves the operations defining $a_0,a_1$,
Corollary~\ref{cor:model-pair} applied to $T'$ gives inseparability
of their images.
\end{proof}

The morphism $F_T(\tau_T)$ is not a Turing morphism in $\mathcal D_T$.
Fix $M\in\mathcal M_T$ and put
$t=F_M(\tau_T):|M|\times|M|\rightharpoonup |M|$.
Define $h:|M|\rightharpoonup|M|$ to have constant value $0^M$ on
the domain
\[
 \operatorname{dom}(h)=\{x\in|M|:(x,x)\notin\operatorname{dom}(t)\}.
\]
Let $\mathbf1$ be the family of singleton sets. Take the morphism
$\mathbf1\times F_T\omega\rightharpoonup F_T\omega$ whose
$M$-coordinate is $h$ under $1\times|M|\cong|M|$, and whose other
coordinates are zero. A Turing factorization with a total parameter
$\mathbf1\to F_T\omega$ would give an $m\in|M|$ with
$h(x)\simeq t(m,x)$ for every $x$. At $x=m$, equality of domains and the
definition of $h$ give
\[
 (m,m)\in\operatorname{dom}(t)
 \quad\Longleftrightarrow\quad m\in\operatorname{dom}(h)
 \quad\Longleftrightarrow\quad (m,m)\notin\operatorname{dom}(t).
\]

Taking coordinate domains identifies the restriction idempotents on
a family $A$ in $\mathcal D_T$ with the Boolean lattice
$\prod_{M\in\mathcal M_T}\mathcal P(A_M)$.
For disjoint restriction idempotents $a,b$ on $X$ in $S_T$, the pair
$F_T(a),F_T(b)$ is therefore separated by $F_T(a)$ and its complement.
For complementary $c,c'$ on $X$ in $S_T$, Lemma~\ref{lem:switch} gives
a total $s:X\to X+X$ whose interpretation in every $M\in\mathcal M_T$
is, under the coproduct identification, the unique section of
$\nabla_{X_M}(F_M(c')+F_M(c))$.

\begin{proposition}\label{prop:standard-separability-counterexample}
Assume that $\PA$ is consistent. There are $\Sigma_1$ formulas
$C_0(x),C_1(x)$ such that $\PA\vdash\forall x\,\neg(C_0(x)\land C_1(x))$
and neither formula has a solution in $\N$, yet the restriction
idempotents $[C_0]_{\PA},[C_1]_{\PA}$ on $\omega$ are inseparable
in $S_{\PA}$.
\end{proposition}
\begin{proof}
Fix a contradiction $\bot$ of arithmetic. Let $G$ be the $\Sigma_1$
sentence asserting that $\PA$ proves $\bot$, using the usual
arithmetized proof predicate.
Consistency gives $\N\models\neg G$. By G\"odel's second
incompleteness theorem \cite[Satz~XI, p.~196]{Goedel1931}\cite[Theorem~30, p.~210]{Kleene1952},
$\PA\nvdash\neg G$. Hence $T'=\PA+G$ is consistent.

For the diagonal predicates $\alpha,\beta$ of
Section~\ref{subsec:arithmetic-internal-comparison}, put
$C_0(x)\equiv G\land\alpha(x)$ and $C_1(x)\equiv G\land\beta(x)$.
Witness search for $C_i(x)$, returning $x$ on success, represents
the partial identity $[C_i]_{\PA}$ for $i=0,1$.
The $\PA$-provable disjointness of $\alpha,\beta$ gives the asserted
disjointness of $C_0,C_1$. Both standard domains are empty since
$\N\models\neg G$.

Since $T'\vdash G$, the quotient $\mathsf{quot}_{\PA,T'}$ sends
$[C_0]_{\PA},[C_1]_{\PA}$ to $[\alpha]_{T'},[\beta]_{T'}$,
respectively. These are the images of the diagonal pair for
$\tau_{\PA}$ and $\zeta$ of Section~\ref{subsec:arithmetic-internal-comparison},
so Corollary~\ref{cor:pair} makes them inseparable in $S_{T'}$.
The quotient preserves order by \eqref{eq:domain-order} and preserves
complements because it preserves meets, joins, zero and identity.
It would therefore send a separator of $[C_0]_{\PA},[C_1]_{\PA}$
in $S_{\PA}$ to a separator of $[\alpha]_{T'},[\beta]_{T'}$ in $S_{T'}$,
contradicting their inseparability.
\end{proof}

\subsection{Provability of numeral instances}

In this subsection suppose that $T$ is computably enumerable.
For a restriction idempotent
$c=[C]_T$ on $\omega$, define the subset of the standard natural numbers
\begin{equation}\label{eq:observation}
 E_T(c)=\{n\in\N:T\vdash C(\underline{n})\}.
\end{equation}
Proof enumeration makes $E_T(c)$ computably enumerable, and
\eqref{eq:domain-order} makes it independent of the representative.
Thus $E_T$ maps the restriction idempotents on $\omega$ in $S_T$
to $\mathcal P(\N)$. It preserves order, finite meets, top and
bottom. For a consistent c.e.\ extension $T'\supseteq T$, every
$T$-proof is also a proof from $T'$, so
$E_T(c)\subseteq E_{T'}(\mathsf{quot}_{T,T'}c)$. For $n\in\N$ choose a constant-function index
$\operatorname{const}(n)$ for which
$\PA\vdash\forall x\forall y\,
(G_{\operatorname{const}(n)}(x,y)\leftrightarrow y=\underline{n})$, and put
$\kappa_n=[\operatorname{const}(n)]_T:\omega\to\omega$. Then
\begin{equation}\label{eq:faithful-observation}
 n\in E_T(c)
 \quad\Longleftrightarrow\quad c\kappa_n=\kappa_n
 \quad\Longleftrightarrow\quad
 F_T(c)F_T(\kappa_n)=F_T(\kappa_n).
\end{equation}
The composition formula makes
$G_{\operatorname{comp}(j_C,\operatorname{const}(n))}(x,y)$
$T$-provably equivalent to $C(\underline{n})\land y=\underline{n}$, which gives
the first equivalence.
The second follows from faithfulness of $F_T$. In the product
category the last equality holds exactly when
$M\models C(\underline{n})$ for every $M\in\mathcal M_T$.

Standard interpretation can also fail to reflect disjointness. Assume
$\PA$ is consistent. With $G$ as in the proof of
Proposition~\ref{prop:standard-separability-counterexample}, take the unary
predicates $A(x)\equiv G$ and $B(x)\equiv(x=x)$.
Their standard domains are $\varnothing$ and $\N$. In $\PA$ their
disjointness is equivalent to $\neg G$, which is unprovable in $\PA$
by G\"odel's second incompleteness theorem. In
Proposition~\ref{prop:standard-separability-counterexample}, $\PA$ proves
$C_0,C_1$ disjoint. The recursive set $\varnothing$ separates
their two empty standard domains, yet their restriction idempotents are
inseparable in $S_{\PA}$.

\subsection{The theory of the standard model}

Put $T=\operatorname{Th}(\N)$. Both $S_T$ and $\mathrm{Rec}$ have
the terms in $\mathsf O$ as objects. On a morphism $[e]_T:X\rightharpoonup Y$,
standard interpretation gives $\varphi_e:|X|\rightharpoonup|Y|$ as in
Section~\ref{subsec:numerical-realization}.
For each pair of objects $X,Y$ it gives a bijection
\[
 S_T(X,Y)\longrightarrow\mathrm{Rec}(X,Y),\qquad
 [e]_T\longmapsto\varphi_e .
\]
Indeed, the inverse sends a partial recursive function to the class
of any program computing it on its indicated type. Two such programs
represent the same class because their graph equality in
\eqref{eq:uniform} is true in $\N$, hence belongs to $T$.
Standard interpretation preserves identities and composition.
These bijections therefore give an isomorphism of categories with
the indicated common objects.
By Corollary~\ref{cor:pair}, $S_T$ has an inseparable pair although
$T=\operatorname{Th}(\N)$ is complete.

\section{Reading the Lean proofs}\label{app:reading-lean-proofs}

\newcommand{\CEIproof}[3]{\href{https://github.com/flengyel/CategoricalEssentialIncompleteness/blob/cei-manuscript-v204/Lean/#1.lean\##2}{#3}}

\subsection{Restriction and extension of an interpretation}

Fix a variable object $V$ and a family
\texttt{NullaryPresentations} on $V$.
It supplies parameter-stable syntax for every object of atoms and an
initial derivation algebra for every axiom subobject. Under the hypotheses of
Theorem~\ref{thm:free-first-order-adjunction}, parameterized lists give such a family.
Conversely, keep $V$ fixed. For each $A$, take the language whose only
nonlogical symbols are nullary predicates indexed by $1+A$. If its syntax
algebra is initial and stable under parameters for every $A$, then every $A$
has a parameterized list object
(\hyperref[par:lists-from-syntax]{Appendix~\ref*{app:categorical-hypotheses}}).\footnote{%
\CEIproof{CategoricalEssentialIncompleteness/V46NullaryPresentationAdjunction}{L27-L31}{The family of presentations},
\CEIproof{CategoricalEssentialIncompleteness/V46SyntaxFromParameterizedLists}{L44-L53}{its construction from lists},
and \CEIproof{CategoricalEssentialIncompleteness/V46ParameterizedListCriterion}{L18-L29}{the converse for fixed $V$}.}

Let $(X,a,b)$ be an object of $\mathsf{Pair}_c(\mathcal D)$ and
$(P,T)$ a consistent theory in $\mathsf{FO}_V(\mathcal D)$.
The bijection of Theorem~\ref{thm:free-first-order-adjunction} is
\[
 \operatorname{Hom}_{\mathsf{FO}_V(\mathcal D)}(\Sigma_{\mathrm{FO}}(X,a,b),(P,T))
 \cong
 \operatorname{Hom}_{\mathsf{Pair}_c(\mathcal D)}((X,a,b),J_{\mathrm{FO}}(P,T)).
\]
Given a translation $\sigma:\Sigma_{\mathrm{FO}}(X,a,b)\to(P,T)$,
\texttt{restrict} composes the atomic sentence morphism $\theta_X:X\to S_X$
with the sentence morphism $\sigma_S:S_X\to S_P$ to give
$f=\sigma_S\theta_X:X\to S_P$. Lean writes this composite as
$\theta_X\mathbin{\gg}\sigma_S$. Since $T_{a,b}\leq\sigma_S^*T$
and $\sigma_S$ preserves negation, the positive and negative axioms
give $a\leq f^*T$ and $b\leq f^*(\nu_P^*T)$, where $\nu_P$ is
negation on $S_P$. These inequalities make $f$ a morphism of pairs.
Conversely, \texttt{extend} takes an assignment $f:X\to S_P$ satisfying
$a\leq f^*T$ and $b\leq f^*(\nu_P^*T)$.
The interpretation $\widehat f$ sends each variable to its variable term
in $P$ and each propositional atom to the closed sentence assigned by $f$.
Substitution fixes these sentences.
Induction on formulas shows that the interpretation commutes with
admissible substitution. By the two inequalities, the restriction of
$f$ to $a$ and the restriction of $\nu_P f$ to $b$ both factor through
$T\hookrightarrow S_P$. Closure under deduction gives
$\widehat f_!T_{a,b}\leq T$.

In \texttt{homEquiv}, extending the restriction of $\sigma$ recovers
$\sigma$ by uniqueness of the interpretation on generators. Restricting
$\widehat f$ recovers $f$ by its defining equation
$\widehat f_S\theta_X=f$. Restriction of the identity on
$\Sigma_{\mathrm{FO}}(X,a,b)$ gives the unit $\theta_X$. Extension of the
identity on $J_{\mathrm{FO}}(P,T)$ gives the counit, which interprets the
propositional atom $\theta_{S_P}(\varphi)$ as the sentence $\varphi$
itself.\footnote{\CEIproof{CategoricalEssentialIncompleteness/V46SignedFirstOrderAdjunction}{L27-L56}{The hom-set bijection}
and \CEIproof{CategoricalEssentialIncompleteness/V46SignedFirstOrderAdjunction}{L58-L91}{its naturality, unit and counit}.}

\subsection{Separators and complete extensions}

Let $i_a:X_a\hookrightarrow X$ and $i_b:X_b\hookrightarrow X$ represent
disjoint subobjects $a,b$. In Corollary~\ref{cor:signed-first-order-incompleteness},
$T_{a,b}$ is the least sentence theory containing the images of
$\theta_X i_a$ and $\nu_X\theta_X i_b$. Suppose that $T_{a,b}$ is consistent and $(a,b)$ is inseparable.
If a consistent closed extension $U$ of $T_{a,b}$ were complete, its
theorem and refutation subobjects $U$ and $\nu_X^*U$ would be
complementary in $S_X$. Pullback along $\theta_X$ gives complementary
subobjects of $X$, and the signed axioms give the two inequalities
\[
   a\leq\theta_X^*U,\qquad b\leq\theta_X^*(\nu_X^*U).
\]
Thus the two inverse images would separate $a$ and $b$.

Conversely, a separator defines $d:X\to 1+1$ with value true on $a$
and false on $b$. Interpret terms in the terminal object, atoms by $d$,
equality by true, negation and implication by their Boolean operations,
and $\forall v\,\varphi$ by the value of $\varphi$. Admissible substitution
fixes the nullary atoms. Every equality has value true, and the other
constructors preserve equality of values. Hence substitution preserves the
valuation, and the instantiation and equality-substitution schemes have value true. The other
logical schemes have value true, and modus ponens and generalization
preserve truth, so the true sentences form a
closed theory, \texttt{booleanTheory}. It contains the signed axioms
and hence $T_{a,b}$. Boolean negation interchanges true and false, so
the theory is consistent and complete. This extension rules out
essential incompleteness of $T_{a,b}$.\footnote{\CEIproof{CategoricalEssentialIncompleteness/V46SignedSubobjectIncompleteness}{L43-L75}{The two implications}
and \CEIproof{CategoricalEssentialIncompleteness/V46SignedBooleanExtension}{L28-L74}{the Boolean extension}.
The \CEIproof{CEIPalomar/Solution}{L86-L93}{subobject formulation}
of Corollary~\ref{cor:signed-first-order-incompleteness}
and the \CEIproof{CEIPalomar/Solution}{L99-L110}{Boolean-assignment theorem}
apply to a nullary calculus with atom object $X$.}

\subsection{One valuation for two derivations}

The consistency assertion in Lemma~\ref{lem:arithmetic-signed-theory}
concerns the theory $t_{\pm}$ generated by the arithmetic diagonal pair.
Proposition~\ref{prop:finite-support-consistency} applies to this pair.
For an arbitrary atom object with decidable equality, \texttt{SupportSound}
asserts that a list defines a valuation making the conclusion of a
sentence derivation true if, after every change of parameter, the list
contains the indices of the derivation's positive axiom leaves and
excludes all negative axiom indices.\footnote{%
\CEIproof{CategoricalEssentialIncompleteness/V46FiniteSupportDerivation}{L163-L170}{The soundness condition for list valuations}.}
Appendix~\ref{app:finite-support-consistency} proves this condition by
induction on derivations with the list as parameter.\footnote{%
\CEIproof{CategoricalEssentialIncompleteness/V46SignedConsistencyFromLists}{L30-L40}{Initiality over the list object and soundness}.}
In the arithmetic word coding, the record of each rule application follows
the words for its premise derivations, taken in premise order. Lemma~\ref{lem:syntactic-derivation-initiality}
uses recursively paired nodes. At each arity $n$, the recoding $\rho_n$
from left-associated powers to right-associated tuples preserves the
order of the premises, and $\PA$ proves the inverse equations.
Conversion between the word and tree codes gives an isomorphism of
derivation algebras over the formula object.\footnote{%
\CEIproof{CategoricalEssentialIncompleteness/V46DerivationTupleCoding}{L251-L256}{The inverse equations in PA}
and \CEIproof{CategoricalEssentialIncompleteness/V46DerivationTreeComparison}{L154-L164}{the isomorphism over judgments and of rule algebras}.}

Fix a model $M\models\PA$. Suppose $p,q$ code derivations in $M$ from the
signed calculus with conclusions $\varphi,\neg\varphi$, respectively.
For a coded derivation $r$ in $M$, write $c(r)$ for its conclusion and
$L_r$ for the list of indices of its positive axiom leaves $P_n$.
The definition \texttt{jointSupport} concatenates $L_p$ and $L_q$.
Write $L$ for the resulting list in $M$.
In the predicate category of $\PA$, let $N$ be the number object and
$j^{\pm}:S^{\pm}\hookrightarrow\Fm^{\pm}$ the sentence inclusion of
the signed language. With $\theta^{\pm}:N\to S^{\pm}$ its atomic
sentence morphism, the valuation satisfies
\[
  v:\List N\times\Fm^{\pm}\longrightarrow\Two,
  \qquad v(\ell,j^{\pm}\theta^{\pm}x)=\mem(x,\ell).
\]
Let $v^M$ be the interpretation of $v$ in $M$. With $L$ fixed, the assertion
\[
  (\forall n\in L_r\;\; n\in L)\quad\Longrightarrow\quad
  v^M(L,c(r))=\mathrm{true}
\]
is arithmetical in $r$. The maps $r\mapsto L_r$, $r\mapsto c(r)$ and
the valuation have arithmetically definable graphs, and membership in
a coded list is arithmetical. At a positive axiom leaf the
antecedent puts its index in $L$. At a negative axiom leaf the index
lies in the negative diagonal domain, disjoint from the positive domain
containing every entry of $L$. Logical axiom instances have value true.
At a rule application, every positive axiom index of a premise also
occurs in $L_r$. The premise words are shorter than the word for $r$,
and modus ponens and generalization preserve truth. Induction in $M$ on
a bound for the word length therefore proves the implication for every $r$.
It applies to $p$ and $q$, even when their lengths are nonstandard.
Their conclusions would both be true at $L$, contrary to Boolean negation.
An atom is true under this valuation exactly when its index occurs in $L$.
A separator would have to assign true to the entire positive
diagonal domain. Since the argument holds in
every model of $\PA$, first-order completeness gives a proof in $\PA$
that no two derivations in the signed calculus conclude a formula and its
negation.\footnote{\CEIproof{CategoricalEssentialIncompleteness/V46SignedPredicateConsistency}{L149-L172}{The common list},
\CEIproof{CategoricalEssentialIncompleteness/V46DerivationInternalInduction}{L33-L80}{induction on word length},
\CEIproof{CategoricalEssentialIncompleteness/V46SignedPredicateConsistency}{L202-L208}{the contradiction},
and \CEIproof{CategoricalEssentialIncompleteness/V46EquationalSignedTheory}{L177-L179}{provability in PA for the even and odd diagonal predicates}.
If $\PA$ is consistent, the inverse images of the two summands under
$\zeta\tau_{\PA}\Delta_\omega$ are inseparable and their
\CEIproof{CategoricalEssentialIncompleteness/V46EquationalSignedTheory}{L98-L106}{signed theory}
is consistent and essentially incomplete.
The \CEIproof{CEIPalomar/Solution}{L116-L145}{existence theorem}
takes two diagonal subobjects in the predicate category of $\PA$ as its witness.}

\subsection{The lift of a conditional}

In Theorem~\ref{thm:comparison}, let $F:\mathscr R\to\mathcal A$ be
the range functor and let $a_0,a_1$ be the inverse images of the two
summand restriction idempotents under $h=\zeta\tau\Delta_U:U\rightharpoonup U+U$.
The disjoint restriction idempotents $P,N$ on $FU$ satisfy $F(a_0)\leq P$ and
$F(a_1)\leq N$. The conditional $s:FU\rightharpoonup FU+FU$ has
summand inverse images $N,P$, in that order.

Let $\chi_{U,U}:FU+FU\to F(U+U)$ be the coproduct isomorphism. Given
a lift $\ell:U\rightharpoonup U+U$ with $F\ell=\chi_{U,U}s$,
\texttt{turing\_diagonal} supplies a total
$g:U\to U$ with $hg=\ell g$. Set
$H=\chi_{U,U}^{-1}Fh:FU\rightharpoonup FU+FU$. Applying $F$ to $hg=\ell g$
gives $H(Fg)=s(Fg)$. Taking inverse images of the two summand idempotents
along this common morphism gives
\[
 (Fg)^*N=(Fg)^*F(a_0)\leq (Fg)^*P,\qquad
 (Fg)^*P=(Fg)^*F(a_1)\leq (Fg)^*N.
\]
The inequalities give $(Fg)^*P=(Fg)^*N$. Since $P$ and $N$ are disjoint
and inverse image preserves \mbox{meets} and zero, both inverse images are zero.\footnote{\CEIproof{CategoricalEssentialIncompleteness/V46Comparison}{L86-L139}{The two inverse images under $Fg$}.}
The declaration \texttt{range\_inf\_sup\_of\_empty\_\allowbreak preimages} gives
$\ran(Fg)(P\vee N)=0$. If $F(1_U)\ne0$, totality of $Fg$ makes
its range nonzero, so $P\vee N\ne1_{FU}$.\footnote{\CEIproof{CategoricalEssentialIncompleteness/V46Comparison}{L32-L70}{The range of a morphism with two empty inverse images}.}

In Proposition~\ref{prop:missing-lift}, let $A\subseteq\N$ be the
nonrecursive separator. Every partial function
$s:\N\rightharpoonup\N+\N$ whose summand inverse images are $A^c,A$ is
total, since they cover $\N$. The inclusion functor preserves the
underlying partial function, so a source lift would be total and hence
recursive. Reading its output summand would decide membership in $A$.\footnote{\CEIproof{CategoricalEssentialIncompleteness/OracleMissingLift}{L89-L103}{The specified conditional}
and \CEIproof{CategoricalEssentialIncompleteness/V46OracleSeparatorLift}{L88-L157}{arbitrary values in the two summands}.}

\subsection{Evaluation of a theory in the slice}

Let $u:U\hookrightarrow S$ be the consistent theory of
Theorem~\ref{thm:associated-incompleteness}, and let $W$ be a closed
extension of its constant family $B_U(u)$. For evaluation, suppose
that $U$ has a point $\lambda_U:1\to U$. A logical theorem factoring through $u$ supplies such
a point. Let $\operatorname{ev}:\mathcal D/U\to\mathcal D$
take the pullback along $\lambda_U$ and then its domain in $\mathcal D$.
Let $B:\mathcal D\to\mathcal D/U$ be the restriction of $B_U$ to total morphisms. Write
$\varepsilon:\operatorname{ev}B\cong 1_{\mathcal D}$ for the projection isomorphism and
$j:S\hookrightarrow\Fm$ for the sentence inclusion. The definition
\texttt{evaluationTheory} pairs the subobject
$W_0=(\varepsilon_S^{-1})^*\operatorname{ev}(W)\hookrightarrow S$ with its proof of closure.

Let $C(W)\hookrightarrow B(\Fm)$ be the formula subobject generated
by $W$ in the slice. Its evaluation lies over $\operatorname{ev}(B\Fm)$. Put
$C_0=(\varepsilon_{\Fm}^{-1})^*\operatorname{ev}(C(W))\hookrightarrow\Fm$.
Since $(Bj)^*C(W)=W$, preservation of pullbacks by $\operatorname{ev}$ and naturality
$\operatorname{ev}(Bj)\varepsilon_S^{-1}=\varepsilon_{\Fm}^{-1}j$ give $j^*C_0=W_0$. Evaluating the rule
operations and transporting them along $\varepsilon$ makes $C_0$ closed under
the rules. The axioms $W_0$ map into $C_0$ under $j$, so initiality gives
an algebra morphism from their derivation algebra to $C_0$. It follows that
\[
 \operatorname{Gen}(W_0)=j^*C(W_0)\le j^*C_0=W_0 .
\]
Axiom introduction gives the reverse inclusion. If $W$ were consistent and complete, so would be $W_0$,
since evaluation preserves the finite limits, images and coproducts
defining these conditions. Evaluating $B_U(u)\leq W$ gives $u\leq W_0$
under $\varepsilon_S:\operatorname{ev}(BS)\cong S$. Thus a complete consistent closed extension in
the slice would give one in the base. Conversely, for every parameter
object $P$, the constant-family functor $B_P$ takes a complete consistent
closed extension of $u$ to one of $B_P(u)$ in the slice over $P$.\footnote{%
\CEIproof{CategoricalEssentialIncompleteness/V46AssociatedClosedTheories}{L81-L117}{Closure under evaluation and the equivalence at a point}
and \CEIproof{CategoricalEssentialIncompleteness/V46AssociatedClosedTheories}{L68-L76}{the implication for every parameter object}.}

\subsection{A uniform choice of independent sentences}

In Theorem~\ref{thm:uniform-independent-sentences},
$E=(\omega,1_\omega)$ is the number object and $S$ the arithmetic sentence
object in $\mathcal B=\Tot(\Split(S_{\PA}))$. Let $\Gamma_e$ consist
of the axioms of $\PA$ and the sentences on whose codes program $e$
halts. For the proof-search morphism
$\ell=[a_\ell]_{\PA}:\omega\times\omega\rightharpoonup\omega+\omega$ of that theorem,
specialization gives the total morphism $g=[k_{a_\ell}]_{\PA}:\omega\to\omega$ in $S_{\PA}$
with $\tau_{\PA}(g\times1_\omega)=\zeta^{-1}\ell$. Composing its image $\iota_{\PA}(g):E\to E$ with the diagonal
sentence morphism $\theta:E\to S$ gives one morphism
$q=\theta \iota_{\PA}(g):E\to S$. For every $e\in\N$, put
$n=F_{\N}(g)(e)=\operatorname{s}(a_\ell,e)$.
Then $(\mathcal G_{\N}q)(e)=\Theta(n)=\ulcorner\alpha(\underline{n})\urcorner$, where
$\alpha(x)$ asserts that the diagonal computation at $x$ has an even output.

Suppose $\Gamma_e$ is consistent. If it proves $\alpha(\underline{n})$,
the proof search selects the odd summand at $(e,n)$. Apply $F_{\N}$ to
$\tau_{\PA}(g\times1_\omega)=\zeta^{-1}\ell$ and evaluate at $(e,n)$.
Since $F_{\N}(g)(e)=n$, program $n$ on input $n$ has odd output.
Hence $\PA\vdash\neg\alpha(\underline{n})$.
If $\Gamma_e$ proves $\neg\alpha(\underline{n})$, the same identity gives
an even output, so $\PA\vdash\alpha(\underline{n})$. Both alternatives contradict consistency
because $\Gamma_e$ extends $\PA$.\footnote{\CEIproof{CategoricalEssentialIncompleteness/V46ArithmeticWordSentences}{L126-L144}{The composite and its sentence code},
\CEIproof{CategoricalEssentialIncompleteness/V46ArithmeticWordSearch}{L123-L141}{the two summands at a consistent index},
and \CEIproof{CategoricalEssentialIncompleteness/V46ArithmeticWordSearch}{L183-L201}{independence for the equational proof search}.}

\subsection{Finite proofs and the theorem domain for a Miller sequence}

In Lemma~\ref{lem:miller-parameterized-deduction}, let $P$ be the
parameter object, $S$ the sentence object and $\Fm$ the formula object.
Let $A\hookrightarrow P\times S$ specify the axioms.
The list criterion in
\hyperref[par:initial-lists]{Appendix~\ref*{app:categorical-hypotheses}}
gives an initial derivation algebra for these rules. Numerical derivation codes
in the Miller category give another presentation of this algebra.
The conclusion morphism $c_A:D_A\to P\times\Fm$
sends a derivation of $\varphi$ at parameter $w$ to $(w,\varphi)$.
For the inference endofunctor $H$ on
$\mathcal D_a/(P\times\Fm)$, write $\delta:H(D_A,c_A)\to(D_A,c_A)$
for the algebra of finite derivations. Given an algebra
$\beta:H(Q,q)\to(Q,q)$ with $q:Q\to P\times\Fm$, its interpretation of derivations
is the unique $\widehat\beta:D_A\to Q$ satisfying
\[
     q\widehat\beta=c_A,\qquad \widehat\beta\delta=\beta H(\widehat\beta).
\]
The equation \texttt{printedFold\_conclusion} fixes both the parameter and
the conclusion. The equation \texttt{printedFold\_constructor} determines
$\widehat\beta$ at each leaf and at each application of an inference rule.
A logical axiom leaf at $w$ carries an instance of a
logical scheme. A nonlogical axiom leaf with sentence $\psi$ at $w$
requires $(w,\psi)\in A$.\footnote{%
\CEIproof{CategoricalEssentialIncompleteness/V46MillerParameterizedDeduction}{L97-L126}{The inference algebra and the two equations}
and \CEIproof{CategoricalEssentialIncompleteness/V46MillerParameterizedDeduction}{L130-L151}{initiality for every axiom subobject}.}

For Theorem~\ref{thm:miller-incompleteness}, let $\Gamma$ be the
$\mathcal E_a$-semidecidable set of axiom codes for an extension
of $T_a$. Let $c_\Gamma:D_{\Gamma,S}\to S$ send each derivation
ending in a sentence to that sentence. In the numerical
presentation of $S$, write $s_\varphi$ for the point representing
a closed formula $\varphi$ and $\mathrm{Thm}_\Gamma$ for the domain of the
partial identity $\ran(c_\Gamma)$. The comparison with finite Hilbert
proofs gives
\[
  s_\varphi\in\mathrm{Thm}_\Gamma
    \quad\Longleftrightarrow\quad \Gamma\vdash\varphi .
\]
The comparison of proof objects preserves conclusions and inference
rules. For an arbitrary axiom monomorphism $m:Z\hookrightarrow S$,
let $\Gamma_m$ be the set of sentence words encoding its image in the
numerical presentation. Write $i_{\Gamma_m}:A_{\Gamma_m}\hookrightarrow S$
for the axiom subobject reconstructed from these words.
The isomorphism $u:Z\xrightarrow{\cong}A_{\Gamma_m}$ satisfies
$i_{\Gamma_m}u=m$. Relabeling axiom leaves by $u$ preserves their
sentences; initiality extends this relabeling to derivations, preserving
conclusions. Relabeling by $u^{-1}$ gives the reverse inclusion of
sentence-conclusion images in $S$. Thus the displayed equivalence applies to $m$
with $\Gamma=\Gamma_m$. Pullback of this theorem domain along
$\nu:S\to S$ gives the refutation domain.\footnote{%
\CEIproof{CategoricalEssentialIncompleteness/V46MillerCanonicalProofComparison}{L155-L178}{Preservation of conclusions and inference rules},
\CEIproof{CategoricalEssentialIncompleteness/V46MillerTheoryDomainApplication}{L59-L98}{the equivalence with finite provability}, and
\CEIproof{CategoricalEssentialIncompleteness/V46MillerCanonicalAxiomIncompleteness}{L139-L192}{recovery of the axiom subobject and conclusion image}.
See also \CEIproof{CategoricalEssentialIncompleteness/V46MillerCanonicalAxiomIncompleteness}{L327-L342}{inseparability and the independent sentence}.}


\begin{thebibliography}{99}
\addcontentsline{toc}{section}{\refname}
\small
\bibitem{Aczel}
P.~Aczel, \emph{An introduction to inductive definitions},
in J.~Barwise (ed.), Handbook of Mathematical Logic,
North-Holland, 1977, pp.~739--782.
\href{https://lawrencecpaulson.github.io/papers/Aczel-Inductive-Defs.pdf}{Text}.

\bibitem{Adamek1974}
J.~Ad\'amek, \emph{Free algebras and automata realizations in the language
of categories}, Comment. Math. Univ. Carolin. \textbf{15} (1974),
589--602. \href{https://dml.cz/handle/10338.dmlcz/105583}{Text}.

\bibitem{BarendregtTerwijn}
H. Barendregt and S.~A. Terwijn, \emph{Fixed point theorems for
precomplete numberings}, Ann. Pure Appl. Logic \textbf{170} (2019),
1151--1161.
\href{https://doi.org/10.1016/j.apal.2019.04.013}{doi:10.1016/j.apal.2019.04.013}.

\bibitem{BauerHanson}
A.~Bauer and J.~E. Hanson, \emph{The Countable Reals},
\href{https://arxiv.org/abs/2404.01256v3}{arXiv:2404.01256v3}, 2026.

\bibitem{Bernardi}
C.~Bernardi, \emph{Precomplete equivalence relations in dominical
categories}, Proc. Amer. Math. Soc. \textbf{98} (1986), 124--134.
\href{https://doi.org/10.1090/S0002-9939-1986-0848889-9}{doi:10.1090/S0002-9939-1986-0848889-9}.

\bibitem{Cheng}
Y.~Cheng, \emph{Finding the limit of incompleteness I},
Bull. Symbolic Logic \textbf{26} (2020), 268--286.
\href{https://doi.org/10.1017/bsl.2020.9}{doi:10.1017/bsl.2020.9}.

\bibitem{CockettLists}
J.~R.~B. Cockett, \emph{List-arithmetic distributive categories: Locoi},
J. Pure Appl. Algebra \textbf{66} (1990), no.~1, 1--29.
\href{https://doi.org/10.1016/0022-4049(90)90121-W}{doi:10.1016/0022-4049(90)90121-W}.

\bibitem{CockettComputability}
J.~R.~B. Cockett, \emph{Categories and Computability},
lecture notes, 12 August 2014.
\href{https://cspages.ucalgary.ca/~robin/talks/estonia-winter-2010/estonia-notes.pdf}{Author's text}.

\bibitem{CGHRangeI}
J.~R.~B. Cockett, X.~Guo, and P.~Hofstra,
\emph{Range categories I: General theory},
Theory and Applications of Categories \textbf{26} (2012),
no.~17, pp.~412--452.
\href{https://www.tac.mta.ca/tac/volumes/26/17/26-17abs.html}{Journal page}.

\bibitem{CGHRangeII}
J.~R.~B. Cockett, X.~Guo, and P.~Hofstra,
\emph{Range categories II: Towards regularity},
Theory and Applications of Categories \textbf{26} (2012),
no.~18, pp.~453--500.
\href{https://www.tac.mta.ca/tac/volumes/26/18/26-18abs.html}{Journal page}.

\bibitem{CockettHofstra}
J.~R.~B. Cockett and P.~J.~W. Hofstra,
\emph{Introduction to Turing categories},
Ann. Pure Appl. Logic \textbf{156} (2008), 183--209.

\bibitem{CockettLack}
J.~R.~B. Cockett and S.~Lack, \emph{Restriction categories. I.
Categories of partial maps}, Theoret. Comput. Sci. \textbf{270}
(2002), 223--259.

\bibitem{CockettLackIII}
J.~R.~B. Cockett and S.~Lack,
\emph{Restriction categories III: colimits, partial limits and extensivity},
Math. Structures Comput. Sci. \textbf{17} (2007), 775--817.

\bibitem{CurryCosheaves}
J.~M. Curry, \emph{Dualities between cellular sheaves and cosheaves},
J. Pure Appl. Algebra \textbf{222} (2018), 966--993.
\href{https://doi.org/10.1016/j.jpaa.2017.06.001}
{doi:10.1016/j.jpaa.2017.06.001}.

\bibitem{DiPaolaFixedPoints}
R.~A. Di Paola, \emph{A uniformly, extremely nonextensional formula of
arithmetic with many undecidable fixed points in many theories},
Proc. Amer. Math. Soc. \textbf{91} (1984), 291--297.
\href{https://doi.org/10.2307/2044645}{doi:10.2307/2044645}.

\bibitem{DPH}
R.~A. Di Paola and A.~Heller, \emph{Dominical categories:
recursion theory without elements}, J. Symbolic Logic
\textbf{52} (1987), no.~3, 594--635.
\href{https://doi.org/10.2307/2274352}{doi:10.2307/2274352}.

\bibitem{DPM}
R.~A. Di Paola and F.~Montagna, \emph{Some properties of the syntactic
$p$-recursion categories generated by consistent, recursively enumerable
extensions of Peano arithmetic}, J. Symbolic Logic \textbf{56} (1991),
643--660.

\bibitem{Downey}
R.~G. Downey, \emph{Maximal theories}, Ann. Pure Appl. Logic
\textbf{33} (1987), 245--282.
\href{https://doi.org/10.1016/0168-0072(87)90083-2}{doi:10.1016/0168-0072(87)90083-2}.

\bibitem{Ehrenfeucht}
A.~Ehrenfeucht, \emph{Separable theories},
Bull. Acad. Polon. Sci. S\'er. Sci. Math. Astronom. Phys.
\textbf{9} (1961), no.~1, 17--19.

\bibitem{Ershov1977}
Yu.~L. Ershov, \emph{Teoriya numeratsii} (in Russian),
Nauka, Moscow, 1977.
\href{https://ikfia.ysn.ru/wp-content/uploads/2018/01/Ershov1977ru.pdf}{Text}.

\bibitem{FPT}
M.~Fiore, G.~Plotkin, and D.~Turi,
\emph{Abstract syntax and variable binding},
Proceedings of the Fourteenth Annual IEEE Symposium on Logic in
Computer Science, IEEE Computer Society, 1999, pp.~193--202.
\href{https://doi.org/10.1109/LICS.1999.782615}{doi:10.1109/LICS.1999.782615}.

\bibitem{GabbayPitts}
M.~J. Gabbay and A.~M. Pitts,
\emph{A new approach to abstract syntax with variable binding},
Formal Aspects of Computing \textbf{13} (2002), 341--363.
\href{https://doi.org/10.1007/s001650200016}{doi:10.1007/s001650200016}.

\bibitem{Goedel1931}
K.~G\"odel, \emph{\"Uber formal unentscheidbare S\"atze der Principia
Mathematica und verwandter Systeme~I}, Monatsh. Math. Phys.
\textbf{38} (1931), 173--198.
\href{https://doi.org/10.1007/BF01700692}{doi:10.1007/BF01700692}.

\bibitem{GoguenBurstall}
J.~A. Goguen and R.~M. Burstall,
\emph{A study in the foundations of programming methodology:
Specifications, institutions, charters and parchments},
in D.~Pitt, S.~Abramsky, A.~Poign\'e, and D.~Rydeheard (eds.),
Category Theory and Computer Programming, Lecture Notes in Computer
Science \textbf{240}, Springer, 1986, pp.~313--333.
\href{https://doi.org/10.1007/3-540-17162-2_131}{doi:10.1007/3-540-17162-2\_131}.

\bibitem{GTWW}
J.~A. Goguen, J.~W. Thatcher, E.~G. Wagner, and J.~B. Wright,
\emph{Initial algebra semantics and continuous algebras},
J. ACM \textbf{24} (1977), no.~1, 68--95.
\href{https://doi.org/10.1145/321992.321997}{doi:10.1145/321992.321997}.

\bibitem{HP}
P.~H\'ajek and P.~Pudl\'ak, \emph{Metamathematics of First-Order
Arithmetic}, Perspectives in Logic, Cambridge \mbox{University} Press,
2017 reissue of the Springer text, originally published in 1993.
\href{https://doi.org/10.1017/9781316717271}{doi:10.1017/9781316717271}.

\bibitem{Heller}
A.~Heller, \emph{An existence theorem for recursion categories},
J. Symbolic Logic \textbf{55} (1990), 1252--1268.

\bibitem{HH}
H.~P.~Hirst and J.~L.~Hirst, \emph{A Primer for Logic and Proof},
2015 edition.
\href{https://www.appstate.edu/~hirstjl/primer/hirst.pdf}{Authors' text}.

\bibitem{Janiczak}
A.~Janiczak, \emph{Undecidability of some simple formalized theories},
Fund. Math. \textbf{40} (1953), 131--139.
\href{https://doi.org/10.4064/fm-40-1-131-139}{doi:10.4064/fm-40-1-131-139}.

\bibitem{Jerabek}
E.~Je\v{r}\'{a}bek, \emph{The ubiquity of conservative translations},
Rev. Symb. Log. \textbf{5} (2012), no.~4, 666--678.
\href{https://doi.org/10.1017/S1755020312000226}{doi:10.1017/S1755020312000226}.

\bibitem{Katsumata}
S.-y. Katsumata,
\emph{A generalisation of pre-logical predicates to simply typed formal systems},
in J.~D\'iaz, J.~Karhum\"aki, A.~Lepist\"o, and D.~Sannella (eds.),
Automata, Languages and Programming, Lecture Notes in Computer Science
\textbf{3142}, Springer, 2004, pp.~831--845.
\href{https://doi.org/10.1007/978-3-540-27836-8_70}{doi:10.1007/978-3-540-27836-8\_70}.

\bibitem{Keisler}
H.~J. Keisler, \emph{The ultraproduct construction},
author's survey, 1 June 2010.
\href{https://people.math.wisc.edu/~hkeisler/ultraproducts-web-final.pdf}{Author's text}.

\bibitem{KirstPeters}
D.~Kirst and B.~Peters, \emph{G\"odel's theorem without tears ---
essential incompleteness in synthetic computability},
in B.~Klin and E.~Pimentel (eds.), 31st EACSL Annual Conference on
Computer Science Logic (CSL 2023), Leibniz International Proceedings
in Informatics \textbf{252}, Schloss Dagstuhl, 2023, pp.~30:1--30:18.
\href{https://doi.org/10.4230/LIPIcs.CSL.2023.30}{doi:10.4230/LIPIcs.CSL.2023.30}.

\bibitem{Kleene1950}
S.~C. Kleene, \emph{A symmetric form of G\"odel's theorem},
Proc. Koninkl. Nederl. Akad. Wetensch. \textbf{53} (1950), 800--802.
\href{https://dwc.knaw.nl/DL/publications/PU00018825.pdf}{Text}.

\bibitem{Kleene1952}
S.~C. Kleene, \emph{Introduction to Metamathematics},
North-Holland, Amsterdam, 1952.

\bibitem{Lengyel2004}
F.~Lengyel, \emph{More existence theorems for recursion categories},
Ann. Pure Appl. Logic \textbf{125} (2004), 1--41.

\bibitem{Lengyel2006}
F.~Lengyel, \emph{Locally connected recursion categories},
Technical Report TR-2006011, Graduate Center, City University of New York,
2006. \url{https://academicworks.cuny.edu/gc_cs_tr/277/}.

\bibitem{Corrections}
F.~Lengyel, \emph{Corrections to More existence theorems for recursion
categories}, version 10, 20 October 2026,
\href{https://github.com/flengyel/errata/blob/5555e4fa1da7b8e3a0836dd1fbf1ca385cacd03b/lengyel2004/lengyel2004_repairs_v10.tex}{source}.

\bibitem{Composition}
F.~Lengyel, \emph{Pointwise provable equality and the failure of
composition}, 2026,
\href{https://arxiv.org/abs/2609.25556}{arXiv:2609.25556}.

\bibitem{MaiettiLists}
M.~E. Maietti, \emph{Joyal's arithmetic universe as list-arithmetic pretopos},
Theory and Applications of Categories \textbf{24} (2010),
no.~3, 39--83.
\href{https://www.kurims.kyoto-u.ac.jp/EMIS/journals/TAC/volumes/24/3/24-03.pdf}{Published article}.

\bibitem{MartinPourEl}
D.~A. Martin and M.~B. Pour-El, \emph{Axiomatizable theories with few
axiomatizable extensions}, J. Symbolic Logic \textbf{35} (1970), 205--209.
\href{https://doi.org/10.2307/2270510}{doi:10.2307/2270510}.

\bibitem{Miller2004}
J.~S. Miller, \emph{Degrees of unsolvability of continuous functions},
J. Symbolic Logic \textbf{69} (2004), no.~2, 555--584.
\href{https://doi.org/10.2178/jsl/1082418543}{doi:10.2178/jsl/1082418543}.
\href{https://people.math.wisc.edu/~jsmiller8/Papers/continuous.pdf}{Author's text}.

\bibitem{Montagna}
F.~Montagna, \emph{``Pathologies'' in two syntactic categories of partial
maps}, Notre Dame J. Formal Logic \textbf{30} (1989), 105--116.

\bibitem{MPV}
J.~Murwanashyaka, F.~Pakhomov, and A.~Visser,
\emph{There are no minimal essentially undecidable theories},
J. Logic Comput. \textbf{34} (2024), 1159--1171.
\href{https://doi.org/10.1093/logcom/exad005}{doi:10.1093/logcom/exad005}.

\bibitem{PourEl}
M.~B. Pour-El, \emph{Effectively extensible theories},
J. Symbolic Logic \textbf{33} (1968), no.~1, 56--68.
\href{https://doi.org/10.2307/2270052}{doi:10.2307/2270052}.

\bibitem{PourEl1970}
M.~B. Pour-El, \emph{A recursion-theoretic view of axiomatizable theories},
Dialectica \textbf{24} (1970), no.~4, 267--276.
\href{https://www.jstor.org/stable/42970364}{JSTOR 42970364}.
\href{https://pi.math.cornell.edu/~yytran/PourEl_recursion_axiomatizable_theories.pdf}{Full text}.

\bibitem{Ramesh2023}
S.~Ramesh, \emph{Introspective Theories and Geminal Categories},
Ph.D. dissertation, University of California, Berkeley, 2023.
\href{https://escholarship.org/uc/item/3mn0c475}{University repository}.

\bibitem{RobinsonRosolini}
E.~Robinson and G.~Rosolini, \emph{Categories of partial maps},
Inform. and Comput. \textbf{79} (1988), no.~2, 95--130.
\href{https://doi.org/10.1016/0890-5401(88)90034-X}{doi:10.1016/0890-5401(88)90034-X}.

\bibitem{RosoliniThesis}
G.~Rosolini, \emph{Continuity and effectiveness in topoi}, D.Phil.
thesis, University of Oxford, 1986.

\bibitem{Rosolini}
G.~Rosolini, \emph{Representation theorems for $P$-categories},
in F.~Borceux (ed.), \emph{Categorical Algebra and its Applications},
Lecture Notes in Mathematics \textbf{1348}, Springer, Berlin, 1988,
307--315. \href{https://doi.org/10.1007/BFb0081368}{doi:10.1007/BFb0081368}.

\bibitem{Shoenfield}
J.~R. Shoenfield, \emph{Degrees of formal systems},
J. Symbolic Logic \textbf{23} (1958), no.~4, 389--392.
\href{https://doi.org/10.2307/2964013}{doi:10.2307/2964013}.

\bibitem{Smullyan}
R.~M. Smullyan, \emph{Theory of Formal Systems},
Annals of Mathematics Studies, no.~47, Princeton University Press,
Princeton, 1961.

\bibitem{vanDijkGO}
J.~van Dijk and A.~Gietelink Oldenziel,
\emph{G\"odel incompleteness through arithmetic universes after A.~Joyal},
2020. \href{https://arxiv.org/abs/2004.10482}{arXiv:2004.10482}.

\bibitem{VisserEHU}
A.~Visser, \emph{Essential hereditary undecidability},
Arch. Math. Logic \textbf{63} (2024), nos.~5--6, 529--562.
\href{https://doi.org/10.1007/s00153-024-00911-y}{doi:10.1007/s00153-024-00911-y}.

\bibitem{Voutsadakis}
G.~Voutsadakis, \emph{Categorical abstract algebraic logic:
categorical algebraization of first-order logic without terms},
Arch. Math. Logic \textbf{44} (2005), no.~4, 473--491.
\href{https://doi.org/10.1007/s00153-004-0266-7}{doi:10.1007/s00153-004-0266-7}.

\bibitem{Wissmann}
T.~Wi\ss{}mann, \emph{Minimality notions via factorization systems and examples},
Log. Methods Comput. Sci. \textbf{18} (2022),
no.~3, article~31, 31:1--31:26.
\href{https://doi.org/10.46298/lmcs-18(3:31)2022}{doi:10.46298/lmcs-18(3:31)2022}.
\bibitem{WittocxMarienDenecker}
J.~Wittocx, M.~Mari\"en, and M.~Denecker,
\emph{Grounding FO and FO(ID) with bounds},
J. Artif. Intell. Res. \textbf{38} (2010), 223--269.
\href{https://doi.org/10.1613/jair.2980}{doi:10.1613/jair.2980}.
\end{thebibliography}
\end{document}